\documentclass[11pt,a4paper,reqno]{amsart}
\usepackage[T1]{fontenc}
\usepackage{lmodern,amssymb,mathtools}
\usepackage[left=29mm,right=29mm,top=27mm,bottom=26mm]{geometry}
\usepackage{xcolor}
\usepackage{tikz}
\usepackage[colorlinks,linkcolor=teal,urlcolor=teal,citecolor=teal]{hyperref}
\makeatletter
\renewcommand{\@captionfont}{\normalfont\small}
\makeatother
\newtheorem{theorem}{Theorem}[section]
\newtheorem*{euclideantheorem}{Theorem}
\newtheorem{proposition}[theorem]{Proposition}
\newtheorem{corollary}[theorem]{Corollary}
\numberwithin{equation}{section}
\newtheorem{lemma}[theorem]{Lemma}
\theoremstyle{definition}
\newtheorem{example}{Example}[section]
\newtheorem*{remark}{Remark}
\theoremstyle{plain}
\newcommand{\R}{\mathbb R}
\newcommand{\TV}{\operatorname{Var}}
\newcommand{\p}{\partial}
\newcommand{\M}{\mathcal M}
\newcommand{\id}{\mathrm{Id}}
\newcommand{\dd}{\,d}
\newcommand{\e}{\varepsilon}
\newcommand{\norm}[1]{\left\|#1\right\|}
\newcommand{\sph}{\mathbb S^{n-1}}
\title[Local smoothing for rough coefficients]{Local smoothing for wave equations\\ with rough coefficients}
\author{David Lee}
\address{School of Mathematical and Physical Sciences,\newline\hspace*{\parindent}University of Technology Sydney, Sydney, Australia}
\email{\href{mailto:davidchanwoo.lee@uts.edu.au}{davidchanwoo.lee@uts.edu.au}}
\author{Alex Rose}
\address{Mathematical Sciences Institute,\newline\hspace*{\parindent}Australian National University, Canberra, Australia}
\email{\href{mailto:alex.rose@anu.edu.au}{alex.rose@anu.edu.au}}
\date{21 December 2026}
\subjclass[2020]{Primary 42B37, 35L05;
Secondary 35R05, 42B15, 42B25}

\keywords{Local smoothing, rough coefficients, bounded variation, wave equation, Kakeya maximal function, refraction}
\hypersetup{bookmarksdepth=3,pdftitle={Local smoothing for wave equations with rough coefficients},pdfauthor={David Lee and Alex Rose}}
\begin{document}
\begin{abstract}
We study how the direction of variation of the coefficients of a wave
equation affects local smoothing. For uniformly elliptic operators of the form
\[
 L=-\sum_{j=1}^n \partial_{x_j}\big(a_j(x_j)\partial_{x_j}\big),
\]
where each \(a_j\) is of bounded variation, we obtain the full
conjectured Euclidean range of local smoothing estimates in every
dimension \(n\ge1\).
\par
For \(1<p<\infty\) we prove a two-sided transference theorem for the
joint spectral multipliers of the coordinate operators. For finite
families of smooth kernels supported in a fixed cube and even in each
variable, the \(L^p\) operator norms of these multipliers and the
corresponding Euclidean convolutions are comparable, uniformly in the
size of the family and the norm on the target space. In particular, for \(2\leq p<\infty\), the
\(L^p_x\to L^p_{t,x}\) norms of the spectrally localised half-wave
propagators are comparable to their Euclidean counterparts uniformly
at high frequencies.
\par
For stratified media described by
\[
 H=-\partial_z\big(a(z)\partial_z\big)-b(z)\Delta_x,
 \qquad (x,z)\in\mathbb R^{n-1}\times\mathbb R,
\]
we obtain a characterisation in dimensions \(n\geq 3\). Suppose that \(a\)
and \(b\) are uniformly positive, of bounded variation and constant on
each side of a bounded slab. The critical local smoothing estimate with
arbitrarily small Sobolev loss holds on every bounded time interval if and
only if \(b\) is constant almost everywhere. Otherwise at least \(1/(4n)\)
derivatives are necessary at \(p=2n/(n-1)\) on some interval after
transmission. This obstruction persists for arbitrarily small smooth
perturbations of the Euclidean coefficients.
\par
When \(b\) is nonconstant, we show that from each point of an open set
one can send a ray which, after transmission, lies in a common hyperplane
throughout a fixed time interval. By taking a weak limit of the transmission coefficient
on the frequency scale of a wave packet, we recover the resulting
concentration of the wave in the presence of internal reflections.
\par
For \(L\) in dimensions \(n\ge2\) we also prove a local spherical
maximal theorem in the sharp range \(n/(n-1)<p<\infty\) and obtain
restriction and extension estimates for generalised eigenfunctions.
If \(\max_j\TV(\log a_j)<2\pi\), we obtain the global spherical
maximal theorem and Bochner--Riesz summability in the Euclidean
range. For finitely many constant layers in each coordinate direction
we prove Kakeya and Nikodym estimates with energy weights and, under
an additional variation hypothesis, with absolute amplitude weights.
\end{abstract}
\maketitle
\clearpage
\begingroup\small
\hypersetup{linktoc=all,linkcolor=blue!50!black}
\setcounter{tocdepth}{2}
\tableofcontents
\endgroup
\clearpage

\section{Introduction}\label{intro}
In 1991 Sogge \cite{Sogge} formulated the local smoothing conjecture
for the Euclidean wave equation. The problem is to determine how much
of the loss of derivatives in the fixed-time \(L^p\) estimates for the
wave equation one can recover by averaging in time. The conjecture has
long been known to imply the Bochner--Riesz, Fourier restriction and
\mbox{Kakeya conjectures~\cite{BHSsurvey,Tao,BCSS}}.
\par
In this article we investigate to what extent the Euclidean local
smoothing estimates persist for wave equations with rough coefficients.
Consider \(\p_t^2u+Lu=0\), where \(L=-\operatorname{div}(A\nabla)\)
and \(A\) is a real symmetric, uniformly elliptic matrix with bounded
measurable coefficients. We seek conditions on \(A\) under which
\[
 \norm{e^{it\sqrt L}f}_{L^p(J\times\R^n)}
 \lesssim_{J,p,s,L}\norm f_{W^{s,p}(\R^n)}
\]
holds on every bounded time interval \(J\) for the Euclidean range
of \(p\) and \(s\).
\par
One may interpret this problem physically in terms of wave propagation
through stratified media. In a medium consisting of homogeneous layers,
the total variation of a coefficient is simply the sum of the absolute
sizes of its jumps across the interfaces. It is therefore natural to
consider coefficients of bounded variation.
\par
We shall see that the direction in which the coefficients vary plays
a decisive role. For operators of the form
\[
 L=-\sum_{j=1}^n\p_{x_j}\big(a_j(x_j)\p_{x_j}\big),
\]
with each \(a_j\) of bounded variation, we obtain the full Euclidean
range in every dimension \(n\ge1\). The wave speed in each coordinate
direction may vary along that direction but is constant in all
transverse directions. To see what can happen when the
tangential speed varies with depth, we compare two media with the
same normal speed.

\begin{figure}[!htb]
\centering
\definecolor{slabink}{HTML}{354654}
\definecolor{slablight}{HTML}{9CCBBF}
\definecolor{slabdeep}{HTML}{67A59A}
\definecolor{slablavender}{HTML}{C6B3E8}
\definecolor{slablavenderside}{HTML}{9983C2}
\definecolor{rayink}{HTML}{212948}
\begin{tikzpicture}[x=1pt,y=1pt,font=\footnotesize,
 normalmark/.style={draw=white,opacity=.63,line width=.66pt},
 tanmark/.style={draw=white,opacity=.63,line width=.65pt},
 edge/.style={draw=slabink!38,line width=.32pt,line join=round},
 ray/.style={draw=rayink,line width=1.13pt,line join=round,line cap=round},
 tip/.style={draw=rayink,line width=1.13pt,->,>=stealth}]
% Orthographic cutaways. The incident tangential slowness is 5/12.
% For H^2 = a xi_z^2 + b xi_x^2 = 1 the horizontal displacement
% per unit vertical distance is b p / sqrt(a(1-b p^2)).
\pgfmathsetmacro{\runin}{25*5/sqrt(119)}
\pgfmathsetmacro{\runone}{44*5/(2*sqrt(119))}
\pgfmathsetmacro{\runtwo}{44*5/sqrt(11)}
\foreach \offset/\j/\run/\kind in
 {0/1/\runone/Anisotropic,222/2/\runtwo/Isotropic}{
 \begin{scope}[xshift=\offset pt]
  % The two exterior regions are the same in both panels.
  \path[edge,fill=slabink!3] (0,94)--(33,110)--(178,110)--(145,94)--cycle;
  \foreach \low/\high in {0/25,69/94}{
    \path[edge,fill=slabink!7] (0,\low) rectangle (145,\high);
    \path[edge,fill=slabink!20] (145,\low)--(178,\low+16)
      --(178,\high+16)--(145,\high)--cycle;
  }
  % Vertical strokes mark the change in A_zz. The additional horizontal
  % strokes mark the simultaneous change in both tangential entries.
  \ifnum\j=1
    \path[edge,top color=slablight!80!white,bottom color=slablight] (0,25) rectangle (145,69);
    \path[edge,fill=slabdeep] (145,25)--(178,41)--(178,85)--(145,69)--cycle;
  \else
    \path[edge,top color=slablavender!78!white,bottom color=slablavender] (0,25) rectangle (145,69);
    \path[edge,fill=slablavenderside] (145,25)--(178,41)--(178,85)--(145,69)--cycle;
  \fi
  \foreach \u in {4.5,12.5,...,140.5}
    \draw[normalmark] (\u,25)--(\u,69);
  \foreach \k in {1,...,5}
    \draw[normalmark] ({145+33*\k/6},{25+16*\k/6})--++(0,44);
  \ifnum\j=2
    \foreach \v in {31,39,...,63}
      \draw[tanmark] (0,\v)--(145,\v)--++(33,16);
  \fi
  \foreach \h/\level in {25/0,69/1}{
    \draw[slabink!58,line width=.4pt] (0,\h)--(145,\h)--(178,\h+16);
    \node[left,font=\scriptsize] at (0,\h) {$z=\level$};
  }
  \foreach \x in {10,27,44}{
    \begin{scope}[xshift=\x pt]
      \draw[ray,preaction={draw=white,line width=1.85pt}] (0,94)--(\runin,69)--++(\run,-44)--++(\runin,-25);
      \draw[tip] (0,94)--({.68*\runin},77);
      \draw[tip] (\runin,69)--++({.58*\run},-25.52);
      \draw[tip] ({\runin+\run},25)--++({.68*\runin},-17);
    \end{scope}
  }
  % Tangential axes follow the edges of the slab.
  \begin{scope}[shift={(93,77)},font=\scriptsize,>=stealth,
                every node/.style={inner sep=1.4pt}]
    \draw[->,slabink,line width=.65pt] (0,0)--(27,0) node[right] {\(x_1\)};
    \draw[->,slabink,line width=.65pt] (0,0)--(22,10.67) node[right] {\(x_2\)};
    \draw[->,slabink,line width=.65pt] (0,0)--(0,23) node[above] {\(z\)};
  \end{scope}
  \ifnum\j=1
    \node[font=\small] at (86,-12) {\(L_1\quad A=\operatorname{diag}(1,1,a(z))\)};
  \else
    \node[font=\small] at (86,-12) {\(L_2\quad A=\operatorname{diag}(a(z),a(z),a(z))\)};
  \fi
 \end{scope}
}
\fill[slablight] (18,-34) rectangle (38,-24);
\foreach \u in {20.5,25.5,...,35.5} \draw[normalmark] (\u,-34)--(\u,-24);
\node[right] at (40,-29) {Only normal speed doubles};
\fill[slablavender] (237,-34) rectangle (257,-24);
\foreach \u in {239.5,244.5,...,254.5} \draw[normalmark] (\u,-34)--(\u,-24);
\foreach \v in {-32,-29,-26} \draw[tanmark] (237,\v)--(257,\v);
\node[right] at (259,-29) {Both speeds double};
\end{tikzpicture}
\caption{Refraction in the \(x_1z\)-plane in Example~\ref{ex:slab}.
The parallel rays bend towards the normal for \(L_1\) and away from it
for \(L_2\).}
\label{fig:media}
\end{figure}
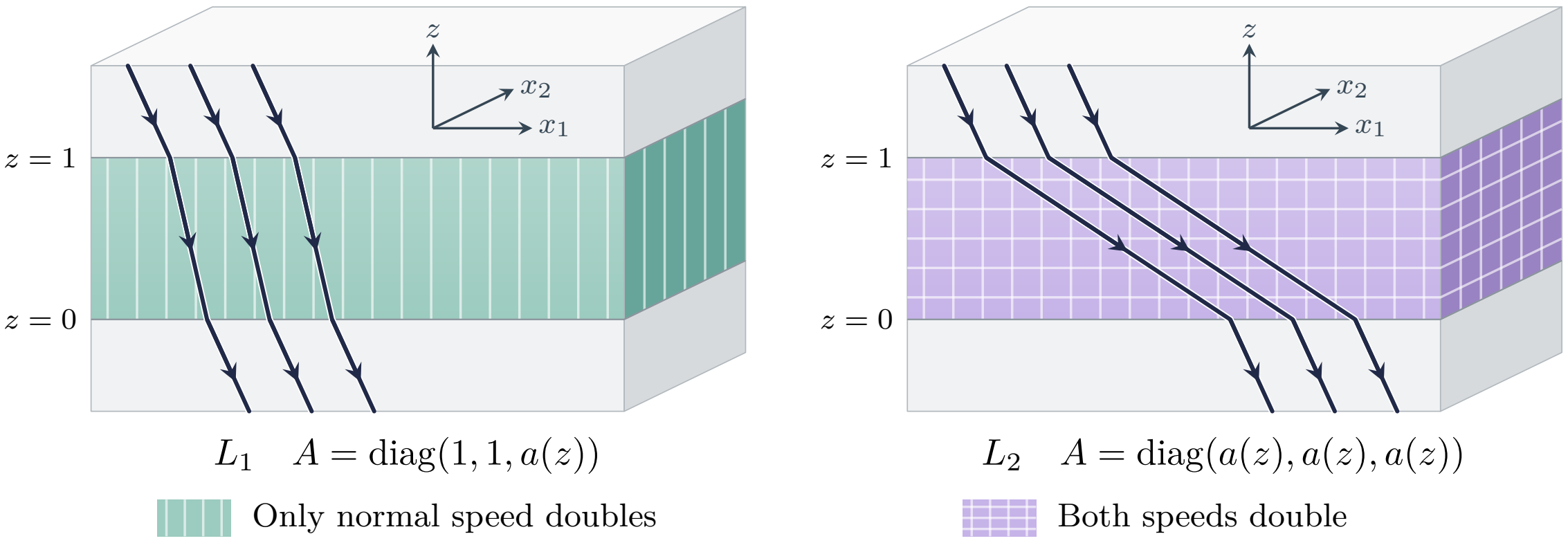

\begin{example}[Two stratified media]\label{ex:slab}
Write \((x,z)\in\R^2\times\R\), where \(z\) denotes depth. Let
\(a(z)=1+3\mathbf{1}_{(0,1)}(z)\) and consider
\[
 L_1=-\p_z(a(z)\p_z)-\Delta_x,\qquad
 L_2=-\p_z(a(z)\p_z)-a(z)\Delta_x .
\]
The normal speed doubles inside the slab in both media. The tangential
speed remains one for \(L_1\) and doubles for \(L_2\) (Figure~\ref{fig:media}).
\par
For \(L_1\) only the normal coefficient varies with depth, so
Theorem~\ref{main} gives the full Euclidean range. In particular, at
\(p=3\) every \(s>0\) suffices on every bounded time interval.
For \(L_2\) the coefficients of the \(x_1\)- and \(x_2\)-derivatives
also depend on \(z\), violating separation. Theorem~\ref{layerthm}
shows that the Euclidean range fails for \(L_2\) since at \(p=3\)
there is an interval on which \(s\ge1/12\) is necessary.
\end{example}

To see how the loss arises, consider rays
entering the slab from different directions.
The \emph{incident slope} \(m_j=dx_j/dz\) is the change in \(x_j\)
per unit change in \(z\) before the ray enters the slab. Fix a small
nonzero \(m_1\) and vary \(m_2\) near zero. For \(L_1\) the displacement
in \(x_1\) across the slab is independent of \(m_2\). For \(L_2\)
we can vary \(m_2\) to compensate for differences in the entry
positions \(x_1\) and thereby arrange for initially dispersed rays
to emerge in a common plane. The resulting concentration of wave
packets accounts for the loss of derivatives in Example~\ref{ex:slab}.
We explain the geometry in Section~\ref{refraction} (Figure~\ref{fig:transmitted}).

\begin{figure}[!htb]
\centering
\definecolor{profileblue}{HTML}{1B527F}
\begin{tikzpicture}[x=78pt,y=15pt,font=\scriptsize,
  profile/.style={draw=profileblue,line width=.95pt,line join=round,line cap=round},
  guide/.style={draw=black!30,line width=.35pt,dash pattern=on 1.7pt off 1.7pt}]
\foreach \offset/\name in {0/{(a) Step},144/{(b) Smooth bump},288/{(c) Cantor profile}}{
 \begin{scope}[xshift=\offset pt]
  \fill[profileblue!5] (0,0) rectangle (1,4.4);
  \draw[guide] (0,0)--(0,4.4) (1,0)--(1,4.4) (-.18,4)--(1.18,4);
  \draw[black!60,line width=.4pt] (-.18,4.5) node[above,black] {$a(z)$}
    --(-.18,0)--(1.2,0) node[right,black] {$z$};
  \foreach \v in {1,4} \draw[black!60] (-.18,\v)--(-.215,\v) node[left,black] {$\v$};
  \foreach \v in {0,1} \draw[black!60] (\v,0)--(\v,-.15) node[below,black] {$\v$};
  \node[font=\small] at (.5,-1.55) {\name};
  \draw[profile] (-.18,1)--(0,1) (1,1)--(1.18,1);
 \end{scope}
}
\draw[profile] (0,1)--(0,4)--(1,4)--(1,1);
\begin{scope}[xshift=144pt]
 \draw[profile] (0,1)--(.1,1) -- plot[domain=.101:.899,samples=101,variable=\t]
   (\t,{1+3*exp(4-.64/((\t-.1)*(.9-\t)))}) --(1,1);
\end{scope}
% Piecewise linear approximations of the Cantor function and its reflection.
\begin{scope}[xshift=288pt]
 \def\stair#1#2#3#4#5{%
   \ifnum#1=0
     \draw[profile] (#2,#3)--(#4,#5);
   \else
     \pgfmathsetmacro{\lt}{(2*#2+#4)/3}
     \pgfmathsetmacro{\rt}{(#2+2*#4)/3}
     \pgfmathsetmacro{\midy}{(#3+#5)/2}
     \draw[profile] (\lt,\midy)--(\rt,\midy);
     \edef\nextsteps{\noexpand\stair{\number\numexpr#1-1\relax}{#2}{#3}{\lt}{\midy}%
       \noexpand\stair{\number\numexpr#1-1\relax}{\rt}{\midy}{#4}{#5}}\nextsteps
   \fi}
 \stair{5}{0}{1}{.5}{4}
 \stair{5}{.5}{4}{1}{1}
\end{scope}
\end{tikzpicture}
\caption{Three depth profiles of equal total variation in
Example~\ref{ex:profiles}. The distributional
derivative is purely atomic in (a), absolutely continuous in (b) and
singular continuous in (c). Panel (c) shows the fifth approximation.}
\label{fig:profiles}
\end{figure}
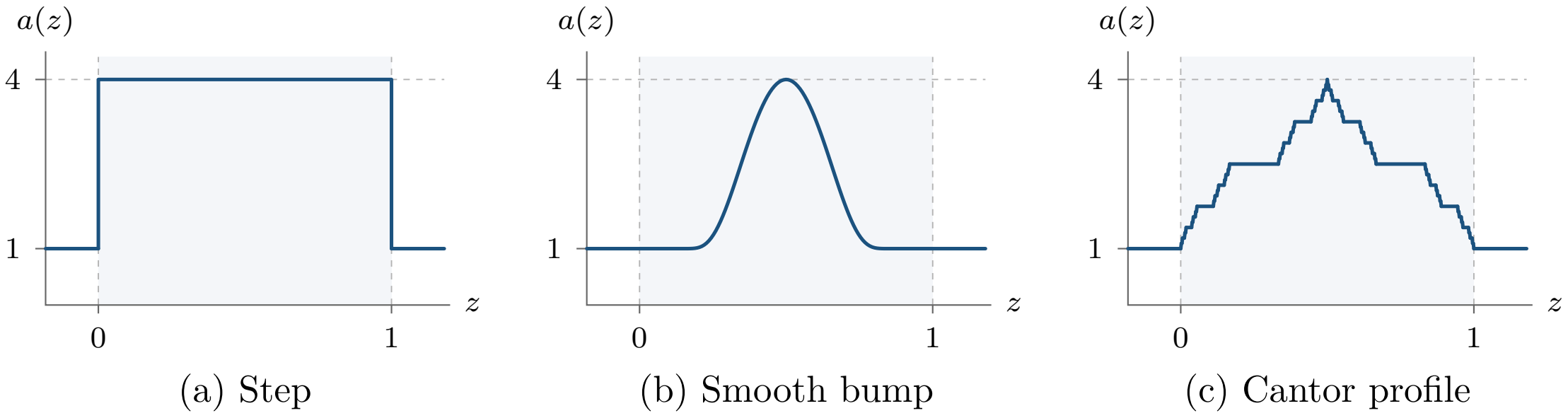

\begin{example}[Continuous and discontinuous profiles]\label{ex:profiles}
Consider the two operators \(L_1\) and \(L_2\) of Example~\ref{ex:slab},
now allowing the depth profile \(a\) to vary. Figure~\ref{fig:profiles}
illustrates three choices of \(a\), each with total variation six.
The first is the step function of Example~\ref{ex:slab}. The second
is a smooth bump. For the third we rescale the Cantor function to
rise from one to four on \([0,1/2]\) and reflect its graph about
\(z=1/2\). The resulting profile is continuous with derivative zero
almost everywhere.
\par
In all three cases \(L_1\) admits the full Euclidean range of local
smoothing estimates, whereas \(L_2\) requires \(s\ge1/12\) at \(p=3\).
The same conclusions hold upon replacing \(a\) by \(1+\delta(a-1)\)
for any \(0<\delta<1\) (Section~\ref{stratified-results}).
\end{example}

More generally, for the stratified media of Theorem~\ref{layerthm} in
dimensions \(n\ge3\), the Euclidean estimate at the critical exponent
holds on every bounded interval for every \(s>0\) if and only if the
tangential wave speed is constant almost everywhere. Thus even
arbitrarily small smooth perturbations of the Euclidean coefficients
can force a positive loss of derivatives at the critical exponent.

In Example~\ref{ex:slab} two parallel interfaces suffice to produce
a loss of derivatives for \(L_2\). We now consider how many interfaces a medium can admit while
retaining the full Euclidean range. Under separation we can arrange
for infinitely many interfaces to meet every open ball in the unit
cube, with uniform estimates at every stage of the construction.

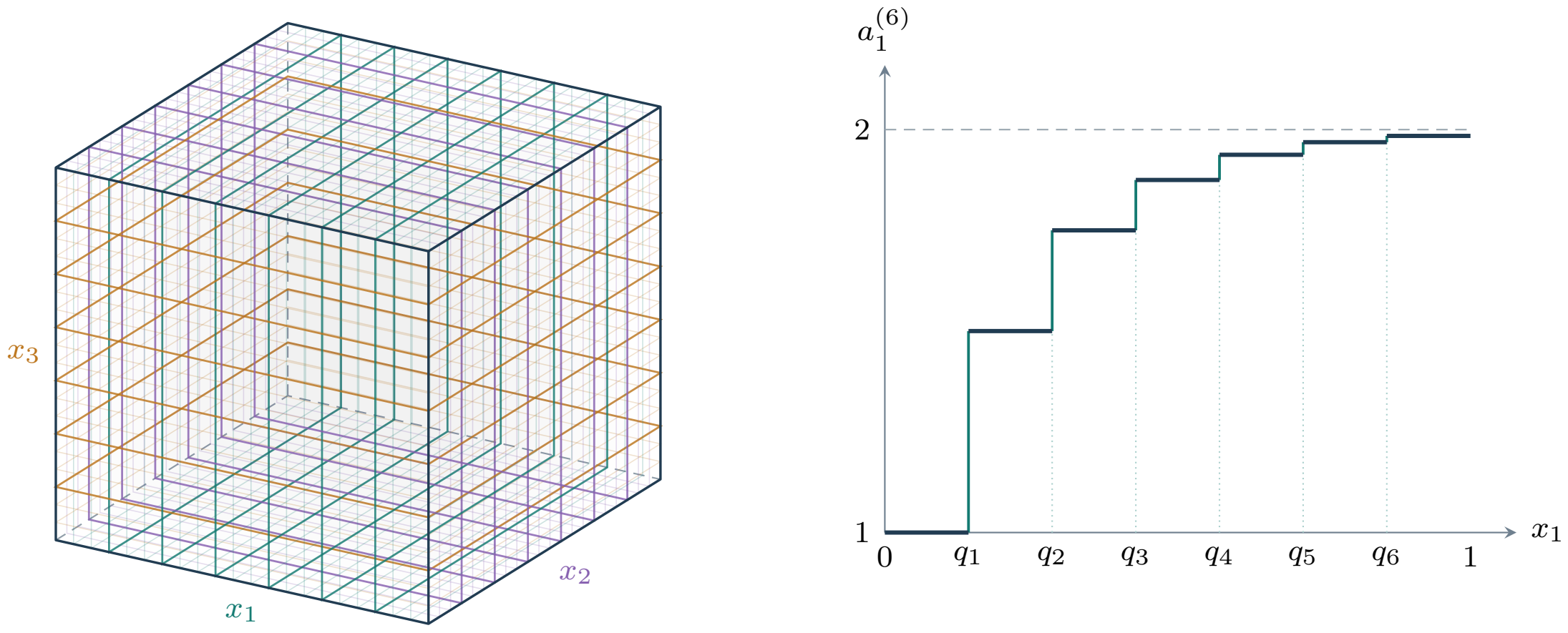
\begin{figure}[!htb]
\centering
\definecolor{planeone}{HTML}{147B72}
\definecolor{planetwo}{HTML}{8760B0}
\definecolor{planethree}{HTML}{BD761D}
\definecolor{cubeink}{HTML}{213C52}
\begin{tikzpicture}[font=\scriptsize,
 plane/.style={fill=#1,draw=#1,fill opacity=.007,weight},
 rim/.style={draw=cubeink,line join=round,line width=.64pt}]
% Three families of parallel sections of the unit cube.
\begin{scope}[x={(98pt,-22pt)},y={(61pt,38pt)},z={(0pt,98pt)}]
 \draw[cubeink!50,densely dashed] (0,0,0)--(0,1,0)--(1,1,0)
       (0,1,0)--(0,1,1);
 % Keep the first six positions k/7 and trisect the seven gaps.
 \foreach \k in {1,...,20}{
  \pgfmathsetmacro{\q}{\k/21}
  \ifnum\numexpr\k/3*3\relax=\k\relax
    \tikzset{weight/.style={draw opacity=.82,line width=.52pt}}
  \else
    \tikzset{weight/.style={draw opacity=.21,fill opacity=.003,line width=.3pt}}
  \fi
  \path[plane=planetwo] (0,\q,0)--(1,\q,0)--(1,\q,1)--(0,\q,1)--cycle;
  \path[plane=planeone] (\q,0,0)--(\q,1,0)--(\q,1,1)--(\q,0,1)--cycle;
  \path[plane=planethree] (0,0,\q)--(1,0,\q)--(1,1,\q)--(0,1,\q)--cycle;
 }
 \draw[rim] (0,0,0)--(1,0,0)--(1,1,0)--(1,1,1)--(0,1,1)--(0,0,1)--cycle
   (0,0,1)--(1,0,1)--(1,1,1) (1,0,0)--(1,0,1);
 \path (.5,0,0) node[below=2pt,planeone] {\(x_1\)}
       (1,.5,0) node[below right,planetwo] {\(x_2\)}
       (0,0,.5) node[left,planethree] {\(x_3\)};
\end{scope}
% First six rational positions. Horizontal segments include their right endpoints.
\begin{scope}[shift={(218pt,2pt)},x=22pt,y=106pt]
 \draw[cubeink!65,->,>=stealth] (0,0)--(7.55,0) node[right,black] {\(x_1\)};
 \draw[cubeink!65,->,>=stealth] (0,0)--(0,1.16) node[above,black] {\(a_1^{(6)}\)};
 \draw[cubeink!45,densely dashed] (0,1) node[left,black] {\(2\)}--(7,1);
 \node[left] at (0,0) {\(1\)};
 \node[below] at (0,0) {\(0\)};
 \node[below] at (7,0) {\(1\)};
 \foreach \k in {1,...,6}{
  \pgfmathsetmacro{\hi}{1-1/(2^\k)}
  \pgfmathsetmacro{\lo}{1-2/(2^\k)}
  \draw[planeone!35,densely dotted] (\k,0)--(\k,\lo);
  \draw[planeone,line width=.72pt] (\k,\lo)--(\k,\hi);
  \node[below] at (\k,0) {\(q_{\k}\)};
  \draw[cubeink,line width=1.12pt] (\k-1,\lo)--(\k,\lo);
 }
 \draw[cubeink,line width=1.12pt] (6,.984375)--(7,.984375);
\end{scope}
\end{tikzpicture}
\caption{The first twenty interfaces in each coordinate direction
in Example~\ref{ex:dense}. We take \(q_k=k/7\) for \(1\le k\le6\)
and then trisect the seven intervals. The six darker teal planes
correspond to the jumps of \(a_1^{(6)}\) shown on the right.}
\label{fig:dense}
\end{figure}

\begin{example}[Dense families of interfaces]\label{ex:dense}
Let \((q_k)_{k\ge1}\) enumerate \(\mathbb Q\cap(0,1)\) and set
\[
 a_j(x_j)=1+\sum_{k=1}^\infty 2^{-k}\mathbf{1}_{(q_k,\infty)}(x_j),
 \qquad 1\le j\le n.
\]
Every open ball in the unit cube meets infinitely many of the hyperplanes
\(x_j=q_k\) for each \(j\). Yet each coefficient increases from one to
two, so \(\TV(\log a_j)=\log 2\). Write \(a_j^{(N)}\) for the sum truncated after \(N\) terms.
Each additional term introduces a new interface in each coordinate
direction. Figure~\ref{fig:dense} shows the medium for \(N=20\)
alongside the graph of \(a_1^{(6)}\). By Theorem~\ref{main} the same
constants suffice for all \(N\) and for the full series, independently
of the enumeration.
\end{example}

\begingroup
\interlinepenalty=10000
As the spacing between interfaces decreases, a pulse can undergo
arbitrarily many reflections in a fixed time. We return to
Example~\ref{ex:dense} in Section~\ref{separated-results} to explain
the role of \(\TV(\log a_j)\) in the uniform estimates.
The key step, proved in Section~\ref{travel}, is to control the sum
of the absolute amplitudes of the reflected and transmitted waves
independently of the number of interfaces.\par
\endgroup

\subsection{Circular averages and wave propagation}\label{circularaverages}
We return for the time being to the Euclidean problem and give
some background and motivation. Sogge's conjecture arose
in his work \cite{Sogge} on variable coefficient generalisations of
Bourgain's circular maximal theorem~\cite{Bourgain86}.

\subsubsection{The half-wave decomposition}\label{circular-half-waves}
Let \(\sigma_t\) denote normalised arclength measure on the circle
of radius \(t\) centred at the origin. The circular average of \(f\)
is \(A_tf=f*\sigma_t\). By rotational invariance,
\[
 \widehat{\sigma_t}(\xi)
 =\frac1{2\pi}\int_0^{2\pi}e^{-it|\xi|\cos\theta}\,d\theta
 =J_0(t|\xi|).
\]
Applying stationary phase at the two critical points \(\theta=0,\pi\),
one obtains, for \(1\le t\le2\) and \(|\xi|\ge1\),
\[
 \widehat{\sigma_t}(\xi)
 =\sum_{\pm}
 \underbrace{|\xi|^{-1/2}}_{\text{decay from curvature}}\quad
 \underbrace{\vphantom{|\xi|^{-1/2}}e^{\pm it|\xi|}}_{\text{wave propagation}}\,
 a_\pm(t,|\xi|),
\]
where \(a_\pm(t,R)\) are symbols of order zero in \(R\) with leading
terms \(e^{\mp i\pi/4}/\sqrt{2\pi t}\). For the derivation of the Bessel
asymptotics and the Fourier transform of spherical measure, see
Stein \cite[Chapter~VIII, pp.~338, 347--348]{Stein}.
\par
Note that \(e^{\pm it|\xi|}\) are the Fourier multipliers of the
half-wave propagators \(e^{\pm it|D|}\), where \(|D|=\sqrt{-\Delta}\).
The additional factor \(|\xi|^{-1/2}a_\pm(t,|\xi|)\) gives half a
derivative of smoothing relative to each half-wave.

\subsubsection{The circular maximal theorem and fixed-time estimates}\label{circular-maximal}
In 1986 Bourgain~\cite{Bourgain86} proved that the circular maximal
operator is bounded on \(L^p(\R^2)\) for \(2<p\le\infty\), that is,
\[
 \left\|\sup_{t>0}|A_tf|\right\|_{L^p(\R^2)}
 \lesssim_p \|f\|_{L^p(\R^2)}.
\]
To see how local smoothing enters the problem, consider first the
supremum over radii \(t\in I=[1,2]\). For \(2<p<\infty\), Sobolev
embedding in \(t\) at each \(x\), followed by integration in \(x\), gives
\[
 \left\|\sup_{t\in I}|A_tf|\right\|_{L^p_x}
 \lesssim_s \|A_tf\|_{L^p_x W^{s,p}_t(I)},\qquad s>1/p.
\]
How much of the half derivative supplied by the curvature of the
circle is available to obtain this regularity in \(t\)?
\par
Suppose that \(\widehat f\) is supported where \(N/2\le|\xi|\le 2N\),
\(N\ge2\). The contribution of the positive phase to \(A_tf\) is
\[
 e^{it|D|}g_t,\qquad g_t=|D|^{-1/2}a_+(t,|D|)f.
\]
At each fixed \(t\), we may regard \(g_t\) as initial data for the
half-wave propagator. The planar fixed-time estimate
\cite{Peral,Miyachi} loses \(1/2-1/p\) derivatives, so
\[
 \begin{aligned}
 \|e^{it|D|}g_t\|_{L^p_x}
 &\lesssim N^{1/2-1/p}\|g_t\|_{L^p_x}\\
 &\lesssim N^{1/2-1/p}N^{-1/2}\|f\|_{L^p_x}
 =N^{-1/p}\|f\|_{L^p_x}.
 \end{aligned}
\]
The second inequality uses the order-zero symbol bounds for \(a_+\).
Thus the net gain in derivatives is
\[
 \frac12-\left(\frac12-\frac1p\right)=\frac1p.
\]
To see how this gives regularity in \(t\), we differentiate
the entire expression, including the data \(g_t\), to obtain
\[
 \p_t(e^{it|D|}g_t)=e^{it|D|}\big(i|D|g_t+\p_tg_t\big).
\]
Since \(|\xi|\simeq N\) on the support of \(\widehat g_t\) and
\(\p_t a_+\) is again of order zero,
\[
 \||D|g_t\|_{L^p_x}\lesssim N^{1/2}\|f\|_{L^p_x},
 \qquad
 \|\p_tg_t\|_{L^p_x}\lesssim N^{-1/2}\|f\|_{L^p_x}.
\]
Applying the same fixed-time estimate to the
new data and treating the negative half-wave in the same way gives
\(\|\p_t A_tf\|_{L^p_x}\lesssim N^{1-1/p}\|f\|_{L^p_x}\).
Integrating the bounds for \(A_tf\) and \(\p_t A_tf\) in \(t\)
and interpolating, we obtain for \(0\le s\le1\)
\[
 \|A_tf\|_{L^p_x W^{s,p}_t(I)}
 \lesssim (N^{-1/p})^{1-s}(N^{1-1/p})^s\|f\|_{L^p_x}
 = N^{s-1/p}\|f\|_{L^p_x}.
\]
The fixed-time estimate thus gives a bound independent of \(N\)
up to \(s=1/p\), whereas Sobolev embedding requires \(s>1/p\).

\subsubsection{From local smoothing to the circular maximal theorem}\label{smoothing-maximal}
It follows that any positive gain in regularity from averaging in time
suffices to overcome this difficulty. Indeed, a gain of \(\delta>0\)
derivatives replaces \(N^{s-1/p}\) by \(N^{s-1/p-\delta}\).
To apply local smoothing with time-dependent data, write
\(g_t=g_1+\int_1^t\p_r g_r\,dr\) and use Minkowski's inequality.
The same argument applies to \(i|D|g_t+\p_tg_t\), since the
\(t\)-derivatives of \(a_+\) are again of order zero.
Taking \(1/p<s<\min\{1,1/p+\delta\}\) gives
\[
 \left\|\sup_{t\in I}|A_tf|\right\|_{L^p_x}
 \lesssim N^{-\varepsilon}\|f\|_{L^p_x},
 \qquad \varepsilon=1/p+\delta-s>0.
\]
\par
To pass to all radii, let \(P_m\) be smooth Littlewood--Paley
projections to \(2^{m-1}\le|\xi|\le2^{m+1}\), \(m\in\mathbb Z\).
For \(t\in 2^k I\) write
\(f=P_{\le-k}f+\sum_{j\ge1}P_{j-k}f\).
The kernel of \(A_tP_{\le-k}\) is rapidly decreasing on the scale
\(2^k\), so \(|A_tP_{\le-k}f|\) is bounded by a constant times the
Hardy--Littlewood maximal function of \(f\). Rescaling \(2^k I\)
to \(I\) takes frequencies of order \(2^{j-k}\) to frequencies of
order \(2^j\). Hence
\[
 \left\|\sup_{k\in\mathbb Z}\sup_{t\in 2^k I}|A_tP_{j-k}f|\right\|_{L^p_x}
 \lesssim 2^{-j\varepsilon}
 \left(\sum_{k\in\mathbb Z}\|P_{j-k}f\|_{L^p_x}^p\right)^{1/p}
 \lesssim 2^{-j\varepsilon}\|f\|_{L^p_x}.
\]
Here we bounded the supremum in \(k\) by the \(\ell^p\) norm and
used \(\ell^2\subset\ell^p\) and the Littlewood--Paley inequality.
Summing in \(j\) gives Bourgain's theorem. Mockenhaupt, Seeger and
Sogge~\cite{MSS92} gave an alternative proof of the theorem by this
method (see also \cite[Lemma~3.4 and Section~3.3]{BHSsurvey}).

\subsection{The Euclidean local smoothing theorem}\label{smoothingconjecture}
We have seen that any positive gain in regularity from averaging in
time suffices to recover Bourgain's circular maximal theorem. How much
regularity can one hope to gain in this way?
\par
Let \(n\ge2\) and \(2\le p<\infty\). By the fixed-time estimates of Peral~\cite{Peral} and Miyachi~\cite{Miyachi},
for each \(t\ne0\) the half-wave
propagator \(e^{it|D|}\) is bounded from the Bessel potential space
\(W^{s,p}(\R^n)\) to \(L^p(\R^n)\) precisely when
\[
 s\ge\gamma_p:=(n-1)\left(\frac12-\frac1p\right).
\]
\par
To see how much of this loss one may hope to recover, consider an
incoming spherical wave of frequency \(R\) which focuses at the origin
at time \(t_0\in(1,2)\). Such waves show that the fixed-time estimate
is sharp. At the focus the spatial \(L^p\) norm is of order
\(R^{\gamma_p}\) times the \(L^p\) norm of the initial data.
Since the rays travel at unit speed, they remain within one wavelength
of the origin for a time of order \(R^{-1}\). Throughout this interval
the spatial \(L^p\) norm remains comparable to its value at the focus.
Thus averaging in time can save at most a factor of \(R^{-1/p}\),
corresponding to a gain of \(1/p\) derivatives. We give the details
of this example in Section~\ref{euclidean-sharpness}.
\par
On the other hand, a wave whose Fourier transform is supported in a
ball of fixed radius centred at a frequency of magnitude \(R\)
propagates approximately by translation over a bounded time interval.
Thus one cannot expect an estimate with \(s<0\).
\par
Sogge~\cite{Sogge} conjectured that, apart from the endpoint, these
are the only obstructions. The conjecture was proved in the plane by
Guth, H.~Wang and Zhang~\cite{GWZ} and in higher dimensions by
OpenAI~\cite{O}.
\begin{euclideantheorem}[Resolution of Sogge's Local Smoothing Conjecture]
Let \(n\ge2\), \(2\le p<\infty\) and \(I=[1,2]\). Then
\[
 \|e^{it|D|}f\|_{L^p(I\times\R^n)}
 \lesssim_{p,s}\|f\|_{W^{s,p}(\R^n)},
 \qquad s>\sigma_p:=\max\{\gamma_p-1/p,0\},
\]
for all \(f\in W^{s,p}(\R^n)\).
\end{euclideantheorem}
The two necessary conditions coincide at the critical exponent
\(p_c=2n/(n-1)\). Since \(\gamma_{p_c}=1/p_c\), averaging in time
recovers the entire fixed-time loss of derivatives up to an arbitrarily
small positive Sobolev order.
\par

\subsection{History of the problem}\label{history}
In the plane \(p_c=4\), so the loss to be recovered at the critical
exponent is \(1/4\) of a derivative. In 1991 Sogge~\cite{Sogge}
obtained a positive gain at \(p=4\) and hence, by interpolation, for
every \(2<p<\infty\). In 1992 Mockenhaupt, Seeger and Sogge~\cite{MSS92}
used a square function estimate for the cone to recover half this
loss, namely \(1/8\) of a derivative at \(p=4\). In 1993 they treated
more general Fourier integral operators~\cite{MSS93}.
\par
Bourgain~\cite{BourgainCone} improved the gain at \(p=4\) in 1995.
In 2000 Tao and Vargas~\cite{TV} improved it further by deducing
square function estimates from bilinear restriction estimates for
the cone. For an account of the early work on the problem, see
Beltran, Hickman and Sogge~\cite[Appendix~A]{BHSsurvey}.

\subsubsection{Cone decoupling}\label{history-decoupling}
The first sharp results came at large \(p\). In 2000 Wolff~\cite{Wolff}
introduced cone decoupling and obtained every gain below \(1/p\)
in the plane for \(p>74\). In 2002 \L{}aba and
Wolff~\cite{LW} extended the argument to higher dimensions. In the
plane, Garrig\'os and Seeger~\cite{GS} lowered the threshold in Wolff's
inequality to \(190/3\) in a 2007 preprint published in 2009.
In 2008 Garrig\'os, Schlag and Seeger~\cite{GSS} lowered it to \(20\).
\par
To see how decoupling enters the problem, suppose that \(\widehat f\)
is supported where \(|\xi|\simeq R\), \(R\ge1\). On a sector of
aperture \(R^{-1/2}\) about \(\omega\in\sph\), the phase
\(t|\xi|\) differs from \(t\omega\cdot\xi\) by \(O(1)\) for \(t\in I\).
The linear phase gives a translation. After rescaling the sector,
the remaining multiplier has uniformly bounded derivatives. Thus the
fixed-time estimate costs no derivatives on a single sector. How much
does one lose in summing over the sectors?
\par
In 2015 Bourgain and Demeter~\cite[Theorem~1.2]{BD} proved the sharp
\(\ell^2\) decoupling inequality for the cone. Applying their inequality
in spacetime, followed by H\"older's inequality in the sector index
and interpolation, gives, for every \(\varepsilon>0\),
\[
 \|e^{it|D|}f\|_{L^p(I\times\R^n)}
 \lesssim_{\varepsilon,p} R^{\gamma_p-1/p+\varepsilon}\|f\|_{L^p(\R^n)},
 \qquad p\ge\frac{2(n+1)}{n-1}.
\]
This gives every gain below \(1/p\) in the indicated range.\footnote{In
2011 Heo, Nazarov and Seeger~\cite[Theorem~1.2]{HNS} proved the
estimate at the Sobolev endpoint \(s=\sigma_p\) for \(n\ge4\) and
\(p>2+4/(n-3)\).}

\subsubsection{Square functions and wave packet density}\label{history-plane-manifolds}
In the plane decoupling gave \(p\ge6\), leaving \(4\le p<6\) open.
In 2020 Guth, H.~Wang and Zhang~\cite{GWZ} returned to the square
function approach of Mockenhaupt, Seeger and Sogge~\cite{MSS92}.
Their sharp \(L^4\) square function estimate for the cone in \(\R^3\)
gave every gain below \(1/4\) at \(p=4\), settling the planar
conjecture. Later that year Gao, Liu, Miao and Xi~\cite{GLMX}
proved a variable coefficient analogue and settled the conjecture on
compact Riemannian surfaces.
\par
In odd dimensions \(n\ge3\), the examples of Minicozzi and
Sogge~\cite{MS} from 1997 show that to obtain every gain below
\(1/p\) on all compact Riemannian manifolds one must have
\[
 p\ge p_n^+:=2+\frac{8}{3n-3}.
\]
Using estimates for the density of wave packets, Gan and Wu~\cite{GW25}
reached this threshold in dimension three in 2025. In January 2026
Gan, He, Li and Wu~\cite[Theorem~1.3]{GHLW} reached it in every odd
dimension \(n\ge3\). Later in 2026 X.~Wang~\cite{Wdensity} improved
the range in even dimensions \(n\ge4\).
\par
In dimension three decoupling gives \(p\ge4\), the sharp range on
general compact manifolds is \(p\ge10/3\), and the Euclidean critical
exponent is \(3\). Can the same density estimate hold in Euclidean
space for \(3<p<10/3\)?
X.~Wang~\cite[Theorem~2.4]{Wdensity} constructed a family of wave
packets tangent to a hyperboloid. The packets overlap near the
hyperboloid, yet the density of the family is comparable to that of
a single packet. For odd \(n\ge3\) this example rules out the density
estimate of~\cite{GHLW} throughout \(p_c<p<p_n^+\), even in Euclidean
space.

\subsubsection{The Monge--Amp\`ere approach}\label{history-monge-ampere}
In October 2026 OpenAI~\cite{O} proved the Euclidean local smoothing
conjecture in all dimensions using fully nonlinear elliptic equations
and compensated integrability. At the critical exponent their
annular estimate incurs a logarithmic loss. We shall see that
transference preserves this loss and that the ordinary Sobolev
estimate~\eqref{ls} already follows from an arbitrarily small power loss.
\par
We briefly describe the main ideas of the argument, following the
exposition of X.~Wang~\cite{W}, to which we refer the reader for
further details.
\par
In his work on compensated integrability,
Serre~\cite{Serre} used the real Monge--Amp\`ere equation to bound
the integral of \((\det A)^{1/(d-1)}\) for positive divergence-free
symmetric tensors \(A\) in dimension \(d\). A quaternionic analogue of this argument enters the proof of
local smoothing~\cite[Section~1.3]{W}.
\par
To retain the interference between waves travelling in different
directions, one adds the filtered waves before taking the squared
modulus. This gives the \(tt\) entry of a positive semidefinite matrix
field in an enlarged space. The columns of this field are divergence
free. Let \(\mu\) denote the \(tt\) entry after regularisation.
\par
Fix the time \(t\) and two auxiliary variables \(\tau\in\R^2\), and
put \(z=(t,\tau)\). On a domain \(\Omega_z\) in the remaining
variables one solves the quaternionic Monge--Amp\`ere equation
\cite[equation~(3.2)]{W}
\[
 \det\nolimits_{\mathbb H} H_{\mathrm{fib}}(B_0+u)=\lambda\mu,
 \qquad H_{\mathrm{fib}}(B_0+u)>0\quad\text{in }\Omega_z,
 \qquad u|_{\partial\Omega_z}=0.
\]
Here \(H_{\mathrm{fib}}\) is the quaternionic Hessian in those variables,
\(\det\nolimits_{\mathbb H}\) is the Moore determinant and \(\lambda>0\)
depends on the frequency scale.
\par
The choice of the background potential \(B_0\) explains the appearance
of \(p_c\). Its quaternionic Hessian has rank one, with nonzero
eigenvalue \(\beta\simeq\lambda\). Thus
\[
 \det\nolimits_{\mathbb H}\big(H_{\mathrm{fib}}(B_0)+\alpha I\big)
 =(\beta+\alpha)\alpha^{n-1}\simeq\lambda\alpha^{n-1},
 \qquad 0<\alpha\le\lambda.
\]
By~\cite[(3.1)]{W}, \(\lambda\) is chosen so that \(\mu^{1/(n-1)}\le\lambda\).
Suppose that \(\mu\ge m>0\) on a ball of radius \(r\) in \(\Omega_z\).
Take a quadratic function vanishing on the boundary of the ball with
quaternionic Hessian \(\alpha I\), where \(\alpha=c\,m^{1/(n-1)}\le\lambda\).
For \(c>0\) sufficiently small the determinant after adding this
function to \(B_0\) is at most \(\lambda m\). Since \(u\le0\), comparison gives
\(-u\gtrsim r^2m^{1/(n-1)}\) at the centre of the ball.
At this point the integrand in the energy satisfies
\[
 (-u)\mu\gtrsim r^2m^{1+1/(n-1)}=r^2m^{p_c/2}.
\]
Since the wave enters the density quadratically, this gives precisely
the critical exponent \(p_c\).
\par
Using the divergence-free condition one computes the Laplacian of
the energy in \(z\). A correction cancels the term of indeterminate
sign, the determinant of the full Hessian. The maximum principle then
compares the energy on \(1\le t\le2\) with its initial value, giving
the logarithmic bound at \(p_c\) in Section~\ref{euclidean-input}
\cite[Sections~3.2--3.5]{W}.

\subsection{Bochner--Riesz, Fourier restriction and Kakeya}
The Euclidean local smoothing theorem implies Bochner--Riesz
summability. This in turn gives Fourier restriction for the sphere,
from which one can deduce the Kakeya maximal estimate.
We shall not attempt to trace the history of these problems here.
Among the many major advances are the resolution of the planar
Bochner--Riesz conjecture by Carleson and Sj\"olin~\cite{CS72}, the
Stein--Tomas restriction theorem~\cite{Stein,Tomas} and the 2025 proof
of the Kakeya set conjecture in dimension three by H.~Wang and
Zahl~\cite{WZ}. For further background we refer the reader to the
surveys of Tao~\cite{TaoSurvey}, Oliveira e Silva~\cite[Section~3]{OliveiraSilva}
and Guth~\cite{GuthSurvey}.

\subsubsection{The Bochner--Riesz conjecture}\label{classical-bochner-riesz}
In summing the Fourier integral of \(f\), the Bochner--Riesz means
replace the sharp cutoff to \(|\xi|<R\) by
\[
 m_\alpha(\xi/R),\qquad m_\alpha(\xi)=(1-|\xi|^2)_+^\alpha.
\]
By dilation, uniform \(L^p\) boundedness of these means reduces to
boundedness of the multiplier \(m_\alpha\). For \(2<p<\infty\) the
conjectured range is \(\alpha>\sigma_p\). Duality gives the range
for \(1<p<2\), and Plancherel's theorem allows \(\alpha=0\) at \(p=2\).
\par
To see why the exponent \(\sigma_p\) occurs here, we follow
Sogge~\cite{Sogge} (see also \cite[Proposition~3.2]{BHSsurvey}).
Decompose \(m_\alpha\) near the unit sphere by smooth cutoffs to
dyadic shells \(1-|\xi|\simeq\delta\). On each shell we factor out
\(\delta^\alpha\) and dilate to a shell of width one at frequency
\(\delta^{-1}\). Fourier inversion in the radial variable expresses
the resulting operator as an average of half-waves with a weight
which decays rapidly in time, uniformly in \(\delta\). Local
smoothing at frequency \(\delta^{-1}\) thus bounds the contribution of
each shell to the \(L^p\) operator norm by \(C_s\delta^{\alpha-s}\)
for any \(s>\sigma_p\). For \(\alpha>\sigma_p\) we may choose
\(\sigma_p<s<\alpha\) and sum over the shells.

\subsubsection{The Fourier restriction conjecture}\label{classical-restriction}
For \(f\in L^2(\R^n)\), the values of \(\widehat f\) on the unit
sphere are undetermined since the sphere has Lebesgue measure zero. For which \(r,q\) does the map
\(f\mapsto\widehat f|_{\sph}\), initially defined on Schwartz
functions, extend to a bounded map from \(L^r(\R^n)\) to \(L^q(\sph)\)?
Its adjoint is the extension operator
\[
 Eg(x)=\int_{\sph}e^{ix\cdot\omega}g(\omega)\,d\sigma(\omega),
\]
where \(d\sigma\) denotes surface measure. In its diagonal form,
Stein's restriction conjecture asserts that
\[
 \|Eg\|_{L^p(\R^n)}\lesssim_p\|g\|_{L^p(\sph)},
 \qquad p>p_c=\frac{2n}{n-1}.
\]
The necessity of this strict inequality is already apparent for
\(g=1\), since the leading oscillatory terms in the Fourier transform
of surface measure decay like \(|x|^{-(n-1)/2}\).
\par
In 1999 Tao~\cite{Tao} deduced restriction for the sphere from the
Bochner--Riesz conjecture. To see the connection, evaluate a
Bochner--Riesz mean far from the support of a compactly supported
function. The two phases of the kernel are then nearly linear in
the integration variable. The leading terms sample the Fourier
transform of the function at the two antipodal points determined by
the direction of observation. Tao used this approximation to prove a
local restriction estimate with an arbitrarily small power loss.
An epsilon-removal argument then gives the global estimate in the
open range.

\subsubsection{The Kakeya conjecture}\label{classical-kakeya}
A Kakeya set in \(\R^n\) contains a unit line segment in every
direction. The Kakeya set conjecture asserts that every such set has
Hausdorff dimension \(n\). A stronger quantitative statement concerns
the maximal operator
\[
 K_\delta f(\omega)=\sup_{T\parallel\omega}
 \frac{1}{|T|}\int_T |f(x)|\,dx,
\]
where \(T\) ranges over tubes of length one and radius \(\delta\)
in the direction \(\omega\in\sph\). The Kakeya maximal conjecture
asserts that for every \(\varepsilon>0\),
\[
 \|K_\delta f\|_{L^n(\sph)}
 \lesssim_\varepsilon\delta^{-\varepsilon}\|f\|_{L^n(\R^n)},
 \qquad 0<\delta\le1.
\]
To see how tubes arise, take a smooth nonnegative bump of height one
on a cap of diameter \(c\delta\) centred at \(\omega\). The cap has
width \(O(c\delta)\) in the tangential directions and thickness
\(O(c^2\delta^2)\) in the normal direction. Thus for \(c\) small
the phase varies by less than one across the cap whenever \(x\) lies
in a tube of radius \(\delta^{-1}\) and length \(\delta^{-2}\)
centred at the origin in the direction \(\omega\). On this tube the
extension has modulus comparable to \(\delta^{n-1}\).
\par
For each direction in a maximal \(\delta\)-separated family choose
a tube \(T\) of length one and radius \(\delta\). Modulating the
corresponding bump translates its extension so that it is large
on \(\delta^{-2}T\)~\cite{BCSS}.
Multiply each bump by \(\sqrt{b_T}\), \(b_T\ge0\), and give the
bumps independent random signs. On squaring the sum of their
extensions and averaging in the signs, the cross terms vanish.
Since the caps are disjoint, Jensen's inequality and the extension
estimate give, after rescaling,
\[
 \Big\|\sum_T b_T\mathbf1_T\Big\|_{L^{p/2}(\R^n)}
 \lesssim_p \delta^{-4\sigma_p}
 \Big(\delta^{n-1}\sum_T b_T^{p/2}\Big)^{2/p},
 \qquad p>p_c.
\]
Here \(-4\sigma_p=4n/p-2(n-1)\). By duality we obtain the
maximal estimate for the chosen directions at \(q=(p/2)'\) with the
same loss. Enlarging the radii by a constant factor covers all
directions. As \(p\downarrow p_c\), we have \(q\uparrow n\) and
\(\sigma_p\downarrow0\). Interpolating with the trivial \(L^\infty\)
bound gives the stated estimate~\cite[Section~9]{O}.

\subsection{Wave equations with rough coefficients}\label{rough}
The study of partial differential equations with rough coefficients
arises naturally in a number of problems in mathematical physics.
For instance, the thermal conductivity of a composite material or
the speed of sound in a stratified medium may change abruptly at
an interface. Even if one assumes that these quantities vary
smoothly across thin transition layers, one would like estimates
which remain uniform as the thickness of the layers tends to zero.
For a related problem in composite materials, Li and
Vogelius~\cite{LV} obtained gradient estimates independent of the
distance between interfaces.
\par
Rough coefficients also arise in the study of nonlinear partial
differential equations. For example, on linearising a quasilinear
wave equation about a solution of low regularity, one obtains a
linear wave equation whose coefficients inherit the limited
regularity of the solution. This has motivated much of the work
on Strichartz estimates for wave equations with rough coefficients
(see Smith and Tataru~\cite{STquasi}).
\par
To see how divergence form arises in acoustics, consider a fluid
of equilibrium density \(\rho(x)\)
and constant bulk modulus \(K\). The pressure
perturbation \(u\) and the particle velocity \(v\) satisfy the linearised equations~\cite[p.~11]{Demanet}
\[
 \rho(x)\p_t v=-\nabla u,\qquad \p_t u=-K\operatorname{div}v.
\]
Differentiating the second equation in time and using the first gives
\[
 \p_t^2u=K\operatorname{div}\big(\rho(x)^{-1}\nabla u\big)
        =\operatorname{div}\big(a(x)\nabla u\big),
 \qquad a(x)=K/\rho(x).
\]
Here \(a\) is the square of the sound speed. Across an interface
where the density jumps, the pressure and the normal velocity
are continuous. By the first equation the normal flux
\(a\p_\nu u=-K\p_t(v\cdot\nu)\) is therefore continuous
as well~\cite[p.~36]{Demanet}.
\par
In an anisotropic medium the wave speed may depend on direction.
Replacing the Euclidean inner product by \(\langle A(x)\xi,\eta\rangle\)
with \(A(x)\) real symmetric and positive definite gives the energy
and its Euler--Lagrange operator
\[
 \mathcal E_A(u)=\frac12\int_{\R^n}\langle A(x)\nabla u,\nabla u\rangle\,dx,
 \qquad L=-\operatorname{div}(A(x)\nabla).
\]
Uniform ellipticity, \(\ell\mathrm{Id}\le A(x)\le\Lambda\mathrm{Id}\) with
\(0<\ell\le\Lambda<\infty\), makes \(\mathcal E_A\) comparable to the
Dirichlet energy even for merely measurable \(A\). In the acoustic
example \(A(x)=a(x)\mathrm{Id}\).
\par
For constant \(A\) the change of variables \(y=A^{-1/2}x\) reduces
\(\p_t^2u+Lu=0\) to the Euclidean wave equation. We are interested
in determining to what extent the Euclidean local smoothing estimates
persist when \(A\) is allowed to vary with position.

\subsubsection{Concentration of rays and wave packets}\label{rough-packets}
In Section~\ref{smoothingconjecture} the incoming rays spend only
\(O(R^{-1})\) time within one wavelength of the focus, giving the
factor \(R^{-1/p}\). In a variable medium rays may bend or split.
\par
In 1998 Smith~\cite[Sections~2 and~3]{Smith} constructed a wave
packet parametrix for \(C^{1,1}\) coefficients. At frequency
\(\lambda\) he decomposed the data into packets of angular width
\(\lambda^{-1/2}\) and smoothed the coefficients on the transverse
spatial scale \(\lambda^{-1/2}\). To first approximation the packets follow
the resulting rays, whose geometry governs their overlap.
\par
A straight line containing a segment in a hyperplane lies entirely
in it. In the examples of Minicozzi and Sogge~\cite{MS} discussed
in Section~\ref{history}, a family of geodesics fills an open set,
yet each geodesic lies for part of its length in a common
lower-dimensional submanifold. This can occur for arbitrarily small smooth
perturbations of the Euclidean metric (see also~\cite{SXX}).
In dimension three this rules out the full Euclidean range of
gains for \(3\le p<10/3\) on general compact Riemannian manifolds.
For \(p\ge2(n+1)/(n-1)\), Beltran, Hickman and Sogge~\cite{BHS}
obtained every gain below \(1/p\) in all dimensions.
\par
When the coefficients are rough, even the width of a single wave
packet can change. In their 1994 counterexample to Strichartz
estimates, Smith and Sogge~\cite{SS} considered
\[
 (1-|y|^{1+\alpha})\p_t^2 u=(\p_x^2+\Delta_y)u,\qquad 0<\alpha<1,
\]
near the \(x\)-axis in \(\R_x\times\R^{n-1}_y\).
To see how the wave is confined near the axis, substitute
\(u=e^{i(x\xi-t\lambda)}v(y)\). The transverse profile satisfies
\[
 \big(-\Delta_y+\lambda^2|y|^{1+\alpha}\big)v
       =(\lambda^2-\xi^2)v .
\]
On writing \(y=rw\), the two terms on the left have coefficients
\(r^{-2}\) and \(\lambda^2r^{1+\alpha}\). Equating them gives
\(r=\lambda^{-2/(3+\alpha)}=o(\lambda^{-1/2})\).
Smith and Sogge took \(v\) to be the ground state of the
transverse operator. Superposing these modes over a band of
frequencies gives a packet which retains this width for unit time.
Their example gives a logarithmic loss in the Strichartz
estimate in dimension three and a power loss in higher dimensions.
Smith and Tataru~\cite{ST} subsequently obtained sharp counterexamples.
\par
At \(\alpha=1\) the transverse scale is again \(\lambda^{-1/2}\).
For \(C^{1,1}\) coefficients Smith~\cite{Smith} proved Strichartz
estimates in dimensions two and three and Tataru~\cite{Tataru} in
all dimensions.
\par
In the Smith--Sogge example the speed in the \(x\)-direction depends
on \(y\). Separation (Section~\ref{rough-separated}) excludes this
transverse variation. Smith and Sogge exploit it to confine a single
packet near the axis. In our local smoothing counterexample
(Section~\ref{refraction}) transverse variation brings rays from
an open set into a common hyperplane after transmission, even for
smooth coefficients.

\subsubsection{Hardy spaces and wave packet transforms}\label{rough-hardy}
The preceding Strichartz estimates measure the data in \(L^2\)-based
Sobolev spaces. For \(L^p\) data a difficulty arises when one corrects
the error in the parametrix by successive approximations. Each
application of the fixed-time estimate for the propagator would
cost \(\gamma_p\) derivatives for \(p>2\)~\cite[Section~1]{HR}.
\par
In the theory of elliptic and parabolic equations one often replaces
\(L^p\) by a space adapted to the operator. For example, Auscher and
Portal~\cite{AP} used tent spaces to obtain maximal regularity
estimates for parabolic equations with bounded measurable
coefficients. For waves one would also like to keep track of the
direction of propagation.
\par
Following Smith's construction at \(p=1\)~\cite{SmithHardy},
Hassell, Portal and Rozendaal~\cite{HPR} introduced a scale of Hardy
spaces \(\mathcal H^p_{\mathrm{FIO}}(\R^n)\) for Fourier integral
operators. The wave packet transform resolves a function according
to position, direction and scale. One measures the transform in a
tent space over \(\R^n\times\sph\), so that packets travelling in
different directions are distinguished even when they pass through
the same point. Suitable Fourier integral operators of order zero
act boundedly on these spaces. For \(2\le p<\infty\) one has
\[
 W^{\gamma_p/2,p}(\R^n)\hookrightarrow
 \mathcal H^p_{\mathrm{FIO}}(\R^n)\hookrightarrow
 W^{-\gamma_p/2,p}(\R^n).
\]
Hassell and Rozendaal~\cite{HR} carried out the iteration on the
Sobolev scale over \(\mathcal H^p_{\mathrm{FIO}}\) for \(C^{1,1}\)
coefficients. One uses the first embedding to pass to this scale
and the second to return to Sobolev spaces. Each passage costs
\(\gamma_p/2\) derivatives, so the total loss is \(\gamma_p\)
however many iterations are needed.
They obtained sharp fixed-time estimates for a range of
\(p\) about \(2\), including all \(1<p<\infty\) in dimensions two
and three.

\subsubsection{Local smoothing for rough wave equations}\label{rough-general}
How much of this loss can one recover by averaging in time?
For the Euclidean wave equation Hassell, Portal, Rozendaal and
Yung~\cite{HPRY} used cone decoupling to prove local smoothing
estimates in spaces where the exponent of summation over directions
can be chosen independently of the spatial \(L^p\) exponent.
\par
In 2025 Schippa and Tataru~\cite{SchippaTataru} developed a wave
packet decomposition for rough Hamiltonian flows. They used it to
estimate the product of two waves whose packets travel in transverse
directions. In 2026 Rozendaal and Schippa adapted this
decomposition to prove local smoothing estimates from
\(L^p\)-based Sobolev spaces to spacetime \(L^q\) for
\(C^{1,1}\) coefficients and a range of
\(p<q\)~\cite[Theorems~1.1 and~3.16]{RS}.
\par
To obtain a gain on the diagonal, fix the output exponent \(q\).
By finite speed of propagation the solution on a unit ball for
\(0\le t\le1\) depends only on the data in a fixed enlargement of
the ball. For data localised to this larger ball the \(W^{s,p}\)
norm is controlled by the \(W^{s,q}\) norm, since \(p<q\).
Summing the \(q\)-th powers over a cover of bounded overlap gives
the diagonal estimate~\cite[Corollary~3.8]{RS}. At \(p=q=p_c\) this recovers
every gain below \(1/p_c^2\) for general \(C^{1,1}\) coefficients
\cite[Corollary~1.2]{RS}.

\subsubsection{Separated coefficients and bounded variation}\label{rough-separated}
For our first theorem we assume uniform ellipticity, bounded variation
and the separation condition
\[
 A(x)=\operatorname{diag}(a_1(x_1),\ldots,a_n(x_n)).
\]
This allows us to introduce an independent propagation time in each
coordinate direction.
\par
The separation condition has a physical interpretation in anisotropic
acoustics. In the acoustic model discussed in Section~\ref{rough}, one
may replace the scalar density by a positive definite effective
density tensor \(\boldsymbol{\rho}(x)\). For constant bulk modulus
\(K\), the pressure then satisfies
\[
 \p_t^2u
 =K\operatorname{div}\big(\boldsymbol{\rho}(x)^{-1}\nabla u\big).
\]
Such equations arise in effective models of anisotropic acoustic
metamaterials (see, for example, Zhu et al.~\cite[equation~(1)]{ZhuAcoustic}).
If
\[
 \boldsymbol{\rho}(x)=
 \operatorname{diag}(\rho_1(x_1),\ldots,\rho_n(x_n)),
\]
we recover the separated operator with \(a_j(x_j)=K/\rho_j(x_j)\).
This describes an orthotropic effective medium with independent
spatial variation of the inertial response along each coordinate
axis. In an isotropic stratified medium, the same depth-dependent
coefficient governs propagation both normal and tangential to the
layers. We examine the consequences of this distinction for
refraction in Section~\ref{refraction}.
\par
For Lipschitz profiles Frey and Portal~\cite{P} proved the sharp
fixed-time \(L^p\) estimates. In constructing their wave packet
transform they replaced the Fourier multipliers which localise
directions by functions of the generators of commuting transport
groups, defined by the Phillips functional calculus.
Frey and Schippa~\cite{F} used the one-dimensional propagators to
prove Strichartz estimates under a local bound on the variation of
\(\log a_j\).
\par
Suppose now that the fluid in the acoustic example consists of
homogeneous layers of densities \(\rho_j\), so that \(a(z)=K/\rho_j\)
in the \(j\)-th layer. A normally
incident pulse splits at a jump in density into reflected and
transmitted waves. The echoes recorded at the surface give
information about the layers below~\cite[Section~1.1.1]{G}.
The total variation of \(\log a\) is given by
\[
 \TV(\log a)=\sum_j\left|\log\frac{\rho_{j+1}}{\rho_j}\right|.
\]
Replacing a jump of size \(h\) in \(\log a\) by a smooth monotone
transition across a layer of thickness \(\delta\) leaves its
contribution to the variation equal to \(h\), whereas the Lipschitz
constant is at least \(h/\delta\). A bound on the variation thus
allows arbitrarily thin transition layers.
\par
For waves depending only on depth and time, the spatial operator
in this example is \(-\p_z(a(z)\p_z)\). For separated coefficients
we have one such operator in each coordinate.
\par
\begin{samepage}
Since the local wave
speed in the \(j\)-th coordinate direction is \(\sqrt{a_j(x_j)}\),
the time required to traverse an infinitesimal distance \(dx_j\)
is \(dx_j/\sqrt{a_j(x_j)}\). It is therefore natural to measure
distance along each axis in units of travel time by setting
\[
 y_j=\int_0^{x_j}\frac{ds}{\sqrt{a_j(s)}},
 \qquad b_j(y_j)=\sqrt{a_j(x_j)} .
\]
\end{samepage}
For smooth coefficients the chain rule gives
\(-\p_{x_j}(a_j\p_{x_j})=-b_j^{-1}\p_{y_j}(b_j\p_{y_j})\),
so the principal part of the wave equation is \(\p_t^2-\Delta_y\).
For piecewise constant profiles the wave equation is free between interfaces.
\par
To see what happens at an interface, consider a wave depending only on
depth and time and suppose that \(a\) jumps at \(z=0\).
Finite energy implies that \(\p_z u(t,\cdot)\in L^2(\R)\), so \(u\) is
continuous across the interface. Suppose that \(u\) solves
\(\p_t^2u=\p_z(a\p_z u)\) weakly across the interface and is smooth
up to it on each side. Integrating in \(z\) gives
\[
 \big[a\p_z u(t,\cdot)\big]_{-\varepsilon}^{\varepsilon}
 =\int_{-\varepsilon}^{\varepsilon}\p_t^2u(t,z)\,dz
 \longrightarrow 0 \qquad (\varepsilon\downarrow0).
\]
Thus the flux \(a\p_z u\) is also continuous across the interface.
These are the \emph{transmission conditions}. In the \(j\)-th travel-time
coordinate the flux is \(a_j\p_{x_j}u=b_j\p_{y_j}u\).
The transmission conditions determine the amplitudes of the reflected
and transmitted waves. Even a single slab can produce arbitrarily many
reflections.
\par
For separated coefficients of bounded variation,
Theorem~\ref{twosided} compares the local smoothing norm on each
sufficiently high spectral annulus with its Euclidean counterpart
in both directions. Even logarithmic losses are preserved.
At \(p_c\) we recover every gain below \(1/p_c\), even when the
coefficients have jumps (Theorem~\ref{main}).
\par
In a stratified medium the separation hypothesis allows the normal
wave speed to vary with depth but requires the tangential wave speed
to remain constant. As we shall see, relaxing this condition can
lead to a failure of the Euclidean local smoothing estimates even
for arbitrarily small smooth perturbations of the coefficients.

\subsection{Refraction in stratified media}\label{refraction}
We return to the two stratified media of Example~\ref{ex:slab} to
explain how variation in the tangential wave speed can lead to
concentration. We now work in arbitrary dimension \(n\) and take
\(a(z)>0\) smooth, nonconstant and equal to one outside the slab
\(0<z<d\). Recall that on \(\R^{n-1}_x\times\R_z\) the two operators are
\[
 L_1=-\p_z(a(z)\p_z)-\Delta_x,\qquad
 L_2=-\p_z(a(z)\p_z)-a(z)\Delta_x .
\]
In the first medium only the normal wave speed varies with depth.
In the second the normal and tangential speeds vary together.
For waves depending only on \(z\) and \(t\),
both equations reduce to
\[
 \p_t^2u-\p_z(a(z)\p_z u)=0.
\]
Thus the two media have identical reflection and transmission
properties at normal incidence.
\par
Consider now a ray entering the slab at an oblique angle. At unit
temporal frequency the characteristic surfaces in the variables
\((\xi,\zeta)\) dual to \((x,z)\) are given by
\[
 |\xi|^2+a(z)\zeta^2=1
 \qquad\text{and}\qquad
 |\xi|^2+\zeta^2=\frac1{a(z)}.
\]
The direction of the ray is normal to the ellipsoid in the first
case and to the sphere in the second. Hence
\[
 \frac{dx}{dz}=\frac{\xi}{a(z)\zeta}
 \qquad\text{and}\qquad
 \frac{dx}{dz}=\frac{\xi}{\zeta},
\]
respectively. Since the coefficients depend only on \(z\), the
tangential frequency \(\xi\) is conserved. Write \(m=dx/dz\) for the
slope of the incident ray. For \(|m|\) sufficiently small the normal
frequency \(\zeta\) remains positive
throughout the slab and returns to its incident value at \(z=d\).
Thus in both media the outgoing ray is parallel to the incident ray.
\par
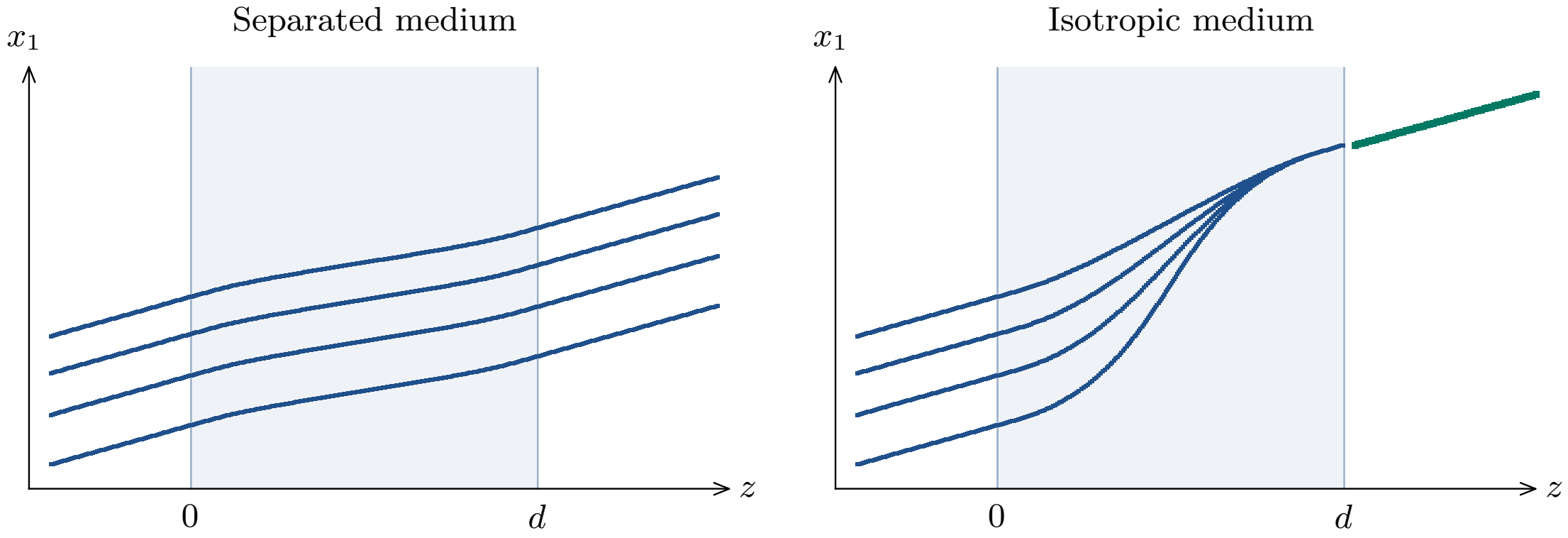
\begin{figure}[htbp]
\centering
\definecolor{rayblue}{HTML}{20508B}
\definecolor{raygreen}{HTML}{007964}
\setlength{\unitlength}{1pt}
\begin{picture}(420,145)
\footnotesize
% Projected rays for d=1, m_1=.28, |m|^2=.45,.396,.295,.09.
% Inside the slab a=1+2 exp(-t^2/(1-t^2)), t=2z-1. Entry heights
% are chosen to give a common exit height in the isotropic medium.
\put(102,137){\makebox(0,0){Separated medium}}
\put(53,13){\color{rayblue!7}\rule{92pt}{112pt}}
\put(53,13){\color{rayblue!48}\rule{.45pt}{112pt}}
\put(53,6){\makebox(0,0){\(0\)}}
\put(145,13){\color{rayblue!48}\rule{.45pt}{112pt}}
\put(145,6){\makebox(0,0){\(d\)}}
\put(10,13){\rule{186pt}{.45pt}}
\put(196,13.2){\qbezier(-4,1.6)(-2,.8)(0,0)\qbezier(-4,-1.6)(-2,-.8)(0,0)}
\put(10,13){\rule{.45pt}{112pt}}
\put(10.2,125){\qbezier(1.6,-4)(.8,-2)(0,0)\qbezier(-1.6,-4)(-.8,-2)(0,0)}
\put(201,13){\makebox(0,0){\(z\)}}
\put(9,132){\makebox(0,0){\(x_1\)}}
{\color{rayblue}\linethickness{1.12pt}
\qbezier(16.00,19.64)(34.50,24.82)(53.00,30.00)
\qbezier(53.00,30.00)(55.88,30.81)(58.75,31.60)
\qbezier(58.75,31.60)(61.63,32.38)(64.50,33.02)
\qbezier(64.50,33.02)(67.38,33.66)(70.25,34.22)
\qbezier(70.25,34.22)(73.13,34.78)(76.00,35.29)
\qbezier(76.00,35.29)(78.88,35.81)(81.75,36.30)
\qbezier(81.75,36.30)(84.63,36.79)(87.50,37.26)
\qbezier(87.50,37.26)(90.38,37.73)(93.25,38.20)
\qbezier(93.25,38.20)(96.13,38.67)(99.00,39.13)
\qbezier(99.00,39.13)(101.88,39.60)(104.75,40.06)
\qbezier(104.75,40.06)(107.63,40.53)(110.50,41.01)
\qbezier(110.50,41.01)(113.38,41.48)(116.25,41.97)
\qbezier(116.25,41.97)(119.13,42.46)(122.00,42.97)
\qbezier(122.00,42.97)(124.88,43.49)(127.75,44.05)
\qbezier(127.75,44.05)(130.63,44.60)(133.50,45.25)
\qbezier(133.50,45.25)(136.38,45.89)(139.25,46.67)
\qbezier(139.25,46.67)(142.13,47.46)(145.00,48.27)
\qbezier(145.00,48.27)(169.00,54.99)(193.00,61.71)
\qbezier(16.00,32.81)(34.50,37.99)(53.00,43.17)
\qbezier(53.00,43.17)(55.88,43.98)(58.75,44.77)
\qbezier(58.75,44.77)(61.63,45.55)(64.50,46.19)
\qbezier(64.50,46.19)(67.38,46.83)(70.25,47.39)
\qbezier(70.25,47.39)(73.13,47.95)(76.00,48.46)
\qbezier(76.00,48.46)(78.88,48.98)(81.75,49.46)
\qbezier(81.75,49.46)(84.63,49.95)(87.50,50.43)
\qbezier(87.50,50.43)(90.38,50.90)(93.25,51.37)
\qbezier(93.25,51.37)(96.13,51.84)(99.00,52.30)
\qbezier(99.00,52.30)(101.88,52.77)(104.75,53.23)
\qbezier(104.75,53.23)(107.63,53.70)(110.50,54.17)
\qbezier(110.50,54.17)(113.38,54.65)(116.25,55.14)
\qbezier(116.25,55.14)(119.13,55.63)(122.00,56.14)
\qbezier(122.00,56.14)(124.88,56.66)(127.75,57.21)
\qbezier(127.75,57.21)(130.63,57.77)(133.50,58.41)
\qbezier(133.50,58.41)(136.38,59.06)(139.25,59.83)
\qbezier(139.25,59.83)(142.13,60.62)(145.00,61.43)
\qbezier(145.00,61.43)(169.00,68.15)(193.00,74.87)
\qbezier(16.00,43.82)(34.50,49.00)(53.00,54.18)
\qbezier(53.00,54.18)(55.88,54.99)(58.75,55.78)
\qbezier(58.75,55.78)(61.63,56.56)(64.50,57.20)
\qbezier(64.50,57.20)(67.38,57.84)(70.25,58.40)
\qbezier(70.25,58.40)(73.13,58.96)(76.00,59.47)
\qbezier(76.00,59.47)(78.88,59.99)(81.75,60.47)
\qbezier(81.75,60.47)(84.63,60.96)(87.50,61.44)
\qbezier(87.50,61.44)(90.38,61.91)(93.25,62.38)
\qbezier(93.25,62.38)(96.13,62.85)(99.00,63.31)
\qbezier(99.00,63.31)(101.88,63.78)(104.75,64.24)
\qbezier(104.75,64.24)(107.63,64.71)(110.50,65.18)
\qbezier(110.50,65.18)(113.38,65.66)(116.25,66.15)
\qbezier(116.25,66.15)(119.13,66.64)(122.00,67.15)
\qbezier(122.00,67.15)(124.88,67.66)(127.75,68.22)
\qbezier(127.75,68.22)(130.63,68.78)(133.50,69.42)
\qbezier(133.50,69.42)(136.38,70.07)(139.25,70.84)
\qbezier(139.25,70.84)(142.13,71.63)(145.00,72.44)
\qbezier(145.00,72.44)(169.00,79.16)(193.00,85.88)
\qbezier(16.00,53.69)(34.50,58.87)(53.00,64.05)
\qbezier(53.00,64.05)(55.88,64.86)(58.75,65.65)
\qbezier(58.75,65.65)(61.63,66.43)(64.50,67.07)
\qbezier(64.50,67.07)(67.38,67.71)(70.25,68.27)
\qbezier(70.25,68.27)(73.13,68.83)(76.00,69.34)
\qbezier(76.00,69.34)(78.88,69.86)(81.75,70.34)
\qbezier(81.75,70.34)(84.63,70.83)(87.50,71.31)
\qbezier(87.50,71.31)(90.38,71.78)(93.25,72.25)
\qbezier(93.25,72.25)(96.13,72.72)(99.00,73.18)
\qbezier(99.00,73.18)(101.88,73.65)(104.75,74.11)
\qbezier(104.75,74.11)(107.63,74.58)(110.50,75.05)
\qbezier(110.50,75.05)(113.38,75.53)(116.25,76.02)
\qbezier(116.25,76.02)(119.13,76.51)(122.00,77.02)
\qbezier(122.00,77.02)(124.88,77.54)(127.75,78.09)
\qbezier(127.75,78.09)(130.63,78.65)(133.50,79.29)
\qbezier(133.50,79.29)(136.38,79.94)(139.25,80.71)
\qbezier(139.25,80.71)(142.13,81.50)(145.00,82.31)
\qbezier(145.00,82.31)(169.00,89.03)(193.00,95.75)
}
\put(316,137){\makebox(0,0){Isotropic medium}}
\put(267,13){\color{rayblue!7}\rule{92pt}{112pt}}
\put(267,13){\color{rayblue!48}\rule{.45pt}{112pt}}
\put(267,6){\makebox(0,0){\(0\)}}
\put(359,13){\color{rayblue!48}\rule{.45pt}{112pt}}
\put(359,6){\makebox(0,0){\(d\)}}
\put(224,13){\rule{186pt}{.45pt}}
\put(410,13.2){\qbezier(-4,1.6)(-2,.8)(0,0)\qbezier(-4,-1.6)(-2,-.8)(0,0)}
\put(224,13){\rule{.45pt}{112pt}}
\put(224.2,125){\qbezier(1.6,-4)(.8,-2)(0,0)\qbezier(-1.6,-4)(-.8,-2)(0,0)}
\put(415,13){\makebox(0,0){\(z\)}}
\put(223,132){\makebox(0,0){\(x_1\)}}
{\color{rayblue}\linethickness{1.12pt}
\qbezier(230.00,19.64)(248.50,24.82)(267.00,30.00)
\qbezier(267.00,30.00)(269.88,30.80)(272.75,31.63)
\qbezier(272.75,31.63)(275.63,32.46)(278.50,33.60)
\qbezier(278.50,33.60)(281.38,34.75)(284.25,36.33)
\qbezier(284.25,36.33)(287.13,37.92)(290.00,40.02)
\qbezier(290.00,40.02)(292.88,42.11)(295.75,44.83)
\qbezier(295.75,44.83)(298.63,47.54)(301.50,50.97)
\qbezier(301.50,50.97)(304.38,54.41)(307.25,58.54)
\qbezier(307.25,58.54)(310.13,62.68)(313.00,67.14)
\qbezier(313.00,67.14)(315.88,71.60)(318.75,75.75)
\qbezier(318.75,75.75)(321.63,79.87)(324.50,83.32)
\qbezier(324.50,83.32)(327.38,86.74)(330.25,89.46)
\qbezier(330.25,89.46)(333.13,92.17)(336.00,94.27)
\qbezier(336.00,94.27)(338.88,96.37)(341.75,97.95)
\qbezier(341.75,97.95)(344.63,99.54)(347.50,100.69)
\qbezier(347.50,100.69)(350.38,101.83)(353.25,102.66)
\qbezier(353.25,102.66)(356.13,103.49)(359.00,104.29)
\qbezier(230.00,32.81)(248.50,37.99)(267.00,43.17)
\qbezier(267.00,43.17)(269.88,43.97)(272.75,44.79)
\qbezier(272.75,44.79)(275.63,45.62)(278.50,46.75)
\qbezier(278.50,46.75)(281.38,47.88)(284.25,49.39)
\qbezier(284.25,49.39)(287.13,50.90)(290.00,52.81)
\qbezier(290.00,52.81)(292.88,54.72)(295.75,57.03)
\qbezier(295.75,57.03)(298.63,59.34)(301.50,62.03)
\qbezier(301.50,62.03)(304.38,64.72)(307.25,67.68)
\qbezier(307.25,67.68)(310.13,70.65)(313.00,73.73)
\qbezier(313.00,73.73)(315.88,76.80)(318.75,79.77)
\qbezier(318.75,79.77)(321.63,82.74)(324.50,85.43)
\qbezier(324.50,85.43)(327.38,88.11)(330.25,90.43)
\qbezier(330.25,90.43)(333.13,92.74)(336.00,94.65)
\qbezier(336.00,94.65)(338.88,96.56)(341.75,98.07)
\qbezier(341.75,98.07)(344.63,99.58)(347.50,100.71)
\qbezier(347.50,100.71)(350.38,101.83)(353.25,102.66)
\qbezier(353.25,102.66)(356.13,103.49)(359.00,104.29)
\qbezier(230.00,43.82)(248.50,49.00)(267.00,54.18)
\qbezier(267.00,54.18)(269.88,54.98)(272.75,55.80)
\qbezier(272.75,55.80)(275.63,56.63)(278.50,57.72)
\qbezier(278.50,57.72)(281.38,58.82)(284.25,60.21)
\qbezier(284.25,60.21)(287.13,61.60)(290.00,63.26)
\qbezier(290.00,63.26)(292.88,64.92)(295.75,66.79)
\qbezier(295.75,66.79)(298.63,68.67)(301.50,70.71)
\qbezier(301.50,70.71)(304.38,72.75)(307.25,74.90)
\qbezier(307.25,74.90)(310.13,77.05)(313.00,79.23)
\qbezier(313.00,79.23)(315.88,81.42)(318.75,83.56)
\qbezier(318.75,83.56)(321.63,85.71)(324.50,87.75)
\qbezier(324.50,87.75)(327.38,89.80)(330.25,91.67)
\qbezier(330.25,91.67)(333.13,93.55)(336.00,95.21)
\qbezier(336.00,95.21)(338.88,96.86)(341.75,98.25)
\qbezier(341.75,98.25)(344.63,99.65)(347.50,100.74)
\qbezier(347.50,100.74)(350.38,101.83)(353.25,102.66)
\qbezier(353.25,102.66)(356.13,103.49)(359.00,104.29)
\qbezier(230.00,53.69)(248.50,58.87)(267.00,64.05)
\qbezier(267.00,64.05)(269.88,64.85)(272.75,65.67)
\qbezier(272.75,65.67)(275.63,66.50)(278.50,67.53)
\qbezier(278.50,67.53)(281.38,68.56)(284.25,69.78)
\qbezier(284.25,69.78)(287.13,70.99)(290.00,72.34)
\qbezier(290.00,72.34)(292.88,73.69)(295.75,75.13)
\qbezier(295.75,75.13)(298.63,76.57)(301.50,78.07)
\qbezier(301.50,78.07)(304.38,79.56)(307.25,81.10)
\qbezier(307.25,81.10)(310.13,82.63)(313.00,84.17)
\qbezier(313.00,84.17)(315.88,85.71)(318.75,87.24)
\qbezier(318.75,87.24)(321.63,88.77)(324.50,90.27)
\qbezier(324.50,90.27)(327.38,91.77)(330.25,93.21)
\qbezier(330.25,93.21)(333.13,94.65)(336.00,95.99)
\qbezier(336.00,95.99)(338.88,97.34)(341.75,98.56)
\qbezier(341.75,98.56)(344.63,99.78)(347.50,100.81)
\qbezier(347.50,100.81)(350.38,101.84)(353.25,102.66)
\qbezier(353.25,102.66)(356.13,103.49)(359.00,104.29)
}
{\color{raygreen}\linethickness{1.8pt}
\qbezier(359.00,104.29)(383.00,111.01)(407.00,117.73)
}
\end{picture}
\caption{Projections of the same family of incident rays onto the
\((z,x_1)\)-plane. The rays have a common \(m_1\) and different
values of \(m_2\). On the left the outgoing rays project onto distinct
parallel lines. On the right they lie in a common hyperplane and
project onto a single line.}\label{fig:transmitted}
\end{figure}

In the second medium two rays with the same slope in \(x_1\) can
enter the slab at different values of \(x_1\) and leave it at the same
value of \(x_1\) when \(n\ge3\). To compute the displacement, note
that the incident frequency is
\[
 (\xi,\zeta)=\frac{(m,1)}{\sqrt{1+|m|^2}}.
\]
In each case we substitute for \(\xi\), take the positive root for
\(\zeta\) and integrate \(dx/dz\) from \(0\) to \(d\). The tangential
displacements are
\[
 m\int_0^d\frac{dz}{\sqrt{a(z)}}\qquad\text{and}\qquad mF(|m|^2),
 \qquad F(U)=\int_0^d\frac{\sqrt{a(z)}}{\sqrt{1+(1-a(z))U}}\,dz .
\]
Suppose we fix a nonzero first component \(m_1\) of the incident slope.
In the first medium this determines the displacement in \(x_1\)
independently of the other components of \(m\). In the second
medium the displacement in \(x_1\) depends on the full slope
through \(|m|^2\). When \(n\ge3\) we can therefore alter the
displacement in \(x_1\) by varying \(m_2\) while keeping the outgoing
slope in \(x_1\) fixed (Figure~\ref{fig:transmitted}).

More precisely, a ray starting at \((y,s)\), \(s<0\), enters the slab
at \(x_1=y_1-m_1s\). In the second medium its outgoing line lies in
the hyperplane
\[
 x_1-m_1z=y_1-m_1s+m_1\big(F(|m|^2)-d\big).
\]
We wish to compensate for a change in \(y_1-m_1s\) by varying \(m_2\).
Since \(a\) is nonconstant, for small \(U\) we have
\[
 F''(U)=\frac34\int_0^d
 \frac{\sqrt{a(z)}(a(z)-1)^2}{(1+(1-a(z))U)^{5/2}}\,dz>0 .
\]
Thus even if \(F'(0)=0\), we can choose \(m\) arbitrarily small
so that the derivative \(2m_1m_2F'(|m|^2)\) of the intercept with
respect to \(m_2\) is nonzero. By the implicit function theorem we
may then vary \(m_2\) alone as \((y,s)\) ranges over an open set,
keeping both \(m_1\) and the intercept fixed.
\par
Thus from every point of an open set we can send a ray whose
outgoing segment lies in the same hyperplane. In Euclidean space any straight line containing
a segment in a hyperplane lies entirely in it, so all the starting
points would have to lie in the hyperplane as well.
\par
Recall the incoming spherical wave of Section~\ref{smoothingconjecture}.
At frequency \(R\) the rays spend a time of order \(R^{-1}\) within
one wavelength of the focus. Here the transmitted rays remain in
the hyperplane throughout a fixed time interval, independently of
\(R\). Proposition~\ref{packets} shows that throughout this interval
each of the corresponding wave packets retains at least a fixed
proportion of its initial \(L^2\) mass within distance \(O(R^{-1/2})\) of the hyperplane.
\par
In Section~\ref{cube} we superpose these packets with random signs.
For \(n\ge3\) this gives a loss of at least \(1/(4n)\) derivatives at
\(p=2n/(n-1)\), even for arbitrarily small smooth perturbations of
the Euclidean coefficients (Theorem~\ref{layerthm}).
The proof of Proposition~\ref{packets} in Section~\ref{layerproof}
extends the choice of incident directions to the stratified media
of Section~\ref{stratified-results} with nonconstant tangential speed.
A packet reflected twice at nearby interfaces may emerge so soon
after the directly transmitted packet that the two overlap. To
estimate the mass near the plane we average the full transmission
coefficient over the normal frequencies of each incident packet.
\par
In the first medium the Euclidean estimates persist for uniformly
positive \(a\) of bounded variation (Theorem~\ref{main}).
Measuring depth by the travel time \(\int_0^z a(s)^{-1/2}\,ds\)
straightens the directly transmitted rays. We use this coordinate
in Section~\ref{travel} to study propagation on the line and in
Section~\ref{rays} to prove weighted Kakeya estimates for reflected
and transmitted rays.

\section{Main results and applications}\label{results}
We now state our main local smoothing estimate for separated, bounded
variation \mbox{coefficients}. This corresponds to
\(L=-\operatorname{div}(A(x)\nabla)\) in the special case\newline
\(A(x)=\operatorname{diag}(a_1(x_1),\ldots,a_n(x_n))\)
discussed in Section~\ref{rough-separated}.

\subsection{Local smoothing for separated BV coefficients}\label{separated-results}
Let \(n\ge2\) and fix ellipticity constants \(0<\ell\le\Lambda<\infty\).
We consider the operator
\begin{equation}\label{operator}
 L=-\sum_{j=1}^n\p_{x_j}\big(a_j(x_j)\p_{x_j}\big)
 \quad\text{on }\R^n,\qquad \ell\le a_j\le\Lambda.
\end{equation}
Since the coefficients may be discontinuous, we define \(L\) by
means of the quadratic form
\[
 \mathcal Q[f]=\sum_{j=1}^n\int_{\R^n}
 a_j(x_j)|\p_{x_j}f|^2\,dx,\qquad f\in H^1(\R^n).
\]
By uniform ellipticity this form is closed and nonnegative.
We take \(L\) to be the associated nonnegative self-adjoint
operator on \(L^2(\R^n)\).
\par
To see how the transmission conditions of Section~\ref{rough-separated}
enter the operator domain, consider \(L_1=-\p_{x_1}(a_1\p_{x_1})\)
on \(\R\), with \(a_1\) constant on each side of the origin.
If \(g\in D(L_1)\), then \(g\in H^1(\R)\) and \(L_1g\in L^2(\R)\).
The first condition gives continuity of \(g\) at the origin. The second
requires continuity of the flux \(a_1g'\), since a jump in the flux
would contribute a Dirac mass to \(L_1g\).
\par
The same self-adjoint realisation of \(L\) determines the half-wave
propagator \(e^{it\sqrt L}\). Since \(|e^{it\sqrt\lambda}|=1\) for
\(\lambda\ge0\), the spectral theorem gives a unitary operator on all
of \(L^2(\R^n)\). Thus \(e^{it\sqrt L}f\) is defined even when
\(f\notin D(L)\). In Theorem~\ref{main} we measure the regularity of
\(f\) in the ordinary Sobolev space \(W^{s,p}(\R^n)\). Even for
\(f\in C_c^\infty(\R^n)\) the initial flux \(a_j\p_{x_j}f\) may jump
across an interface.
\par
We denote by \(\TV(b)\) the total variation of \(b\) on \(\R\).
By ellipticity, \(\TV(a_j)<\infty\) if and only if \(\TV(\log a_j)<\infty\).
As in the notational setup of Section~\ref{smoothingconjecture}, let \(I=[1,2]\),
\(p_c=2n/(n-1)\) and \(\sigma_p=\max\{(n-1)/2-n/p,0\}\).

\begin{theorem}[Local smoothing for separated BV coefficients]\label{main}
Suppose \(\TV(\log a_j)<\infty\) for each \(j\). Then for \(2\le p<\infty\), \(s>\sigma_p\) and \(f\in C_c^\infty(\R^n)\),
\begin{equation}\label{ls}
 \norm{e^{it\sqrt L} f}_{L^p(I\times\R^n)}
 \lesssim_{p,s} \norm f_{W^{s,p}(\R^n)} .
\end{equation}
At the critical exponent \(p_c=2n/(n-1)\), for
\(\varphi\in C_c^\infty((0,\infty))\) and \(R\ge2\),
\begin{equation}\label{annular}
 \norm{e^{it\sqrt L}\varphi(\sqrt L/R)f}_{L^{p_c}(I\times\R^n)}
 \lesssim_{\varphi} [\log(2+R)]^{2/p_c}\norm f_{p_c}.
\end{equation}
For fixed ellipticity constants and any fixed \(\kappa>0\), the above
estimates hold uniformly over all coefficients satisfying
\[
 \max_{1\le j\le n}\TV(\log a_j)\le 2\pi-\kappa.
\]
\end{theorem}

\smallskip\noindent\textit{The one-dimensional case.}
For \(n=1\), Proposition~\ref{linehalf} gives~\eqref{ls} with \(s=0\)
for every \(1<p<\infty\). In fact, the half-wave propagator is bounded
on \(L^p(\R)\) uniformly on every bounded time interval.

\begin{remark}
In~\eqref{annular} the scale \(R\) refers to the spectrum of
\(\sqrt L\) and need not coincide with the Fourier scale
(see Section~\ref{rectangles}).
For each fixed choice of the coefficients, the optimal constant
in the frequency-localised estimate~\eqref{annular} is comparable to the
corresponding Euclidean constant, uniformly in \(R\ge2\)
(Proposition~\ref{converse}). Thus any improvement in the logarithmic
loss in the Euclidean problem carries over to the rough coefficient
setting, and conversely.
\end{remark}

\smallskip\noindent\textit{Sharpness of the estimates.}
For any fixed choice of the coefficients, \eqref{ls} implies the
Euclidean estimate with the same exponents \(s\) and \(p\)
(Proposition~\ref{converse}). Indeed, each \(a_j\) has a limit at
\(+\infty\) since it has bounded variation on \(\R\). Translating the initial data
towards \(+\infty\) in every coordinate therefore gives a constant
coefficient problem in the limit. Rescaling each coordinate reduces
this problem to the Euclidean one.
\par
It follows that the Sobolev exponent \(\sigma_p\) in
Theorem~\ref{main} is optimal. At \(p=p_c\), \eqref{ls} holds for
every \(s>0\) and fails for \(s=0\), whereas at \(p=2\) unitarity
gives the endpoint \(s=0\). Even for Schwartz data with Fourier support in an annulus of radius
\(R\), a bound independent of \(R\) requires \(s\ge\sigma_p\)
(Corollary~\ref{ordinarytest}).

\smallskip\noindent\textit{Comparison with previous estimates.}
For the wave equation of Section~\ref{rough} with general uniformly
elliptic \(C^{1,1}\) coefficients, Rozendaal and Schippa~\cite[Corollary~1.2]{RS}
prove that
\[
 \|u\|_{L^{p_c}([0,1]\times\R^n)}
 \lesssim_s \|u(0)\|_{W^{s,p_c}}+\|u_t(0)\|_{W^{s-1,p_c}},
 \qquad s>\frac1{p_c}-\frac1{p_c^2}.
\]
For separated BV coefficients the corresponding estimate on \(I=[1,2]\)
holds for every
\(s>0\) by Theorem~\ref{main} and Corollary~\ref{cauchy}.
Relative to the Euclidean fixed-time loss of \(1/p_c\) derivatives,
the respective gains are almost \(1/p_c^2\) and almost \(1/p_c\).
In dimension three, for instance, the general \(C^{1,1}\) estimate
recovers almost \(1/9\) of a derivative. Under separation we recover
almost \(1/3\), even when the coefficients have jumps.

\smallskip\noindent\textit{Dependence on the coefficients.}
For a fixed medium finite variation suffices, however large it may be.
The bound \(2\pi\) enters when we seek estimates uniform over a class of media.
\par
Consider three homogeneous layers. At the first interface an incident
pulse splits into a reflected and a transmitted pulse. Part of the
transmitted pulse travels back and forth across the middle layer.
As this layer becomes thinner, the number of reflections in a fixed
time interval can be arbitrarily large.
\par
We must therefore control the sum of the absolute amplitudes of the
resulting waves. Each reflection reverses the direction of travel, so
the successive reflection sites lie alternately to the left and to the
right of the preceding site. In Section~\ref{travel} we use alternating
permutations to bound this sum independently of the number of layers
when \(\TV(\log a_j)\) stays uniformly below \(2\pi\) for each \(j\).
\par
In Example~\ref{ex:dense}, we have \(\TV(\log a_j^{(N)})=\log(2-2^{-N})<\log 2\).
Thus the same constants in~\eqref{ls} and~\eqref{annular} suffice
for every finite truncation and for the full series, independently
of the spacing of the interfaces.
\par
The constant \(2\pi\) is sharp for the dispersive estimate of Beli,
Ignat and Zuazua~\cite{B}. For their local dispersive bound Frey and
Schippa~\cite[Proposition~9]{F} require the variation
of \(\log a_j\) to stay uniformly below \(2\pi\) on intervals of
fixed length. Whether \(2\pi\) is optimal for uniform local smoothing
and transference remains open.

\subsection{Local smoothing in stratified media}\label{stratified-results}
We return to the two media of Section~\ref{refraction}. On
\(\R^{n-1}_x\times\R_z\) consider
\begin{equation}\label{layerop}
 H=-\p_z(a(z)\p_z)-b(z)\Delta_x .
\end{equation}
The normal and tangential wave speeds are \(\sqrt a\) and \(\sqrt b\).
For constant \(b\), Theorem~\ref{main} applies. In the following class,
constancy of \(b\) is also necessary for the Euclidean estimate at \(p_c\)
when \(n\ge3\).
\par
Assume that \(0<\ell\le a,b\le\Lambda<\infty\),
\(\TV(a)+\TV(b)<\infty\) and that \(a,b\) are constant on each of
\((-\infty,0)\) and \((d,\infty)\) for some \(d>0\). The constants
may differ on the two sides. We identify coefficients equal almost
everywhere and use the quadratic form on \(H^1(\R^n)\).

\begin{theorem}[Local smoothing and separation in stratified media]\label{layerthm}
Let \(n\ge3\) and let \(H\) be as in \eqref{layerop}. The estimate
\[
 \|e^{it\sqrt H}f\|_{L^{p_c}(J\times\R^n)}
 \lesssim_{J,s,H}\|f\|_{W^{s,p_c}}
\]
holds for every bounded interval \(J\) and every \(s>0\) if and only if
\(b\) is constant almost everywhere.
\par
More precisely, if \(b\) is nonconstant, there exists a compact interval
\(J\subset(0,\infty)\) of positive length such that, for \(2<p<\infty\),
\begin{equation}\label{layernecessary}
 \|e^{it\sqrt H}f\|_{L^p(J\times\R^n)}
 \lesssim\|f\|_{W^{s,p}} \quad\Longrightarrow\quad
 s\ge\frac14-\frac1{2p}.
\end{equation}
It suffices to test this implication on smooth data supported in a fixed
compact subset of the incident half-space.
\end{theorem}

\begin{remark}
In Section~\ref{cube} we use the cosine to show that the obstruction
already occurs for zero initial velocity. For real \(f\),
\(\cos(t\sqrt H)f=\operatorname{Re}(e^{it\sqrt H}f)\).
\end{remark}

\smallskip\noindent\textit{The role of separation.}
We return to the examples in Figure~\ref{fig:profiles}, with an arbitrary
amplitude parameter. For \(\e>0\) the first two profiles
have the form
\[
 a(z)=1+\e\mathbf{1}_{(0,1)}(z),\qquad
 a(z)=1+\e\omega(z),
\]
where \(0\ne\omega\in C_c^\infty((0,1))\) is nonnegative.
Figure~\ref{fig:transmitted} illustrates refraction in the smooth case.
For the third profile let \(C\) denote the Cantor function on \([0,1]\)
and set
\[
 a(z)=1+\e
 \begin{cases}
 C(2z),&0\le z\le 1/2,\\
 C(2-2z),&1/2<z\le1,\\
 0,&\text{otherwise}.
 \end{cases}
\]
Then \(a\) is continuous and \(a'=0\) almost everywhere, yet
\(\TV(a)=2\e\). For each of these profiles and every \(\e>0\),
taking \(b=1\) gives the Euclidean estimates. Taking \(b=a\)
forces, on some interval after transmission,
\[
 s\ge\frac14-\frac1{2p_c}=\frac1{4n}
 \qquad\text{at }p=p_c.
\]

The lower bound in~\eqref{layernecessary}
exceeds \(\sigma_p\) for \(2<p<(4n-2)/(2n-3)\), that is, for \(2<p<10/3\)
in dimension three.
\par
The examples of Minicozzi and Sogge~\cite{MS} give the same range
of failure in dimensions three and four and a larger range in higher
dimensions (see also~\cite[Section~2]{BHSsurvey}). Their metrics are also
stratified, with unequal tangential wave speeds. In our setting
concentration occurs even in an isotropic medium \(a=b\). More generally,
within the class~\eqref{layerop}, every nonconstant tangential speed
produces this obstruction, irrespective of the normal speed.

\smallskip\noindent\textit{Concentration after transmission.}
Suppose a wave \(u_R=\cos(t\sqrt H)f_R\) of frequency \(R\), initially
spread over a region of unit volume, concentrates a fixed amount of \(L^2\)
mass in a set \(E_R\) of volume \(O(R^{-1/2})\) throughout \(J\).
For \(p>2\), H\"older's inequality gives
\[
 1\lesssim \|u_R\|_{L^2(J\times E_R)}
 \le (|J|\,|E_R|)^{1/2-1/p}\|u_R\|_{L^p(J\times E_R)}
 \lesssim R^{-1/4+1/(2p)}\|u_R\|_{L^p(J\times\R^n)}.
\]
Thus \(\|u_R\|_{L^p(J\times\R^n)}\gtrsim R^{1/4-1/(2p)}\).
For our data \(\|f_R\|_{W^{s,p}}\lesssim R^s\) for \(s\ge0\), giving~\eqref{layernecessary}.
\par
As in Section~\ref{refraction}, we choose rays whose transmitted
segments lie in a common hyperplane throughout \(J\). Internal reflections may
interfere with the directly transmitted wave. In Section~\ref{layerproof}
we use bounded variation to recover a fixed proportion of each packet's
\(L^2\) mass within \(O(R^{-1/2})\) of the plane (Proposition~\ref{packets}).
In Section~\ref{cube} we superpose initially disjoint packets with
random signs so that the cross terms vanish on average.

\smallskip\noindent\textit{Implications for general coefficients.}
The example \(b=a=1+\e\omega\) also gives a necessary condition
for the general \(C^{1,1}\) problem. For \(T>\sup J\) the rescaling
\(u(Tt,Tx,Tz)\) moves the concentration to \(J/T\subset[0,1]\)
and leaves the coefficients smooth. In dimension three at \(p_c=3\),
Theorem~\ref{layerthm} thus requires \(s\ge1/12\) for an estimate
valid throughout this class. Rozendaal and Schippa~\cite[Corollary~1.2]{RS}
prove that \(s>2/9\) suffices.
\par
For \(n\ge3\) it remains open whether the loss \(1/(4n)\) is optimal
for the class~\eqref{layerop}. Beyond this class it remains unclear
which nonseparated coefficients admit the Euclidean estimates.

\smallskip\noindent\textit{The two-dimensional case.}
The restriction \(n\ge3\) in Theorem~\ref{layerthm} is essential.
In dimension two the local smoothing theorem of Gao, Liu, Miao and
Xi~\cite{GLMX} for Fourier integral operators gives the Euclidean
range for smooth stratified coefficients, even when the tangential
speed is nonconstant. Our construction requires two tangential
directions, since we vary one component of the incident momentum
to adjust the displacement while preserving the outgoing slope in
another direction.
\par
We do not know whether, for arbitrary uniformly elliptic BV profiles
\(a,b\) satisfying the exterior constancy assumptions of
Theorem~\ref{layerthm}, the planar operator \(H\) in~\eqref{layerop}
satisfies
\[
 \|e^{it\sqrt H}f\|_{L^4(J\times\R^2)}
 \lesssim_{J,s,H}\|f\|_{W^{s,4}(\R^2)}
\]
for every bounded interval \(J\) and every \(s>0\). When \(b\) is
nonconstant, the normal and tangential operators need no longer
commute, so the transference argument of Section~\ref{transfertimes}
does not apply directly.

\subsection{Two-sided transference}\label{transfertimes}
Consider first a radial Fourier multiplier \(m(|\xi|)=\widehat K(\xi)\),
where \(K\) is smooth and supported in a fixed cube \([-S,S]^n\).
For the separated operator \(L\) in~\eqref{operator} satisfying the
local variation hypothesis~\eqref{windows} below, we prove that
\[
 \|m(\sqrt L)\|_{p\to p}\asymp\|m(\sqrt{-\Delta})\|_{p\to p},
 \qquad 1<p<\infty,
\]
with constants independent of \(m\). Theorem~\ref{twosided} extends
this comparison to finite families of joint multipliers of the
coordinate operators. For local smoothing we apply it to a family
of truncated half-wave kernels indexed by time.
\par
To see how convolution enters the problem, introduce an independent
propagation time in each coordinate. For \(u\in\R^n\) put
\[
 L_j=-\p_{x_j}\big(a_j(x_j)\p_{x_j}\big),\qquad
 C_j(v)=\cos(v\sqrt{L_j}),\qquad D(u)=\prod_{j=1}^n C_j(u_j).
\]
The \(L_j\) commute spectrally and their form sum is \(L\). Indeed,
finite sums of smooth compactly supported tensors are dense in
\(H^1(\R^n)\) by product mollification and Riemann sums. Thus in the
joint spectral variables \(\lambda_j\) of \(\sqrt{L_j}\), the symbol
of \(\sqrt L\) is \(|\lambda|\).
\par
Fix \(S>0\). For \(K\in C_c^\infty([-S,S]^n)\) even in each
variable, define
\[
 B_K f=\int_{\R^n}K(v)D(v)f\,dv
      =\widehat K(\sqrt{L_1},\ldots,\sqrt{L_n})f .
\]
Evenness eliminates all sine terms. For \(L=-\Delta\) we have
\(B_K f=K*f\). In the radial case
\(\widehat K(\lambda)=m(|\lambda|)\) we recover \(B_K=m(\sqrt L)\).
\par
For these kernels we show that the joint spectral calculus of
\(L_1,\ldots,L_n\) recovers the Euclidean Fourier multiplier norms
up to uniform constants, even for discontinuous periodic coefficients.
The reverse inequality relies on a local reconstruction of free waves.
The forward inequality draws on Haase's cosine transference
theorem~\cite[Theorem~3.1]{Haase} and the multiparameter approach of
Frey and Portal~\cite[Theorem~2.2]{P} to Coifman--Weiss
transference~\cite{CW}.
\par
For transference we need to control the variation on short intervals
after removing the largest jump. Recall that for \(b\in BV_{\rm loc}(\R)\)
the distributional derivative \(Db\) is a locally finite signed Radon
measure. Its total variation measure \(|Db|\) satisfies
\(|Db|(\R)=\TV(b)\), and the mass of an atom at \(z\) is
\(|b(z+)-b(z-)|\).
\par
Suppose that \(\log a_j\in BV_{\rm loc}(\R)\) and put
\(\nu_j=\tfrac14|D\log a_j|\). We assume that for some \(\rho>0\),
every \(j\) and every interval \(J\) of length at most \(\rho\),
\begin{equation}\label{windows}
 \nu_j(J)-\sup_{z\in J}\nu_j(\{z\})\le\tfrac12.
\end{equation}
We omit the largest jump because a ray reflected there must
reflect elsewhere before returning. Under~\eqref{windows} the
bounds~\eqref{ls} and~\eqref{annular} depend only on
\(n,\ell,\Lambda,\rho\) and the parameters indicated there.
\par
Every finite \(\nu_j\) satisfies~\eqref{windows} for some \(\rho>0\).
Otherwise, by tightness, a sequence of shrinking intervals violating
\eqref{windows} would accumulate at a point whose every punctured
neighbourhood has mass at least \(1/2\). For periodic profiles we
first translate the intervals into a fixed compact set.
\par
We formulate the transference theorem for vector-valued operators
so that different choices of norm on the range give comparisons
for local smoothing, maximal functions and square functions.
The one-dimensional propagation and continuation bounds in
Section~\ref{travel} hold uniformly over finite-dimensional normed
spaces. Their proofs estimate sums of translated and reflected
functions by the triangle inequality and bounds on the sums of
absolute amplitudes.
\par
Give \(E=\mathbb C^m\) any norm. For a family \(K=(K_k)_{k=1}^m\)
of kernels as above, let \(\mathcal B_p(K;E)\) and \(\mathcal C_p(K;E)\)
denote the respective operator norms from \(L^p(\R^n)\) to
\(L^p(\R^n;E)\) of
\[
 f\longmapsto(B_{K_k}f)_{k=1}^m,\qquad
 g\longmapsto(K_k*g)_{k=1}^m .
\]

\begin{theorem}[Two-sided transference]\label{twosided}
Suppose that \eqref{windows} holds. For \(1<p<\infty\),
\begin{equation}\label{twonorm}
 \mathcal B_p(K;E)\asymp_{n,p,\ell,\Lambda,\rho,S}\mathcal C_p(K;E)
\end{equation}
uniformly in \(m\), the choice of norm on \(E\) and the kernels
\(K_1,\ldots,K_m\).
\par
In particular, for \(2\le p<\infty\) and a fixed nonzero
\(\varphi\in C_c^\infty((0,\infty))\), let
\[
 N_p(L,R)=\|e^{it\sqrt L}\varphi(\sqrt L/R)\|_{L^p_x\to L^p(I\times\R^n)} .
\]
Then \(N_p(L,R)\asymp N_p(-\Delta,R)\) for all sufficiently large \(R\),
with constants and threshold depending only on \(n,p,\ell,\Lambda,\rho,\varphi\).
\end{theorem}

For local smoothing, let \(t_k=1+k/m\), \(1\le k\le m\), and let
\(K_k\) be the truncated half-wave kernel at time \(t_k\)
(Lemma~\ref{tails}). Give \(E=\mathbb C^m\) the norm
\(\|(z_k)\|_E=(m^{-1}\sum_{k=1}^m|z_k|^p)^{1/p}\). Then
\[
 \|(B_{K_k}f)_{k=1}^m\|_{L^p(\R^n;E)}^p
 =\frac1m\sum_{k=1}^m\|B_{K_k}f\|_p^p.
\]
By continuity in time of the truncated kernels in \(L^1\), these
Riemann sums converge to the time integral of the spatial \(L^p\)
norm to the \(p\)-th power. Uniformity in \(m\) ensures that the
comparison constant in~\eqref{twonorm} is unchanged in the limit.
Taking \(E=\ell^\infty_m\) gives the corresponding maximal estimates,
also with constants independent of \(m\).
\par
Write \(*_u\) for convolution in the propagation variables, with
\(x\) fixed. For the upper bound the cosine addition formula gives
\(D(u)B_K f=K*_u(D(\cdot)f)(u)\). Thus we can apply the Euclidean
convolution estimate in the propagation variables.
\par
For profiles of finite variation, translation to a constant medium
at infinity gives the reverse bound for \(N_p(L,R)\)
(Proposition~\ref{converse}). For nonconstant periodic profiles
there is no such limit. We use the continuation in Lemma~\ref{anchor}
to recover \(K*g\) on a fixed cube in travel-time coordinates.
Integrating over all translates of \(g\) gives the global bound
while the medium and the cube remain fixed.

\subsection{The Euclidean estimate and its role in the proof}\label{euclidean-input}
The propagation times \(u_1,\ldots,u_n\) of Section~\ref{transfertimes}
serve as spatial coordinates for a Euclidean wave equation. We first
explain how the dependence on frequency in the Euclidean estimate
enters the two conclusions of Theorem~\ref{main}.

\smallskip\noindent\textit{The role of transference.}
For a suitable smooth cutoff \(\chi\) put
\[
 F_f(u,x)=\chi(u)D(u)f(x)
 =\chi(u)\prod_{j=1}^n\cos(u_j\sqrt{L_j})f(x).
\]
For each fixed \(x\) we take \(F_f(\cdot,x)\) as initial data for
the Euclidean half-wave in \(u\). Write \(|D_u|=\sqrt{-\Delta_u}\).
Let \(h:[1,\infty)\to[1,\infty)\) and suppose that for each
\(\varphi\in C_c^\infty((0,\infty))\) and \(R\ge2\),
\begin{equation}\label{free}
 \norm{e^{it|D_u|}\varphi(|D_u|/R)g}_{L^{p_c}(I\times\R^n_u)}
 \lesssim_{n,\varphi,h} h(R)\norm g_{L^{p_c}(\R^n_u)} .
\end{equation}
Applying~\eqref{free} to \(F_f(\cdot,x)\) and integrating in \(x\)
gives the same factor \(h(R)\) for the spectrally localised half-wave
by~\eqref{localineq} and Lemma~\ref{recovercube}.
In particular, taking \(h(R)=[\log(2+R)]^{2/p_c}\) as in
OpenAI~\cite[Theorem~1.2]{O} and X.~Wang~\cite[Theorem~1.2]{W}
gives~\eqref{annular}.
\par
For~\eqref{ls} it suffices to have~\eqref{free} with
\(h(R)=R^\e\) for every \(\e>0\). The comparison of spectral and
ordinary Fourier frequencies in Proposition~\ref{bands} allows us
to absorb this loss in the difference \(s-\sigma_p\).
Theorem~\ref{twosided} and the necessary condition~\eqref{layernecessary}
are independent of~\eqref{free}.

\smallskip\noindent\textit{The logarithmic loss.}
Recall the incoming spherical wave of Section~\ref{smoothingconjecture}.
There we considered the time interval of length \(R^{-1}\) about
the focus. At \(p=p_c\) the subsequent expansion of the wave accounts
for a logarithmic loss~\cite[Proposition~8.1]{O}.
\par
Let \(\tau\) denote the time elapsed since the wave focused.
For \(C_1/R\le\tau\le1/4\) the outgoing wave has amplitude at least
\(cR^{(n+1)/2}\tau^{-(n-1)/2}\) on a shell of volume comparable to
\(R^{-1}\tau^{n-1}\) (Section~\ref{euclidean-sharpness}). Since the initial
\(L^{p_c}\) norm is at most \(CR^{(n+1)/2-1/p_c}\), the powers of
\(R\) cancel in the lower bound for the \(p_c\)-th power of the
operator norm. This leaves
\[
 \tau^{n-1}\,\tau^{-(n-1)p_c/2}=\tau^{-1},
 \qquad
 \int_{C_1/R}^{1/4}\frac{d\tau}{\tau}\sim\log R.
\]
Thus each dyadic interval in \(\tau\) contributes equally to the
lower bound. Taking the \(p_c\)-th root and combining this with
the logarithmic case of~\eqref{free} and Theorem~\ref{twosided}, we obtain, for suitable
cutoffs and all sufficiently large \(R\),
\[
 (\log R)^{1/p_c}\lesssim N_{p_c}(L,R)
 \asymp N_{p_c}(-\Delta,R)\lesssim(\log R)^{2/p_c}.
\]
These bounds leave the optimal power of the logarithm undetermined.
The two-sided comparison shows that any improvement for either
operator carries over to the other.

\subsection{Spherical maximal functions}\label{sphere-intro}
The following applications use different parts of our analysis.
For spherical maximal functions we use the vector-valued transference
argument, while Bochner--Riesz summability uses an upper transference
bound independent of the size of the kernel support. Restriction and
extension instead use continuation of free waves. For Kakeya and
Nikodym estimates we use the geometry of the rays and the bounds
on their reflection and transmission weights.

On the line a sphere consists of two points. By d'Alembert's formula
the average over these points gives the free wave with initial
displacement \(f\) and zero initial velocity. In coordinate \(j\), for
\(s>0\),
\[
 C_j^0(s)f(x):=\frac{f(x+se_j)+f(x-se_j)}2
 =\big(\cos(s\sqrt{-\p_{x_j}^2})f\big)(x).
\]
For \(n\ge2\), let \(\sigma\) be normalised surface measure on
\(\sph\). On the positive orthant \(\mathbb S^{n-1}_+\) put
\(d\sigma_+=2^n\,d\sigma\), so that \(\sigma_+\) also has mass one.
Fix \(t>0\) and \(\omega\in\mathbb S^{n-1}_+\). Averaging successively
in the \(n\) coordinates at distances \(t\omega_j\) gives equal weight
to the \(2^n\) vertices of a box centred at \(x\). Each lies at
distance \(t\) from \(x\) since \(\sum_j(t\omega_j)^2=t^2\). As
\(\omega\) varies, each vertex traces one orthant of the sphere. Thus
\[
 \begin{aligned}
 A_tf(x)&=\int_{\sph} f(x+t\omega)\,d\sigma(\omega)\\
 &=\int_{\mathbb S^{n-1}_+}\frac1{2^n}
 \sum_{\varepsilon\in\{-1,1\}^n}
 f\Big(x+t\sum_{j=1}^n\varepsilon_j\omega_j e_j\Big)\,d\sigma_+(\omega)\\
 &=\int_{\mathbb S^{n-1}_+}
 \Big(\prod_{j=1}^n C_j^0(t\omega_j)\Big)f(x)\,d\sigma_+(\omega).
 \end{aligned}
\]
For~\eqref{operator} we replace \(C_j^0(s)\) by
\(C_j(s)=\cos(s\sqrt{L_j})\). By evenness we may integrate over
the whole sphere. In the notation of Section~\ref{transfertimes},
\[
 A_t^Lf:=\int_{\sph}D(t\omega)f\,d\sigma(\omega)
 =m_n(t\sqrt L)f,\qquad m_n(r)=\widehat\sigma(re_1).
\]
Indeed, in the joint spectral variables the product
\(\prod_j\cos(t\omega_j\lambda_j)\) is the average of
\(e^{-it\omega\cdot\lambda}\) over the coordinate signs. Its spherical
average is \(m_n(t|\lambda|)\) by rotation invariance. Thus \(u=t\omega\)
ranges over a sphere in the space of propagation times. In physical
space an interface can split the contribution from a single vertex.

\smallskip\noindent\textit{A single interface.}
In the plane \(m_2=J_0\), as in Section~\ref{circularaverages}.
The box is a rectangle, and we include the four choices of signs
by letting the angle \(\theta\) run from \(0\) to \(2\pi\).
Consider the circular mean at \((0,-h)\), \(h>0\), for
\(L=-\p_x^2-\p_z(a(z)\p_z)\) with \(a=1\) below \(z=0\) and
\(a=4\) above it. Put
\[
 x=t\cos\theta,\qquad y=t\sin\theta-h.
\]
For \(y\le0\) this direction contributes \(f(x,y)\) as in the
homogeneous medium. For \(y>0\) we trace the vertical wave back
from \(-h\) to the interface in time \(h\). There remain
\(t\sin\theta-h=y\) units of propagation time. At speed two the
transmitted branch reaches \(z=2y\), and at speed one the reflected
branch reaches \(z=-y\).
\par
The impedances below and above the interface are \(1\) and \(2\).
By~\eqref{scattering} the reflected term has weight \(r=-1/3\).
For the data above the interface, undoing the normalisation by
the square root of the impedance gives the transmission weight
\(\sqrt2\,\tau=\sqrt2\,(2\sqrt2/3)=4/3\). Thus for smooth \(f\),
\[
 A_t^Lf(0,-h)=\frac1{2\pi}\int_0^{2\pi}
 \begin{cases}
 f(x,y),&y\le0,\\[2pt]
 \frac43 f(x,2y)-\frac13 f(x,-y),&y>0
 \end{cases}
 \,d\theta .
\]
The two weights sum to one. In a Riemann sum over \(N\) equally
spaced directions, the factor \(1/N\) multiplies the entire
contribution of each direction.
\par
\begin{figure}[htbp]
\centering
\definecolor{sphereblue}{HTML}{205FB4}
\definecolor{spheregreen}{HTML}{007964}
\definecolor{spherered}{HTML}{B23341}
\setlength{\unitlength}{1pt}
\begin{picture}(394,183)
\footnotesize
\put(96,176){\makebox(0,0){Homogeneous medium}}
\put(298,176){\makebox(0,0){One interface}}
\put(202,94){\color{spheregreen!8}\rule{192pt}{71pt}}
\put(0,21){\color{sphereblue!4}\rule{192pt}{144pt}}
\put(202,21){\color{sphereblue!4}\rule{192pt}{73pt}}
\put(207,155){\makebox(0,0)[l]{\(a=4\)}}
\put(207,31){\makebox(0,0)[l]{\(a=1\)}}
\put(5,155){\makebox(0,0)[l]{\(a=1\)}}
\put(5,101){\makebox(0,0)[l]{\(z=0\)}}
\put(207,101){\makebox(0,0)[l]{\(z=0\)}}
\multiput(0,94)(6,0){32}{\color{gray}\rule{3pt}{.45pt}}
\put(202,94){\color{gray}\rule{192pt}{.45pt}}
% Circle of radius 50pt with centre 17.5pt below the interface.
\linethickness{1.35pt}
\color{sphereblue}
\qbezier[61](146.00,76.50)(146.00,86.45)(142.19,95.63)
\qbezier[61](142.19,95.63)(138.39,104.82)(131.36,111.86)
\qbezier[61](131.36,111.86)(124.32,118.89)(115.13,122.69)
\qbezier[61](115.13,122.69)(105.95,126.50)(96.00,126.50)
\qbezier[61](96.00,126.50)(86.05,126.50)(76.87,122.69)
\qbezier[61](76.87,122.69)(67.68,118.89)(60.64,111.86)
\qbezier[61](60.64,111.86)(53.61,104.82)(49.81,95.63)
\qbezier[61](49.81,95.63)(46.00,86.45)(46.00,76.50)
\qbezier[61](46.00,76.50)(46.00,66.55)(49.81,57.37)
\qbezier[61](49.81,57.37)(53.61,48.18)(60.64,41.14)
\qbezier[61](60.64,41.14)(67.68,34.11)(76.87,30.31)
\qbezier[61](76.87,30.31)(86.05,26.50)(96.00,26.50)
\qbezier[61](96.00,26.50)(105.95,26.50)(115.13,30.31)
\qbezier[61](115.13,30.31)(124.32,34.11)(131.36,41.14)
\qbezier[61](131.36,41.14)(138.39,48.18)(142.19,57.37)
\qbezier[61](142.19,57.37)(146.00,66.55)(146.00,76.50)
\qbezier[60](251.16,94.00)(247.75,84.85)(248.02,75.10)
\qbezier[60](248.02,75.10)(248.29,65.34)(252.22,56.40)
\qbezier[60](252.22,56.40)(256.15,47.46)(263.14,40.65)
\qbezier[60](263.14,40.65)(270.14,33.85)(279.19,30.17)
\qbezier[60](279.19,30.17)(288.24,26.50)(298.00,26.50)
\qbezier[60](298.00,26.50)(307.76,26.50)(316.81,30.17)
\qbezier[60](316.81,30.17)(325.86,33.85)(332.86,40.65)
\qbezier[60](332.86,40.65)(339.85,47.46)(343.78,56.40)
\qbezier[60](343.78,56.40)(347.71,65.34)(347.98,75.10)
\qbezier[60](347.98,75.10)(348.25,84.85)(344.84,94.00)
\color{spheregreen}
\qbezier[95](344.84,94.00)(342.16,108.32)(337.47,120.38)
\qbezier[95](337.47,120.38)(332.78,132.45)(326.50,141.16)
\qbezier[95](326.50,141.16)(320.23,149.87)(312.93,154.44)
\qbezier[95](312.93,154.44)(305.64,159.00)(298.00,159.00)
\qbezier[95](298.00,159.00)(290.36,159.00)(283.07,154.44)
\qbezier[95](283.07,154.44)(275.77,149.87)(269.50,141.16)
\qbezier[95](269.50,141.16)(263.22,132.45)(258.53,120.38)
\qbezier[95](258.53,120.38)(253.84,108.32)(251.16,94.00)
\color{spherered}
\qbezier[15](344.84,94.00)(344.02,91.80)(342.99,89.69)
\qbezier[15](341.41,86.68)(340.24,84.65)(338.89,82.73)
\qbezier[15](336.84,80.02)(335.37,78.19)(333.72,76.52)
\qbezier[15](331.27,74.17)(329.51,72.61)(327.62,71.22)
\qbezier[15](324.82,69.30)(322.84,68.04)(320.75,66.97)
\qbezier[15](317.67,65.53)(315.52,64.61)(313.28,63.89)
\qbezier[15](310.01,62.96)(307.74,62.40)(305.41,62.05)
\qbezier[15](302.04,61.66)(299.70,61.47)(297.35,61.50)
\qbezier[15](293.96,61.66)(291.62,61.85)(289.31,62.26)
\qbezier[15](285.99,62.96)(283.71,63.53)(281.49,64.30)
\qbezier[15](278.33,65.53)(276.17,66.46)(274.11,67.58)
\qbezier[15](271.18,69.30)(269.20,70.56)(267.34,72.00)
\qbezier[15](264.73,74.17)(262.98,75.73)(261.38,77.45)
\qbezier[15](259.16,80.02)(257.68,81.84)(256.38,83.80)
\qbezier[15](254.59,86.68)(253.43,88.72)(252.46,90.86)
\color{black}
\multiput(96,76.5)(202,0){2}{\makebox(0,0){\(\bullet\)}}
\multiput(251.16,94)(93.68,0){2}{\makebox(0,0){\(\bullet\)}}
\put(39,8){\color{sphereblue}\rule{15pt}{1.35pt}}
\put(59,8){\makebox(0,0)[l]{Direct \(1\)}}
\put(135,8){\color{spheregreen}\rule{15pt}{1.35pt}}
\put(155,8){\makebox(0,0)[l]{Transmitted \(4/3\)}}
\multiput(268,8)(6,0){3}{\color{spherered}\rule{3.5pt}{1.35pt}}
\put(289,8){\makebox(0,0)[l]{Reflected \(-1/3\)}}
\end{picture}
\caption{Circular means at \((0,-0.35)\) for \(t=1\). The dashed arc
is the reflection of the upper cap across \(z=0\). The weights
multiply the original angular measure \(d\theta/(2\pi)\).}
\label{fig:spheres}
\end{figure}
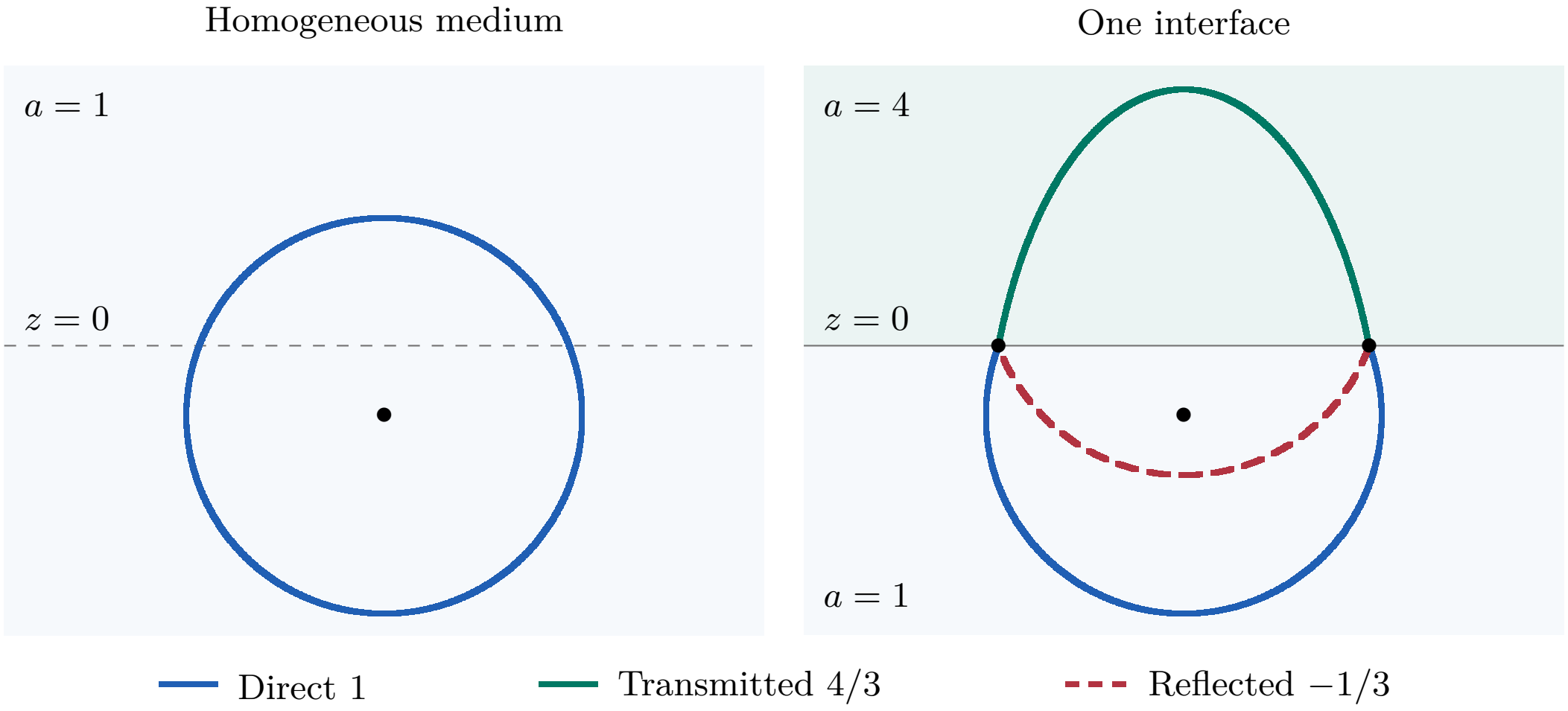

For \(t\le h\) we recover the ordinary circular mean. For \(t>h\),
we substitute \(y=z/2\) and \(y=-z\) in \(x^2+(y+h)^2=t^2\)
to obtain the two new arcs in Figure~\ref{fig:spheres}.
\[
 \begin{array}{lll}
 \text{transmitted}& x^2+(z/2+h)^2=t^2,& z>0,\\
 \text{reflected}& x^2+(z-h)^2=t^2,& z<0.
 \end{array}
\]
At \(t=2h\) the reflected arc passes through the centre of the circle.

In Section~\ref{sphere-proof} we apply the proof of
Theorem~\ref{twosided} to surface measures. The maximal norms for
\(L\) and \(-\Delta\) are comparable uniformly over finite sets of
radii in \((0,T)\). We thus recover the sharp range of exponents
of Stein~\cite{SteinMax} for \(n\ge3\) and Bourgain~\cite{Bourgain86}
for \(n=2\).
\begin{corollary}[Spherical maximal theorem]\label{sphere-max}
Suppose that \(L\) satisfies \eqref{operator} and \eqref{windows}.
For each \(0<T<\infty\) and \(1<p<\infty\),
\[
 \left\|\sup_{0<t<T}|A_t^Lf|\right\|_p\lesssim_{L,p,T}\|f\|_p
 \qquad\text{if and only if}\qquad p>\frac{n}{n-1}.
\]
If \(\max_j\TV(\log a_j)<2\pi\), one may take \(T=\infty\).
\end{corollary}
Every fixed collection of BV coefficients satisfies~\eqref{windows}
for some \(\rho>0\), so the finite-time bound requires no smallness
assumption on the total variation.

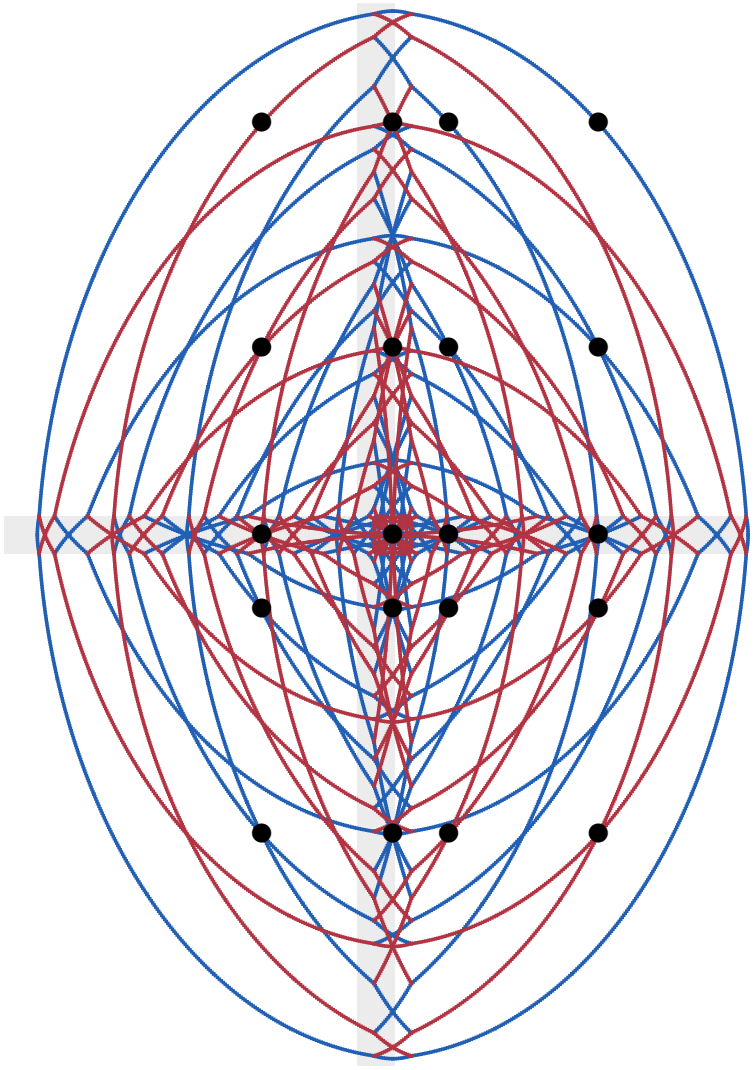
\begin{figure}[htbp]
\centering
\definecolor{sphereblue}{HTML}{205FB4}
\definecolor{spherered}{HTML}{B23341}
\setlength{\unitlength}{1pt}
\begin{picture}(400,229)
\footnotesize
\put(102,218){\makebox(0,0){One direction \(\omega=(3/5,4/5)\)}}
\put(311,218){\makebox(0,0){All directions}}
\put(8,169){\color{gray}\rule{194pt}{.4pt}}
\put(42,37){\color{gray}\rule{.4pt}{154pt}}
\put(25,181){\makebox(0,0){\(x_2\backslash x_1\)}}
\put(63,181){\makebox(0,0){\(-7\)}}
\put(25,154){\makebox(0,0){\(22\)}}
\put(63,154){\makebox(0,0){\color{spherered}\(\displaystyle -\frac{2}{3}\)}}
\put(25,127.5){\makebox(0,0){\(10\)}}
\put(63,127.5){\makebox(0,0){\color{spherered}\(\displaystyle -\frac{1}{6}\)}}
\put(25,101){\makebox(0,0){\(0\)}}
\put(63,101){\makebox(0,0){\color{spherered}\(\displaystyle -\frac{1}{36}\)}}
\put(25,74.5){\makebox(0,0){\(-4\)}}
\put(63,74.5){\makebox(0,0){\color{sphereblue}\(\displaystyle \frac{1}{12}\)}}
\put(25,48){\makebox(0,0){\(-16\)}}
\put(63,48){\makebox(0,0){\color{sphereblue}\(\displaystyle \frac{1}{3}\)}}
\put(102,181){\makebox(0,0){\(0\)}}
\put(102,154){\makebox(0,0){\color{spherered}\(\displaystyle -\frac{1}{18}\)}}
\put(102,127.5){\makebox(0,0){\color{spherered}\(\displaystyle -\frac{1}{72}\)}}
\put(102,101){\makebox(0,0){\color{spherered}\(\displaystyle -\frac{1}{432}\)}}
\put(102,74.5){\makebox(0,0){\color{sphereblue}\(\displaystyle \frac{1}{144}\)}}
\put(102,48){\makebox(0,0){\color{sphereblue}\(\displaystyle \frac{1}{36}\)}}
\put(141,181){\makebox(0,0){\(3\)}}
\put(141,154){\makebox(0,0){\color{sphereblue}\(\displaystyle \frac{2}{9}\)}}
\put(141,127.5){\makebox(0,0){\color{sphereblue}\(\displaystyle \frac{1}{18}\)}}
\put(141,101){\makebox(0,0){\color{sphereblue}\(\displaystyle \frac{1}{108}\)}}
\put(141,74.5){\makebox(0,0){\color{spherered}\(\displaystyle -\frac{1}{36}\)}}
\put(141,48){\makebox(0,0){\color{spherered}\(\displaystyle -\frac{1}{9}\)}}
\put(180,181){\makebox(0,0){\(11\)}}
\put(180,154){\makebox(0,0){\color{sphereblue}\(\displaystyle 2\)}}
\put(180,127.5){\makebox(0,0){\color{sphereblue}\(\displaystyle \frac{1}{2}\)}}
\put(180,101){\makebox(0,0){\color{sphereblue}\(\displaystyle \frac{1}{12}\)}}
\put(180,74.5){\makebox(0,0){\color{spherered}\(\displaystyle -\frac{1}{4}\)}}
\put(180,48){\makebox(0,0){\color{spherered}\(\displaystyle -1\)}}
\put(103,18){\makebox(0,0){\textcolor{sphereblue}{Positive weight}\qquad\textcolor{spherered}{Negative weight}}}
\put(311,104){\begin{picture}(0,0)
\put(-3.52,-100){\color{gray!15}\rule{7.04pt}{200pt}}
\put(-70,-3.52){\color{gray!15}\rule{140pt}{7.04pt}}
\linethickness{.66pt}
% Each arc is the image of a part of the circle of radius 10.
% The two signs give its four reflections in the coordinate axes.
\def\drawquadrant#1#2{%
\color{sphereblue}%
\qbezier[50](#166.53,#23.52)(#165.72,#215.57)(#163.11,#227.04)%
\qbezier[48](#163.11,#227.04)(#160.51,#238.50)(#156.24,#248.78)%
\qbezier[45](#156.24,#248.78)(#151.97,#259.06)(#146.26,#267.63)%
\qbezier[42](#146.26,#267.63)(#140.55,#276.19)(#133.70,#282.60)%
\qbezier[38](#133.70,#282.60)(#126.84,#289.00)(#119.20,#292.91)%
\qbezier[35](#119.20,#292.91)(#111.55,#296.81)(#13.52,#298.03)%
\qbezier[8](#166.88,#20.00)(#166.88,#21.76)(#166.53,#23.52)%
\qbezier[47](#157.45,#23.52)(#153.26,#214.39)(#147.49,#223.50)%
\qbezier[43](#147.49,#223.50)(#141.72,#232.59)(#134.69,#239.41)%
\qbezier[39](#134.69,#239.41)(#127.65,#246.23)(#119.75,#250.38)%
\qbezier[36](#119.75,#250.38)(#111.85,#254.53)(#13.52,#255.79)%
\qbezier[10](#163.64,#23.52)(#162.51,#21.72)(#161.00,#20.00)%
\qbezier[11](#161.00,#20.00)(#159.42,#21.81)(#157.45,#23.52)%
\qbezier[28](#127.17,#23.52)(#121.59,#27.57)(#115.64,#210.09)%
\qbezier[27](#115.64,#210.09)(#19.68,#212.62)(#13.52,#213.55)%
\qbezier[19](#146.76,#23.52)(#143.01,#21.61)(#138.72,#20.00)%
\qbezier[26](#138.72,#20.00)(#133.28,#22.04)(#127.17,#23.52)%
\qbezier[8](#13.52,#298.03)(#11.76,#298.56)(#10.00,#298.56)%
\qbezier[8](#13.52,#255.79)(#11.76,#256.32)(#10.00,#256.32)%
\qbezier[8](#13.52,#213.55)(#11.76,#214.08)(#10.00,#214.08)%
\qbezier[41](#149.56,#23.52)(#147.52,#213.23)(#144.28,#222.19)%
\qbezier[39](#144.28,#222.19)(#141.05,#231.14)(#136.73,#239.00)%
\qbezier[37](#136.73,#239.00)(#132.41,#246.86)(#127.17,#253.33)%
\qbezier[34](#127.17,#253.33)(#121.93,#259.81)(#115.96,#264.67)%
\qbezier[31](#115.96,#264.67)(#110.00,#269.52)(#13.52,#272.58)%
\qbezier[8](#152.45,#23.52)(#152.09,#21.75)(#151.38,#20.00)%
\qbezier[9](#151.38,#20.00)(#150.65,#21.78)(#149.56,#23.52)%
\qbezier[30](#132.68,#23.52)(#128.64,#29.70)(#123.98,#214.81)%
\qbezier[28](#123.98,#214.81)(#119.32,#219.92)(#114.17,#223.83)%
\qbezier[27](#114.17,#223.83)(#19.02,#227.74)(#13.52,#230.34)%
\qbezier[13](#143.37,#23.52)(#141.26,#21.69)(#138.72,#20.00)%
\qbezier[15](#138.72,#20.00)(#135.93,#21.86)(#132.68,#23.52)%
\qbezier[21](#113.09,#23.52)(#18.44,#22.40)(#13.52,#21.62)%
\qbezier[9](#10.00,#275.31)(#11.75,#276.38)(#13.52,#276.91)%
\qbezier[9](#10.00,#233.07)(#11.75,#234.14)(#13.52,#234.67)%
\qbezier[8](#10.00,#20.71)(#11.75,#20.35)(#13.52,#20.18)%
\qbezier[10](#13.52,#272.58)(#11.78,#274.21)(#10.00,#275.31)%
\qbezier[10](#13.52,#230.34)(#11.78,#231.97)(#10.00,#233.07)%
\qbezier[8](#13.52,#21.62)(#11.78,#21.08)(#10.00,#20.71)%
\qbezier[52](#138.37,#23.52)(#137.53,#216.02)(#134.76,#227.87)%
\qbezier[50](#134.76,#227.87)(#131.99,#239.72)(#127.45,#250.27)%
\qbezier[47](#127.45,#250.27)(#122.90,#260.82)(#116.84,#269.48)%
\qbezier[43](#116.84,#269.48)(#110.77,#278.13)(#13.52,#284.41)%
\qbezier[8](#138.72,#20.00)(#138.72,#21.76)(#138.37,#23.52)%
\qbezier[35](#129.29,#23.52)(#126.21,#211.52)(#122.25,#218.60)%
\qbezier[33](#122.25,#218.60)(#118.29,#225.67)(#113.57,#231.61)%
\qbezier[31](#113.57,#231.61)(#18.85,#237.55)(#13.52,#242.17)%
\qbezier[10](#135.48,#23.52)(#134.35,#21.72)(#132.84,#20.00)%
\qbezier[11](#132.84,#20.00)(#131.26,#21.81)(#129.29,#23.52)%
\qbezier[19](#118.60,#23.52)(#114.85,#21.61)(#110.56,#20.00)%
\qbezier[16](#110.56,#20.00)(#17.18,#21.27)(#13.52,#22.32)%
\qbezier[12](#10.00,#289.74)(#11.72,#292.00)(#13.52,#293.70)%
\qbezier[12](#10.00,#247.50)(#11.72,#249.76)(#13.52,#251.46)%
\qbezier[12](#10.00,#25.26)(#11.72,#27.52)(#13.52,#29.22)%
\qbezier[14](#13.52,#284.41)(#11.81,#287.37)(#10.00,#289.74)%
\qbezier[14](#13.52,#242.17)(#11.81,#245.13)(#10.00,#247.50)%
\qbezier[5](#11.26,#23.52)(#10.64,#24.43)(#10.00,#25.26)%
\qbezier[6](#13.52,#22.32)(#12.41,#22.96)(#11.26,#23.52)%
\qbezier[35](#121.40,#23.52)(#119.67,#211.78)(#117.06,#219.50)%
\qbezier[34](#117.06,#219.50)(#114.46,#227.22)(#111.05,#234.21)%
\qbezier[32](#111.05,#234.21)(#17.64,#241.19)(#13.52,#247.25)%
\qbezier[8](#124.29,#23.52)(#123.93,#21.75)(#123.22,#20.00)%
\qbezier[9](#123.22,#20.00)(#122.49,#21.78)(#121.40,#23.52)%
\qbezier[4](#14.52,#23.52)(#14.02,#24.27)(#13.52,#25.01)%
\qbezier[13](#115.21,#23.52)(#113.10,#21.69)(#110.56,#20.00)%
\qbezier[15](#110.56,#20.00)(#17.77,#21.86)(#14.52,#23.52)%
\qbezier[17](#10.00,#256.32)(#11.69,#260.12)(#13.52,#263.29)%
\qbezier[17](#10.00,#214.08)(#11.69,#217.88)(#13.52,#221.05)%
\qbezier[21](#13.52,#247.25)(#11.86,#252.14)(#10.00,#256.32)%
\qbezier[21](#13.52,#25.01)(#11.86,#29.90)(#10.00,#214.08)%
\qbezier[39](#110.21,#23.52)(#19.59,#212.76)(#17.90,#221.70)%
\qbezier[38](#17.90,#221.70)(#16.22,#230.63)(#13.52,#238.99)%
\qbezier[8](#110.56,#20.00)(#110.56,#21.76)(#110.21,#23.52)%
\qbezier[10](#17.32,#23.52)(#16.19,#21.72)(#14.68,#20.00)%
\qbezier[4](#14.68,#20.00)(#14.13,#20.64)(#13.52,#21.26)%
\qbezier[27](#10.00,#256.32)(#11.61,#262.75)(#13.52,#268.37)%
\qbezier[27](#10.00,#214.08)(#11.61,#220.51)(#13.52,#226.13)%
\qbezier[2](#13.02,#23.52)(#13.27,#23.27)(#13.52,#23.02)%
\qbezier[38](#13.52,#238.99)(#12.04,#248.16)(#10.00,#256.32)%
\qbezier[23](#12.32,#23.52)(#11.27,#29.01)(#10.00,#214.08)%
\qbezier[6](#13.52,#21.26)(#12.96,#22.41)(#12.32,#23.52)%
\qbezier[31](#11.62,#23.52)(#12.40,#210.90)(#13.52,#217.87)%
\qbezier[8](#10.18,#23.52)(#10.35,#21.75)(#10.71,#20.00)%
\qbezier[8](#10.71,#20.00)(#11.08,#21.78)(#11.62,#23.52)%
\color{spherered}%
\qbezier[50](#163.64,#23.52)(#161.16,#215.32)(#156.94,#225.94)%
\qbezier[46](#156.94,#225.94)(#152.71,#236.56)(#146.97,#245.43)%
\qbezier[43](#146.97,#245.43)(#141.22,#254.30)(#134.26,#260.94)%
\qbezier[39](#134.26,#260.94)(#127.31,#267.58)(#119.52,#271.63)%
\qbezier[36](#119.52,#271.63)(#111.72,#275.67)(#13.52,#276.91)%
\qbezier[8](#166.53,#23.52)(#166.17,#21.75)(#165.46,#20.00)%
\qbezier[9](#165.46,#20.00)(#164.73,#21.78)(#163.64,#23.52)%
\qbezier[42](#146.76,#23.52)(#141.02,#212.29)(#134.09,#218.86)%
\qbezier[38](#134.09,#218.86)(#127.17,#225.43)(#119.42,#229.44)%
\qbezier[36](#119.42,#229.44)(#111.67,#233.44)(#13.52,#234.67)%
\qbezier[13](#157.45,#23.52)(#155.34,#21.69)(#152.80,#20.00)%
\qbezier[15](#152.80,#20.00)(#150.01,#21.86)(#146.76,#23.52)%
\qbezier[25](#127.17,#23.52)(#121.59,#22.17)(#115.64,#21.33)%
\qbezier[26](#115.64,#21.33)(#19.68,#20.49)(#13.52,#20.18)%
\qbezier[8](#13.52,#276.91)(#11.76,#277.44)(#10.00,#277.44)%
\qbezier[8](#13.52,#234.67)(#11.76,#235.20)(#10.00,#235.20)%
\qbezier[8](#13.52,#20.18)(#11.76,#20.00)(#10.00,#20.00)%
\qbezier[51](#152.45,#23.52)(#151.62,#215.83)(#148.92,#227.51)%
\qbezier[49](#148.92,#227.51)(#146.22,#239.20)(#141.80,#249.64)%
\qbezier[46](#141.80,#249.64)(#137.37,#260.07)(#131.46,#268.69)%
\qbezier[42](#131.46,#268.69)(#125.55,#277.31)(#118.47,#283.65)%
\qbezier[38](#118.47,#283.65)(#111.38,#289.98)(#13.52,#293.70)%
\qbezier[8](#152.80,#20.00)(#152.80,#21.76)(#152.45,#23.52)%
\qbezier[38](#143.37,#23.52)(#140.09,#212.03)(#135.82,#219.49)%
\qbezier[35](#135.82,#219.49)(#131.56,#226.95)(#126.44,#233.10)%
\qbezier[33](#126.44,#233.10)(#121.33,#239.25)(#115.55,#243.88)%
\qbezier[30](#115.55,#243.88)(#19.77,#248.51)(#13.52,#251.46)%
\qbezier[10](#149.56,#23.52)(#148.43,#21.72)(#146.92,#20.00)%
\qbezier[11](#146.92,#20.00)(#145.34,#21.81)(#143.37,#23.52)%
\qbezier[24](#113.09,#23.52)(#18.44,#26.89)(#13.52,#29.22)%
\qbezier[19](#132.68,#23.52)(#128.93,#21.61)(#124.64,#20.00)%
\qbezier[26](#124.64,#20.00)(#119.20,#22.04)(#113.09,#23.52)%
\qbezier[9](#10.00,#296.43)(#11.75,#297.50)(#13.52,#298.03)%
\qbezier[9](#10.00,#254.19)(#11.75,#255.26)(#13.52,#255.79)%
\qbezier[9](#10.00,#211.95)(#11.75,#213.02)(#13.52,#213.55)%
\qbezier[10](#13.52,#293.70)(#11.78,#295.33)(#10.00,#296.43)%
\qbezier[10](#13.52,#251.46)(#11.78,#253.09)(#10.00,#254.19)%
\qbezier[10](#13.52,#29.22)(#11.78,#210.85)(#10.00,#211.95)%
\qbezier[40](#135.48,#23.52)(#133.51,#212.90)(#130.43,#221.57)%
\qbezier[38](#130.43,#221.57)(#127.34,#230.24)(#123.24,#237.91)%
\qbezier[36](#123.24,#237.91)(#119.14,#245.57)(#114.17,#251.98)%
\qbezier[33](#114.17,#251.98)(#19.19,#258.38)(#13.52,#263.29)%
\qbezier[8](#138.37,#23.52)(#138.01,#21.75)(#137.30,#20.00)%
\qbezier[9](#137.30,#20.00)(#136.57,#21.78)(#135.48,#23.52)%
\qbezier[26](#118.60,#23.52)(#115.24,#28.65)(#111.46,#213.06)%
\qbezier[24](#111.46,#213.06)(#17.67,#217.46)(#13.52,#221.05)%
\qbezier[13](#129.29,#23.52)(#127.18,#21.69)(#124.64,#20.00)%
\qbezier[15](#124.64,#20.00)(#121.85,#21.86)(#118.60,#23.52)%
\qbezier[12](#10.00,#268.62)(#11.72,#270.88)(#13.52,#272.58)%
\qbezier[12](#10.00,#226.38)(#11.72,#228.64)(#13.52,#230.34)%
\qbezier[8](#10.00,#22.94)(#11.72,#22.19)(#13.52,#21.62)%
\qbezier[14](#13.52,#263.29)(#11.81,#266.25)(#10.00,#268.62)%
\qbezier[14](#13.52,#221.05)(#11.81,#224.01)(#10.00,#226.38)%
\qbezier[3](#11.26,#23.52)(#10.64,#23.22)(#10.00,#22.94)%
\qbezier[51](#124.29,#23.52)(#123.46,#215.75)(#120.80,#227.37)%
\qbezier[49](#120.80,#227.37)(#118.12,#238.99)(#113.75,#249.38)%
\qbezier[46](#113.75,#249.38)(#19.37,#259.77)(#13.52,#268.37)%
\qbezier[8](#124.64,#20.00)(#124.64,#21.76)(#124.29,#23.52)%
\qbezier[28](#115.21,#23.52)(#112.81,#29.74)(#19.88,#215.42)%
\qbezier[27](#19.88,#215.42)(#16.94,#221.10)(#13.52,#226.13)%
\qbezier[10](#121.40,#23.52)(#120.27,#21.72)(#118.76,#20.00)%
\qbezier[11](#118.76,#20.00)(#117.18,#21.81)(#115.21,#23.52)%
\qbezier[3](#14.52,#23.52)(#14.02,#23.27)(#13.52,#23.02)%
\qbezier[17](#10.00,#277.44)(#11.69,#281.24)(#13.52,#284.41)%
\qbezier[17](#10.00,#235.20)(#11.69,#239.00)(#13.52,#242.17)%
\qbezier[9](#10.00,#20.00)(#11.69,#21.27)(#13.52,#22.32)%
\qbezier[21](#13.52,#268.37)(#11.86,#273.26)(#10.00,#277.44)%
\qbezier[21](#13.52,#226.13)(#11.86,#231.02)(#10.00,#235.20)%
\qbezier[10](#13.52,#23.02)(#11.86,#21.39)(#10.00,#20.00)%
\qbezier[32](#17.32,#23.52)(#15.77,#210.90)(#13.52,#217.87)%
\qbezier[8](#110.21,#23.52)(#19.85,#21.75)(#19.14,#20.00)%
\qbezier[9](#19.14,#20.00)(#18.41,#21.78)(#17.32,#23.52)%
\qbezier[27](#10.00,#235.20)(#11.61,#241.63)(#13.52,#247.25)%
\qbezier[4](#13.02,#23.52)(#13.27,#24.27)(#13.52,#25.01)%
\qbezier[10](#10.00,#20.00)(#11.39,#21.86)(#13.02,#23.52)%
\qbezier[38](#13.52,#217.87)(#12.04,#227.04)(#10.00,#235.20)%
\qbezier[9](#12.32,#23.52)(#11.27,#21.69)(#10.00,#20.00)%
\qbezier[39](#10.18,#23.52)(#10.49,#212.76)(#11.33,#221.70)%
\qbezier[37](#11.33,#221.70)(#12.17,#230.63)(#13.52,#238.99)%
\qbezier[8](#10.00,#20.00)(#10.00,#21.76)(#10.18,#23.52)%
\qbezier[8](#11.62,#23.52)(#12.19,#21.72)(#12.94,#20.00)%
\qbezier[3](#12.94,#20.00)(#13.22,#20.64)(#13.52,#21.26)%
}
\drawquadrant{}{}\drawquadrant{-}{}\drawquadrant{}{-}\drawquadrant{-}{-}
\color{black}
\put(-24.64,77.44){\makebox(0,0){\(\bullet\)}}
\put(-24.64,35.20){\makebox(0,0){\(\bullet\)}}
\put(-24.64,0.00){\makebox(0,0){\(\bullet\)}}
\put(-24.64,-14.08){\makebox(0,0){\(\bullet\)}}
\put(-24.64,-56.32){\makebox(0,0){\(\bullet\)}}
\put(0.00,77.44){\makebox(0,0){\(\bullet\)}}
\put(0.00,35.20){\makebox(0,0){\(\bullet\)}}
\put(0.00,0.00){\makebox(0,0){\(\bullet\)}}
\put(0.00,-14.08){\makebox(0,0){\(\bullet\)}}
\put(0.00,-56.32){\makebox(0,0){\(\bullet\)}}
\put(10.56,77.44){\makebox(0,0){\(\bullet\)}}
\put(10.56,35.20){\makebox(0,0){\(\bullet\)}}
\put(10.56,0.00){\makebox(0,0){\(\bullet\)}}
\put(10.56,-14.08){\makebox(0,0){\(\bullet\)}}
\put(10.56,-56.32){\makebox(0,0){\(\bullet\)}}
\put(38.72,77.44){\makebox(0,0){\(\bullet\)}}
\put(38.72,35.20){\makebox(0,0){\(\bullet\)}}
\put(38.72,0.00){\makebox(0,0){\(\bullet\)}}
\put(38.72,-14.08){\makebox(0,0){\(\bullet\)}}
\put(38.72,-56.32){\makebox(0,0){\(\bullet\)}}
\end{picture}}
\end{picture}
\caption{Circular mean at the origin for \(t=10\). On the left the entry
in column \(x_1\) and row \(x_2\) multiplies \(f(x_1,x_2)\).
The dots on the right mark these twenty points on the arcs traced
as \(\omega\) varies. The shaded strips are \(|x_j|<1\).}
\label{fig:crossed}
\end{figure}

Repeated reflections in several coordinates can give much more
complicated spherical means. Consider two perpendicular strips
\(\{|x_j|<1\}\) in the plane, with \(a_j=1\) inside the \(j\)-th strip
and \(a_j=c_j^2\) outside, where \(c_1=2\) and \(c_2=3\).
For radius \(t=10\) and direction \(\omega=(3/5,4/5)\), the reflected
and transmitted contributions to the circular mean at the origin
give twenty points with signed weights (Figure~\ref{fig:crossed}).
The right panel shows the arcs traced by the contributing points as
\(\omega\) varies. In Section~\ref{crossed-reflections} we derive these
weights, and in Section~\ref{graph-means} we interpret them in terms of
waves on products of metric graphs.

\smallskip\noindent\textit{The wave equation in three dimensions.}
In dimension three \(m_3(r)=\sin(r)/r\). Thus if \(u_{tt}+Lu=0\),
\(u(0)=0\) and \(u_t(0)=f\), then
\[
 A_t^Lf=\frac{\sin(t\sqrt L)}{t\sqrt L}f=\frac{u(t,\cdot)}{t}.
\]
For \(3/2<p<\infty\) the corollary bounds the maximal function of
these difference quotients in \(L^p\). By density,
\(u(t,x)/t\to f(x)\) almost everywhere as \(t\downarrow0\)
(Section~\ref{sphere-proof}).

\subsection{Bochner--Riesz means}\label{br-results}
For \(L\) as in~\eqref{operator} the means \(S_R^\alpha=(1-L/R^2)_+^\alpha\)
have the Euclidean symbol \((1-|\lambda|^2/R^2)_+^\alpha\) in the
joint spectral variables of Section~\ref{transfertimes}. Their action
on an ordinary plane wave can be quite different.

\begin{corollary}[Bochner--Riesz summability and maximal estimates]\label{br-cor}
Let \(L\) be as in~\eqref{operator} with \(\max_j\TV(\log a_j)<2\pi\).
For \(\alpha>\max\{0,n|1/p-1/2|-1/2\}\) we have
\begin{equation}\label{roughBR}
 \sup_{R>0}\|S_R^\alpha\|_{p\to p}<\infty\quad(1<p<\infty),
 \qquad
 \Big\|\sup_{R>0}|S_R^\alpha f|\Big\|_p\lesssim\|f\|_p
 \quad(2\le p<\infty).
\end{equation}
\end{corollary}
The second estimate allows \(R\) to depend on \(x\).
A shell of width \(h\) at the unit sphere involves propagation times
of order \(h^{-1}\) (Section~\ref{classical-bochner-riesz}).
Theorem~\ref{twosided} allows the constant to grow with the kernel
support.
For smooth profiles the dilation \(a_j(x_j)\mapsto a_j(x_j/h)\)
can increase the \(C^{1,1}\) norm but preserves \(\TV(\log a_j)\).
Under the variation bound, Lemma~\ref{cosine} controls the cosines
for all time. Thus~\eqref{uniform-upper} applies independently of
the support (Section~\ref{spectralconseq}).

\smallskip\noindent\textit{The Fourier symbol at an interface.}
Consider again \(L=-\Delta_{x'}-\p_z(a(z)\p_z)\), with \(a=1\)
for \(z<0\) and \(a=4\) for \(z>0\). Take \(R=1\), \(\alpha=1/2\)
and zero tangential frequency. Writing \(m(s)=(1-s^2)_+^{1/2}\),
we obtain the frozen symbols \(m(\eta)\) and \(m(2\eta)\) on
the two sides. Both vanish for \(|\eta|>1\).
\par
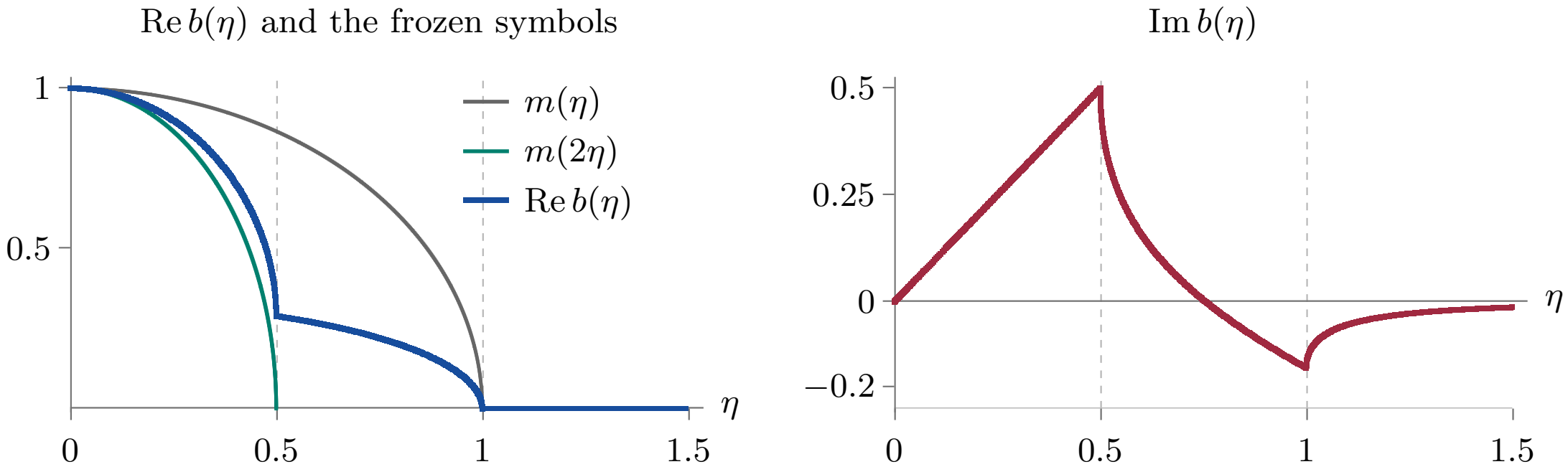
\begin{figure}[htbp]
\centering
\definecolor{plotblue}{HTML}{174D9D}
\definecolor{plotred}{HTML}{A02940}
\definecolor{plotteal}{HTML}{00806E}
\setlength{\unitlength}{1pt}
\begin{picture}(419,127)
\footnotesize
\put(105,118){\makebox(0,0){\(\operatorname{Re}b(\eta)\) and the frozen symbols}}
\multiput(78,17)(0,4){22}{\color{black!28}\rule{0.42pt}{2pt}}
\multiput(132,17)(0,4){22}{\color{black!28}\rule{0.42pt}{2pt}}
\put(24,16){\color{black!55}\rule{0.4pt}{88pt}}
\put(24,17){\color{black!55}\rule{166pt}{0.42pt}}
\put(24,14){\color{black!55}\rule{0.42pt}{3pt}}
\put(24,6){\makebox(0,0){\(0\)}}
\put(78,14){\color{black!55}\rule{0.42pt}{3pt}}
\put(78,6){\makebox(0,0){\(0.5\)}}
\put(132,14){\color{black!55}\rule{0.42pt}{3pt}}
\put(132,6){\makebox(0,0){\(1\)}}
\put(186,14){\color{black!55}\rule{0.42pt}{3pt}}
\put(186,6){\makebox(0,0){\(1.5\)}}
\put(197,17){\makebox(0,0){\(\eta\)}}
\put(21,59){\color{black!55}\rule{3pt}{0.4pt}}
\put(19,59){\makebox(0,0)[r]{\(0.5\)}}
\put(21,101){\color{black!55}\rule{3pt}{0.4pt}}
\put(19,101){\makebox(0,0)[r]{\(1\)}}
\color{black!60}\linethickness{0.85pt}
\qbezier[66](24,101)(34.64,101)(45.07,99.39)
\qbezier[65](45.07,99.39)(55.5,97.77)(65.33,94.61)
\qbezier[63](65.33,94.61)(75.16,91.44)(84,86.84)
\qbezier[61](84,86.84)(92.84,82.25)(100.37,76.4)
\qbezier[58](100.37,76.4)(107.89,70.55)(113.8,63.67)
\qbezier[55](113.8,63.67)(119.71,56.79)(123.78,49.15)
\qbezier[53](123.78,49.15)(127.85,41.5)(129.92,33.39)
\qbezier[52](129.92,33.39)(132,25.27)(132,17)
\color{black}
\color{plotteal}\linethickness{0.95pt}
\qbezier[70](24,101)(34.74,100.97)(44.66,94.61)
\qbezier[81](44.66,94.61)(54.58,88.19)(62.18,76.4)
\qbezier[45](62.18,76.4)(65.94,70.55)(68.9,63.67)
\qbezier[48](68.9,63.67)(71.85,56.79)(73.89,49.15)
\qbezier[50](73.89,49.15)(75.92,41.5)(76.96,33.39)
\qbezier[52](76.96,33.39)(78,25.27)(78,17)
\color{black}
\color{plotblue}\linethickness{1.45pt}
\qbezier[68](24,101)(34.74,100.97)(44.66,96.22)
\qbezier[70](44.66,96.22)(54.58,91.42)(62.18,82.79)
\qbezier[72](62.18,82.79)(69.76,74.13)(73.89,63.26)
\qbezier[71](73.89,63.26)(77.98,52.4)(78,41.25)
\color{black}
\color{plotblue}\linethickness{1.45pt}
\qbezier[66](78,41.25)(88.74,39.66)(98.66,37.23)
\qbezier[58](98.66,37.23)(108.58,34.79)(116.18,31.59)
\qbezier[43](116.18,31.59)(123.76,28.38)(127.89,24.65)
\qbezier[30](127.89,24.65)(131.98,20.92)(132,17)
\color{black}
\put(132,16.38){\color{plotblue}\rule{54pt}{1.24pt}}
\put(127,97){\color{black!60}\rule{12pt}{1pt}}
\put(143,97){\makebox(0,0)[l]{\(m(\eta)\)}}
\put(127,84){\color{plotteal}\rule{12pt}{1pt}}
\put(143,84){\makebox(0,0)[l]{\(m(2\eta)\)}}
\put(127,71){\color{plotblue}\rule{12pt}{1.45pt}}
\put(143,71){\makebox(0,0)[l]{\(\operatorname{Re}b(\eta)\)}}
\put(321,118){\makebox(0,0){\(\operatorname{Im}b(\eta)\)}}
\multiput(294,17)(0,4){22}{\color{black!28}\rule{0.42pt}{2pt}}
\multiput(348,17)(0,4){22}{\color{black!28}\rule{0.42pt}{2pt}}
\put(240,17){\color{black!25}\rule{162pt}{0.32pt}}
\put(240,16){\color{black!55}\rule{0.4pt}{88pt}}
\put(240,45){\color{black!55}\rule{166pt}{0.42pt}}
\put(240,14){\color{black!55}\rule{0.42pt}{3pt}}
\put(240,6){\makebox(0,0){\(0\)}}
\put(294,14){\color{black!55}\rule{0.42pt}{3pt}}
\put(294,6){\makebox(0,0){\(0.5\)}}
\put(348,14){\color{black!55}\rule{0.42pt}{3pt}}
\put(348,6){\makebox(0,0){\(1\)}}
\put(402,14){\color{black!55}\rule{0.42pt}{3pt}}
\put(402,6){\makebox(0,0){\(1.5\)}}
\put(413,45){\makebox(0,0){\(\eta\)}}
\put(237,22.6){\color{black!55}\rule{3pt}{0.4pt}}
\put(235,22.6){\makebox(0,0)[r]{\(-0.2\)}}
\put(237,45){\color{black!55}\rule{3pt}{0.4pt}}
\put(235,45){\makebox(0,0)[r]{\(0\)}}
\put(237,73){\color{black!55}\rule{3pt}{0.4pt}}
\put(235,73){\makebox(0,0)[r]{\(0.25\)}}
\put(237,101){\color{black!55}\rule{3pt}{0.4pt}}
\put(235,101){\makebox(0,0)[r]{\(0.5\)}}
\color{plotred}\linethickness{1.35pt}
\qbezier[61](240,45)(240,45)(253.5,59)
\qbezier[76](253.5,59)(260.25,66)(270.38,76.5)
\qbezier[106](270.38,76.5)(280.5,87)(294,101)
\color{black}
\color{plotred}\linethickness{1.35pt}
\qbezier[74](294,101)(294,87.9)(297.38,77.69)
\qbezier[67](297.38,77.69)(300.75,67.47)(307.5,59)
\qbezier[73](307.5,59)(314.25,50.51)(324.38,42.86)
\qbezier[88](324.38,42.86)(334.5,35.18)(348,27.67)
\color{black}
\color{plotred}\linethickness{1.35pt}
\qbezier[29](348,27.67)(348,32.31)(351.38,35.22)
\qbezier[36](351.38,35.22)(354.75,38.11)(361.5,39.75)
\qbezier[54](361.5,39.75)(368.25,41.38)(378.38,42.24)
\qbezier[74](378.38,42.24)(388.5,43.11)(402,43.55)
\color{black}
\end{picture}
\caption{The Fourier symbol at the interface for \(\eta\ge0\).
The real part vanishes for \(\eta>1\), while the imaginary part
has a tail beyond both cutoffs. For negative frequencies
\(b(-\eta)=\overline{b(\eta)}\).}
\label{fig:interface-symbol}
\end{figure}

The plane wave \(e^{i\eta z}\) is continuous at the interface,
but its normal flux jumps from \(i\eta\) to \(4i\eta\). Thus a
single Fourier frequency can contribute to a range of spectral
frequencies. In Section~\ref{spectralconseq} we show that
\[
 b(\eta):=\big[S_1^{1/2}e^{i\eta z}\big]_{z=0}
 =\frac{m(\eta)+2m(2\eta)}3
  +\frac{i}3\big(2H(2\eta)-H(\eta)\big),
\]
where \(H(s)=s-\operatorname{sgn}(s)(s^2-1)_+^{1/2}\).
As Figure~\ref{fig:interface-symbol} shows, \(b\) has square-root
singularities at both \(|\eta|=1/2\) and \(|\eta|=1\), of the
same order as in the Euclidean case. Beyond both cutoffs the
terms of order \(\eta^{-1}\) cancel, leaving the tail
\[
 b(\eta)=-\frac{i}{32\eta^3}+O(|\eta|^{-5})
 \qquad (|\eta|\to\infty).
\]

\subsection{Restriction and extension}
The Euclidean extension operator superposes plane waves of a
given frequency travelling in different directions. As we have
just seen, an ordinary plane wave may fail to satisfy the
transmission conditions for \(L\). To obtain a solution of
\(L\psi=R^2\psi\) we continue the wave across each interface,
matching its value and normal flux.

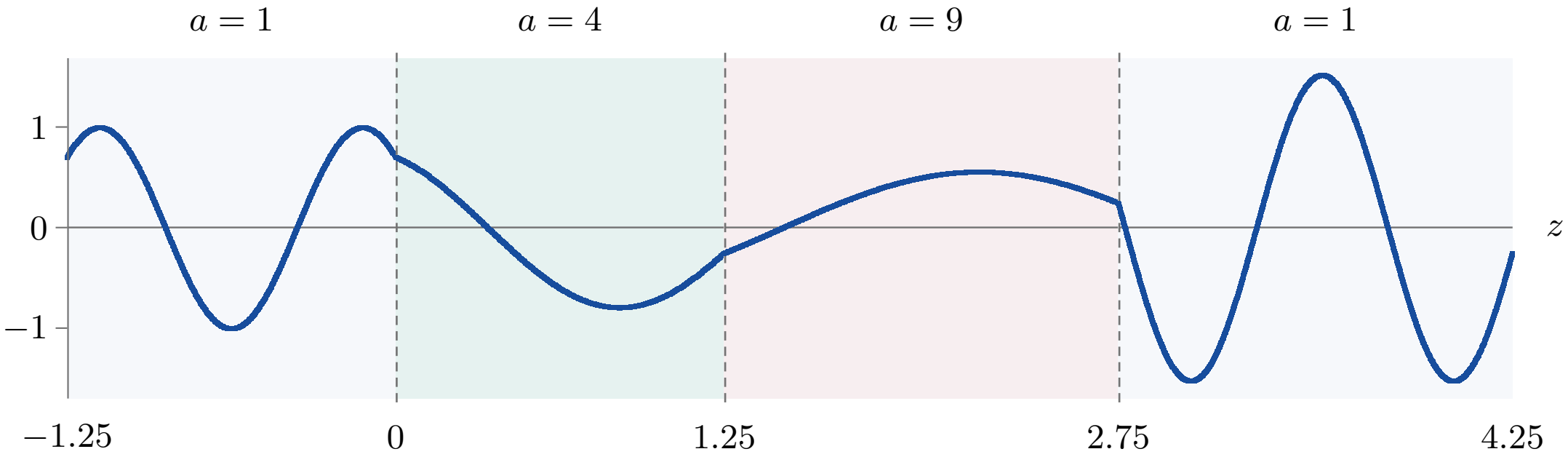
\begin{figure}[htbp]
\centering
\definecolor{plotblue}{HTML}{174D9D}
\definecolor{plotred}{HTML}{A02940}
\definecolor{plotteal}{HTML}{00806E}
\setlength{\unitlength}{1pt}
\begin{picture}(414,123)
\footnotesize
\put(22,17){\color{plotblue!4}\rule{85pt}{88pt}}
\put(64.5,115){\makebox(0,0){\(a=1\)}}
\put(22,61){\color{black!55}\rule{85pt}{0.45pt}}
\put(22,7){\makebox(0,0){\(-1.25\)}}
\color{plotblue}\linethickness{1.3pt}
\qbezier[27](22,79.38)(24.66,83.97)(27.31,85.88)
\qbezier[20](27.31,85.88)(29.97,87.75)(32.63,86.5)
\qbezier[25](32.63,86.5)(35.28,85.21)(37.94,81.1)
\qbezier[36](37.94,81.1)(40.59,76.95)(43.25,70.95)
\qbezier[43](43.25,70.95)(45.91,64.93)(48.56,58.45)
\qbezier[41](48.56,58.45)(51.22,51.98)(53.88,46.56)
\qbezier[32](53.88,46.56)(56.53,41.16)(59.19,38.07)
\qbezier[21](59.19,38.07)(61.84,35.02)(64.5,35)
\qbezier[21](64.5,35)(67.16,35.02)(69.81,38.07)
\qbezier[32](69.81,38.07)(72.47,41.16)(75.13,46.56)
\qbezier[41](75.13,46.56)(77.78,51.98)(80.44,58.45)
\qbezier[43](80.44,58.45)(83.09,64.93)(85.75,70.95)
\qbezier[36](85.75,70.95)(88.41,76.95)(91.06,81.1)
\qbezier[25](91.06,81.1)(93.72,85.21)(96.38,86.5)
\qbezier[20](96.38,86.5)(99.03,87.75)(101.69,85.88)
\qbezier[27](101.69,85.88)(104.34,83.97)(107,79.38)
\color{black}
\put(107,17){\color{plotteal!10}\rule{85pt}{88pt}}
\put(149.5,115){\makebox(0,0){\(a=4\)}}
\put(107,61){\color{black!55}\rule{85pt}{0.45pt}}
\multiput(107,16)(0,4){23}{\color{black!55}\rule{0.5pt}{2.4pt}}
\put(107,7){\makebox(0,0){\(0\)}}
\color{plotblue}\linethickness{1.3pt}
\qbezier[39](107,79.38)(112.31,77.07)(117.63,72.88)
\qbezier[44](117.63,72.88)(122.94,68.67)(128.25,63.57)
\qbezier[46](128.25,63.57)(133.56,58.46)(138.88,53.65)
\qbezier[42](138.88,53.65)(144.19,48.86)(149.5,45.47)
\qbezier[37](149.5,45.47)(154.81,42.12)(160.13,40.96)
\qbezier[34](160.13,40.96)(165.44,39.83)(170.75,41.18)
\qbezier[37](170.75,41.18)(176.06,42.55)(181.38,46.08)
\qbezier[43](181.38,46.08)(186.69,49.63)(192,54.5)
\color{black}
\put(192,17){\color{plotred!8}\rule{102pt}{88pt}}
\put(243,115){\makebox(0,0){\(a=9\)}}
\put(192,61){\color{black!55}\rule{102pt}{0.45pt}}
\multiput(192,16)(0,4){23}{\color{black!55}\rule{0.5pt}{2.4pt}}
\put(192,7){\makebox(0,0){\(1.25\)}}
\color{plotblue}\linethickness{1.3pt}
\qbezier[44](192,54.5)(198.38,57.09)(204.75,59.97)
\qbezier[44](204.75,59.97)(211.13,62.85)(217.5,65.6)
\qbezier[43](217.5,65.6)(223.88,68.34)(230.25,70.52)
\qbezier[42](230.25,70.52)(236.63,72.7)(243,74)
\qbezier[81](243,74)(255.75,76.6)(268.5,74.79)
\qbezier[41](268.5,74.79)(274.88,73.87)(281.25,71.98)
\qbezier[42](281.25,71.98)(287.63,70.08)(294,67.5)
\color{black}
\put(294,17){\color{plotblue!4}\rule{102pt}{88pt}}
\put(345,115){\makebox(0,0){\(a=1\)}}
\put(294,61){\color{black!55}\rule{102pt}{0.45pt}}
\multiput(294,16)(0,4){23}{\color{black!55}\rule{0.5pt}{2.4pt}}
\put(294,7){\makebox(0,0){\(2.75\)}}
\color{plotblue}\linethickness{1.3pt}
\qbezier[38](294,67.5)(295.59,61.71)(297.19,55.9)
\qbezier[36](297.19,55.9)(298.78,50.08)(300.38,44.74)
\qbezier[32](300.38,44.74)(301.97,39.39)(303.56,34.98)
\qbezier[26](303.56,34.98)(305.16,30.56)(306.75,27.46)
\qbezier[32](306.75,27.46)(309.94,21.18)(313.13,21.48)
\qbezier[34](313.13,21.48)(316.31,21.93)(319.5,28.83)
\qbezier[27](319.5,28.83)(321.09,32.24)(322.69,36.88)
\qbezier[33](322.69,36.88)(324.28,41.53)(325.88,47.02)
\qbezier[37](325.88,47.02)(327.47,52.5)(329.06,58.35)
\qbezier[38](329.06,58.35)(330.66,64.21)(332.25,69.92)
\qbezier[35](332.25,69.92)(333.84,75.63)(335.44,80.72)
\qbezier[30](335.44,80.72)(337.03,85.8)(338.63,89.82)
\qbezier[39](338.63,89.82)(341.81,97.96)(345,100)
\qbezier[30](345,100)(348.19,101.9)(351.38,97.04)
\qbezier[22](351.38,97.04)(352.97,94.62)(354.56,90.77)
\qbezier[30](354.56,90.77)(356.16,86.9)(357.75,81.93)
\qbezier[35](357.75,81.93)(359.34,76.95)(360.94,71.29)
\qbezier[38](360.94,71.29)(362.53,65.63)(364.13,59.77)
\qbezier[37](364.13,59.77)(365.72,53.91)(367.31,48.35)
\qbezier[34](367.31,48.35)(368.91,42.79)(370.5,38.02)
\qbezier[28](370.5,38.02)(372.09,33.25)(373.69,29.67)
\qbezier[21](373.69,29.67)(375.28,26.1)(376.88,24.02)
\qbezier[30](376.88,24.02)(380.06,19.85)(383.25,22.48)
\qbezier[42](383.25,22.48)(386.44,25.25)(389.63,33.93)
\qbezier[32](389.63,33.93)(391.22,38.21)(392.81,43.46)
\qbezier[36](392.81,43.46)(394.41,48.72)(396,54.5)
\color{black}
\put(19,35){\color{black!55}\rule{3pt}{0.4pt}}
\put(17,35){\makebox(0,0)[r]{\(-1\)}}
\put(19,61){\color{black!55}\rule{3pt}{0.4pt}}
\put(17,61){\makebox(0,0)[r]{\(0\)}}
\put(19,87){\color{black!55}\rule{3pt}{0.4pt}}
\put(17,87){\makebox(0,0)[r]{\(1\)}}
\put(22,17){\color{black!55}\rule{0.4pt}{88pt}}
\put(396,7){\makebox(0,0){\(4.25\)}}
\put(407,61){\makebox(0,0){\(z\)}}
\end{picture}
\caption{The real part of a continued plane wave along a normal
line with \(R\omega'\cdot x'=\pi/4\) and \(R\omega_n=2\pi\).
The dashed lines mark the interfaces. At each jump the slopes satisfy
\(a_-u'(z-)=a_+u'(z+)\), where \(u=\operatorname{Re}\psi_{R,\omega}\).}
\label{fig:continued-wave}
\end{figure}

\smallskip
\begingroup\interlinepenalty=10000
\noindent\textit{Continuation of a plane wave.}
In the preceding example write \(\omega=(\omega',\omega_n)\in\sph\)
and put \(\eta=R\omega_n\). Prescribe the plane wave on \(z<0\).
On \(z>0\) the normal frequencies are \(\pm\eta/2\), since
\(4(\eta/2)^2=\eta^2\). If \(A\) and \(B\) are the coefficients
of these two waves, continuity of the value and flux gives
\(A+B=1\) and \(4(i\eta/2)(A-B)=i\eta\). Hence for \(\eta\ne0\)
\[
 \psi_{R,\omega}(x',z)=e^{iR\omega'\cdot x'}
 \begin{cases}
 e^{i\eta z}, &z\le0,\\[2pt]
 \tfrac34 e^{i\eta z/2}+\tfrac14 e^{-i\eta z/2}, &z>0.
 \end{cases}
\]\par
\endgroup
\noindent The formula also holds for \(\eta=0\). Here we prescribe the
entire wave on one side. In the scattering problem of
Section~\ref{sphere-intro} we prescribe the incoming waves on
the two sides. This accounts for the different coefficients.
Figure~\ref{fig:continued-wave} illustrates successive applications
of the continuation formula~\eqref{jump}.

\smallskip\noindent\textit{Superposition over the sphere.}
Suppose now that \(L\) satisfies~\eqref{operator} and
\(\TV(\log a_j)<\infty\) for each \(j\). We continue
\(e^{iR\omega\cdot y}\) from \(-\infty\) in each travel coordinate
\(y_j\) by~\eqref{ordered}. In physical coordinates the resulting
wave \(\psi_{R,\omega}\) satisfies \(L\psi_{R,\omega}=R^2\psi_{R,\omega}\)
weakly.
\par
The same continuation operator \(\mathcal T\) works for every
frequency \(R\) and direction \(\omega\). We may therefore perform
the continuation after integrating over the sphere. With \(E\) as
in Section~\ref{classical-restriction},
\[
 E_{L,R}g(x):=\int_{\sph}g(\omega)\psi_{R,\omega}(x)\,d\sigma(\omega)
 =\mathcal T\big[(Eg)(R\,\cdot)\big](x).
\]

\begin{corollary}[Restriction and extension]\label{ext-cor}
Let \(L\) be as in~\eqref{operator} with \(\TV(\log a_j)<\infty\) for each \(j\).
For \(1<r\le\infty\) and \(\max\{p_c,(n+1)r'/(n-1)\}<q<\infty\) we have
\begin{equation}\label{roughExt}
 \|E_{L,R}g\|_{L^q(\R^n)}
 \lesssim R^{-n/q}\|g\|_{L^r(\sph)},\qquad R>0.
\end{equation}
For test functions \(f\) the adjoint of \(E_{L,R}\) gives the restriction estimate
\[
 \mathcal F_L f(R\omega):=\int_{\R^n}f(x)\overline{\psi_{R,\omega}(x)}\,dx,
 \qquad
 \|\mathcal F_L f(R\,\cdot)\|_{L^{r'}(\sph)}
 \lesssim R^{-n/q}\|f\|_{q'}.
\]
\end{corollary}
Here \(d\sigma\) is surface measure on the sphere of incident directions.
Lemma~\ref{continuation} bounds \(\mathcal T\) on \(L^q\), so the Euclidean
extension estimate and dilation give~\eqref{roughExt} without a Plancherel
formula for \(\mathcal F_L\) (Section~\ref{restrictionconseq}).

\subsection{Kakeya and Nikodym estimates}\label{rays-intro}
For separated coefficients the travel coordinates
\(y_j=\int_0^{x_j}a_j(s)^{-1/2}\,ds\) straighten directly transmitted
rays. Uniform ellipticity makes this map bi-Lipschitz, so~\eqref{straight}
gives the Euclidean estimates even for measurable coefficients.
At a jump, however, the ray splits. If we thicken each branch to a
tube of radius \(\delta\), we must decide how much weight to give it.

\smallskip\noindent\textit{Trapping between two interfaces.}
Let the impedance \(b_1\) be \(2\) in the slab \(0<y_1<\delta\)
and \(1\) outside, with the other impedances constant. Start at
\((\delta/2,0,\ldots,0)\) and follow the reflected branch at every
encounter. In this way the box
\([0,\delta]\times[-1,1]^{n-1}\) contains a path of unit travel
time in every initial direction. Its volume is \(O(\delta)\).
Thus taking the supremum over all branches precludes a Kakeya
estimate with logarithmic loss uniform in the spacing of the layers.
\par
By~\eqref{scattering} the reflected branch retains only \(1/9\)
of the incident energy at each encounter. After \(k\) reflections
the fraction remaining in the slab is \(9^{-k}\). Equivalently,
follow a random ray which reflects with probability \(1/9\) and
passes through the interface with probability \(8/9\). For
\(\omega_1\ne0\) the expected time to leave the slab is
\[
 \frac{\delta}{|\omega_1|}
 \left(\frac12+\sum_{k\ge1}9^{-k}\right)
 =\frac{5\delta}{8|\omega_1|}.
\]
The ray starts halfway across the slab and makes a further
crossing each time it reflects.

\smallskip\noindent\textit{The energy recorded by a detector.}
For finitely many constant layers, let \(\Gamma\) start at \(y\)
in direction \(\omega\) and choose reflection or transmission at
each encounter with probabilities equal to the corresponding
fractions of the incident energy flux. Write \(B_\delta g\) for
the average of \(|g|\) over a ball of radius \(\delta\) in travel
coordinates. The energy weights in~\eqref{split} give
\[
 \mathcal A_{\delta,2}g(y,\omega)
 =\mathbb E_{y,\omega}\int_0^1 B_\delta g(\Gamma(s))\,ds .
\]
For \(g=\mathbf1_D\) this is the time average of the energy
recorded by a detector occupying \(D\), if we distribute each
branch's energy uniformly over the ball about its centre.
The Kakeya supremum is over starting points and the Nikodym
supremum over initial directions.
\par
Theorem~\ref{raytheorem} gives both \(L^n\) bounds with loss
\([\log(2/\delta)]^{4/p_c}\), uniformly in the number and spacing
of the layers for bounded logarithmic variation. In particular,
suppose that for every initial direction we can place the source
so that the detector records a time average of at least \(\theta>0\).
Then
\[
 |D|\gtrsim \theta^n[\log(2/\delta)]^{-2(n-1)}.
\]
Thus the thin box above can contain a path in every direction
but cannot retain a fixed fraction of the energy in every direction
as \(\delta\downarrow0\). For absolute amplitude weights the same maximal
estimates hold if
\(\max_j\TV(\log a_j)<2\pi\).

Unlike the spherical means of Section~\ref{sphere-intro}, the energy
averages omit interference between coherent waves.
In Section~\ref{graph-energy} we illustrate this distinction on a metric
graph with a shrinking edge, for which taking the limit of the
amplitudes and taking the limit of the probabilities give different
answers. This leads to questions about weighted Kakeya and Nikodym
estimates on products of metric graphs.

\smallskip\noindent\textit{Organisation of the paper.}
We prove the three main theorems in Section~\ref{cube}, deferring the
one-dimensional propagation and comparison of frequencies for the
separated operator to Sections~\ref{travel} and~\ref{rectangles},
and the transmission analysis for stratified media to
Section~\ref{layerproof}. In Section~\ref{consequences} we give
applications for separated media and extend the local smoothing
estimates to variable density and stiffness. We conclude in
Section~\ref{rays} with weighted Kakeya and Nikodym estimates
for reflected and transmitted rays.

\section{Proofs of the main theorems}\label{cube}
We first prove Theorem~\ref{twosided} using two results on the line
proved in Section~\ref{travel}. Bounds for the cosine propagator give
the forward inequality, while local recovery of free waves gives the
reverse inequality. Neither uses Euclidean local smoothing.
\par
For Theorem~\ref{main}, forward transference gives~\eqref{annular}
from the Euclidean estimate. To obtain~\eqref{ls} in ordinary Sobolev
spaces we also use the comparison of spectral and Fourier frequencies
proved in Section~\ref{rectangles}.
\par
Finally we prove Theorem~\ref{layerthm}. For constant \(b\) we apply
Corollary~\ref{bounded-time}. Otherwise we superpose packets which
concentrate near a common hyperplane after transmission through the
slab. Section~\ref{layerproof} treats the individual packets.

\subsection{One-dimensional propagation and recovery of free waves}\label{one-dimensional-propagation}
For separated coefficients we assume~\eqref{windows} throughout.
On the line write
\begin{equation}\label{travel-coordinate}
 L_a=-\p_x(a(x)\p_x),\qquad
 y=\Phi(x)=\int_{x_0}^x\frac{ds}{\sqrt{a(s)}}.
\end{equation}
Recall from Section~\ref{rough-separated} that in the travel-time
coordinate \(y\) the rays propagate at unit speed between reflections.
We distinguish the variable-coefficient cosine propagator
\(C(v)=\cos(v\sqrt{L_a})\) in the physical coordinate \(x\) from the
free cosine propagator \(C_v=\cos(v\sqrt{-\p_y^2})\) in the travel-time
coordinate \(y\). Both correspond to zero initial velocity. For free
initial displacement \(g\), d'Alembert's formula gives
\[
 C_vg(y)=\frac{g(y+v)+g(y-v)}2.
\]
We refer to \(g\) as the free wave profile. The two translations
correspond to waves travelling in opposite directions. For constant
\(a\) the change to travel-time coordinates conjugates \(C(v)\) to
\(C_v\). In a piecewise constant medium with jumps these waves
undergo reflection and transmission at the interfaces. We use this description and finite
propagation speed in Section~\ref{travel} to continue a prescribed
free wave across the interfaces.
\par
The frequency-localised half-wave multiplier
\(e^{it|\lambda|}\varphi(|\lambda|/R)\) is even in each joint
spectral variable \(\lambda_j\). As in Section~\ref{transfertimes},
we can thus represent the half-wave operator with this cutoff by
integrating products of cosine propagators against the inverse
Fourier transform of the multiplier. Lemma~\ref{tails} controls
the error of restricting the kernel to bounded propagation times.
For transference we need an \(L^p\) bound for \(C(v)\). To compare
frequencies we also need a bound for its derivative in propagation
time. On the form domain of \(L_a\), the spectral calculus gives
\[
 C'(v)=-\sqrt{L_a}\sin(v\sqrt{L_a}).
\]
One power of the spectral frequency enters upon differentiation
in \(v\). The second estimate below controls this derivative in terms
of ordinary spatial regularity. We defer the proof of the lemma to
Section~\ref{cosine-proof}.

\begin{lemma}[Local cosine bounds]\label{cosine}
Suppose that \(a\) satisfies~\eqref{windows}.
For \(1<p<\infty\) and \(0<S<\infty\), we have
\begin{equation}\label{cosbounds}
 \begin{aligned}
  \sup_{|u|\le S}\|C(u)g\|_{L^p}
    &\lesssim_S\|g\|_{L^p},\\
  \sup_{|u|\le S}\|C'(u)g\|_{L^p}
    &\lesssim_S\|g\|_{W^{1,p}}.
 \end{aligned}
\end{equation}
The first estimate holds also on \(L^p(\R;E)\), uniformly over all
finite-dimensional normed spaces \(E\). The implicit constants depend
additionally on \(p,\ell,\Lambda\) and \(\rho\).
\par
If \(\TV(\log a)\le 2\pi-\kappa\) for some \(\kappa>0\), the estimates
hold uniformly for all time, with dependence on \(\kappa\) in place
of \(S\) and \(\rho\).
\end{lemma}

Lemma~\ref{cosine} allows us to bound the operator norm in the
variable medium by its Euclidean counterpart. For the reverse
inequality we must be able to test the variable coefficient operator
on initial data which reproduce the action of Euclidean convolution
on an arbitrary function \(g\). It suffices to do so on a fixed
observation interval, since translation of \(g\) will subsequently
yield the global estimate. We prove the following lemma in
Section~\ref{continue}.

\begin{lemma}[Local recovery of free waves]\label{anchor}
Suppose that \(a\) satisfies \eqref{windows}, and let \(S>0\) and
\(1<p<\infty\). We may choose an origin, a radius \(0<r\le1\) bounded
below in terms of \(\ell,\Lambda,\rho\), and a bounded linear operator
\[
 \mathcal A:L^p(\R_y)\longrightarrow L^p(\R_x)
\]
such that
\begin{equation}\label{ancint}
 C(v)\mathcal A g=\mathcal A C_vg
 \quad\text{on }\{x:|\Phi(x)|<r\},\qquad |v|\le S,
\end{equation}
and
\begin{equation}\label{ancclose}
 \|(\mathcal A g)\circ\Phi^{-1}-g\|_{L^p((-r,r);E)}
 \le\tfrac12\|g\|_{L^p((-r,r);E)}.
\end{equation}
Here \(\Phi\) is the travel-time coordinate in~\eqref{travel-coordinate},
measured from the chosen origin. The operator \(\mathcal A\) is bounded on both \(L^p\) and
\(L^2\), with bounds depending only on \(\ell,\Lambda,\rho,S\) and
the exponent. The estimates hold uniformly over finite-dimensional
normed spaces \(E\), and \eqref{ancclose} holds on each smaller concentric interval.
\end{lemma}
Equation~\eqref{ancint} allows us to reproduce free propagation in the
variable medium on the observation interval. By~\eqref{ancclose},
the local norm of \(g\) is bounded by twice the local norm of its
continuation in the travel-time coordinate. We need this lower bound
to recover the norm of the Euclidean convolution.

\subsection{Two-sided transference}\label{transference-proof}
We prove the upper bound in Theorem~\ref{twosided} by applying
Haase's argument~\cite[Theorem~3.1]{Haase} in each coordinate.
The fixed support of the kernels allows us to use local cosine bounds.
We also derive mixed-derivative estimates for Section~\ref{rectangles}.
\subsubsection{Recovery in the propagation variables}
Put \(g=(B_{K_1}f,\ldots,B_{K_m}f)\). We can estimate the evolution
\[
 D(u)g(x)=\big(D(u)B_{K_k}f(x)\big)_{k=1}^m
\]
by convolution in the propagation variables, averaged over
\(Q_0=[-2,2]^n\). We must recover the norm of \(g=D(0)g\) from this
averaged estimate. The double-angle identity for the cosine allows
us to do so.
\par
To apply the Euclidean convolution bound we need a function in
\(L^p_{u,x}\), whereas \(D(u)f\) need not belong to this space
even for free propagation. We therefore restrict \(u\) to a bounded
set, on which the local cosine bounds apply. For convolution at
\(u\in Q_0\), the kernel support ensures that
\(u-v\in Q_0+[-S,S]^n\) for every \(v\in\operatorname{supp} K_k\).
Choose a smooth compactly supported cutoff \(\chi\) on \(\R^n\),
depending only on \(n\) and \(S\), with \(\chi=1\) on
\(Q_0+[-S,S]^n\). This choice leaves the convolution on \(Q_0\)
unchanged. Set
\[
 F_f(u,x)=\chi(u)D(u)f(x).
\]
We use \(\widehat g(\xi)=\int e^{-iu\cdot\xi}g(u)\,du\).

\begin{lemma}[Recovery and mixed-derivative estimates]\label{recovercube}
Let \(1<p<\infty\). For \(E\)-valued \(g\) and scalar \(f\) we have,
uniformly in \(E\),
\[
 \|g\|_{L^p_x(E)}\lesssim\|D(u)g\|_{L^p(Q_0\times\R^n;E)},\qquad
 \|F_f\|_{L^p_{u,x}}\lesssim\|f\|_p .
\]
For scalar data and \(A\subseteq\{1,\ldots,n\}\), with
\(\p_{u,A}=\prod_{j\in A}\p_{u_j}\) and likewise in \(x\),
\begin{equation}\label{mixed}
 \|\p_{u,A}F_f\|_{L^p_{u,x}}\lesssim
 \sum_{B\subseteq A}\|\p_{x,B}f\|_p .
\end{equation}
\end{lemma}
\begin{proof}
The double-angle identity \(2\cos^2\theta-\cos(2\theta)=1\)
gives \(2C_j(v_j)^2-C_j(2v_j)=\id\) by the spectral calculus.
We expand \(\id=\prod_j(2C_j(v_j)^2-C_j(2v_j))\).
With \(J_\lambda=\{j:\lambda_j=1\}\), commutation gives
\[
 g=\sum_{\lambda\in\{1,2\}^n}2^{|J_\lambda|}(-1)^{n-|J_\lambda|}
 \left(\prod_{j\in J_\lambda} C_j(v_j)\right)
 D(\lambda_1v_1,\ldots,\lambda_nv_n)g.
\]
For \(v\in[-1,1]^n\), Lemma~\ref{cosine} bounds the factors in
parentheses uniformly on \(L^p_x(E)\), giving
\[
 \|g\|_{L^p_x(E)}\lesssim\sum_{\lambda\in\{1,2\}^n}
 \|D(\lambda_1v_1,\ldots,\lambda_nv_n)g\|_{L^p_x(E)}.
\]
Taking \(p\)-th powers, integrating over \([-1,1]^n\) and changing
variables \(u_j=\lambda_j v_j\) gives the first bound, since
\(u\in Q_0\).
\par
For \eqref{mixed} take \(f\) to be a finite sum of tensors
\(\prod_j f_j(x_j)\), with \(f_j\in C_c^\infty(\R)\).
By \eqref{cosbounds} and Fubini,
\(\|C'_j(u_j)h\|_p\lesssim\|h\|_p+\|\p_{x_j}h\|_p\) for bounded
\(u_j\). The spatial derivative \(\p_{x_j}\) commutes with the
cosine factors in other coordinates. Successive applications of these
bounds yield, for \(B\subseteq A\),
\[
 \|\p_{u,B}D(u)f\|_p\lesssim\sum_{J\subseteq B}\|\p_{x,J}f\|_p,
 \qquad u\in\operatorname{supp}\chi.
\]
The product rule gives
\[
 \p_{u,A}F_f=\sum_{B\subseteq A}
 (\p_{u,A\setminus B}\chi)\p_{u,B}D(u)f.
\]
The cutoff derivatives are bounded, so integration over their fixed
compact support gives \eqref{mixed}. Finite sums of these tensors
are dense in the norm \(\sum_{J\subseteq A}\|\p_{x,J}f\|_p\) by smooth
truncation, product mollification and Riemann sum approximation,
so the estimate extends by density. Taking \(A=\varnothing\) gives the bound for \(F_f\).
\end{proof}

The comparison~\eqref{twonorm} requires a kernel of bounded support,
whereas the frequency-localised half-wave kernel has unbounded
support. The following lemma, whose proof we defer to Section~\ref{smooth-cutoffs},
allows us to truncate this kernel to a fixed ball. The error
decays faster than any power of \(R^{-1}\) in both the Euclidean
and the variable coefficient estimates.
\par
For \(t\in I\), \(R\ge2\) and \(\varphi\) as in~\eqref{annular}, put
\(m_{t,R}(\xi)=e^{it|\xi|}\varphi(|\xi|/R)\) and
\(A_{t,R}=e^{it\sqrt L}\varphi(\sqrt L/R)\).

\begin{lemma}[Truncation of the half-wave kernel]\label{tails}
There are smooth radial kernels \(K_0(t,\cdot)\) supported in \(|u|\le4\),
continuous in \(t\) in \(L^1\), such that for \(2\le p<\infty\)
\[
 \sup_{t\in I}\left(\|A_{t,R}-B_{K_0(t,\cdot)}\|_{p\to p}
  +\|\mathcal F^{-1}m_{t,R}-K_0(t,\cdot)\|_1\right)\lesssim_N R^{-N}
\]
for every \(N\), with coefficient dependence only through ellipticity.
\end{lemma}

\subsubsection{Proof of the two-sided transference theorem}
We now prove Theorem~\ref{twosided}, first for finite families of
kernels and then, using Lemma~\ref{tails}, for the frequency-localised
half-wave propagator.

\begin{proof}[Proof of Theorem~\ref{twosided}]
\textit{Upper norm bound.} By the choice of \(\chi\), for
\(u\in Q_0\) we have
\[
 (K_k*_u F_f)(u,x)=\int_{\R^n}K_k(v)D(u-v)f(x)\,dv.
\]
We wish to identify this with \(D(u)B_{K_k}f(x)\). Recall from
Section~\ref{transfertimes} that \(D(u-v)=\prod_j C_j(u_j-v_j)\).
Its symbol in the joint spectral variables \(\lambda_j\) of
\(\sqrt{L_j}\) is therefore \(\prod_j\cos((u_j-v_j)\lambda_j)\).
Since \(K_k\) is even in each coordinate, every term containing a
factor \(\sin(v_j\lambda_j)\) in the expansion of the cosine addition
formula integrates to zero. Thus
\[
 \int K_k(v)\prod_j\cos((u_j-v_j)\lambda_j)\,dv
 =\widehat K_k(\lambda)\prod_j\cos(u_j\lambda_j).
\]
The joint spectral calculus gives the identity on \(Q_0\) for
\(f\in L^2\cap L^p\). Both sides are bounded in \(L^p(Q_0\times\R^n)\) by a constant
times \(\|f\|_p\), using Lemma~\ref{cosine} and the integrability of
\(K_k\). The identity thus extends to all \(f\in L^p\):
\begin{equation}\label{orbitidentity}
 (K_k*_u F_f)(u,x)=D(u)B_{K_k}f(x).
\end{equation}
Averaging over \(Q_0\) by Lemma~\ref{recovercube} gives
\[
 \|(B_{K_k}f)_k\|_{L^p_x(E)}
 \lesssim\|(K_k*_uF_f)_k\|_{L^p_{u,x}(E)}
 \le\mathcal C_p(K;E)\|F_f\|_{L^p_{u,x}}
 \lesssim\mathcal C_p(K;E)\|f\|_p.
\]
\par
\textit{Lower norm bound.} Apply Lemma~\ref{anchor} in each
coordinate, writing \(\mathcal A_j\) and \(\Phi_j\) for the
continuation operator and travel-time map in the \(j\)-th coordinate.
Use a common \(r\), decreasing the radii if necessary, and put
\(Q=(-r,r)^n\). Let \(\mathcal A_*=\bigotimes_{j=1}^n\mathcal A_j\)
be the tensor product of the continuation operators, acting separately
in each coordinate, and put \(\Phi_*=(\Phi_j)_j\).
For every \(h\in L^p(\R^n;E)\), successive applications
of \eqref{ancclose} and the change of variables give
\[
 \|h\|_{L^p(Q;E)}\lesssim\|\mathcal A_*h\|_{L^p(\Phi_*^{-1}Q;E)} .
\]
On \(\Phi_*^{-1}Q\), the intertwining identity~\eqref{ancint}
in each coordinate and evenness of \(K_k\) give
\[
 B_{K_k}\mathcal A_*g=\mathcal A_*(K_k*g).
\]
The identity holds for finite sums of product functions and extends
to \(L^p\) by boundedness of the continuation and convolution operators.
Put \(Q^+=Q+[-S,S]^n\) and
\(g_0=g\mathbf1_{Q^+}\). Then \(K_k*g=K_k*g_0\) on \(Q\).
Applying the preceding inequality with \(h=(K_k*g_0)_{k=1}^m\)
and using the intertwining identity gives
\[
 \|(K_k*g)_k\|_{L^p(Q;E)}
 \lesssim\|(B_{K_k}\mathcal A_*g_0)_k\|_{L^p_x(E)}
 \lesssim\mathcal B_p(K;E)\|g\|_{L^p(Q^+)} .
\]
Apply this to \(g(\cdot+y)\). Convolution commutes with translation
and, for any \(h\in L^p(\R^n;E)\) and measurable set \(U\) of
finite volume, Fubini gives
\[
 \int_{\R^n}\int_U\|h(x+y)\|_E^p\,dx\,dy
 =\int_U\int_{\R^n}\|h(x+y)\|_E^p\,dy\,dx
 =|U|\|h\|_{L^p(\R^n;E)}^p.
\]
Integrating the preceding local estimate to the \(p\)-th power in
\(y\), we therefore obtain a global estimate with volume factors
\(|Q|\) and \(|Q^+|\) on the respective sides. Their ratio is
\(|Q^+|/|Q|=(1+S/r)^n\), proving~\eqref{twonorm}.
\par
\textit{Half-wave norm comparison.} Take \(S=4\) and use the kernels of
Lemma~\ref{tails}
at the points \(t_k\) of a Riemann sum on \(I\). Use
\(E=\mathbb C^m\) with norm
\(\|z\|_E=(\sum_{k=1}^m\Delta t_k|z_k|^p)^{1/p}\), where
\(\Delta t_k\) are the interval lengths. Continuity in \(L^1\) and \eqref{cosbounds}
give convergence in operator norm into spacetime \(L^p\).
Restoring the tails costs \(O_N(R^{-N})\) on either
side. Test the free operator on \(e^{iRr_0x_1}g(x/M)\) with
\(0\ne\widehat g\in C_c^\infty\) and \(|\varphi(r_0)|=\|\varphi\|_\infty\).
After demodulation and dilation the multiplier converges smoothly on
\(\operatorname{supp}\widehat g\) to \(e^{itRr_0}\varphi(r_0)\) as
\(M\to\infty\), uniformly for \(t\in I\). Since \(|I|=1\),
\(N_p(-\Delta,R)\ge\|\varphi\|_\infty\), so we may absorb both errors
for large \(R\).
\end{proof}

\begin{remark}
The lower bound in~\eqref{twonorm} cannot be uniform in \(S\), even
for \(p=2\). Increasing \(S\) allows \(\widehat K\) to concentrate in
a spectral gap.
\par
Let \(a_1\) alternate periodically between \(1\) and \(4\) on intervals
of lengths \(1\) and \(2\), respectively. Both have travel time one.
For \(-(a_1v')'=\lambda^2v\) the transfer matrix for \((v,a_1v')\)
across a layer with \(a_1=a\) is
\[
 T_a(\lambda)=
 \begin{pmatrix}
 \cos\lambda & \dfrac{\sin\lambda}{\lambda\sqrt a}\\[4pt]
 -\lambda\sqrt a\sin\lambda & \cos\lambda
 \end{pmatrix},
 \qquad
 \tfrac12\operatorname{tr}(T_4T_1)
 =\cos^2\lambda-\tfrac54\sin^2\lambda .
\]
Since \(\det(T_4T_1)=1\), the eigenvalues are \(-2\) and \(-1/2\)
at \(\lambda_0=\pi/2\) and remain off the unit circle nearby.
The corresponding solutions decay at opposite ends of the line and
have nonzero flux Wronskian. The Green kernel therefore decays
exponentially in \(|x-y|\), giving a gap in the spectrum of
\(\sqrt{L_1}\) about \(\lambda_0\).
\par
\begin{samepage}
Take \(k_S(v)=S^{-1}\eta(v/S)\cos(\lambda_0v)\) with
\(\eta\in C_c^\infty((-1,1))\) even of integral one. Then
\[
 \widehat k_S(\lambda)=\tfrac12\big[
 \widehat\eta(S(\lambda-\lambda_0))+
 \widehat\eta(S(\lambda+\lambda_0))\big].
\]
By Plancherel, the \(L^2\) operator norm of convolution by \(k_S\)
is at least \(|\widehat k_S(\lambda_0)|\to1/2\). On the spectrum
of \(\sqrt{L_1}\) we have \(\widehat k_S\to0\) uniformly, so
\(\|\widehat k_S(\sqrt{L_1})\|_{2\to2}\to0\).
Tensoring with fixed nonzero even kernels in \(C_c^\infty(\R)\)
gives the example in higher dimensions.
\end{samepage}
\end{remark}

\par
For the proof of Theorem~\ref{main} we retain the auxiliary function
\(F_f\) in the forward transference estimate, since its mixed
derivatives will control the sum over spectral scales. Take \(S=4\) in the definition of \(F_f\). With
\(K_0(t,\cdot)\) as in Lemma~\ref{tails}, apply Lemma~\ref{recovercube}
and~\eqref{orbitidentity} at each \(t\in I\) to obtain
\[
 \|A_{t,R}f\|_p
 \lesssim \|K_0(t,\cdot)*_u F_f\|_{L^p_{u,x}}
 +C_NR^{-N}\|f\|_p.
\]
Replace \(K_0\) by the full Euclidean kernel using Young's inequality,
Lemma~\ref{tails} and \(\|F_f\|_{L^p_{u,x}}\lesssim\|f\|_p\).
Integration in \(t\) gives, for \(2\le p<\infty\), \(R\ge2\)
and every \(N>0\),
\begin{equation}\label{localineq}
 \begin{aligned}
 &\|e^{it\sqrt L}\varphi(\sqrt L/R)f\|_{L^p_{t,x}(I\times\R^n)}\\
 &\qquad\lesssim
 \|e^{it|D_u|}\varphi(|D_u|/R)F_f\|_{L^p_{t,u,x}(I\times\R^{2n})}
 +C_NR^{-N}\|f\|_p.
 \end{aligned}
\end{equation}

\subsection{Local smoothing for separated BV coefficients}\label{separated-proof}
The proof of Theorem~\ref{main} requires a comparison between spectral
and ordinary Fourier frequencies. A single jump in the coefficient
illustrates the difficulty. For
\(a=1+3\mathbf1_{(0,\infty)}\) we have, in the sense of distributions,
\(L_af=-af''-3f'(0)\delta_0\). A band-limited Schwartz function with
\(f'(0)\ne0\) lies outside the operator domain and hence has unbounded
spectral support.
\par
Let \(|D|=\sqrt{-\Delta}\) and choose smooth inhomogeneous dyadic
partitions of unity \((\psi_K)_K\) and \((\varphi_R)_R\) on
\([0,\infty)\), with \(K,R\in\{1,2,4,\ldots\}\). Set
\[
 f_K=\psi_K(|D|)f,\qquad P_R=\varphi_R(\sqrt L),\qquad
 \sum_K\psi_K(\lambda)=\sum_R\varphi_R(\lambda)=1
 \quad(\lambda\ge0).
\]
The cutoffs are supported in \([K/2,2K]\) and \([R/2,2R]\) above
scale one, with fixed smooth profiles under dilation. At scale one
they are supported in \([0,2]\) and are smooth and even upon extension
to the line. Thus \(K\) is the ordinary Fourier scale of \(f_K\),
and \(R\) is the spectral scale of \(P_R f_K\) relative to \(\sqrt L\).
\par
To estimate the evolution of \(f_K\) we must sum over all spectral
scales \(R\). The following proposition, proved in
Section~\ref{rectangle-bounds}, retains the Euclidean factor \(h(R)\)
of~\eqref{free}. When \(R>K\), the gain \(K/R\) multiplies
\(K^{\sigma_p}\) in place of \(R^{\sigma_p}\). This distinction
allows us to sum in \(R\) even when \(\sigma_p\ge1\).

\begin{proposition}[Comparison of frequency scales]\label{bands}
Assume~\eqref{windows} and let \(h\) be any function as in
Section~\ref{euclidean-input} satisfying~\eqref{free}. For
\(2\le p<\infty\) and dyadic \(R,K\ge1\),
\begin{equation}\label{twoscales}
 \|e^{it\sqrt L}P_R f_K\|_{L^p_{t,x}}
 \lesssim h(R)\min\{R,K\}^{\sigma_p}
 \frac{\min\{R,K\}}{\max\{R,K\}}\|f_K\|_p.
\end{equation}
The bound is uniform under the global variation restriction of
Theorem~\ref{main}, and holds for any fixed smooth annular cutoff
at scales \(R\ge2\).
\end{proposition}

\begin{proof}[Proof of Theorem~\ref{main}]
\textit{Spectral local smoothing.} For each fixed \(x\), apply
\eqref{free} to \(g=F_f(\cdot,x)\). Integrating the \(p_c\)-th powers
in \(x\) gives
\[
 \|e^{it|D_u|}\varphi(|D_u|/R)F_f\|_{L^{p_c}_{t,u,x}}
 \lesssim h(R)\|F_f\|_{L^{p_c}_{u,x}}
 \lesssim h(R)\|f\|_{p_c},
\]
where we used~\eqref{mixed} with \(A=\varnothing\). Since \(h(R)\ge1\),
\eqref{localineq} gives \(N_{p_c}(L,R)\lesssim h(R)\).
The logarithmic choice of \(h\) in Section~\ref{euclidean-input}
gives~\eqref{annular}. Proposition~\ref{converse} gives the norm
comparison at every \(R\ge2\).
\par
\textit{Ordinary Sobolev estimates.} Fix \(s>\sigma_p\) and
\(0<\e<\min\{1,s-\sigma_p\}\). We need only the case \(h(R)=R^\e\)
of~\eqref{free}. Indeed, the Euclidean local smoothing theorem of
Section~\ref{smoothingconjecture} and localisation to the annulus give
\[
 \|e^{it|D_u|}\varphi(|D_u|/R)g\|_{L^{p_c}_{t,u}}
 \lesssim_\e \|\varphi(|D_u|/R)g\|_{W^{\e,p_c}}
 \lesssim_{\e,\varphi} R^\e\|g\|_{p_c}.
\]
The last bound follows by dilation, since
\((R^{-2}+|\xi|^2)^{\e/2}\varphi(|\xi|)\) has uniformly bounded
derivatives on a fixed annulus.
\par
Writing \(R=2^jK\) in~\eqref{twoscales} gives
\[
 \sum_R\|e^{it\sqrt L}P_R f_K\|_{L^p_{t,x}}
 \lesssim K^{\sigma_p}\|f_K\|_p
 \sum_{j:\,2^jK\ge1}2^{-|j|}h(2^jK).
\]
For \(h(R)=R^\e\) the last sum is at most
\(h(K)\sum_{j\in\mathbb Z}2^{-(1-\e)|j|}\).
For the logarithmic choice it is also \(O(h(K))\), since
\(h(2^jK)\lesssim h(K)(1+|j|)^{2/p_c}\).
Thus in either case
\begin{equation}\label{physband}
 \|e^{it\sqrt L}f_K\|_{L^p(I\times\R^n)}
 \lesssim K^{\sigma_p}h(K)\|f_K\|_p.
\end{equation}
Taking \(h(K)=K^\e\) and using
\(\|f_K\|_p\lesssim K^{-s}\|f\|_{W^{s,p}}\) gives~\eqref{ls}
on summing in \(K\), since \(\sigma_p+\e-s<0\).
Convergence in spacetime \(L^2\) identifies the limit. The upper bounds use only the forward cosine
estimates, giving uniformity by Lemma~\ref{cosine} and Proposition~\ref{bands}.
\end{proof}

\begin{corollary}\label{bounded-time}
Under the hypotheses of Theorem~\ref{main}, \eqref{ls} and~\eqref{annular}
hold with \(I\) replaced by any bounded interval \(J\), with constants
depending also on \(J\).
\end{corollary}
\begin{proof}
Cover \(J\setminus\{0\}\) by dyadic dilates \(\pm\alpha I\) with
\(\alpha\) bounded above. On \(\alpha I\) rescale space and time in
\eqref{free} to frequency \(\alpha R\). For \(\alpha R\ge2\) either
choice of \(h\) gives \(h(\alpha R)\lesssim_J h(R)\). Otherwise use
the smooth annular multiplier bound. Conjugation treats negative times.
Sum the \(p_c\)-th powers using \(\sum_\alpha\alpha<\infty\).
Enlarge the kernel cutoff to cover \(J\). The angular estimates
in Section~\ref{rectangles} are uniform on \(J\).
\end{proof}

\subsection{Concentration after transmission}
For the nonconstant case of Theorem~\ref{layerthm}, we first
choose incident directions so that the directly transmitted rays
lie in a common hyperplane. The construction in Lemma~\ref{geometry}
uses the exterior coefficients and integrals of the bounded
measurable profiles in the slab, as in Section~\ref{refraction}.
Bounded variation enters the subsequent
analysis of the transmitted waves, where we must recover a fixed
proportion of each packet's \(L^2\) mass near the hyperplane despite
internal reflections. We choose packets of spatial width
\(\delta=R^{-1/2}\). Their frequency width is of order \(\sqrt R\),
the scale on which we analyse the transmission coefficient
in Section~\ref{packetaverage}.
\par
Write \(Y,X\) for incident and outgoing coordinates, measuring normal
distance in travel time from the nearer face of the slab.
We defer the proof of the following proposition to
Section~\ref{packet-recovery}.

\begin{proposition}[Mass near a common plane]\label{packets}
Under the hypotheses of Theorem~\ref{layerthm} with \(b\) nonconstant
there are a closed box \(\mathcal B\) of positive volume in the incident
half-space, a hyperplane \(\Pi\), a compact interval \(J\subset(0,\infty)\)
of positive length and smooth choices \(\xi(Y_j)\), \(X_j(t)\in\Pi\)
for \(Y_j\in\mathcal B\), \(t\in J\). The centres \(X_j(t)\) stay in
a compact subset of the outgoing half-space. Fix \(0\ne\psi\in C_c^\infty\)
supported in the unit ball. For \(\delta=R^{-1/2}\) and
\(\xi_j=\xi(Y_j)\) put
\[
 f_j(Y)=e^{iR\xi_j\cdot(Y-Y_j)}\psi((Y-Y_j)/\delta).
\]
There are \(M,c>0\) such that for all sufficiently large \(R\),
uniformly in \(Y_j\in\mathcal B\),
\begin{equation}\label{packetlower}
 \int_{|X-X_j(t)|\le M\delta}|\cos(t\sqrt H)f_j(X)|^2\,dX\ge c\delta^n
 \qquad(t\in J).
\end{equation}
\end{proposition}

In the incident coordinates, a change of variables gives
\[
 \|f_j\|_{L^2(dY)}^2=\delta^n\|\psi\|_2^2.
\]
The physical volume elements are constant multiples of \(dY\) and
\(dX\). Thus~\eqref{packetlower} guarantees a fixed fraction of the
incident squared norm within \(M\delta\) of the hyperplane throughout
an interval \(J\) of positive length independent of \(R\). This
persistence gives the spacetime lower bound.
\par
We now prove Theorem~\ref{layerthm}.

\begin{proof}[Proof of Theorem~\ref{layerthm}]
For constant \(b\), apply Corollary~\ref{bounded-time}.
\par
For nonconstant \(b\), we superpose initially disjoint packets from
Proposition~\ref{packets} to control the initial Sobolev norm, and use
random signs to retain their transmitted \(L^2\) mass on average.
Choose \(\asymp\delta^{-n}\) centres in
\(\mathcal B\) separated by \(3\delta\). Put \(f_R=\sum_j\epsilon_j f_j\)
with independent equiprobable signs. Since the incident packets
have disjoint supports, for every choice of signs we have
\[
 \|f_R\|_{L^p(dY)}^p=\sum_j\|f_j\|_{L^p(dY)}^p
 =\sum_j\delta^n\|\psi\|_p^p\asymp1.
\]
By the product rule, a derivative of order \(m\) of \(f_j\) has
\(L^p(dY)\) norm at most \(C_mR^m\delta^{n/p}\), since the
\(\xi_j\) are bounded and \(\delta^{-1}=\sqrt R\).
Disjointness of the differentiated packets and interpolation give
\[
 \|f_R\|_{W^{s_0,p}}\lesssim_{s_0} R^{s_0},\qquad s_0\ge0.
\]
The exterior coordinate changes are fixed linear dilations and
translations and affect these estimates by constant factors.
\par
The \(M\delta\)-neighbourhood of \(\Pi\) intersected with
a fixed bounded region containing the outgoing balls gives a set \(E_R\)
of volume \(O(\delta)\). Averaging cancels the cross terms, so by \eqref{packetlower},
\[
 \mathbb E\int_J\int_{E_R}|\cos(t\sqrt H)f_R|^2\,dX\,dt
 =\sum_j\int_J\int_{E_R}|\cos(t\sqrt H)f_j|^2\,dX\,dt\gtrsim1 .
\]
Fix signs attaining this lower bound. For \(p>2\), H\"older's inequality
on \(J\times E_R\) gives
\[
 1\lesssim \|\cos(t\sqrt H)f_R\|_{L^2(J\times E_R)}
 \lesssim\delta^{1/2-1/p}
 \|\cos(t\sqrt H)f_R\|_{L^p(J\times\R^n)}.
\]
Consequently,
\[
 \|\cos(t\sqrt H)f_R\|_{L^p(J\times\R^n)}
 \gtrsim \delta^{-(1/2-1/p)}=R^{1/4-1/(2p)}.
\]
Comparing with \(\|f_R\|_{W^{s_0,p}}\lesssim R^{s_0}\) gives
\(s_0\ge1/4-1/(2p)\) for the cosine.
The embedding \(L^p\subset W^{s_0,p}\) excludes \(s_0<0\).
\par
Since \(H\) has real coefficients, either \(\operatorname{Re}f_R\) or
\(\operatorname{Im}f_R\) gives the same lower bound up to a factor of two.
For real \(f\), \(\cos(t\sqrt H)f=\operatorname{Re}(e^{it\sqrt H}f)\).
This proves~\eqref{layernecessary} with the same support restriction
and gives \(s_0\ge1/(4n)\) at \(p_c\).
\end{proof}

\section{Propagation and continuation on the line}\label{travel}
We now prove the two results on one-dimensional wave propagation
used in the proof of Theorem~\ref{twosided}. The forward transference
inequality relies on the cosine estimates of Lemma~\ref{cosine}, while
the reverse inequality relies on the continuation construction of
Lemma~\ref{anchor}. Both arguments become simpler upon introducing
a coordinate in which the wave speed is constant.
\par
Recall from Section~\ref{one-dimensional-propagation} that we are
studying the one-dimensional operator
\[
 L_a=-\p_x(a(x)\p_x).
\]
Since the local wave speed is \(\sqrt{a(x)}\), the time taken by a ray
travelling directly from \(0\) to \(x>0\) is
\[
 \Phi(x)=\int_0^x\frac{ds}{\sqrt{a(s)}}.
\]
We introduce the travel-time coordinate \(y=\Phi(x)\) and set
\[
 b(y)=\sqrt{a(\Phi^{-1}(y))}.
\]
Writing \(f(x)=v(\Phi(x))\), the change of variables and the chain rule
give, almost everywhere,
\[
 dx=b(y)\,dy,\qquad f'(x)=\frac{v'(y)}{b(y)}.
\]
Consequently,
\[
 \int_{\R}|f|^2\,dx=\int_{\R}|v|^2b\,dy,\qquad
 \int_{\R}a|f'|^2\,dx=\int_{\R}b|v'|^2\,dy.
\]
The operator \(L_a\) therefore takes the form
\[
 H_b=-b^{-1}\p_y(b\p_y)\quad\text{on }L^2(b\,dy).
\]
In these coordinates the propagation speed is one. The variation
of \(b\), which we refer to as the impedance, determines reflection
and transmission of waves. We measure the relative variation of
the impedance by the signed measure
\[
 \mu=\tfrac12 D\log b=\tfrac14\Phi_\#(D\log a).
\]
Here \(\Phi_\#\) denotes the pushforward of a measure under \(\Phi\).
The second identity follows by taking increments on intervals, since
\(\Phi\) is increasing and bi-Lipschitz.
\par
In Section~\ref{interface-scattering} we analyse reflection and
transmission at individual interfaces. We then use the resulting
amplitude estimates to prove Lemma~\ref{cosine} in
Section~\ref{cosine-proof}, before developing the continuation
construction in Section~\ref{continue}.

\subsection{Reflection and transmission at an interface}\label{interface-scattering}
We first derive the reflection and transmission amplitudes at an individual
interface, and then estimate the sum of the absolute amplitudes over paths
which encounter several interfaces.
\subsubsection{Reflection and transmission at a single interface}
Suppose first that \(b\) is a step function with finitely many jumps.
On each interval of constancy the equation
\[
 \p_t^2v+H_bv=0
\]
reduces to the free wave equation. We write its solution as a superposition
of right- and left-moving waves
\[
 v=\frac{F_++F_-}{\sqrt b},\qquad
 (\p_t+\p_y)F_+=0,\qquad (\p_t-\p_y)F_-=0.
\]
Indeed, the two transport equations give \(F_+(t,y)=A_+(y-t)\)
and \(F_-(t,y)=A_-(y+t)\) for appropriate profiles \(A_\pm\).
The waves travel in opposite directions at unit speed. The normalisation
by \(\sqrt b\) removes the impedance weight from the energy density
on an interval of constancy:
\[
 \frac b2\big(|\p_t v|^2+|\p_y v|^2\big)
 =|\p_y F_+|^2+|\p_y F_-|^2.
\]
\par
At a jump \(z\) with left and right limits \(b_l,b_r\), write
\[
 h_z=\tfrac12\log\frac{b_r}{b_l}=\mu(\{z\}).
\]
At a given time let \(I_l=F_+(z-)\) and \(I_r=F_-(z+)\) denote the
incoming amplitudes from the left and right, and let \(O_l=F_-(z-)\)
and \(O_r=F_+(z+)\) denote the outgoing amplitudes. Continuity of \(v\)
and of \(\sqrt b(F_+-F_-)\) is expressed by the equations
\[
 \frac{I_l+O_l}{\sqrt{b_l}}=\frac{O_r+I_r}{\sqrt{b_r}},
 \qquad
 \sqrt{b_l}(I_l-O_l)=\sqrt{b_r}(O_r-I_r).
\]
The second condition implies continuity of the flux \(b\p_y v\),
since on each side \(b\p_y v=-\p_t(\sqrt b(F_+-F_-))\).
Solving these two equations for the outgoing amplitudes gives
\begin{equation}\label{scattering}
 \begin{pmatrix} F_-(z-)\\ F_+(z+)\end{pmatrix}
 =
 \begin{pmatrix} r_z&\tau_z\\ \tau_z&-r_z\end{pmatrix}
 \begin{pmatrix} F_+(z-)\\ F_-(z+)\end{pmatrix},
\end{equation}
where
\[
 r_z=\frac{b_l-b_r}{b_l+b_r}=-\tanh h_z,\qquad
 \tau_z=\frac{2\sqrt{b_lb_r}}{b_l+b_r}=\operatorname{sech}h_z.
\]
The scattering matrix in~\eqref{scattering} is orthogonal. The
amplitudes \(r_z\) and \(\tau_z\) are the reflection and transmission
coefficients in our energy normalisation.
\par
Put \(\rho_z=|r_z|\). Since \(\rho_z=|\tanh h_z|\le |h_z|\), we have
\begin{equation}\label{rt}
 \rho_z^2+\tau_z^2=1,\qquad
 \sum_z\rho_z\le V:=\sum_z|h_z|
 =\tfrac12\TV(\log b)=\tfrac14\TV(\log a).
\end{equation}
For small jumps \(\rho_z\sim |h_z|\). For general BV profiles
\(|\mu|(\R)\) also includes the continuous variation.
\par
\subsubsection{Summation over reflected paths}\label{reflected-paths}
To prove the cosine estimates of Lemma~\ref{cosine}, we express the
evolved wave as a sum of contributions from reflection and transmission
paths. For a fixed propagation time and final direction, tracing each
path backwards determines the corresponding point on the initial wave.
Let \(H=(z_1,\ldots,z_m)\) denote the list of reflection sites, and
let \(A_H\) denote the product of the reflection and transmission
coefficients along the path. Since every reflection reverses the direction
of propagation, the contribution from each path has the form
\[
 A_H(u,y)F_{\epsilon(H)}(0,(-1)^m y+d_H),
\]
where \(\epsilon(H)\) denotes the initial direction and \(d_H\) is a
translation determined by the reflection list, propagation time and final
direction. For inadmissible paths we set \(A_H=0\).
\par
Recall that \(\rho_z=|r_z|\) and that every transmission coefficient
satisfies \(\tau_z\leq1\). It follows that
\[
 |A_H(u,y)|\leq c(H):=\prod_{j=1}^m\rho_{z_j},
\]
with \(c(H)=1\) for the empty reflection list. Since translations and
reflections preserve the \(L^p\) norm, Minkowski's inequality gives
\[
 \|F_\pm(u,\cdot)\|_p
 \leq
 \left(\sum_H c(H)\right)
 \max_{\sigma\in\{+,-\}}\|F_\sigma(0,\cdot)\|_p .
\]
Thus, to obtain the desired propagation estimates, it suffices to
bound the sum of the absolute path amplitudes.
\par
Recall from~\eqref{rt} that
\[
 \sum_z\rho_z\leq V=\tfrac14\TV(\log a).
\]
If we sum over all lists of \(m\) reflection sites without imposing
restrictions on their order, we obtain
\[
 \sum_{z_1,\ldots,z_m}\rho_{z_1}\cdots\rho_{z_m}\leq V^m.
\]
Summing over \(m\) would give a finite bound when \(V<1\). We can
improve this estimate using the geometry of the reflected paths.
Indeed, successive reflections reverse the direction of propagation,
so a wave initially travelling to the right must encounter reflection
sites satisfying
\[
 z_1>z_2<z_3>z_4<\cdots.
\]
For initial motion to the left the inequalities are reversed.
We can therefore restrict the summation to alternating lists of
reflection sites and use the generating function for alternating
permutations.
\par
We shall also need an estimate that permits a single large jump in
the impedance, provided the remaining logarithmic variation is small.
In this case we exploit the fact that a wave reflected at one interface
must reflect elsewhere before returning to it. This gives the local
propagation estimates under~\eqref{windows}.

\begin{lemma}\label{lists}
Fix the initial direction of travel. For each reflection list
\(H=(z_1,\ldots,z_m)\), including the empty list, the product of the
absolute amplitude factors along the corresponding path is bounded by
a quantity \(c(H)\) independent of the starting point, speed and elapsed
time, with
\begin{equation}\label{alternation}
 \sum_H c(H)\le \sec V+\tan V,\qquad V<\frac{\pi}{2}.
\end{equation}
Alternatively, distinguish one interface \(z_*\) and put
\[
 \rho_*=\rho_{z_*},\qquad V_0=\sum_{z\ne z_*}|h_z|.
\]
Then
\begin{equation}\label{onejump}
 \sum_H c(H)\le \frac{1+\rho_*}{1-(1+\rho_*)V_0},
 \qquad (1+\rho_*)V_0<1.
\end{equation}
One may take \(z_*\) to be a site of zero contrast. Both estimates hold
for paths traced backwards with prescribed final direction.
\end{lemma}
\begin{proof}
Since \(\tau_z\le1\), take \(c(H)=\prod_i\rho_{z_i}\).
For \(V>0\) sample \(m\) sites independently with probabilities
\(|h_z|/V\), breaking ties by independent uniform marks. The ranks are
uniform on the \(m!\) permutations. Strict alternation of the sites
implies alternation of the ranks. Let \(E_m\) denote the number of alternating
permutations of \(m\) elements of a prescribed orientation, with \(E_0=1\).
Since \(\rho_z\le|h_z|\), we have
\[
 \sum_{|H|=m}c(H)\le V^m\mathbb P(\text{strict alternation in the given order})
 \le V^m E_m/m! .
\]
We now use Andr\'e's generating function identity \cite{Stanley},
\[
 \sum_{m=0}^{\infty}\frac{E_m}{m!}V^m
 =\sec V+\tan V,\qquad 0\le V<\frac{\pi}{2}.
\]
Summing the preceding bound gives~\eqref{alternation}, also immediate
for \(V=0\). The restriction \(V<\pi/2\) corresponds to
\(\TV(\log a)<2\pi\) by~\eqref{rt}.
\par
For \eqref{onejump}, a wave which has reflected at \(z_*\) must
reflect elsewhere before returning there. Delete all occurrences
of \(z_*\) from each list. If \(k\) entries remain, each of the \(k+1\)
gaps, including the ends, admits at most one insertion of \(z_*\).
The lists of remaining sites have total weight at most \(V_0^k\)
without order restrictions. Summing over the insertions gives
\[
 \sum_H c(H)\le \sum_{k=0}^{\infty}(1+\rho_*)^{k+1}V_0^k
 =\frac{1+\rho_*}{1-(1+\rho_*)V_0}.
\]
By \eqref{scattering}, reversing a path preserves all the absolute
amplitude factors.
\end{proof}

\subsection{Bounds for the cosine propagator}\label{cosine-proof}
We now prove Lemma~\ref{cosine}. We first deduce bounds for the cosine
propagator and its time derivative from the path estimates of
Lemma~\ref{lists} for piecewise constant coefficients. The bounds are
uniform in the number of layers under the variation hypotheses of
Lemma~\ref{lists}. This permits passage to BV coefficients by
approximation and resolvent convergence. To treat
the local variation condition~\eqref{windows}, we then use finite
propagation speed to apply the estimates on short time intervals and
the cosine identities to extend them to any bounded time interval.

\begin{samepage}
\par\medskip
\noindent\textit{Proof of Lemma~\ref{cosine}.}\par\nobreak
\subsubsection{Piecewise constant coefficients}\label{cosine-step}
Suppose that the impedance \(b\) is piecewise constant with finitely
many jumps. Let \(v_0\) be a smooth, compactly supported initial
displacement in the travel-time coordinate, constant near each jump.
To obtain the cosine evolution we take the initial velocity to be zero
and set the initial amplitudes to
\(F_\pm(0,y)=\sqrt b\,v_0/2\). Translation and \eqref{scattering}
construct the wave on successive time intervals shorter than the minimum
spacing. The data are compatible at time zero and the two transmission
conditions give the energy solution by uniqueness.
\par
\end{samepage}
Tracing backwards from \(y\) in a fixed final direction gives
\[
 F_\pm(u,y)=\sum_H A_H^\pm(u,y)F_{\epsilon(H)}(0,(-1)^{|H|}y+d_H),
 \qquad |A_H^\pm(u,y)|\le c(H).
\]
Recall from Section~\ref{reflected-paths} that \(A_H^\pm(u,y)\)
is the product of the signed reflection and transmission factors
encountered along the path, and is zero when the path is inadmissible.
The map \(y\mapsto(-1)^{|H|}y+d_H\) is a translation or a reflection
followed by a translation, so it preserves the \(L^p(E)\) norm.
By Minkowski's inequality and the bound for \(A_H^\pm\),
\[
 \begin{aligned}
 \|F_\pm(u,\cdot)\|_{L^p(E)}
 &\le\sum_H c(H)\,
 \|F_{\epsilon(H)}(0,(-1)^{|H|}\,\cdot+d_H)\|_{L^p(E)}\\
 &=\sum_H c(H)\,\|F_{\epsilon(H)}(0,\cdot)\|_{L^p(E)}.
 \end{aligned}
\]
Since \(v=(F_++F_-)/\sqrt b\) and
\(F_\pm(0,y)=\sqrt b\,v_0/2\), ellipticity gives
\[
 \|v(u)\|_{L^p(E)}
 \lesssim\left(\sum_H c(H)\right)\|v_0\|_{L^p(E)}.
\]
The time independence of the scattering matrices permits us to
propagate \(\p_uF_\pm\) by the same formula. On each interval of
constancy the transport equations give
\(\p_uF_\pm(0,y)=\mp\sqrt b\,v_0'(y)/2\).
Applying the preceding estimate to the differentiated components yields
\[
 \|v_u(u)\|_p
 \lesssim\left(\sum_H c(H)\right)\|v'_0\|_p.
\]
This explains why the initial displacement needs one spatial
derivative for the bound on the time derivative of the cosine
propagator.
\par
The logarithmic variation measures the relative changes in impedance:
for a step impedance, \(\TV(\log b)=\sum_z|\log(b_r/b_l)|\).
It therefore controls the reflection coefficients, as in~\eqref{rt}.
If \(\TV(\log a)\le2\pi-\kappa\), then
\(V\le\pi/2-\kappa/4\). Thus \(\sec V+\tan V\) in
\eqref{alternation} is bounded in terms of \(\kappa\) alone.
For the local estimate we use
\eqref{onejump}. Ellipticity gives
\(\rho_*\le(\sqrt\Lambda-\sqrt\ell)/(\sqrt\Lambda+\sqrt\ell)<1\),
so \(V_0\le1/2\) suffices uniformly.
\par
To remove the restriction on the initial displacement, we flatten smooth
data on shrinking neighbourhoods of the jumps. This changes the values by at most a
constant times the widths and keeps the derivatives bounded. The
approximation therefore converges in \(W^{1,p}\cap H^1\). Returning to
the physical coordinate \(x\) and using density gives the bounds
in~\eqref{cosbounds} for step coefficients under either variation
hypothesis above.

\subsubsection{Passage to bounded variation}\label{cosine-bv}
We approximate \(a\) in the physical coordinate by step functions
\(a_m\), sampling one-sided traces on increasingly fine meshes and
extending constantly outside expanding compact intervals. To preserve
the hypotheses of the path estimates we arrange that
\[
 a_m\longrightarrow a\quad\text{a.e.},\qquad
 \TV(\log a_m)\le\TV(\log a).
\]
To retain a distinguished jump, include its location as a mesh point
and take the actual one-sided traces on the two adjacent intervals.
Summing increments separately on either side shows that the variation
away from this jump does not increase.
\par
It remains to pass to the limit in the propagators. Write
\(L_m=L_{a_m}\) and \(C_m(u)=\cos(u\sqrt{L_m})\).
For \(w=(1+L_a)^{-1}f\), \(f\in L^2\), subtraction of the resolvent
equations for \(L_m\) and \(L_a\) gives
\[
 \|(1+L_m)^{-1}f-w\|_{H^1}
 \lesssim\|(a_m-a)w'\|_2\longrightarrow0
\]
by dominated convergence, also for elliptic matrices in any dimension.
Thus bounded continuous multipliers converge strongly on \(L^2\).
Indeed polynomials in the resolvent approximate functions vanishing
at infinity, and the complementary cutoff applied to fixed data has
arbitrarily small limiting norm as the cutoff expands. For \(g,h\in H^1\)
the part of \(\langle C'_m(u)g,h\rangle\) above \(\sqrt{L_m}=N\)
is at most \(N^{-1}\|\sqrt{L_m}g\|_2\|\sqrt{L_m}h\|_2\).
The bound tends to zero uniformly in \(m\). Cutting off first and
passing to the limit by duality proves \eqref{cosbounds} for all
times if \(\TV(\log a)\le2\pi-\kappa\) or if
\(|\mu|(\R\setminus\{z_*\})\le1/2\) for some \(z_*\).
For the vector estimate we
pass to the limit in each component of the pairing with an
\(E^*\)-valued test function, retaining the bound for the whole pairing.

\subsubsection{Local variation and finite propagation}\label{cosine-local}
Section~\ref{cosine-bv} treats BV coefficients when the total
logarithmic variation is small or when the variation away from one
distinguished interface is small. We now allow the total
logarithmic variation on the line to be arbitrarily large, assuming
only the local condition~\eqref{windows}. Recall that \(\rho\) is the
length scale on which the variation excluding the largest jump is
controlled (distinct from the reflection amplitudes \(\rho_z\)). Since the propagation speed is at most \(\sqrt\Lambda\),
a wave observed on an interval over a sufficiently short time depends
only on the medium and initial data in a neighbourhood of that
interval. We use this fact to reduce the short-time bounds to the
estimates already obtained.
\par
Partition the physical line into intervals \(Q\) of length \(\rho/4\).
Let \(a_Q\) agree with \(a\) on the concentric open interval \(3Q\),
extending by constant interior traces. The length of \(3Q\) is
\(3\rho/4\); hence~\eqref{windows} gives the global variation hypothesis
with one distinguished interface for \(a_Q\). The bound from
Section~\ref{cosine-bv} therefore holds uniformly in \(Q\).
\par
Choose a smooth cutoff \(\chi_Q\) supported in \(3Q\), equal to one on
\(2Q\), with \(|\chi_Q'|\lesssim\rho^{-1}\). Writing
\(C_Q(u)=\cos(u\sqrt{L_{a_Q}})\), finite propagation gives
\[
 C(u)g=C_Q(u)(\chi_Qg)\quad\text{on }Q
 \qquad\text{for } |u|\le u_0=\frac{\rho}{16\sqrt{\Lambda}}.
\]
The same identity holds for the time derivatives.
Indeed the local energy \(e=(|v_t|^2+a|v_x|^2)/2\) satisfies
\(\p_t e=\p_x\operatorname{Re}(av_x\overline{v_t})\) with flux bounded
by \(\sqrt\Lambda\,e\). Integrate on a cone shrinking at that speed for
the difference of the solutions. For energy solutions we first smooth in time
on interior cylinders, test with the smoothed time derivative times a
spatial cutoff and pass to the limit by energy continuity. In higher
dimensions the same proof uses flux
\(\operatorname{Re}((a_j\p_jv)_j\overline{v_t})\).
\par
For \(|u|\le u_0\), the local estimate and the bounded overlap of
the intervals \(3Q\) give
\[
 \|C(u)g\|_{L^p(E)}^p
 =\sum_Q\|C_Q(u)(\chi_Qg)\|_{L^p(Q;E)}^p
 \lesssim\sum_Q\|\chi_Qg\|_{L^p(E)}^p
 \lesssim\|g\|_{L^p(E)}^p .
\]
For \(C'(u)\) we use the same argument with the scalar \(W^{1,p}\)
norm of \(\chi_Qg\) on the right. The product rule and
\(|\chi_Q'|\lesssim\rho^{-1}\) give
\(\sum_Q\|\chi_Qg\|_{W^{1,p}}^p
\lesssim_\rho\|g\|_{W^{1,p}}^p\).
\par
To extend the estimates to \(|u|\le S\), recall the double-angle
identity \(C(2u)=2C(u)^2-\id\).
More generally, the Chebyshev polynomial \(P_m\), defined by
\(P_m(\cos s)=\cos(ms)\), gives
\[
 C(u)=P_m(C(u/m)),\qquad
 C'(u)=m^{-1}P'_m(C(u/m))C'(u/m)
\]
on \(H^1\). We choose \(m=\max\{1,\lceil S/u_0\rceil\}\), so that
\(|u/m|\le u_0\) for \(|u|\le S\).
If \(K\) is the short-time \(L^p(E)\) operator bound, uniform in
\(E\), and \(P_m(s)=\sum_{k=0}^m c_{m,k}s^k\), then
\[
 \|C(u)\|_{L^p(E)\to L^p(E)}
 \le\sum_{k=0}^m|c_{m,k}|K^k .
\]
The same polynomial estimate for \(P'_m\), together with the
short-time derivative bound, proves the second estimate
in~\eqref{cosbounds}. The constants may grow with \(m\), which
depends only on \(S,\rho,\Lambda\); in particular they are
independent of frequency. This gives the finite-time estimates of
Lemma~\ref{cosine}. Its uniform-in-time estimates under the global
variation hypotheses were obtained in Section~\ref{cosine-bv}.
\par
For smooth compactly supported \(g\), \(C'(u)g\) is continuous in
\(L^2\) by spectral calculus and locally bounded in every \(L^q\),
\(1<q<\infty\), by the estimates above. Interpolation gives continuity
in \(L^p\). Integrating in time and using density in \(W^{1,p}\)
identifies the extension with the strong derivative.
\qed

On the line the free half-wave translates the positive and negative
frequency parts of the data in opposite directions. This gives a
fixed-time estimate without loss of derivatives by transference.

\begin{proposition}[The half-wave on the line]\label{linehalf}
Let \(L_a=-\p_x(a(x)\p_x)\) with \(0<\ell\le a\le\Lambda\) satisfying
\eqref{windows}. For \(1<p<\infty\) and \(S>0\),
\[
 \sup_{|t|\le S}\|e^{it\sqrt{L_a}}f\|_{L^p(\R)}
 \le C_S\|f\|_{L^p(\R)},\qquad
 \|e^{it\sqrt{L_a}}f\|_{L^p(J\times\R)}
 \le C_S|J|^{1/p}\|f\|_{L^p(\R)}
\]
for every interval \(J\subset[-S,S]\). The constant depends only on
\(p,\ell,\Lambda,\rho,S\). If \(\TV(\log a)\le2\pi-\kappa\) for some
\(\kappa>0\), one may replace \(\rho,S\) by \(\kappa\) in this dependence.
\end{proposition}

\begin{proof}
By duality it suffices to prove the fixed-time bound for \(p\ge2\).
Put \(B=|t|\sqrt{L_a}\) for \(0<|t|\le S\). The proof of the upper bound in
Section~\ref{transference-proof}, applied in one variable to
\(\cos(uB)=C(|t|u)\), gives
\[
 \|\widehat K(B)\|_{p\to p}\lesssim_S\|K*\|_{p\to p}
\]
for even smooth \(K\) supported in \([-4,4]\). Indeed, the argument
uses only the cosine bounds of Lemma~\ref{cosine} on a fixed interval
in \(u\). The implied constant is independent of \(S\) under the
global variation bound.

Choose an even \(\chi\in C_c^\infty(\R)\) equal to one near zero.
Write \(\chi_j(\lambda)=\chi(2^{-j}\lambda)\),
\(\varphi_j=\chi_j-\chi_{j-1}\) and \(m(\lambda)=e^{\pm i|\lambda|}\).
We estimate
\[
 m\chi_N=\chi_0+\sum_{j\le0}(m-1)\varphi_j
                  +\sum_{j=1}^N m\varphi_j .
\]
The proof of~\eqref{smoothrem} applies in dimension one, with
\(R=2^j/|t|\) for multipliers at scale \(2^j\) in \(B\).
It bounds \(\chi_0(B)\) uniformly and the \(j\)th low-frequency
term by \(O(2^j)\), since
\((m(2^j\,\cdot)-1)\varphi_0\) is supported away from zero and
has Schwartz seminorms \(O(2^j)\) for \(j\le0\).

For \(j\ge1\), truncate \(\mathcal F^{-1}(m\varphi_j)\) to
\([-4,4]\) as in Lemma~\ref{tails}, obtaining \(K_j\).
At time \(\pm1\) the discarded tail is \(O(2^{-2j})\) in every
fixed Schwartz seminorm by the integration by parts in
Section~\ref{half-wave-truncation}. Thus its \(L^1\) norm and,
by~\eqref{smoothrem} with \(R=1/|t|\), the norm of its Fourier
transform evaluated at \(B\) are both \(O(2^{-2j})\).
Transferring the sum of the \(K_j\) as a single kernel gives
\[
 \Big\|\sum_{j=1}^N(m\varphi_j)(B)\Big\|_{p\to p}
 \lesssim_S 1+\|m(D)(\chi_N-\chi_0)(D)\|_{p\to p}\lesssim_S 1.
\]
Indeed, the cutoffs have uniformly bounded kernel \(L^1\) norms and
\[
 m(D)g(x)=P_+g(x\pm1)+P_-g(x\mp1),
\]
where \(P_\pm\) are the bounded Riesz projections onto the two
frequency half-lines.

Thus \((m\chi_N)(B)\) is bounded uniformly in \(N\). For
\(f\in L^2\cap L^p\) the spectral theorem gives convergence in \(L^2\)
to \(m(B)f\). Fatou's lemma along a subsequence and density give the
fixed-time bound. Integrating first for \(L^2\cap L^p\) data and
then using density gives the spacetime estimate.
\end{proof}

\subsection{Continuation across interfaces}\label{continue}
To bound the Euclidean convolution norm by its variable-coefficient
counterpart in Theorem~\ref{twosided}, we construct initial data in
the variable medium which reproduce the evolution of a prescribed
free wave on an observation interval.
The operator \(\mathcal A\) of Lemma~\ref{anchor} must intertwine
free and variable-coefficient propagation as in~\eqref{ancint}.
We also need the estimate~\eqref{ancclose}, which ensures that the
continued displacement in the travel-time coordinate has local
\(L^p\) norm at least half that of the prescribed displacement.
\par
We first construct a continuation across a single interface by
matching the value and flux of the wave. Iterating this construction
leads to an ordered series of reflections which is well-defined for
impedances of bounded variation. We then prove the intertwining
identity for the corresponding differential operators and use the
series to obtain~\eqref{ancclose} on an interval of small variation.

\subsubsection{Continuation across a single interface}\label{continue-single}
At a jump \(z\), let \(v_-\) be a smooth free initial displacement on
the left, extended to the whole line. We seek a free displacement
\(v_+\) on the right so that the two cosine evolutions, restricted
to their respective sides, have matching values and flux at \(z\).
The reflection operator
\[
 (R_zv)(y)=v(2z-y)
\]
preserves the value of \(v\) at \(z\) and reverses its derivative:
\[
 (R_zv)(z)=v(z),\qquad (R_zv)'(z)=-v'(z).
\]
If we choose \(v_+=\alpha v_-+\beta R_zv_-\), the transmission conditions
\[
 v_+(z)=v_-(z),\qquad b_r v_+'(z)=b_l v_-'(z)
\]
hold provided \(\alpha+\beta=1\) and \(\alpha-\beta=b_l/b_r\).
Since \(R_z\) commutes with free propagation, these conditions
continue to hold with \(v_\pm\) replaced by \(C_uv_\pm\).
Solving for \(\alpha,\beta\) and recalling that
\(b_l/b_r=e^{-2h_z}\) and \(R_z^2=\id\), we obtain
\begin{equation}\label{jump}
 \begin{aligned}
 v_+&=\frac{1+e^{-2h_z}}2v_-+\frac{1-e^{-2h_z}}2R_zv_-\\
    &=e^{-h_z}\exp(h_zR_z)v_-.
 \end{aligned}
\end{equation}
The continuation in~\eqref{jump} is a linear operator acting on the
whole free displacement. For several interfaces encountered from left
to right we compose these operators in increasing order of the sites.
The order of composition matters, since
\(R_zR_wv(y)=v(y+2(w-z))\).

\subsubsection{The continuation operator for BV impedances}\label{continue-bv}
Gibson \cite[Section~3]{G} studies ordered integrals for scattering
by regulated impedances. Vicente-Ben\'itez \cite[Sections~5--6]{V}
constructs transmutation operators for Sturm--Liouville equations in
impedance form on bounded intervals under Sobolev regularity
assumptions. We use an ordered reflection series to obtain an \(L^p\) bound
on the line under finite logarithmic variation, including for jump
impedances.
\par
Suppose that \(\mu=\tfrac12D\log b\) is a finite signed measure.
Multiplying \(b\) by a positive constant leaves \(H_b\) unchanged, so
we may normalise \(b(-\infty)=1\). Put
\[
 V=|\mu|(\R),\qquad \theta(y)=\mu((-\infty,y)).
\]
For \(z_1,\ldots,z_m\in\R\), denote their increasing rearrangement by
\(z_{(1)}\le\cdots\le z_{(m)}\). We define
\begin{equation}\label{ordered}
 (T_b v)(y)=e^{-\theta(y)}\left[
 v(y)+\sum_{m=1}^\infty\frac1{m!}
 \int_{(-\infty,y)^m}
 (R_{z_{(m)}}\cdots R_{z_{(1)}}v)(y)\dd\mu^{\otimes m}(z)\right].
\end{equation}
For a finitely supported measure this formula recovers precisely the
successive continuations in \eqref{jump}. Indeed, grouping together
repeated occurrences of each interface produces the factorials in the
corresponding exponential series.

The following lemma establishes both boundedness of the continuation
operator and its action on the differential operators. The flux
identity~\eqref{der} accounts for the transmission conditions at
jumps and supplies the operator identity~\eqref{inter} upon a second
differentiation.

\begin{lemma}[Continuation]\label{continuation}
For \(1\le p<\infty\) and any finite-dimensional normed space \(E\),
\begin{equation}\label{forward}
 \|T_b\|_{L^p(E)\to L^p(E)}\le e^{2V}.
\end{equation}
Moreover,
\begin{align}
 b(T_bv)'&=T_{1/b}(v') &&(v\in W^{1,p}(\R)),\label{der}\\
 H_bT_bv&=T_b(-v'') &&(v\in H^2(\R)).\label{inter}
\end{align}
\end{lemma}
\begin{proof}
Each product of reflections preserves the \(L^p(E)\) norm, being a
composition of translations and reflections. Restricting \(y\)
to \(y>z_{(m)}\) only decreases its norm. Thus Minkowski bounds
the series by \(e^V\sum_{m\ge0}V^m/m!=e^{2V}\).
For a jump, \(\p_yR_z=-R_z\p_y\) gives
\[
 b_r v_+'=e^{h_z}\exp(-h_zR_z)(b_lv_-').
\]
This is continuation for the reciprocal impedance. Iteration gives
\eqref{der} for steps, since continuity of \(T_bv\) precludes atoms
in its derivative.
\par
For a general impedance of bounded variation, approximate \(\mu\) by
finitely supported measures \(\mu_m=(\pi_m)_\#\mu\), where \(\pi_m\)
are nondecreasing, finite-valued maps converging pointwise to the
identity. Such maps may be obtained by truncation and rounding. In
particular, \(|\mu_m|(\R)\le|\mu|(\R)\). Let \(b_m\) denote the
corresponding normalised step impedances.
\par
In each term of \eqref{ordered}, pulling back the integration variables
by \(\pi_m\) preserves their order. The products of reflections converge
strongly on \(L^p\) by continuity of translations. The half-line
indicators converge almost everywhere, as do the exponential factors
away from the atoms of \(\mu\). Dominated convergence, together with
the summable bounds for \eqref{forward}, gives
\[
 T_{b_m}v\longrightarrow T_bv\quad\text{in }L^p(\R).
\]
Applying the same argument to \(-\mu\) gives
\[
 T_{1/b_m}v\longrightarrow T_{1/b}v\quad\text{in }L^p(\R).
\]
Since the \(b_m\) are uniformly bounded above and below and converge
almost everywhere to \(b\), the identity
\[
 (T_{b_m}v)'=b_m^{-1}T_{1/b_m}(v')
\]
passes to the limit in \(L^p\) for \(v\in W^{1,p}(\R)\), proving
\eqref{der}.
Apply \eqref{der} again with \(1/b\) in place of \(b\).
For \(v\in H^2\), both \(T_bv\) and its flux belong to \(H^1\), and
\(-b^{-1}\p_y T_{1/b}(v')=-T_b(v'')\). This proves \eqref{inter}
including the domain assertion.
\end{proof}

\subsubsection{Local recovery of free waves}\label{continue-local}
We now use Lemma~\ref{continuation} to construct the operator
\(\mathcal A\). Its boundedness only requires finite variation of the
medium through which the wave propagates. We select an observation
interval with small variation to ensure that the continuation there
is close to the identity.

\begin{proof}[Proof of Lemma~\ref{anchor}]
Put \(\nu=\tfrac14|D\log a|\). For \(|J|=\rho/2\), \eqref{windows} gives
\(\nu(J)\le 1/2+\tfrac14\log(\Lambda/\ell)\).
Partition \(J\) into sufficiently many equal subintervals. One open
subinterval \(J_0\) has mass at most \(1/20\) and length bounded below
in terms of \(\ell,\Lambda,\rho\). Take a continuity point in its middle
third as origin and \(0<r\le1\) with the same type of lower bound and
\(\Phi^{-1}([-r,r])\subset J_0\).
Since we shall consider propagation times of magnitude at most \(S\),
we retain the coefficient on the physical interval of radius
\((S+2)\sqrt{\Lambda}\) about the origin and extend it constantly on
either side by its interior traces. Covering this interval by intervals
of length \(\rho/2\) gives a bound for the total logarithmic variation
of the extended coefficient in terms of \(\ell,\Lambda,\rho,S\).
We use the travel-time coordinate of this extension, which agrees
with \(\Phi\) locally, and normalise its impedance so that \(b(0)=1\).
\par
On \(y>0\) apply \eqref{ordered} with \(\mu=\tfrac12D\log b\)
restricted to \((0,\infty)\). On \(y<0\) do the same for \(b(-y)\)
and \(g(-y)\), then reflect back. Denote this continuation by \(U\).
For \(\mathcal A g=(Ug)\circ\Phi\) in the extended coordinate,
the global \(L^p\) and \(L^2\) bounds follow from \eqref{forward}
and the bi-Lipschitz change of variables.
\par
For \(g\in H^2(\R)\), the two continuations have the same value and
flux at the origin. More precisely, in the original orientation,
\[
 (Ug)(0\pm)=g(0),\qquad (b(Ug)')(0\pm)=g'(0).
\]
Indeed, the variation of the logarithm of the impedance between zero
and \(y\) tends to zero as \(y\to0\). The higher-order terms in
\eqref{ordered} consequently tend to zero, and the corresponding
assertion for the flux follows from \eqref{der}.
The two half-line equations thus give \(H_bUg=U(-g'')\) globally.
Consequently, as operators from \(L^2(dy)\) to \(L^2(b\,dy)\),
the resolvents satisfy
\[
 (1+H_b)^{-1}U=U(1-\p_y^2)^{-1}.
\]
The spectral calculus then gives \(\cos(v\sqrt{H_b})U=UC_v\).
For \(|v|\le S\), finite propagation ensures that the cosine
evolution on the observation interval is unchanged when we replace
the extended coefficient by the original one. This proves~\eqref{ancint}.
\par
To prove~\eqref{ancclose}, we must check that the restriction of
\(Ug\) to \((-r,r)\) depends only on the values of \(g\) on that
interval. For \(0<y<r\) the sites in~\eqref{ordered} act in
decreasing order.
Reflection at \(z\) sends \(y\) to \(2z-y\), and reflection at the
next site \(w\le z\) maps \([2z-y,y]\) into \([2w-y,y]\). Thus only
data on \([-|y|,|y|]\) enter on either side. On each half the zeroth
term differs from the identity by at most \(e^{1/20}-1\) in norm.
The remaining terms contribute at most \(e^{1/20}(e^{1/20}-1)\)
by \eqref{forward} and its proof. Adding gives an error at most
\(2(e^{1/10}-1)<1/2\) times the local norm on every concentric
interval of radius at most \(r\).
\end{proof}

\section{Comparison of Fourier and spectral frequencies}\label{rectangles}
In Section~\ref{separated-proof}, the Euclidean local smoothing
estimate obtained by the Monge--Amp\`ere method, combined with the
transference estimate \eqref{localineq}, gave the spectrally
localised estimate \eqref{annular}. To obtain the estimate
\eqref{ls} for the full half-wave propagator, with the regularity
of the initial data measured in ordinary Sobolev spaces, we must
compare spectral and Fourier frequencies. We now prove
Proposition~\ref{bands}, which we used for this purpose in
Section~\ref{separated-proof}.
\par
Recall that \(K\) denotes the ordinary Fourier frequency scale of
the initial data \(f_K\), whereas \(R\) denotes the spectral scale
of \(P_R f_K\) relative to \(\sqrt L\).
For \(L=-\Delta\), the spectral cutoff \(\varphi(\sqrt L/R)\)
is simply the Fourier multiplier with symbol
\(\varphi(|\xi|/R)\), so only comparable scales contribute.
In the presence of variable coefficients, however, a function
localised at Fourier frequency \(K\) may have unbounded spectral
support, as the example at the beginning of Section~\ref{separated-proof} illustrates.
Even at the critical exponent \(p_c\), the bound \eqref{annular}
does not control the sum of all spectral pieces of \(f_K\).
We prove~\eqref{twoscales} for any \(h\) satisfying~\eqref{free}.
For the two choices of \(h\) in Section~\ref{separated-proof},
summation then gives
\[
 \sum_R\norm{e^{it\sqrt L}P_R f_K}_{L^p_{t,x}}
 \lesssim h(K)K^{\sigma_p}\norm{f_K}_p,
\]
with the regularity cost expressed in terms of the ordinary Fourier
scale \(K\).
\par
In Section~\ref{smooth-cutoffs} we establish the multiplier and
gradient estimates needed to treat the case \(R\le K\) and to
control the error arising from truncation of the half-wave kernel.
When \(R>K\), a gain of \(K/R\) in the annular estimate would
leave a factor of \(h(R)KR^{\sigma_p-1}\),
which is insufficient for summability when \(\sigma_p\ge1\).
In Section~\ref{rectangle-bounds} we decompose the frequencies
dual to the propagation variables into rectangles. This allows us to
retain the precise dependence of our estimates on the frequency
scales in each of the separated coordinate directions, rather than
on the radial frequency alone. The mixed derivative estimates then
provide a gain in each direction which compensates for the
contribution of the angular sectors meeting the rectangle. This gives
\(K^{\sigma_p}\) in place of \(R^{\sigma_p}\) in the annular bound
with the factor \(K/R\), allowing us to sum in \(R\).

\subsection{Smooth spectral cutoffs}\label{smooth-cutoffs}
Suppose \(K>R\). To obtain the factor \(R/K\) in
\eqref{twoscales}, we must estimate the contribution of data at
ordinary Fourier frequency \(K\) to a smooth spectral cutoff at the
lower scale \(R\). Let \(T=b(\sqrt L/R)\), where \(b\) is an even
Schwartz function. Since \(f_K\) is Fourier-localised to an annulus of radius
\(K\), we may write
\[
 f_K=K^{-1}\operatorname{div}G_K,
 \qquad
 \widehat G_K(\xi)=-\frac{iK\xi}{|\xi|^2}\widehat f_K(\xi).
\]
The multiplier defining \(G_K\), cut off smoothly to a slightly larger
annulus, has a kernel of uniformly bounded \(L^1\) norm by dilation. Hence
\(\norm{G_K}_p\lesssim\norm{f_K}_p\).
By duality and integration by parts, for a test function \(g\),
\[
 \begin{aligned}
 |\langle Tf_K,g\rangle|
 &=K^{-1}|\langle G_K,\nabla T^*g\rangle|\\
 &\le K^{-1}\norm{G_K}_p\norm{\nabla T^*g}_{p'}.
 \end{aligned}
\]
It therefore suffices to prove the gradient estimate
\[
 \norm{\nabla T^*g}_{p'}\lesssim_b R\norm g_{p'},
\]
which gives \(\norm{Tf_K}_p\lesssim_b (R/K)\norm{f_K}_p\).
\par
We also need an \(L^p\) multiplier bound to control the part of the
half-wave kernel outside the truncation region in Lemma~\ref{tails}.
Both bounds require only uniform ellipticity.

\subsubsection{Multiplier and gradient bounds}\label{smooth-gradient-bounds}
We record standard estimates for smooth spectral multipliers.
We give a proof using the finite propagation method
(see Sikora~\cite[Lemma~3]{Sikora}) to make explicit the dependence
on the ellipticity constants and the Schwartz seminorms of the
multiplier, including the gradient estimate on \(L^1\).
Neither separation nor bounded variation is needed in this argument:
the proof uses only uniform ellipticity of the real symmetric
divergence-form operator.
\begin{lemma}[Multiplier and gradient bounds]\label{cutoffs}
Let \(L\) be as in \eqref{operator}, with only the ellipticity
assumption. For even Schwartz \(b\), \(R>0\), \(2\le p\le\infty\) and
\(1\le q\le2\),
\begin{align}
 \|b(\sqrt L/R)\|_{p\to p}&\lesssim\mathcal N(b),\label{smoothrem}\\
 \|\nabla b(\sqrt L/R)\|_{q\to q}&\lesssim R\mathcal N(b),\label{gradmult}
\end{align}
where \(\mathcal N\) is a finite sum of Schwartz seminorms.
If \(\widehat g_K\) is supported in \(K/2\le|\xi|\le2K\), then
\begin{equation}\label{lowhigh}
 \|b(\sqrt L/R)g_K\|_p\lesssim_b\frac RK\|g_K\|_p.
\end{equation}
\end{lemma}
\begin{proof}
We establish the multiplier and gradient bounds at \(p=\infty\)
and \(q=1\), respectively, and interpolate with the \(L^2\) bounds.
For the endpoint estimates we combine heat semigroup smoothing
with finite propagation for the wave equation.
The quadratic form is Markovian, so the heat semigroup is
contractive on \(L^1\). Nash's inequality for \(v=e^{-tL}v_0\)
then gives
\(-\p_t\|v\|_2^2\gtrsim\|v\|_2^{2+4/n}\|v_0\|_1^{-4/n}\).
Integration gives \(\|e^{-tL}\|_{1\to2}\lesssim t^{-n/4}\).
The Laplace integral for powers and duality give
\[
 \|(1+L/R^2)^{-k}\|_{1\to2}+
 \|(1+L/R^2)^{-k}\|_{2\to\infty}\lesssim R^{n/2},\qquad k>n/4.
\]
\par
By evenness and Fourier inversion,
\[
 b(\sqrt L/R)=\frac1{2\pi}\int_{\R}
 \widehat b(t)\cos(t\sqrt L/R)\,dt.
\]
To localise in space, split \(\widehat b\) by a smooth even
inhomogeneous dyadic partition into \(\widehat b_l\) supported in
\(|t|\le2^{l+1}\), \(l\ge0\). For \(l\ge1\) these cutoffs are
supported where \(|t|\asymp2^l\).
Integration by parts bounds \((1+s^2)^{k+1}|b_l(s)|\) by
\(C_N2^{-Nl}\mathcal N_N(b)\) for fixed integral \(k>n/4\).
Put \(T_l=b_l(\sqrt L/R)\), \(S_R=(1+L/R^2)^{-k}\) and
\(M_l=(1+L/R^2)^k T_l\). By the spectral theorem and the form estimate
\(\|\nabla v\|_2\lesssim\|\sqrt L v\|_2\), we have
\(\|M_l\|_{2\to2}+R^{-1}\|\nabla M_l\|_{2\to2}
\lesssim_N 2^{-Nl}\mathcal N_N(b)\).
Using \(T_l=S_RM_l=M_lS_R\), we estimate \(T_l\) via
\(S_R:L^2\to L^\infty\) and \(\nabla T_l=(\nabla M_l)S_R\)
via \(S_R:L^1\to L^2\). Thus
\[
 \|T_l\|_{2\to\infty}+R^{-1}\|\nabla T_l\|_{1\to2}
 \lesssim_N R^{n/2}2^{-Nl}\mathcal N_N(b).
\]
On a cube \(Q\) of side \(2^l/R\), both operators use only data on a
fixed dilate \(CQ\), by cosine inversion and finite propagation.
Cauchy--Schwarz on the input for \(T_l\) and on the output for the
gradient introduces factors \(|CQ|^{1/2}\) and \(|Q|^{1/2}\),
respectively. Since
\[
 R^{n/2}|Q|^{1/2}
 =R^{n/2}(2^l/R)^{n/2}=2^{ln/2},
\]
and \(|CQ|\asymp|Q|\), we obtain
\[
 \|T_l f\|_{L^\infty(Q)}\lesssim d_l\|f\|_{L^\infty(CQ)},\qquad
 \|\nabla T_l f\|_{L^1(Q)}\lesssim R d_l\|f\|_{L^1(CQ)},
 \quad d_l=2^{(n/2-N)l}\mathcal N_N(b).
\]
Tile by these cubes, use bounded overlap and sum in \(l\) with \(N>n/2\).
Interpolation with the \(L^2\) estimates from the form and spectral
theorem proves \eqref{smoothrem} and \eqref{gradmult}.
\par
For \eqref{lowhigh}, apply \eqref{gradmult} to the adjoint at
\(q=p'\) and use the duality calculation at the beginning of
Section~\ref{smooth-cutoffs} with \(f_K\) replaced by \(g_K\).
\end{proof}

\subsubsection{Truncation of the half-wave kernel}\label{half-wave-truncation}
We now prove Lemma~\ref{tails}, stated in
Section~\ref{transference-proof}, which allows us to apply the
two-sided transference theorem to the frequency-localised half-wave
propagator. Recall that the associated Euclidean multiplier and its
convolution kernel are given by
\[
 m_{t,R}(\xi)=e^{it|\xi|}\varphi(|\xi|/R),
 \qquad K_{t,R}=\mathcal F^{-1}m_{t,R}.
\]
We wish to truncate \(K_{t,R}\) outside a fixed ball in the
propagation variables. We must control the resulting error both in
the \(L^1\) norm of the Euclidean kernel and in the \(L^p\) operator
norm of the corresponding spectral multiplier. The first estimate
follows from nonstationary phase, and the second from the multiplier
bound \eqref{smoothrem}.

\begin{proof}[Proof of Lemma~\ref{tails}]
By the change of variables \(\xi=R\eta\), we have
\[
 K_{t,R}(u)=\frac{R^n}{(2\pi)^n}\int e^{iR(u\cdot\eta+t|\eta|)}
 \varphi(|\eta|)\,d\eta.
\]
The phase \(\Phi_u(\eta)=u\cdot\eta+t|\eta|\) has gradient
\[
 \nabla_\eta\Phi_u(\eta)=u+t\frac{\eta}{|\eta|}.
\]
A stationary point can therefore occur only when \(|u|=t\), which
accounts for the concentration of the kernel near the sphere of radius
\(t\) in the propagation variables. Since \(t\in[1,2]\), all these
spheres lie in a fixed ball, outside which we can use nonstationary
phase uniformly in \(t\).
\par
Choose a smooth radial cutoff \(\psi\) equal to one on the ball of radius
three and supported in the ball of radius four. Write
\[
 K_{t,R}=K_0+K_1,\qquad K_0=\psi K_{t,R},\qquad K_1=(1-\psi)K_{t,R}.
\]
On the support of \(1-\psi\),
\[
 |\nabla_\eta\Phi_u(\eta)|\ge |u|-2\gtrsim 1+|u|.
\]
Integrating by parts with the vector field
\(\nabla_\eta\Phi_u\cdot\nabla_\eta/(iR|\nabla_\eta\Phi_u|^2)\)
gains a factor of \(R^{-1}(1+|u|)^{-1}\) at each step. Repeating this
on the fixed annulus supporting \(\varphi(|\eta|)\), sufficiently many
times to absorb the prefactor \(R^n\) and the powers of \(R\) arising
from differentiation in \(u\), gives
\[
 \sup_{t\in I}\sup_{u\in\R^n}
 (1+|u|)^M|\p_u^\alpha K_1(u)|\lesssim_{M,\alpha,N}R^{-N}
\]
for every \(M,\alpha\) and \(N\). In particular,
\(\sup_{t\in I}\|K_1\|_1\lesssim_N R^{-N}\).
\par
Since \(K_0\) and \(K_1\) are radial, write
\(\widehat K_j(\xi)=b_j(|\xi|)\), \(j=0,1\). The rapid decay of
\(K_1\) and its derivatives gives an \(O(R^{-N})\) bound in every
fixed Schwartz seminorm for every \(N\). By continuity of the Fourier
transform on Schwartz space and restriction to a line, the same
bounds hold for the even extension of \(b_1\).
\par
We can now use the multiplier estimate of Lemma~\ref{cutoffs} to
convert these bounds on the scalar multiplier into an operator norm
estimate for the rough elliptic operator. Indeed, the spectral calculus
gives
\[
 A_{t,R}=(b_0+b_1)(\sqrt L),\qquad B_{K_0}=b_0(\sqrt L).
\]
Applying \eqref{smoothrem} at unit scale, we obtain
\[
 \|A_{t,R}-B_{K_0}\|_{p\to p}
 =\|b_1(\sqrt L)\|_{p\to p}
 \lesssim\mathcal N(b_1)\lesssim_N R^{-N}.
\]
Continuity of \(K_0\) in \(L^1\) follows from the integral formula
and its compact support.
\end{proof}

\subsection{Rectangles in the propagation variables}\label{rectangle-bounds}
We now consider the case \(R>K\). Recall that the transference
estimate \eqref{localineq} allows us to work with the Euclidean
half-wave propagator in the propagation variables \(u\).
Throughout this subsection \(\xi\) denotes the Fourier variable
dual to \(u\). Recall that
\[
 F_{f_K}(u,x)=\chi(u)\prod_{j=1}^n
 \cos(u_j\sqrt{L_j})f_K(x).
\]
By \eqref{mixed} and Bernstein's inequality, for
\(A\subseteq\{1,\ldots,n\}\) we have
\[
 \norm{\p_{u,A}F_{f_K}}_{L^p_{u,x}}
 \lesssim K^{|A|}\norm{f_K}_p,
 \qquad \p_{u,A}=\prod_{j\in A}\p_{u_j}.
\]
The separation of the coefficients allows us to control one
differentiation in each of several distinct coordinate directions
without requiring higher regularity of the individual coefficient
profiles. Lemma~\ref{recovercube} does not give corresponding
estimates for repeated differentiation in a single direction.
To exploit the mixed derivative estimates, we must therefore
retain the individual frequency scales dual to the propagation
variables.
\par
Localisation to an annulus of radius \(R\) tells us that at least one
propagation frequency has magnitude comparable to \(R\), while the
remaining frequencies may be considerably smaller. For instance, when \(K\ll R\) we may
have
\[
 |\xi_1|\asymp R,\qquad |\xi_j|\lesssim K,\quad j=2,\ldots,n.
\]
In this case, recovering a derivative in \(u_1\) gives a gain of
\(K/R\), while the small transverse frequencies restrict the
number of angular sectors that contribute to the local smoothing
estimate. More generally, by localising the frequencies in each
propagation variable at an individual scale \(B_j\), we can recover
a factor of \(K/B_j\) whenever \(B_j>K\). We therefore need a local
smoothing estimate that retains the dependence on the transverse
widths of the rectangle.

\subsubsection{Local smoothing on frequency rectangles}\label{rectangle-local-smoothing}
We first explain the choice of angular aperture in the
decomposition of the annulus. If \(\nu\) is the unit vector along
the central direction of a sector of aperture \(\delta\), then on that sector
\[
 |\xi|-\xi\cdot\nu
 =|\xi|\big(1-\cos\angle(\xi,\nu)\big)=O(R\delta^2).
\]
Thus, for \(t\in I\), the phase \(t|\xi|\) differs from the linear
phase \(t\xi\cdot\nu\) by a bounded amount when
\(\delta=R^{-1/2}\). Such a sector has transverse width of order
\(\sqrt R\). The half-wave multiplier localised to such a sector
has a kernel of uniformly bounded \(L^1\) norm, as we show below.
The number of sectors meeting a rectangle depends on its transverse widths.
\par
For \(2\le p<\infty\), \(R\ge2\), put
\(\theta_p=\max\{0,1-p_c/p\}\), so \(\sigma_p=(n-1)\theta_p/2\).
Let \(h\) be as in Proposition~\ref{bands}.

\begin{lemma}[Rectangular local smoothing estimate]\label{rect}
Let \(P\) be a product of smooth one-dimensional Fourier cutoffs
supported in
\[
 |\xi_j|\le CB_j,\qquad j=1,\ldots,n,
\]
obtained by dilation from a bounded family of smooth compactly
supported functions.
\par
Let
\[
 m_{t,R}(\xi)=e^{it|\xi|}\varphi(|\xi|/R),
\]
and decompose \(m_{t,R}\) by a fixed smooth homogeneous partition of
unity into \(n\) symbols \(m_{t,R,i}\), supported where
\(|\xi_i|\gtrsim R\). Then
\begin{equation}\label{box}
 \norm{m_{t,R,i}(D_u)Pg}_{L^p(I\times\R^n)}
 \lesssim h(R)\prod_{j\ne i}
 \left(1+\frac{B_j}{\sqrt R}\right)^{\theta_p}\norm g_p.
\end{equation}
\end{lemma}
When all \(B_j\asymp R\), the product in \eqref{box} is of order
\(R^{(n-1)\theta_p/2}=R^{\sigma_p}\), giving the usual annular
estimate. For \(p>p_c\), decreasing a transverse width \(B_j\)
reduces the corresponding factor in \eqref{box}.
\begin{proof}
At \(p=p_c\), the estimate follows from \eqref{free}. Indeed, after
inserting a smooth annular cutoff equal to one on the radial support
of \(m_{t,R}\), both the angular cutoff and the product multiplier
\(P\) have uniformly bounded \(L^1\) kernels. The \(L^2\) estimate
follows from Plancherel's theorem and integration over \(I\).
Interpolating the two estimates gives \eqref{box} for
\(2\le p\le p_c\).
\par
For the \(L^\infty\) bound, fix the sign of \(\xi_i\) and partition the
slopes \((\xi_j/\xi_i)_{j\ne i}\) into smooth boxes of side
\(R^{-1/2}\). Since \(|\xi_i|\gtrsim R\) and \(|\xi_j|\lesssim B_j\),
the \(j\)-th slope ranges over an interval of length \(O(B_j/R)\).
Hence at most
\[
 C\prod_{j\ne i}\left(1+\frac{B_j/R}{R^{-1/2}}\right)
 =C\prod_{j\ne i}\left(1+\frac{B_j}{\sqrt R}\right)
\]
sectors meet the rectangle. To estimate the kernel of a sector
centred at the slope \(\omega\in\R^{n-1}\), rescale the longitudinal
coordinate by \(R\) and the deviations from its central ray by
\(\sqrt R\), using the linear change of variables
\[
 \xi_i=Rv,\qquad
 \xi_j=R\omega_jv+\sqrt R\,z_j,\quad j\ne i.
\]
The annular and dominant-coordinate cutoffs ensure
\(|v|\asymp1\) and \(|\omega|\lesssim1\). Moreover,
\[
 \sqrt R\left(\frac{\xi_j}{\xi_i}-\omega_j\right)=\frac{z_j}{v}.
\]
The angular sector cutoff therefore restricts \(|z|\lesssim1\).
Writing \(\epsilon=\operatorname{sgn}v\), we have
\[
 |\xi|=\epsilon Rv\sqrt{1+|\omega|^2}
 +\epsilon\sqrt R\,\frac{\omega\cdot z}{\sqrt{1+|\omega|^2}}
 +E(v,z).
\]
To see that the remainder and its derivatives are uniformly bounded,
put \(q(w)=\sqrt{1+|w|^2}\) and apply Taylor's formula to
\(R|v|q(\omega+z/(\sqrt R\,v))\). The integral remainder is
\[
 E(v,z)=\frac{1}{|v|}\int_0^1(1-s)
 \left\langle D^2q\left(\omega+\frac{sz}{\sqrt R\,v}\right)z,z\right\rangle\,ds.
\]
Since \(|v|\asymp1\), \(|z|\lesssim1\) and \(|\omega|\lesssim1\),
this expression and its derivatives of every fixed order are
bounded independently of \(R\).
\par
Multiplying a Fourier multiplier by \(e^{it\ell(v,z)}\) for a
real linear form \(\ell\) translates its convolution kernel and
preserves the \(L^1\) norm. We may therefore remove the two linear
terms in the phase. In the rescaled coordinates the sector cutoff
is a smooth function of \(z/v\), while the radial and
dominant-coordinate cutoffs are smooth functions of
\(\xi/R\). Thus all the cutoffs in the sector multiplier have
uniformly bounded derivatives on its fixed compact support.
Together with the estimates for \(E\), this gives uniform
bounds on the derivatives of the remaining multiplier.
Its kernel has uniformly bounded \(L^1\) norm by Fourier inversion and
integration by parts. The linear change of frequency variables also
preserves the \(L^1\) norm of the kernel, since the determinant factor
in the kernel cancels the Jacobian in the integral of its absolute value.
\par
We compose the sector operator with \(P\), whose convolution kernel
already has uniformly bounded \(L^1\) norm. This avoids differentiating
the rectangular cutoff in the rescaled sector variables: when
\(B_j<\sqrt R\), a derivative in \(z_j\) acting on the \(j\)-th
cutoff may cost a factor of \(\sqrt R/B_j\).
Summing over the sectors gives the \(L^\infty\) bound with the
sector count above. For \(p>p_c\), interpolation with the estimate at
\(p=p_c\), using \(1/p=(1-\theta_p)/p_c\), gives the sector factor
to the power \(\theta_p\) and a factor of \(h(R)^{1-\theta_p}\le h(R)\).
This proves \eqref{box}.
\end{proof}

\subsubsection{Estimates at high spectral frequencies}\label{high-spectral-frequency}
We now combine the mixed derivative estimates of
Lemma~\ref{recovercube} with the rectangular local smoothing
estimate of Lemma~\ref{rect} to obtain the desired factor
\((K/R)K^{\sigma_p}\) when \(R>K\). For \(R\le K\) we retain the
unrestricted annular bound and subsequently obtain the additional
factor \(R/K\) in Section~\ref{comparison-frequency-proof} using the
spectral gradient estimates. Only an upper bound on the ordinary
frequencies of \(f_K\) is needed in the following proposition,
a condition we use for rough densities in
Section~\ref{section:density}.
\begin{samepage}
\begin{proposition}[Off-diagonal estimate for Fourier-localised data]\label{offdiag}
Suppose that \eqref{windows} holds and let \(2\le p<\infty\).
Let \(f_K\) be a Schwartz function with ordinary Fourier support
in the ball of radius \(2K\), where \(K\ge1\). Then, for \(R\ge2\),
\begin{equation}\label{offdiagbound}
 \norm{A_{t,R}f_K}_{L^p(I\times\R^n)}
 \lesssim h(R)
 \begin{cases}
 R^{\sigma_p}\norm{f_K}_p,&R\le K,\\[4pt]
 \displaystyle\frac KR K^{\sigma_p}\norm{f_K}_p,&R>K.
 \end{cases}
\end{equation}
\end{proposition}
\end{samepage}
\begin{proof}
We retain the decomposition \(m_{t,R}=\sum_{i=1}^n m_{t,R,i}\) of
Lemma~\ref{rect} into regions where \(|\xi_i|\asymp R\).
For \(R\gg K\) this identifies the coordinate in which we recover
the factor \(K/R\). The finer angular decomposition into sectors of
aperture \(R^{-1/2}\) enters through the product of transverse
sector factors in \eqref{box}.
\par
Choose a product low-pass cutoff with \(B_j\asymp R\) for all
\(j\), equal to one on the radial support of \(m_{t,R}\). Applying
\eqref{box} for each dominant coordinate and using the bound
\(\|F_f\|_{L^p_{u,x}}\lesssim\|f\|_p\) of Lemma~\ref{recovercube},
the transference estimate \eqref{localineq} gives
\[
 \|A_{t,R}f\|_{L^p_{t,x}}\lesssim h(R)R^{\sigma_p}\|f\|_p
\]
for arbitrary data. No mixed derivatives are needed in this step.
This gives the first bound in \eqref{offdiagbound}, and also the
second when \(K<R\le C_0K\) for any fixed \(C_0\), since \(K/R\)
is bounded below and \(K^{\sigma_p}\asymp R^{\sigma_p}\).
\par
Fix \(C_0\) sufficiently large. For \(R>C_0K\) take a low-pass
cutoff at \(B_j=K\) and smooth dyadic bands \(B_j=2^\ell K\),
\(\ell\ge1\), in each propagation variable. Write these cutoffs
as \(\beta_{B_j}(\xi_j)\), with \(\beta_K(s)=\beta_0(s/K)\)
and \(\beta_{B_j}(s)=\beta(s/B_j)\) for \(B_j>K\), where
\(\beta_0,\beta\) are smooth and compactly supported, with
\(\beta\) supported away from zero. Choose them to form a partition
of unity in each variable. The product Fourier cutoff \(P_B\),
for \(B=(B_1,\ldots,B_n)\), is then given by
\[
 \widehat{P_Bg}(\xi)=\prod_{j=1}^n\beta_{B_j}(\xi_j)\widehat g(\xi),
\]
where the Fourier transform is taken in \(u\).
Let \(E=\{j:B_j>K\}\) be the set of directions localised to bands
above the scale of the initial data. By \eqref{mixed} and Bernstein's inequality,
\[
 \norm{\p_{u,E}F_{f_K}}_{L^p_{u,x}}
 \lesssim K^{|E|}\norm{f_K}_p.
\]
For each \(j\in E\), the support of \(\beta_{B_j}\) lies away from
zero. We may therefore recover a derivative in \(u_j\) by factoring
the multiplier as
\[
 \beta_{B_j}(\xi_j)
 =\frac{1}{B_j}\gamma(\xi_j/B_j)(i\xi_j),
 \qquad \gamma(s)=\frac{\beta(s)}{is}.
\]
Since \(\gamma\) is smooth and compactly supported, the multiplier
\(B_j^{-1}\gamma(\xi_j/B_j)\) has a convolution kernel of
\(L^1\) norm \(O(B_j^{-1})\) by dilation. The low-pass cutoff
has a uniformly bounded \(L^1\) kernel. Applying these bounds in
each direction yields
\begin{equation}\label{productgain}
 \norm{P_BF_{f_K}}_{L^p_{u,x}}
 \lesssim\prod_{j\in E}\frac K{B_j}\norm{f_K}_p.
\end{equation}
\par
For a contributing rectangle, every coordinate localised to a
dyadic band satisfies \(B_j\asymp|\xi_j|\lesssim R\) on the
annular support of the multiplier. Since \(K<R\), the low-pass
scales also satisfy \(B_j\lesssim R\). On the support of
\(m_{t,R,i}P_B\) we have \(|\xi_i|\asymp R\); for \(C_0\)
sufficiently large the \(i\)-th coordinate cannot lie in the
low-pass band, so \(B_i\asymp R\) and \(i\in E\).
The derivative in this direction gives the factor \(K/R\).
Each transverse direction
\(j\ne i\) contributes a sector factor
\((1+B_j/\sqrt R)^{\theta_p}\) in \eqref{box} and a gain
\(K/B_j\) in \eqref{productgain}, with the convention that
\(K/B_j=1\) when \(B_j=K\).
We wish to combine these factors so that the loss from the angular
sectors depends only on \(K\), while retaining decay in the
frequencies \(B_j>K\) sufficient to sum over the rectangles.
Since \(1\le K\le B_j\lesssim R\), we have
\(1+B_j/\sqrt R\lesssim\sqrt{B_j}\). It follows that
\[
 (1+B_j/\sqrt R)^{\theta_p}\frac K{B_j}
 \lesssim B_j^{\theta_p/2}\frac K{B_j}
 =K^{\theta_p/2}\left(\frac K{B_j}\right)^{1-\theta_p/2}.
\]
The \(n-1\) transverse directions thus contribute the factor
\(K^{(n-1)\theta_p/2}=K^{\sigma_p}\) and leave geometric
decay in each \(B_j>K\).
Applying Lemma~\ref{rect} for each fixed \(x\), with slightly enlarged
cutoffs equal to one on the support of \(P_B\), we obtain
\[
 \begin{aligned}
 &\|m_{t,R,i}(D_u)P_BF_{f_K}\|_{L^p_{t,u,x}}\\
 &\qquad\lesssim h(R)\frac KR K^{\sigma_p}
 \prod_{j\in E\setminus\{i\}}
 \left(\frac K{B_j}\right)^{1-\theta_p/2}
 \|f_K\|_p.
 \end{aligned}
\]
For each \(i\) there are only boundedly many choices of \(B_i\),
since \(B_i\asymp R\). In each transverse direction the sum is bounded by
\[
 \sum_{\ell=0}^{\infty}2^{-\ell(1-\theta_p/2)}\lesssim 1,
\]
since \(1-\theta_p/2\ge1/2\). Summing over the rectangles and over
\(i=1,\ldots,n\) by the triangle inequality therefore gives
\[
 \|e^{it|D_u|}\varphi(|D_u|/R)F_{f_K}\|_{L^p_{t,u,x}}
 \lesssim h(R)\frac KR K^{\sigma_p}\|f_K\|_p.
\]
Applying \eqref{localineq} and absorbing the error
\(R^{-N}\|f_K\|_p\), since \(R^{-N}\le K/R\) for \(N\ge1\),
proves the second bound in \eqref{offdiagbound}.
\end{proof}

\subsubsection{Completion of the frequency comparison}\label{comparison-frequency-proof}
For \(R>K\), Proposition~\ref{offdiag} gives the required estimate
in Proposition~\ref{bands}. It remains to use the multiplier and
gradient bounds of Section~\ref{smooth-cutoffs} to obtain the gain
\(R/K\) when \(R\le K\), including at spectral scale one.

\begin{proof}[Proof of Proposition~\ref{bands}]
Suppose \(1<R\le K\). Let \(\widetilde P_R\) be a smooth even
spectral cutoff at scale \(R\), equal to one on the spectral
support of \(P_R\). Then
\[
 e^{it\sqrt L}P_R f_K=e^{it\sqrt L}P_R\widetilde P_R f_K.
\]
Applying the unrestricted annular bound from Proposition~\ref{offdiag}
and the multiplier estimate \eqref{lowhigh}, we obtain
\[
 \begin{aligned}
 \norm{e^{it\sqrt L}P_R f_K}_{L^p_{t,x}}
 &\lesssim h(R)R^{\sigma_p}\norm{\widetilde P_R f_K}_p\\
 &\lesssim h(R)R^{\sigma_p}\frac RK\norm{f_K}_p.
 \end{aligned}
\]
This proves \eqref{twoscales} for \(1<R\le K\).
\par
At the inhomogeneous scale \(R=1\), write \(P_1=\zeta(\sqrt L)\),
where \(\zeta\) is smooth, even and compactly supported. The even
extension of the symbol of \(e^{it\sqrt L}P_1\) is
\(e^{it|\lambda|}\zeta(\lambda)\), which need not be differentiable
at zero. To apply the smooth multiplier estimate \eqref{smoothrem},
write
\[
 e^{it|\lambda|}\zeta(\lambda)
 =\zeta(\lambda)+(e^{it|\lambda|}-1)\zeta(\lambda).
\]
The first term is covered by \eqref{smoothrem}. The second vanishes
at least to first order at zero. Choose a smooth even annular cutoff
\(\eta\) with \(\sum_{r}\eta(\lambda/r)=1\) for \(\lambda\ne0\),
where the sum runs over dyadic radii. Then the second term is the sum
of \(b_{t,r}(\lambda/r)\), with \(r\lesssim1\), where
\[
 b_{t,r}(s)=\eta(s)(e^{itr|s|}-1)\zeta(rs).
\]
On the fixed annulus supporting \(\eta\), we have
\[
 e^{itr|s|}-1=itr|s|\int_0^1 e^{i\tau tr|s|}\,d\tau.
\]
This expression and its derivatives of every fixed order are \(O(r)\),
uniformly in \(t\in I\). Hence the even Schwartz functions
\(b_{t,r}\) satisfy \(\mathcal N(b_{t,r})\lesssim r\).
Applying \eqref{smoothrem} to \(b_{t,r}(\sqrt L/r)\) and summing
the bounds over \(r\lesssim1\) proves that \(e^{it\sqrt L}P_1\)
is uniformly bounded on \(L^p\) for \(t\in I\).
For \(K>1\) we insert an enlarged smooth even spectral cutoff at
scale one as above and use \eqref{lowhigh} to gain \(1/K\).
At \(K=R=1\) no gain is required.
\par
The dependence on variation enters only through Lemma~\ref{cosine}
in the proof of Lemma~\ref{recovercube}. This completes the proof of
Proposition~\ref{bands}.
\end{proof}

\begin{remark}
In the Sobolev scale associated with \(L\) we need only sum over \(R\),
since \(P_R\) and \((1+L)^{-s/2}\) act on the same spectral variable.
This avoids the comparison with the Fourier frequency \(K\) used in
the proof of~\eqref{ls}. For \(R\ge2\) and \(\widetilde P_R\)
as above, \eqref{smoothrem} gives
\(\|\widetilde P_R(1+L)^{-s/2}\|_{p\to p}\lesssim_s R^{-s}\).
Taking \(h(R)=R^\e\) with \(0<\e<s-\sigma_p\) in
Proposition~\ref{offdiag} gives a summable bound
\(R^{\sigma_p+\e-s}\) on the resulting annular pieces.
Including the low frequency term, we obtain
\[
 \|e^{it\sqrt L}(1+L)^{-s/2}g\|_{L^p(I\times\R^n)}
 \lesssim_{p,s}\|g\|_p,\qquad 2\le p<\infty,\quad s>\sigma_p.
\]
\end{remark}

\section{Transmission through a stratified medium}\label{layerproof}
We now turn to the necessity of separation in the class of stratified
media of Theorem~\ref{layerthm}. Recall that when the tangential
coefficient \(b\) is constant, the local smoothing estimate follows
from Theorem~\ref{main}. When \(b\) is nonconstant, we must establish
Proposition~\ref{packets}: a fixed fraction of the initial squared
\(L^2\) norm of each incident packet remains near a common hyperplane
throughout a fixed time interval after transmission. For packets of
frequency \(R\) and initial width \(R^{-1/2}\), the mass is recovered
within distance \(O(R^{-1/2})\) of the plane.
\par
In Lemma~\ref{geometry} we first choose the incident directions so
that the directly transmitted rays from an open set of initial
positions lie in a common hyperplane. As in Section~\ref{refraction},
the construction depends on the coefficients inside the slab only
through integrals. Bounded measurable profiles therefore suffice
for this geometric argument.
\par
To recover mass near these rays we must account for internal
reflections with delays shorter than a packet width, since the
corresponding transmitted contributions may overlap and interfere
with the directly transmitted packet. It is here that we use bounded
variation. Approximating a BV layer by smooth ones would require
control of the approximation error uniformly on the growing
frequency scale of the packet. The two-interface example in
Section~\ref{packetaverage} shows that the packet-scale limit of the
transmission denominator is not uniform as the interfaces approach
one another. We keep the layer fixed and average its full
transmission coefficient over the normal frequencies of the incident
packet.

\subsection{Geometric construction of the outgoing plane}\label{outgoingplane}
We first construct the hyperplane and the family of incident directions
required in Proposition~\ref{packets}. As in Section~\ref{refraction}, we
fix the slope of the outgoing rays in one tangential direction while
varying the incident frequency in a second tangential direction. When
\(b\) is nonconstant, this variation allows us to control the
displacement of the rays in the first direction. We shall use this
freedom to arrange for rays emanating from an open set of initial
positions to lie in a common hyperplane after transmission.
\par
Write \(z\) for the normal coordinate and \(x\in\R^{n-1}\) for
the tangential coordinates. We use subscripts \(i,o\) for the constant
coefficients in the incident and outgoing media and put
\(w_i=\sqrt{a_i}\), \(w_o=\sqrt{a_o}\). Measuring normal distance in
travel time, we use the incident and outgoing coordinates
\[
 Y=(y,s),\quad s=z/w_i<0,\qquad
 X=(x,r),\quad r=(z-d)/w_o>0.
\]
\par
The frozen principal symbol of \(H\) in~\eqref{layerop}, in the physical
coordinates, is
\[
 a(z)\zeta^2+b(z)|\eta|^2,
\]
where \(\zeta\) is dual to \(z\) and \(\eta\) is dual to \(x\).
Let \(R\xi=R(\eta,q)\) be the incident frequency in the coordinates
\(Y\), with \(q>0\). Since the temporal and tangential frequencies
\(R\lambda\) and \(R\eta\) are conserved across the layer, the
positive normal frequency \(RP(z)\) in the physical coordinate
satisfies
\[
 \lambda^2=q^2+b_i|\eta|^2
          =a(z)P(z)^2+b(z)|\eta|^2.
\]
We also write \(Rh\) for the normal frequency in the outgoing
coordinate \(r\). Thus
\begin{align*}
 \lambda&=(q^2+b_i|\eta|^2)^{1/2},&
 D(z)&=(\lambda^2-b(z)|\eta|^2)^{1/2},&
 h&=(\lambda^2-b_o|\eta|^2)^{1/2},\\
 P(z)&=D(z)/\sqrt{a(z)},&
 Z(z)&=\sqrt{a(z)}D(z),&
 \mathcal I(\xi)&=\int_0^d P(z)\,dz .
\end{align*}
Here \(R\mathcal I\) is the phase accumulated along the directly
transmitted ray in crossing the layer, and \(Z\) is the impedance
used in the transmission formula below.
\par
Fix a small closed convex neighbourhood of \((0,1)\) on which
\(q,h,\lambda\) and \(D(z)\) are bounded below by a positive constant,
uniformly in \(z\). We take the central frequencies in its interior.
On this patch all frequency derivatives of fixed order are uniformly bounded.
The outgoing frequency map \(F(\xi)=(\eta,h)\) has Jacobian \(q/h>0\).
Including the tangential Fourier phase and the time factor
\(e^{-itR\lambda}\) in the direct transmission term of
Lemma~\ref{spectrallayer} gives, after division by \(R\), the phase
\begin{equation}\label{rayphase}
 \phi(X,Y,t,\xi)= X\cdot F(\xi)-Y\cdot\xi+\mathcal I(\xi)-t\lambda .
\end{equation}
The stationary phase equations \(\nabla_\xi\phi=0\) determine the
centre \(X=X(Y,t,\xi)\) of the directly transmitted packet. Since
\(DF\) is invertible, we can solve these equations uniquely for \(X\).
Using \(h_q=q/h\) and \(\nabla_\eta h=(b_i-b_o)\eta/h\), and solving
first for \(r\), we obtain
\begin{equation}\label{rayeq}
 r=h\left(\frac{s}{q}+\frac t\lambda-\frac{\mathcal I_q}{q}\right),\qquad
 x=y-\mathcal I_\eta-r(b_i-b_o)\frac{\eta}{h}
                  +t b_i\frac{\eta}{\lambda}.
\end{equation}
For fixed \(Y,\xi\), differentiation in \(t\) gives the outgoing
velocity and the first tangential slope:
\[
 \frac{dX}{dt}=\frac{1}{\lambda}(b_o\eta,h),
 \qquad \frac{dx_1}{dr}=\frac{b_o\eta_1}{h}.
\]
The slope therefore depends only on the ratio \(\eta_1/h\);
we shall vary the remaining frequency components to prescribe the
intercept.

\begin{lemma}[Choice of incident directions]\label{geometry}
If \(b\) is nonconstant, there is a smooth choice \(\xi(Y)\) on a
closed incident box with interior for which all the outgoing lines
in \eqref{rayeq} lie in one hyperplane. Their centres remain in a
compact subset of \(r>0\) on a common compact interval \(J\subset(0,\infty)\)
of positive length.
\end{lemma}
\begin{proof}
By homogeneity take \(h=1\) and write \(\eta=(u,v,0,\ldots,0)\)
with \(u,v>0\) small. The outgoing slope in the first coordinate is
then \(b_o u\), which we keep fixed by fixing \(u\). The second
component \(v\), available since \(n\ge3\), is free to vary.
With \(U=u^2+v^2\), we have \(q^2=1+(b_o-b_i)U\) and
\(D^2=1+(b_o-b)U\). Eliminating \(t\) in \eqref{rayeq} and using
\[
 \mathcal I_q=\int_0^d\frac{q}{\sqrt a\,D}\,dz,\qquad
 \mathcal I_{\eta_1}=\int_0^d\frac{(b_i-b)u}{\sqrt a\,D}\,dz,
\]
we obtain
\[
 x_1-b_o u r=y_1-G(s,u,v),\qquad
 G=u\left(\frac{b_i s}{q}-\int_0^d\frac{b}{\sqrt a\,D}\,dz\right).
\]
The intercept of the outgoing ray is \(y_1-G(s,u,v)\).
To place all the outgoing rays in the plane \(x_1=b_o u r\),
we must choose \(v\) as a function of the incident position so that
\(y_1=G(s,u,v)\). For this we establish that \(G_v\ne0\) at some
incident position and frequency. We have
\[
 G_v=uv\left(\frac{s b_i(b_i-b_o)}{q^3}
          -\int_0^d\frac{b(b-b_o)}{\sqrt a\,D^3}\,dz\right).
\]
If \(b_i\ne b_o\), the expression in parentheses is affine in \(s\)
with nonzero slope. We can therefore choose \(s<0\) with \(G_v\ne0\).
\par
Suppose \(b_i=b_o=B\). The first term vanishes and the integral
may vanish at \(U=0\) by cancellation between regions where \(b>B\)
and \(b<B\). Its derivative with respect to \(U\) is
\[
 \frac32\int_0^d\frac{b(b-B)^2}{\sqrt a\,D^5}\,dz>0
\]
whenever \(b\) is nonconstant up to null sets. Thus in either case we
can find \(G_v\ne0\) arbitrarily close to normal incidence.
\par
Choose such \(s,u,v\) and set \(y_1=G(s,u,v)\). The implicit
function theorem, with \(u\) fixed, gives \(v\) as a smooth function
of \(s,y_1\) near this point. Restricting to a sufficiently small
closed incident box \(\mathcal B\) with nonempty interior in \(s<0\)
gives the required smooth choice \(\xi(Y)\) inside the frequency patch.
For every \(Y\in\mathcal B\) the entire outgoing line
\(X_Y(t)=X(Y,t,\xi(Y))\) lies in
\begin{equation}\label{commonplane}
 \Pi=\{X:x_1=b_o u r\}.
\end{equation}
Since \(dr/dt=h/\lambda\) is uniformly positive and \(\mathcal B\)
is compact, we can choose a compact time interval
\(J\subset(0,\infty)\) of positive length late enough that the
centres stay in a compact subset of \(r>0\) on \(J\).
\end{proof}
\par
\begin{figure}[htbp]%
\centering%
\definecolor{planeblue}{HTML}{20508B}%
\definecolor{planegreen}{HTML}{007964}%
\setlength{\unitlength}{1pt}%
\begin{picture}(420,192)%
\footnotesize%
% Exact rays for a=1, b_i=b_o=1, b=3 in 0<z<1, h=q=1, u=.25.
% (s,v,x_2 at exit)=(-.90,.06,.80),(-.73,.30,.23),
% (-.88,.46,-.37),(-.70,.56,-.96).
% Both panels use the same physical rays.
\put(116.00,183.00){\makebox(0,0){Three-dimensional rays}}%
\put(330.00,183.00){\makebox(0,0){Projection onto \((z,x_1)\)}}%
{\color{black!30}\linethickness{0.5pt}%
\qbezier(58.50,25.00)(87.47,60.08)(116.45,95.15)%
\qbezier(116.45,95.15)(116.45,126.65)(116.45,158.15)%
\qbezier(116.45,158.15)(87.47,123.08)(58.50,88.00)%
\qbezier(58.50,88.00)(58.50,56.50)(58.50,25.00)%
\qbezier(106.50,25.00)(135.47,60.08)(164.45,95.15)%
\qbezier(164.45,95.15)(164.45,126.65)(164.45,158.15)%
\qbezier(164.45,158.15)(135.47,123.08)(106.50,88.00)%
\qbezier(106.50,88.00)(106.50,56.50)(106.50,25.00)%
\color{black!16}%
\qbezier(58.50,25.00)(82.50,25.00)(106.50,25.00)%
\qbezier(116.45,95.15)(140.45,95.15)(164.45,95.15)%
\qbezier(116.45,158.15)(140.45,158.15)(164.45,158.15)%
\qbezier(58.50,88.00)(82.50,88.00)(106.50,88.00)%
}%
{\color{planeblue!16}\linethickness{0.36pt}%
\qbezier(145.56,124.78)(175.80,129.50)(206.04,134.23)%
\qbezier(148.32,128.13)(178.56,132.85)(208.80,137.58)%
\qbezier(151.09,131.48)(181.33,136.20)(211.57,140.93)%
\qbezier(153.86,134.83)(184.10,139.55)(214.34,144.28)%
\qbezier(156.62,138.18)(186.86,142.90)(217.10,147.63)%
\qbezier(159.39,141.53)(189.63,146.25)(219.87,150.98)%
\qbezier(162.16,144.88)(192.40,149.60)(222.64,154.33)%
\qbezier(154.89,123.32)(165.95,136.72)(177.02,150.11)%
\qbezier(166.98,125.21)(178.05,138.61)(189.12,152.00)%
\qbezier(179.08,127.10)(190.15,140.50)(201.21,153.89)%
\qbezier(191.17,128.99)(202.24,142.39)(213.31,155.78)%
\color{planeblue!65}%
\linethickness{.60pt}%
\qbezier(142.79,121.43)(173.03,126.16)(203.27,130.88)%
\qbezier(203.27,130.88)(214.34,144.28)(225.41,157.67)%
\qbezier(225.41,157.67)(195.17,152.95)(164.93,148.22)%
\qbezier(164.93,148.22)(153.86,134.83)(142.79,121.43)%
}%
{\color{planeblue}\linethickness{1.1pt}%
\qbezier(68.05,110.45)(89.91,114.14)(111.76,117.82)%
\qbezier(111.76,117.82)(136.68,131.01)(161.60,144.20)%
\qbezier(161.60,144.20)(190.74,149.11)(219.88,154.03)%
\qbezier(215.84,151.52)(217.86,152.77)(219.88,154.03)%
\qbezier(215.25,155.07)(217.56,154.55)(219.88,154.03)%
\put(68.05,110.45){\circle*{3.5}}%
}%
{\color{planegreen}\linethickness{1.1pt}%
\qbezier(60.81,90.25)(79.37,94.24)(97.93,98.24)%
\qbezier(97.93,98.24)(127.06,117.94)(156.19,137.65)%
\qbezier(156.19,137.65)(186.69,144.22)(217.21,150.78)%
\qbezier(213.28,148.10)(215.24,149.44)(217.21,150.78)%
\qbezier(212.52,151.62)(214.86,151.20)(217.21,150.78)%
\put(60.81,90.25){\circle*{3.5}}%
}%
{\color{planeblue}\linethickness{1.1pt}%
\qbezier(36.90,62.41)(59.94,68.03)(82.98,73.66)%
\qbezier(82.98,73.66)(116.73,102.20)(150.49,130.75)%
\qbezier(150.49,130.75)(181.91,138.42)(213.33,146.09)%
\qbezier(209.48,143.30)(211.41,144.70)(213.33,146.09)%
\qbezier(208.63,146.80)(210.98,146.45)(213.33,146.09)%
\put(36.90,62.41){\circle*{3.5}}%
}%
{\color{planegreen}\linethickness{1.1pt}%
\qbezier(27.49,30.19)(46.16,35.07)(64.82,39.95)%
\qbezier(64.82,39.95)(104.85,81.95)(144.88,123.96)%
\qbezier(144.88,123.96)(176.87,132.32)(208.86,140.69)%
\qbezier(205.06,137.83)(206.96,139.26)(208.86,140.69)%
\qbezier(204.15,141.32)(206.51,141.00)(208.86,140.69)%
\put(27.49,30.19){\circle*{3.5}}%
}%
{\color{black!70}\linethickness{0.6pt}%
\qbezier(19.00,126.00)(34.00,126.00)(49.00,126.00)%
\qbezier(44.60,124.20)(46.80,125.10)(49.00,126.00)%
\qbezier(44.60,127.80)(46.80,126.90)(49.00,126.00)%
\qbezier(19.00,126.00)(19.00,143.00)(19.00,160.00)%
\qbezier(20.80,155.60)(19.90,157.80)(19.00,160.00)%
\qbezier(17.20,155.60)(18.10,157.80)(19.00,160.00)%
\qbezier(19.00,126.00)(27.50,136.30)(36.00,146.60)%
\qbezier(34.59,142.06)(35.29,144.33)(36.00,146.60)%
\qbezier(31.81,144.35)(33.91,145.48)(36.00,146.60)%
}%
\put(53.00,126.00){\makebox(0,0)[l]{\(z\)}}%
\put(19.00,167.00){\makebox(0,0){\(x_1\)}}%
\put(42.00,151.00){\makebox(0,0)[l]{\(x_2\)}}%
\put(25.00,14.00){\makebox(0,0){\shortstack{Incident\\positions}}}%
\put(135.00,165.00){\makebox(0,0){\color{black!65}Stratified layer}}%
\put(222.00,166.00){\makebox(0,0){\color{planeblue}\(\Pi\)}}%
{\color{black!60}\linethickness{0.45pt}%
\qbezier(58.50,25.00)(58.50,21.50)(58.50,18.00)%
\qbezier(106.50,25.00)(106.50,21.50)(106.50,18.00)%
}%
\put(58.50,10.00){\makebox(0,0){\(z=0\)}}%
\put(106.50,10.00){\makebox(0,0){\(z=d\)}}%
\put(302,18){\color{planeblue!6}\rule{45pt}{140pt}}%
{\color{black!40}\linethickness{0.5pt}%
\qbezier(302.00,18.00)(302.00,88.00)(302.00,158.00)%
\qbezier(347.00,18.00)(347.00,88.00)(347.00,158.00)%
}%
{\color{black!70}\linethickness{0.6pt}%
\qbezier(253.00,18.00)(332.00,18.00)(411.00,18.00)%
\qbezier(406.60,16.20)(408.80,17.10)(411.00,18.00)%
\qbezier(406.60,19.80)(408.80,18.90)(411.00,18.00)%
\qbezier(253.00,18.00)(253.00,88.00)(253.00,158.00)%
\qbezier(254.80,153.60)(253.90,155.80)(253.00,158.00)%
\qbezier(251.20,153.60)(252.10,155.80)(253.00,158.00)%
}%
\put(415.00,18.00){\makebox(0,0)[l]{\(z\)}}%
\put(253.00,166.00){\makebox(0,0){\(x_1\)}}%
\put(302.00,10.00){\makebox(0,0){\(0\)}}%
\put(347.00,10.00){\makebox(0,0){\(d\)}}%
{\color{planeblue}\linethickness{1.2pt}%
\qbezier(261.50,67.28)(281.75,73.70)(302.00,80.11)%
\qbezier(302.00,80.11)(324.50,103.05)(347.00,126.00)%
\put(261.50,67.28){\circle*{3.5}}%
}%
{\color{planegreen}\linethickness{1.2pt}%
\qbezier(269.15,64.32)(285.57,69.52)(302.00,74.72)%
\qbezier(302.00,74.72)(324.50,100.36)(347.00,126.00)%
\put(269.15,64.32){\circle*{3.5}}%
}%
{\color{planeblue}\linethickness{1.2pt}%
\qbezier(262.40,49.86)(282.20,56.13)(302.00,62.40)%
\qbezier(302.00,62.40)(324.50,94.20)(347.00,126.00)%
\put(262.40,49.86){\circle*{3.5}}%
}%
{\color{planegreen}\linethickness{1.2pt}%
\qbezier(270.50,30.15)(286.25,35.13)(302.00,40.12)%
\qbezier(302.00,40.12)(324.50,83.06)(347.00,126.00)%
\put(270.50,30.15){\circle*{3.5}}%
}%
{\color{planeblue}\linethickness{1.4pt}%
\qbezier(347.00,126.00)(374.00,134.55)(401.00,143.10)%
\qbezier(397.35,140.06)(399.17,141.58)(401.00,143.10)%
\qbezier(396.26,143.49)(398.63,143.29)(401.00,143.10)%
}%
\put(380.00,156.00){\makebox(0,0){\color{planeblue}Common line}}%
\end{picture}
\caption{The same four rays, shown in three dimensions (left) and projected
onto the \((z,x_1)\)-plane (right), for \(a=1\), \(b=3\) in \(0<z<1\)
and \(b=1\) outside. The incident rays have distinct positions and the
same first outgoing slope \(u\). After transmission they all lie in
\(\Pi=\{x_1=u(z-1)\}\), and their projections coincide. The rays
need not coincide in the remaining tangential coordinate.}
\label{fig:outgoingplane}
\end{figure}
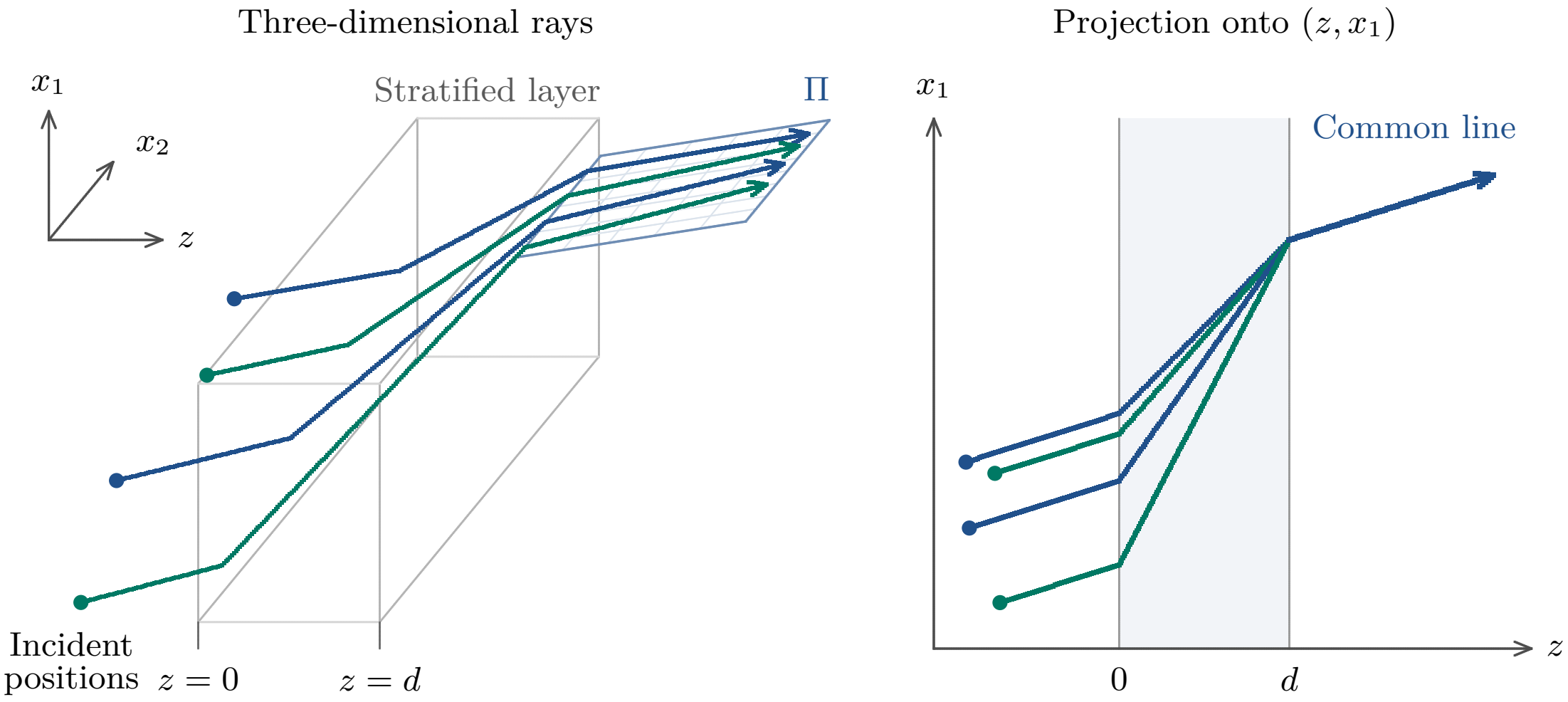

Figure~\ref{fig:outgoingplane} illustrates this construction for a
piecewise constant layer.

\subsection{The transmission coefficient and spectral measure}
Having constructed the family of directly transmitted rays in
Section~\ref{outgoingplane}, we now examine the transmitted wave. At each interface an
incident wave may be partially reflected and partially transmitted.
The contributions from repeated reflections inside the layer may
interfere with the directly transmitted wave. We derive a representation
of the transmission coefficient which includes these contributions and
which we shall use in Section~\ref{packetaverage} to study the
transmitted wave at the scale of an individual packet.

\subsubsection{Reduction to the normal equation}
Taking the Fourier transform in the tangential variables and fixing the
temporal frequency \(R\lambda\), we obtain the normal equation
\[
 -\frac{d}{dz}\left(a(z)\frac{df}{dz}\right)
       +R^2 b(z)|\eta|^2 f=R^2\lambda^2 f .
\]
Here \(f\) is the normal part of a solution at tangential frequency
\(R\eta\). Recall that \(P=D/\sqrt a\) and \(Z=\sqrt a\,D\).
At fixed \(\xi\) introduce the optical coordinate
\[
 l(z)=\int_0^z P(v)\,dv .
\]
Then \(d/dz=P(z)d/dl\), and hence \(a f_z=Z f_l\). Since
\(D^2/P=Z\), the normal equation reduces to
\[
 -\p_l(Z\p_l f)=R^2 Z f .
\]
The change of variable is bi-Lipschitz on the frequency patch, so this
reduction is valid also in the weak formulation. In a region of
constant impedance \(Z\), the local oscillation frequency in the
\(l\) coordinate is \(R\). The variation of the coefficients now enters
through the single function \(Z\) and through the change of coordinate.
\par
For transmission through discontinuities see Aktosun, Klaus and van
der Mee \cite[Proposition~2.1]{AKM}. Gibson \cite[Sections~4.1--4.2]{G2}
derives high-frequency asymptotics for piecewise absolutely
continuous impedances and studies the transmission coefficient
for absolutely continuous impedances. Our packet analysis uses
general BV impedances, including singular continuous variation.

\subsubsection{Transfer matrices and the transmission denominator}
Suppose first that the coefficients are step functions. In a region
where \(Z\) is constant, the normal equation has solutions
\[
 f(l)=A_+e^{iRl}+A_-e^{-iRl}.
\]
At a point in this region let \(V=(v_+,v_-)^{\mathsf T}\) be the column
of the right- and left-travelling wave amplitudes, multiplied by
\(\sqrt Z\). Thus
\[
 v_\pm=\frac12\left(\sqrt Z f\ \pm\
                          \frac{a f_z}{iR\sqrt Z}\right).
\]
These normalised amplitudes are convenient because the normal flux
\(\operatorname{Im}(a\bar f f_z)\) equals
\(R(|v_+|^2-|v_-|^2)\).
\par
\begin{figure}[htbp]
\centering
\definecolor{pathblue}{HTML}{20508B}
\definecolor{pathorange}{HTML}{A45210}
\setlength{\unitlength}{0.95pt}
\begin{picture}(370,167)%
\footnotesize%
\put(112,17){\color{black!5}\rule{80\unitlength}{137\unitlength}}%
{\color{black!42}\linethickness{.55pt}%
\qbezier(112.00,17.00)(112.00,85.50)(112.00,154.00)%
\qbezier(192.00,17.00)(192.00,85.50)(192.00,154.00)%
}%
{\color{black!75}\linethickness{.65pt}%
\qbezier(24.00,17.00)(186.50,17.00)(349.00,17.00)%
\qbezier(345.00,15.00)(347.00,16.00)(349.00,17.00)%
\qbezier(345.00,19.00)(347.00,18.00)(349.00,17.00)%
\qbezier(24.00,17.00)(24.00,84.00)(24.00,151.00)%
\qbezier(26.00,147.00)(25.00,149.00)(24.00,151.00)%
\qbezier(22.00,147.00)(23.00,149.00)(24.00,151.00)%
}%
\put(24.00,161.00){\makebox(0,0){\(t\)}}%
\put(357.00,17.00){\makebox(0,0){\(\tau\)}}%
\put(112.00,8.00){\makebox(0,0){\(0\)}}%
\put(192.00,8.00){\makebox(0,0){\(L_0\)}}%
\put(102.00,147.00){\makebox(0,0){\color{black!65}\(c\)}}%
\put(203.00,147.00){\makebox(0,0){\color{black!65}\(-c\)}}%
{\color{pathblue}\linethickness{1.30pt}%
\qbezier(47.00,24.00)(79.50,33.75)(112.00,43.50)%
\qbezier(112.00,43.50)(152.00,55.50)(192.00,67.50)%
\qbezier(192.00,67.50)(242.00,82.50)(292.00,97.50)%
\qbezier(287.84,93.96)(289.92,95.73)(292.00,97.50)%
\qbezier(286.58,98.17)(289.29,97.84)(292.00,97.50)%
\qbezier(165.84,57.36)(167.92,59.13)(170.00,60.90)%
\qbezier(164.58,61.57)(167.29,61.24)(170.00,60.90)%
}%
{\color{pathorange}\linethickness{1.30pt}%
\qbezier(192.00,67.50)(152.00,79.50)(112.00,91.50)%
\qbezier(117.42,92.17)(114.71,91.84)(112.00,91.50)%
\qbezier(116.16,87.96)(114.08,89.73)(112.00,91.50)%
\qbezier(112.00,91.50)(152.00,103.50)(192.00,115.50)%
\qbezier(187.84,111.96)(189.92,113.73)(192.00,115.50)%
\qbezier(186.58,116.17)(189.29,115.84)(192.00,115.50)%
\qbezier(192.00,115.50)(242.00,130.50)(292.00,145.50)%
\qbezier(287.84,141.96)(289.92,143.73)(292.00,145.50)%
\qbezier(286.58,146.17)(289.29,145.84)(292.00,145.50)%
}%
{\color{black!65}\linethickness{.50pt}%
\qbezier(296.00,97.50)(302.50,97.50)(309.00,97.50)%
\qbezier(296.00,145.50)(302.50,145.50)(309.00,145.50)%
\qbezier(305.00,97.50)(305.00,121.50)(305.00,145.50)%
\qbezier(303.40,100.50)(304.20,99.00)(305.00,97.50)%
\qbezier(306.60,100.50)(305.80,99.00)(305.00,97.50)%
\qbezier(306.60,142.50)(305.80,144.00)(305.00,145.50)%
\qbezier(303.40,142.50)(304.20,144.00)(305.00,145.50)%
}%
\put(319.00,121.50){\makebox(0,0)[l]{\(2L_0\)}}%
\put(67.00,55.00){\makebox(0,0){\color{pathblue}Incident}}%
\put(250.00,49.00){\makebox(0,0){\color{pathblue}Direct transmission}}%
\put(248.00,110.00){\makebox(0,0){\color{pathorange}One round trip}}%
\end{picture}
\caption{Two transmission histories at normal incidence for a layer
with opposite jumps \(c,-c\) in \(\frac12\log Z\), using the
normal travel-time coordinate \(\tau(z)=\int_0^z a(v)^{-1/2}\,dv\).
Both histories share the blue path until the second interface. The
orange continuation adds a round trip and hence a delay of \(2L_0\)
at a fixed outgoing position, where \(L_0\) is the travel time between
the interfaces.}
\label{fig:transmissionhistories}
\end{figure}
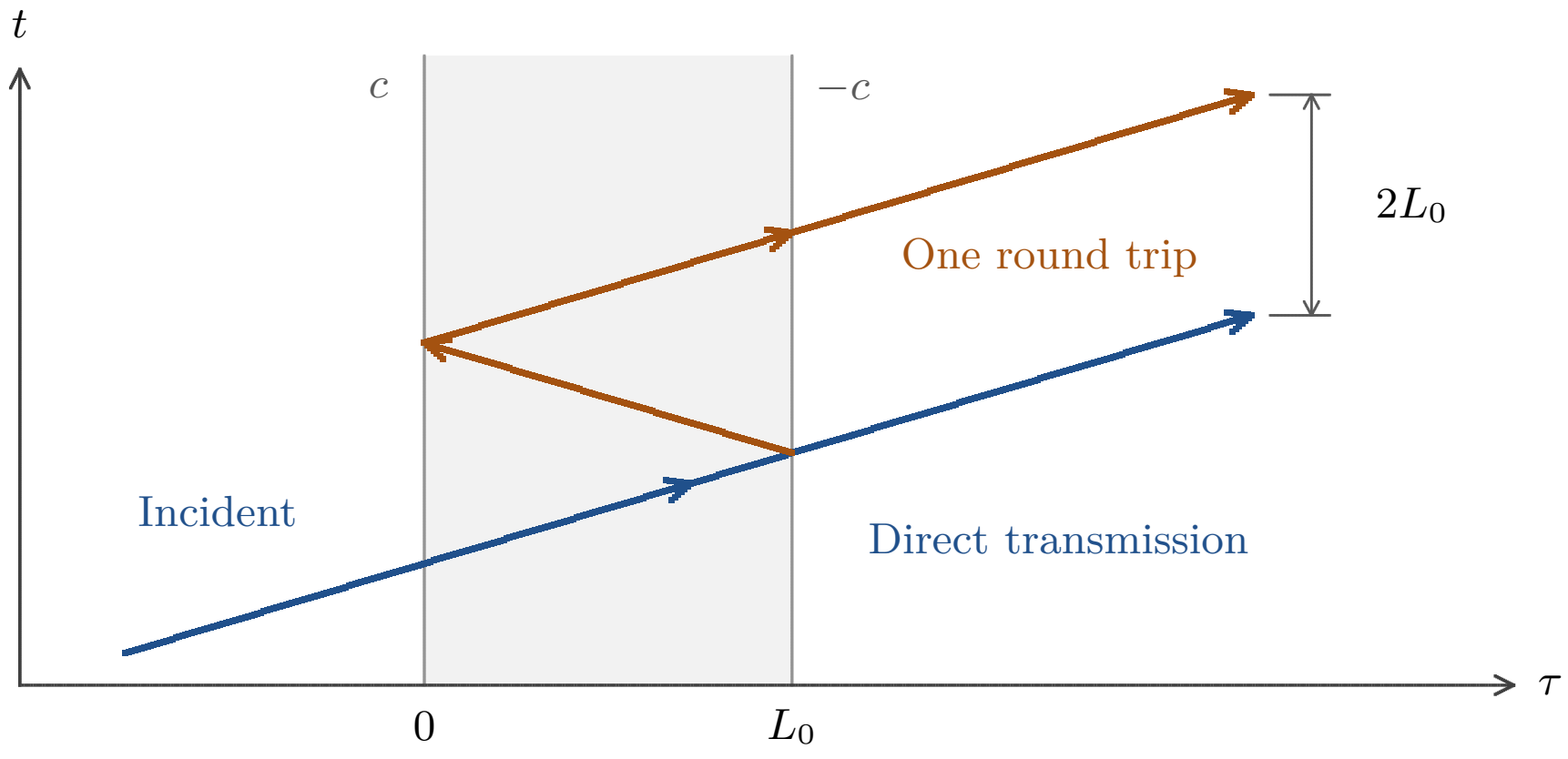

Across an interface \(f\) and \(a f_z\) are continuous. Writing
\(Z_-,Z_+\) for the one-sided values of the impedance and
\(c=\frac12\log(Z_+/Z_-)\), we see that the sum \(v_++v_-\) is
multiplied by \(e^c\) and the difference \(v_+-v_-\) by \(e^{-c}\).
The jump matrix is therefore
\[
 B(c)=\begin{pmatrix}\cosh c&\sinh c\\ \sinh c&\cosh c\end{pmatrix}.
\]
Its off-diagonal entries couple the right- and left-travelling waves.
Across a constant interval the two components propagate independently,
with respective factors \(e^{iR\int P}\) and \(e^{-iR\int P}\).
The transfer matrix through the layer is the ordered product of these
propagation and jump matrices. Figure~\ref{fig:transmissionhistories}
illustrates two of the transmission histories for a single layer
bounded by two interfaces.
\par
\par
For real \(\xi\) on the patch put \(\mu_\xi=\frac12 D_z\log Z\),
including the jumps at \(0,d\). At an interface its mass is precisely
the parameter \(c\) in \(B(c)\). For general BV profiles the signed
measure \(\mu_\xi\) describes the distributional variation of the
logarithmic impedance. A term in the transfer matrix expansion beginning
and ending in the second component has an even number of interchanges.
After factoring out the direct phase, each ordered pair of interchanges
contributes twice the phase between its sites.
\par
Varying the normal frequency across a packet changes both \(Z\)
and the distances between the interfaces in the \(l\) coordinate.
An error of order \(R^{-1/2}\) in a distance can change the phase
by order \(\sqrt R\). We therefore separate the impedance measure
from these phases, so that in Lemma~\ref{weaklimit} we can freeze the
measure while retaining the exact phase. For any finite signed measure
\(\mu\) on \([0,d]\), define
\begin{equation}\label{denom}
 A_R(\xi;\mu)=
 \sum_{m=0}^\infty \frac{1}{(2m)!}
 \int_{[0,d]^{2m}}\exp\left(2iR\sum_{k=1}^m
 \int_{z_{(2k-1)}}^{z_{(2k)}} P(z)\,dz\right)d\mu^{\otimes 2m}.
\end{equation}
Here \(z_{(1)}\le\cdots\le z_{(2m)}\) are the coordinates in increasing
order, with repetitions. The first term is one. The factorial accounts
for ordering the interchanges and for their multiplicities at coincident
sites, as we show below. We write \(A_R(\xi)=A_R(\xi;\mu_\xi)\).
The transmission amplitude for unit incident field at zero will be
shown to equal
\[
 T=\sqrt{\frac{Z_i}{Z_o}}\,
       \frac{e^{iR\mathcal I(\xi)}}{A_R(\xi)},
 \qquad Z_i=w_iq,\quad Z_o=w_oh .
\]
Thus the phase \(R\mathcal I\) of the directly transmitted ray is
separated from the contribution of the interchanges in the denominator.
\par
With \(\|\cdot\|_{\M}\) denoting total variation, we have uniformly
on the patch
\begin{equation}\label{meascont}
 \|\mu_\xi\|_{\M}\lesssim 1,\qquad
 \|\mu_\xi-\mu_{\xi'}\|_{\M}\lesssim|\xi-\xi'|.
\end{equation}
Indeed, \(2\log Z=\log a+\log(q^2+(b_i-b)|\eta|^2)\). On the
range of \(b\) and on the frequency patch, the logarithms are uniformly
Lipschitz in their coefficient arguments. The first estimate follows
from bounded variation of \(a,b\). For the second, the \(\log a\)
terms cancel. The difference of the two logarithms involving \(b\)
has Lipschitz constant in \(b\) bounded by \(C|\xi-\xi'|\).
Applying this to increments of \(b\), including its jumps, gives the
second estimate.

\subsubsection{Spectral resolution across the layer}
To study the transmitted wave packet we need the transmission coefficient
as a function of frequency in the spectral resolution of \(\sqrt H\).
The following lemma gives the kernel between initial positions in the
incident medium and observation points in the outgoing medium.
\begin{lemma}[Spectral resolution across a stratified layer]\label{spectrallayer}
At tangential frequency \(R\eta\), the spectral resolution of \(\sqrt H\) between the two
exteriors, parametrised by \(R\lambda\) with \(q>0\), has kernel relative to \(ds\,dq\)
on this patch given by
\begin{equation}\label{stonelayer}
 \frac R{2\pi}\left[
 \sqrt{\frac{Z_i}{Z_o}}\,
 \frac{e^{iR(rh-sq+\mathcal I)}}{A_R(\xi)}
 +\overline{\sqrt{\frac{Z_i}{Z_o}}\,
 \frac{e^{iR(rh-sq+\mathcal I)}}{A_R(\xi)}}\right].
\end{equation}
Here \(Z_i=w_i q\), \(Z_o=w_o h\). In particular \(|A_R(\xi)|\ge1\).
\end{lemma}
\begin{proof}
\textit{Step profiles.} Let \(M\) be the transfer matrix from \(0-\)
to \(d+\) obtained by multiplying the jump and propagation matrices
above. Each matrix has determinant one and preserves
\(|v_+|^2-|v_-|^2\); hence so does \(M\).
\par
Let \(T\) be the transmitted field amplitude for unit incident
field at zero and let \(r_{\rm ref}\) be the reflected amplitude.
The absence of an incoming wave from the right gives
\[
 M\sqrt{Z_i}\binom{1}{r_{\rm ref}}
 =\sqrt{Z_o}\binom{T}{0}.
\]
Hence \(T=\sqrt{Z_i/Z_o}/M_{22}\), since \(\det M=1\).
Conservation of the difference of squared moduli gives
\(|M_{22}|^2=1+|M_{12}|^2\).
\par
To factor out the direct phase from \(M_{22}\), multiply each
propagation matrix by \(e^{iR\int P}\). The second component now
propagates unchanged, and the first acquires \(e^{2iR\int P}\).
Writing
\[
 B(c)=\exp(cS),\qquad S=\begin{pmatrix}0&1\\1&0\end{pmatrix},
\]
and expanding the exponential, we see that each application of \(S\)
interchanges the two components. Starting and ending in component
two requires \(2m\) interchanges for some \(m\ge0\). The first
component propagates between the first and second interchange,
between the third and fourth, and so on. The exponent in
\eqref{denom} is the sum of the phases on these intervals.
\par
If \(k_j\) interchanges occur at a jump of mass \(c_j\), their
coefficient in the expansion is \(c_j^{k_j}/k_j!\). In the integral
over \(2m\) variables in~\eqref{denom}, the ordered sequence with these
multiplicities occurs \((2m)!/\prod_j k_j!\) times. Dividing by
\((2m)!\) gives exactly the coefficient from the matrix expansion.
This also accounts for repeated sites. Summing over the sequences
gives
\[
 e^{iR\mathcal I}M_{22}=A_R(\xi),\qquad
 T=\sqrt{\frac{Z_i}{Z_o}}\,\frac{e^{iR\mathcal I}}{A_R(\xi)}.
\]
In particular \(|A_R|\ge1\).
\par\smallskip
\noindent\textit{Passage to bounded variation.}
For general profiles use right-continuous representatives and step
approximations taking
the value at each left mesh endpoint on the succeeding interval. Keep the two exteriors.
Then \(\mu_\xi\) for the approximation is the pushforward of the original measure by
rounding up to the next mesh point, fixing mesh points. The functions \(P\) converge in
\(L^1(0,d)\), so their primitives converge uniformly. For fixed \(R\) the series converges
to \eqref{denom} by dominated convergence, with majorant \(\cosh\|\mu_\xi\|_{\M}\).
The transfer matrix also converges to the actual matrix, since the system for
\((f,a f')\) has off-diagonal entries \(1/a,-R^2 D^2\) converging in \(L^1\) and zero
diagonal. This follows directly from the integral equation and Gronwall's inequality.
Thus the transmission formula and the bound \(|A_R|\ge1\) hold for
general BV profiles.
\par
\smallskip\noindent\textit{The spectral measure.}
For a point source in the incident exterior the outgoing resolvent of the normal operator
at energy \(R^2\lambda^2+i0\), relative to physical source measure \(dz'\), has kernel
\[
 \frac{i}{2R Z_i}\sqrt{\frac{Z_i}{Z_o}}\,
 \frac{e^{iR(rh-sq+\mathcal I)}}{A_R(\xi)} .
\]
Indeed, in the constant incident medium the outgoing fundamental solution at
\(z'\) is \(i e^{iR(q/w_i)|z-z'|}/(2R Z_i)\). Its flux has jump \(-1\)
at the source and the reflected wave there solves the homogeneous
equation. Multiplication by the transmission amplitude then gives
the displayed resolvent between the two exteriors.
The outgoing formula is the limit
from the upper half-plane by continuation of the exterior decaying exponentials and
continuous dependence of the interior fundamental matrix on the energy. Its denominator
does not vanish on this patch. Thus on compact source and observation sets the boundary
values are continuous locally in energy for fixed \(R,\eta\), which justifies Stone's formula
against compactly supported tests. At fixed \(\eta\) the change from energy to \(q\) gives
\(d(R^2\lambda^2)=2R^2q\,dq\), while \(dz'=w_i\,ds\).
Taking the imaginary part of the resolvent divided by \(\pi\)
and using \(Z_i=w_iq\) gives \eqref{stonelayer}.
\end{proof}

\subsection{Averaging at the packet scale}\label{packetaverage}
To locate the transmitted mass, we must study the frequency dependence
of \(1/A_R\) in the spectral formula~\eqref{stonelayer}. Recall that the
incident packets of Proposition~\ref{packets} have spatial width
\(\delta=R^{-1/2}\) and are centred at frequency \(R\xi_R\) in the
incident travel-time coordinates.
By Fourier uncertainty their frequency width is of order
\(\delta^{-1}=\sqrt R\). In the rescaled frequency variable \(\xi\)
this corresponds to a width \(R^{-1/2}\). We therefore study
\(1/A_R(\xi)\) on the scale \(\xi=\xi_R+\delta\zeta\).

\subsubsection{A two-interface example}
Suppose \(b\) is constant and \(\frac12\log Z\) has
two opposite jumps \(c,-c\), separated by
a travel time \(L_0=\int_{z_1}^{z_2}a^{-1/2}\,dz\). Then
\[
 A_R(\xi)=\cosh^2 c-\sinh^2 c\,e^{2iRqL_0}.
\]
Expanding the reciprocal as a geometric series gives
\[
 A_R(\xi)^{-1}=\operatorname{sech}^2 c
 \sum_{k=0}^\infty(\tanh c)^{2k}e^{2ikRqL_0}.
\]
The term \(k=0\) corresponds to direct transmission and the
\(k\)-th term for \(k\ge1\) corresponds to transmission after \(k\)
round trips between the interfaces. For these latter terms,
\[
 \left|\frac{1}{\delta}\int_{q_0}^{q_0+\delta}
            e^{2ikRqL_0}\,dq\right|
 \le\frac{1}{kR\delta L_0}=\frac{1}{k\sqrt R L_0}.
\]
Thus, for fixed \(L_0>0\) and \(c\), averaging the absolutely
convergent series over a \(q\)-interval of length \(\delta\) leaves
only the direct transmission coefficient \(\operatorname{sech}^2 c\)
in the limit.

\subsubsection{The packet-scale limit for BV profiles}
In a general BV layer the positive delays may be arbitrarily small.
We use the representation~\eqref{denom} and continue the normal
frequency a distance of order \(\delta\) into the upper half-plane.
There every pair of distinct interchange sites contributes an
exponentially damped term, while pairs of coincident sites contribute
with phase zero. We shall first take the limit at complex frequencies
and then recover weak convergence on the real axis by testing at the
packet scale.

\begin{lemma}[Packet-scale limit of the transmission coefficient]\label{weaklimit}
Fix the profiles \(a,b\). Let \(\delta=R^{-1/2}\), \(\xi_R\to\xi_*\) in the interior of the patch, and
\(\xi=\xi_R+\delta\zeta\). As \(R\to\infty\), locally weak-star in \(L^\infty_\zeta\),
\begin{equation}\label{directlimit}
 \frac{1}{A_R(\xi)}\longrightarrow
 c_*=\prod_{z\in[0,d]}\operatorname{sech}(\mu_{\xi_*}\{z\}),\qquad
 \frac{e^{2iRt_R\lambda(\xi)}}{A_R(\xi)}\longrightarrow0
\end{equation}
for any \(t_R\in J\). The product is over atoms and
\(c_*\ge\exp(-\|\mu_{\xi_*}\|_{\M})\).
\end{lemma}
The first limit gives a positive normalised amplitude for the directly
transmitted packet, after the direct phase has been factored out.
Every jump of the logarithmic impedance contributes a factor
\(\operatorname{sech}(\mu_{\xi_*}\{z\})\); bounded variation ensures
that the infinite product is positive. The convergence means convergence
against compactly supported \(L^1\) tests in \(\zeta\), which is the
form needed when integrating against the Fourier transform of the
packet. The second limit will remove the additional oscillatory term
from the cosine propagator in Section~\ref{packet-recovery}.
\begin{proof}
Write \(\mu_*=\mu_{\xi_*}\) and let \(V\) bound \(\|\mu_\xi\|_{\M}\)
on the patch. As the frequency varies across a packet, the oscillatory
phase in the denominator may vary by order \(\sqrt R\). The variation
measure, however, is Lipschitz in the total variation norm by
\eqref{meascont}. We freeze this measure at \(\mu_*\) and retain the full
phase. Telescoping the product measures in \eqref{denom} and using
\eqref{meascont} gives on compact real \(\zeta\)-sets
\[
 |A_R(\xi)-A_R(\xi;\mu_*)|
 \le \sinh(V)\|\mu_\xi-\mu_*\|_{\M}
 \lesssim |\xi_R-\xi_*|+\delta .
\]
Indeed, the difference of the product measures of order \(2m\) has
variation at most \(2m V^{2m-1}\|\mu_\xi-\mu_*\|_{\M}\), and summing
with the factorial weights gives \(\sinh V\).
With the measure fixed, the jump matrices remain real as we continue
the phase in the normal frequency; this will allow us to bound the
reciprocal off the real axis.
\par\smallskip
\noindent\textit{Control of the reciprocal.}
Write \(\zeta=(\zeta',\zeta_n)\), fix real \(\zeta'\), and set
\(\zeta_n=\alpha+i\beta\) with \(0\le\beta\le1\) and \(\alpha\)
bounded. On every fixed such box, for large \(R\) the positive square roots continue
holomorphically in \(q\), with
\[
 \operatorname{Im} P(z)\ge c\delta\beta,\qquad
 \operatorname{Im}\lambda\ge c\delta\beta .
\]
Indeed, \(\operatorname{Im}q=\delta\beta\), and taking imaginary
parts of \(D^2=q^2+(b_i-b)|\eta|^2\) gives
\(\operatorname{Re}D\,\operatorname{Im}D
 =\operatorname{Re}q\,\delta\beta\). Use
\(\operatorname{Re}q\gtrsim1\) and the uniform bounds on \(a,D\);
the argument for \(\lambda\) is the same.
We claim that \(|A_R(\xi;\mu_*)|\ge1\) throughout this box.
For a finitely supported measure start with the column \((0,1)^{\mathsf T}\)
and alternate the jump matrices \(B(c)\) with the propagation matrices
\(\operatorname{diag}(e^{2iR\int P},1)\), using the exact integrals
between atoms. Because \(c\) is real, each jump preserves
\(|v_2|^2-|v_1|^2\). Propagation can only increase this difference,
since \(|e^{2iR\int P}|\le1\). The difference starts at one, and the
final second component is \eqref{denom}, so its modulus is at least
one. Rounding only the measure gives the
claim in general, since the primitive of \(P\) is continuous and the series is
majorised by \(\cosh V\). The same majorant gives normal convergence in the
interior of the rectangle. Thus the reciprocal is holomorphic there, continuous
up to the boundary and bounded by one. In particular the preceding real-axis
replacement costs \(O(|\xi_R-\xi_*|+\delta)\) also in the reciprocal.
\par
\smallskip\noindent\textit{Terms of zero delay.}
The positive imaginary part of the continued frequency damps the
contribution of a pair of distinct interchange sites. For fixed
\(\beta>0\) each ordered pair \(z\le z'\) contributes a
factor of modulus at most
\[
 \exp\big(-2c\sqrt R\,\beta(z'-z)\big).
\]
The integrand in \eqref{denom} therefore tends to zero unless
\(z_{(2k-1)}=z_{(2k)}\) for every \(k\).
On that exceptional set it equals one. Only atoms contribute to these coincidences under the product
variation measure: the diagonal has zero product measure for
the nonatomic part, including its singular continuous component.
An atom \(z\) occurring \(2m_z\) times contributes
\(\mu_*\{z\}^{2m_z}/(2m_z)!\), since the number of permutations of
these multiplicities is \((2m)!/\prod_z(2m_z)!\). Thus dominated
convergence and absolute summability give
\[
 \lim_{R\to\infty}A_R(\xi;\mu_*)
 =\prod_z\sum_{k=0}^\infty\frac{\mu_*\{z\}^{2k}}{(2k)!}
 =\prod_z\cosh(\mu_*\{z\})\le e^{\|\mu_*\|_{\M}} .
\]
The reciprocal tends to \(c_*\) in the interior of the rectangle.
For the second assertion, since \(J\) is a compact subset of
\((0,\infty)\), we have for each \(\beta>0\), uniformly in \(t_R\in J\),
\[
 |e^{2iRt_R\lambda(\xi)}|
 \le e^{-2c\sqrt R\,t_R\beta}\longrightarrow0 .
\]
\par
\smallskip\noindent\textit{Return to real frequencies.}
We now transfer the interior limits to the real axis using the
Cauchy--Riemann equations. Denote either bounded holomorphic expression
with the frozen measure by \(F_R\), and its interior limit by \(c\).
For a smooth compactly supported test \(k(\alpha)\), differentiating
\(\int k(\alpha)F_R(\alpha+i\beta)\,d\alpha\) in \(\beta\) and using
\(\p_\beta F_R=i\p_\alpha F_R\) gives, after integration by parts in
\(\alpha\) and integration in \(\beta\),
\[
 \int k(\alpha) F_R(\alpha)\,d\alpha
 =\int k(\alpha) F_R(\alpha+i)\,d\alpha
 +i\int_0^1\!\int k'(\alpha) F_R(\alpha+i\beta)\,d\alpha\,d\beta .
\]
By dominated convergence the first term tends to \(c\int k\)
and the second to \(ic\int k'=0\).
The same argument integrates against tests also depending on \(\zeta'\), by Fubini.
Density of smooth compactly supported tests in \(L^1\) on bounded
sets, the uniform bound and the real-axis measure replacement above
finish the proof.
\end{proof}

\subsubsection{Dependence on the variation measure}
The convergence in Lemma~\ref{weaklimit} depends on the amount of
variation at pairs of nearby sites. Put \(\mu_*=\mu_{\xi_*}\) and
\(\sigma=|\mu_*|\).
Against a fixed \(C_c^1\) test in \(\zeta\) the error in the first
limit in \eqref{directlimit} is bounded by a constant times
\[
 |\xi_R-\xi_*|+\delta+
 \iint_{z\ne z'}\min\left\{1,\frac{1}{\sqrt R\,|z-z'|}\right\}
 \,d\sigma(z)\,d\sigma(z').
\]
Indeed, a term in the difference between the frozen denominator and
\(c_*^{-1}\) has at least one strictly separated ordered pair. At height
\(\beta\) this pair contributes a factor at most
\(e^{-c\sqrt R\,\beta|z-z'|}\). Summing over all possible original pairs
costs \(\sum_{m\ge1}\binom{2m}{2}V^{2m-2}/(2m)!=\frac12\cosh V\).
Both denominators have modulus at least one, so the same bound holds
for the difference of reciprocals. Integration in
\(\beta\) and the contribution at height one give the displayed estimate.
The integral tends to zero for every fixed \(\sigma\) by dominated convergence
off the diagonal. On the other hand, if the layer is allowed to depend
on \(R\), separated sites can approach one another faster than the
averaging can resolve. In the two-jump example taking \(L_0=R^{-2}\)
gives \(A_R\to1\) for fixed \(c\ne0\), so convergence cannot be uniform
in the spacing of the jumps.

\subsection{Recovery of the transmitted wave packets}\label{packet-recovery}
We now combine the geometric construction of Lemma~\ref{geometry}
with the transmission formula of Lemma~\ref{spectrallayer} and the
packet-scale limit of Lemma~\ref{weaklimit} to prove Proposition~\ref{packets}.
We shall show that a fixed proportion of the initial squared \(L^2\)
norm of each packet is recovered within a ball of radius
\(O(R^{-1/2})\) centred on its directly transmitted ray.

\begin{samepage}
\par\medskip
\noindent\textit{Proof of Proposition~\ref{packets}.}\par\nobreak
\subsubsection{Spectral localisation of the incident packets}
Choose \(\mathcal B,\xi(Y),J,\Pi\) by Lemma~\ref{geometry}. Use
the data \(f_j\) of Proposition~\ref{packets} and put
\(X_j(t)=X(Y_j,t,\xi_j)\). For large \(R\) the supports of the data
are contained in the constant incident medium. To use the spectral
formula~\eqref{stonelayer}, we first localise the spectrum to
the frequency patch from Section~\ref{outgoingplane}.
\par
\end{samepage}
Take a smooth real cutoff \(\chi(\eta,\lambda)\) supported where the positive root
\(q=(\lambda^2-b_i|\eta|^2)^{1/2}\) belongs to our patch together with \(\eta\), and
equal to one on a neighbourhood of the central parameters. Shrink \(\mathcal B\) if necessary.
The joint cutoff \(\chi(D_x/R,\sqrt H/R)\), where
\(D_x=-i\nabla_x\) in the tangential variables, commutes with the
evolution by tangential translation invariance. We shall see that
inserting it costs at most \(C\delta\|f_j\|_2\) in \(L^2\), uniformly
in time.
\par
In the incident coordinates \(Y=(y,s)\) the operator is
\(H=-b_i\Delta_y-\p_s^2\). Put
\(g_j(Y)=\psi((Y-Y_j)/\delta)\), so
\(f_j(Y)=e^{iR\xi_j\cdot(Y-Y_j)}g_j(Y)\).
The first derivatives of \(g_j\) cost a factor \(\delta^{-1}\) and
the second derivatives a factor \(\delta^{-2}\) in \(L^2\).
In particular
\[
 (D_x/R-\eta_j)f_j
 =-\frac{i}{R}e^{iR\xi_j\cdot(Y-Y_j)}\nabla_y g_j,
\]
and, since \(\lambda(\xi_j)^2=q_j^2+b_i|\eta_j|^2\),
\[
 (H/R^2-\lambda(\xi_j)^2)f_j
 =e^{iR\xi_j\cdot(Y-Y_j)}
 \left[-\frac{2i}{R}
  (b_i\eta_j\cdot\nabla_y+q_j\p_s)g_j
  +\frac{1}{R^2}Hg_j\right].
\]
As \((R\delta)^{-1}=\delta\), we have
\[
 \|(D_x/R-\eta_j)f_j\|_2+
 \|(H/R^2-\lambda(\xi_j)^2)f_j\|_2
 \lesssim\delta\|f_j\|_2 .
\]
On the joint spectrum the cutoff error \(1-\chi(\eta,\lambda)\)
is bounded in absolute value by a constant times
\(|\eta-\eta_j|+|\lambda^2-\lambda(\xi_j)^2|\), since the cutoff
equals one on a neighbourhood of the central parameters. The joint
spectral theorem and the \(L^2\) bound for \(\cos(t\sqrt H)\) therefore
give the asserted error estimate.

\subsubsection{The limiting transmitted profile}
Apply \eqref{stonelayer} and tangential Fourier inversion to the
cut-off cosine. The conjugate spatial term samples the incident
Fourier transform at normal frequency \(-Rq\), whereas the incident
packet is centred at positive normal frequency \(Rq_j\).
Since \(q,q_j\gtrsim1\), the corresponding argument of
\(\widehat\psi\) has normal component of magnitude
\(R\delta(q+q_j)\gtrsim\sqrt R\). By rapid decay of
\(\widehat\psi\) and compact spectral localisation, the conjugate
spatial term is \(O_N(R^{-N})\) pointwise for every \(N\).
The other term, with \(\xi=\xi_j+\delta\zeta\), is
\begin{equation}\label{packint}
 \frac{1}{2(2\pi)^n}\int e^{iR\phi(X,Y_j,t,\xi)}
 \widehat\psi(\zeta)\chi(\eta,\lambda)
 \sqrt{\frac{Z_i}{Z_o}}\,\frac{1+e^{2iRt\lambda}}{A_R(\xi)}\,d\zeta .
\end{equation}
Here the normal spectral measure and the tangential Fourier inversion
contribute \(R\) and \(R^{n-1}\), respectively. The Fourier transform
of the envelope contributes \(\delta^n\), and the change of
frequency variable contributes a further \(\delta^n\).
Their product is \(R^n\delta^{2n}=1\); we use the Fourier phase
\(-Y\cdot\xi\). The numerator in~\eqref{packint} comes from the
two signs of the cosine:
\(e^{-iRt\lambda}+e^{iRt\lambda}
=e^{-iRt\lambda}(1+e^{2iRt\lambda})\).
Lemma~\ref{weaklimit} removes the second term in the numerator
by oscillation.
\par
To obtain a bound uniform in the centre and in time, consider any
sequence with \(R\to\infty\), \(Y_j\to Y_*\) in the box and \(t\to t_*\)
in \(J\).
Set \(X=X_j(t)+\delta W\) and divide \eqref{packint} by
\(e^{iR\phi(X,Y_j,t,\xi_j)}\), thereby removing the central
oscillation. At \(X_j(t)\) the term linear in \(\zeta\) vanishes,
by the stationary phase equations used to obtain~\eqref{rayeq}.
Since \(\phi\) depends on \(X\) through \(X\cdot F(\xi)\),
Taylor expansion at \((X_j(t),\xi_j)\) gives
\begin{align*}
 &R\big[\phi(X_j(t)+\delta W,Y_j,t,\xi_j+\delta\zeta)
          -\phi(X_j(t)+\delta W,Y_j,t,\xi_j)\big]\\
 &\qquad= W\cdot DF(\xi_j)\zeta
       +\tfrac12\zeta^{\mathsf T}Q_j(t)\zeta+O(\delta),\\
 &\hspace{35mm} Q_j(t)=\phi_{\xi\xi}(X_j(t),Y_j,t,\xi_j).
\end{align*}
Indeed, both the displacement term in \(X\) and the quadratic term
in \(\xi\) carry a factor \(R\delta^2=1\). The error is uniform on
bounded sets of \(W,\zeta\), by the frequency derivative bounds on the
patch and compactness of the central parameters. The remaining
phase tends on compact sets to
\[
 W\cdot DF(\xi_*)\zeta+\tfrac12\zeta^{\mathsf T} Q_*\zeta,\qquad
 Q_*=\phi_{\xi\xi}(X_{Y_*}(t_*),Y_*,t_*,\xi_*),\quad \xi_*=\xi(Y_*).
\]
Lemma~\ref{weaklimit} now gives the limiting profile
\[
 U_*(W)=\frac{c_*}{2(2\pi)^n}\sqrt{\frac{Z_i(\xi_*)}{Z_o(\xi_*)}}\,\!
 \int e^{i(W\cdot DF(\xi_*)\zeta+\zeta^{\mathsf T}Q_*\zeta/2)}
       \widehat\psi(\zeta)\,d\zeta .
\]
Indeed on compact sets the test factors converge in \(L^1_\zeta\)
for each \(W\); the weak-star limits of the transmission factors
then give the formula above, and the tails are bounded by the
integral of \(C|\widehat\psi|\). The convergence holds in \(L^2\)
on bounded \(W\)-sets by dominated convergence.

\subsubsection{Recovery of \texorpdfstring{\(L^2\)}{L2} mass}
The quadratic exponential has modulus one. The linear change of
variables \((DF(\xi_*))^{\mathsf T}W\) has determinant \(q/h\).
By Plancherel and this change of variables, the squared
\(L^2(\R^n_W)\) norm of the limiting profile is exactly
\[
 \|U_*\|_2^2=
 \frac{c_*^2}{4}\frac{Z_i}{Z_o}\frac hq\,\|\psi\|_2^2
 =\frac{c_*^2}{4}\frac{w_i}{w_o}\,\|\psi\|_2^2 ,
\]
where the frequency factors are evaluated at \(\xi_*\).
Restoring the physical volume elements \(w_o\,dX\) and \(w_i\,dY\),
and using \(dX=\delta^n\,dW\), the limiting profile therefore
accounts for a fraction \(c_*^2/4\) of the incident squared norm.
The factor \(1/4\) comes from squaring the amplitude \(1/2\) of the
relevant sign in the cosine propagator. By Lemma~\ref{weaklimit},
this fraction is bounded below by \(e^{-2V}/4\), where
\(V=\sup_\xi\|\mu_\xi\|_{\M}\) on the patch.
\par
The matrices \(DF(\xi_*)\), their inverses, and \(Q_*\) are
uniformly bounded as the central parameters vary over the compact sets
\(\mathcal B,J\). Since \(\widehat\psi\) is Schwartz and \(c_*\le1\),
the limiting profiles \(U_*\) have uniformly bounded Schwartz
seminorms. Their \(L^2\) tails outside the ball of radius \(M\)
therefore tend to zero uniformly as \(M\to\infty\). Choose \(M\)
so that this ball captures at least half the squared norm of
every limiting profile. The discarded cutoff error after rescaling
has \(L^2_W\) norm \(O(\delta)\), since
\(\|f_j\|_{L^2(dY)}=\delta^{n/2}\|\psi\|_2\).
\par
If the bound~\eqref{packetlower} with
\(c=e^{-2V}w_i\|\psi\|_2^2/(16w_o)\) failed uniformly for large
\(R\), we could extract a sequence with \(Y_j\to Y_*\) and
\(t\to t_*\) by compactness. On the rescaled ball the demodulated waves along this
sequence converge in \(L^2_W\) to the corresponding \(U_*\), including
the vanishing cutoff and conjugate-term errors. Their limiting squared
norm on the ball is at least
\(e^{-2V}w_i\|\psi\|_2^2/(8w_o)>0\).
Changing back to \(X\) gives the bound~\eqref{packetlower}, uniformly
in the centres and times.\qed

\section{Further estimates and applications for separated media}\label{consequences}
We return to the separated operator \(L\) in~\eqref{operator}
and derive several consequences of Theorems~\ref{main} and~\ref{twosided}.
We first treat the Cauchy problem with general initial data,
examine the sharpness of the local smoothing estimates in ordinary
Sobolev spaces and prove their periodic counterparts. We then prove the
spherical maximal, Bochner--Riesz and Fourier restriction estimates
of Section~\ref{results}. Finally, we extend the local smoothing
estimates to media with variable density and stiffness.

\subsection{Local smoothing for general Cauchy data}
The half-wave \(u(t)=e^{it\sqrt L}f\) in~\eqref{ls} solves \(u_{tt}+Lu=0\).
Here \(u(0)=f\) determines \(u_t(0)=i\sqrt L f\). We now prescribe
the initial displacement \(f\) and velocity \(g\) independently,
allowing \(g\) one derivative less than
\(f\) in the ordinary Sobolev scale. For \(L=-\Delta\) the multiplier
\(\sin(t|\xi|)/|\xi|\) gives a factor \(K^{-1}\) on the Fourier piece
\(g_K\). For rough coefficients \(g_K\) may contribute at many spectral
scales \(R\). On \(P_Rg_K\) with \(R\ge2\), division by \(\sqrt L\)
gains one spectral derivative, giving \(R^{-1}\). When \(R<K\),
the factor \(R/K\) in~\eqref{twoscales} recovers the \(K^{-1}\)
needed for one ordinary derivative.
\begin{corollary}\label{cauchy}
Assume \eqref{windows}, \(2\le p<\infty\) and \(s>\sigma_p\).
The solution of
\[
 \begin{cases}
 u_{tt}+Lu=0,\\
 u(0,\cdot)=f,\\
 u_t(0,\cdot)=g
 \end{cases}
\]
satisfies
\begin{equation}\label{bothdata}
 \|u\|_{L^p(I\times\R^n)}
 \lesssim_s \|f\|_{W^{s,p}(\R^n)}+\|g\|_{W^{s-1,p}(\R^n)}.
\end{equation}
Here we first take smooth compactly supported initial data and then
extend the solution operator on \(I\) by continuity.
\end{corollary}
\begin{proof}
Conjugation and \eqref{ls} estimate the initial displacement. For
the initial velocity put \(S(t)=\sin(t\sqrt L)/\sqrt L\), with value
\(t\) at zero. The gain \(R/K\) in \eqref{twoscales} for \(R<K\)
recovers one ordinary derivative. We may take either choice of
\(h\) in the proof of Theorem~\ref{main}.
For \(R\ge2\), take the difference of the half-waves with cutoff \(\varphi(\lambda)/\lambda\) and divide
by \(2iR\). We obtain
\[
 \|S(t)P_Rg_K\|_{L^p_{t,x}}
 \lesssim\frac{h(R)}K
 \begin{cases}
 R^{\sigma_p}\|g_K\|_p,&R\le K,\\[4pt]
 \displaystyle\left(\frac KR\right)^2K^{\sigma_p}\|g_K\|_p,&R>K.
 \end{cases}
\]
At \(R=1\) the multiplier \(\zeta(\lambda)\sin(t\lambda)/\lambda\)
is smooth and even, uniformly for \(t\in I\). Apply \eqref{lowhigh}
for \(K>1\) and \eqref{smoothrem} for \(K=1\).
For \(R>K\), \(h(R)/h(K)\lesssim R/K\), so the sum is geometric.
Below \(K\) the sum of \(R^{\sigma_p}\) is \(O(K^{\sigma_p})\) for
\(\sigma_p>0\) and \(O(\log(2+K))\) otherwise. Hence
\[
 \|S(t)g_K\|_{L^p_{t,x}}
 \lesssim K^{\sigma_p-1}h(K)
 \big(1+\mathbf1_{\{\sigma_p=0\}}\log(2+K)\big)\|g_K\|_p.
\]
Since \(\|g_K\|_p\lesssim K^{1-s}\|g\|_{W^{s-1,p}}\), summing proves
\eqref{bothdata}.
\end{proof}

\subsection{Sharpness and ordinary Fourier annuli}\label{euclidean-sharpness}
Taking \(a_j\equiv1\) shows that the Sobolev exponent \(\sigma_p\)
in Theorem~\ref{main} is sharp for the class as a whole. We show
that~\eqref{ls} requires \(s\ge\sigma_p\) for each fixed medium in
this class. Since each \(a_j\) has finite variation on \(\R\), it
tends to a constant at \(+\infty\). By translating the data towards
\(+\infty\) in every coordinate and rescaling, we recover the Euclidean
lower bound with constant one for every \(R\ge2\).
\begin{proposition}\label{converse}
Suppose that \(\TV(\log a_j)<\infty\) for each \(j\). Fix a nonzero cutoff \(\varphi\) and \(2\le
p<\infty\). Let \(N_p(L,R)\) denote the \(L^p_x\)-to-\(L^p_{t,x}(I\times\R^n)\) norm of \(A_{t,R}\). Then
\begin{equation}\label{equivalence}
 N_p(-\Delta,R)\le N_p(L,R)\lesssim N_p(-\Delta,R)
 \qquad (R\ge2)
\end{equation}
with constants independent of \(R\). Moreover any estimate \eqref{ls} for this fixed \(L\) implies the
corresponding ordinary Euclidean estimate at the same \(s,p\).
\end{proposition}
\begin{proof}
Choose right-continuous representatives and translate all coefficients
by \(m\) towards \(+\infty\). Translation preserves both input norms.
The translated coefficients converge pointwise to \(a_j^+=a_j(+\infty)\).
The resolvent argument in the proof of Lemma~\ref{cosine} gives strong
\(L^2_x\) convergence for the full and cut-off half-waves at each \(t\),
hence spacetime \(L^2\) convergence by domination. Fatou's lemma along a
subsequence passes the estimates with unchanged constants to
\(-\sum_j a_j^+\p_{x_j}^2\). Under \(x_j=\sqrt{a_j^+}y_j\) the Jacobian
factors cancel in the annular estimate, and the dilation is an isomorphism
on \(W^{s,p}\). This proves the lower bound and the Sobolev implication.
\par
By \eqref{localineq} and \eqref{mixed},
\(N_p(L,R)\lesssim N_p(-\Delta,R)+C_NR^{-N}\).
The lower bound \(N_p(-\Delta,R)\ge\|\varphi\|_\infty\) proved in
Section~\ref{cube} absorbs the error for every \(R\ge2\).
\end{proof}
The local hypothesis~\eqref{windows} allows coefficients with no
limit at infinity. For large \(R\), Theorem~\ref{twosided} gives
\(N_p(L,R)\gtrsim N_p(-\Delta,R)\). We show that this lower bound
persists when we restrict the supremum defining \(N_p(L,R)\) to data
with Fourier support in \(|\xi|\sim R\). For such data
\(\|f\|_{W^{s,p}}\asymp R^s\|f\|_p\), so~\eqref{ls} forces
\(N_p(-\Delta,R)\lesssim R^s\).
\begin{corollary}\label{ordinarytest}
Under the hypotheses of Theorem~\ref{twosided}, for \(2\le p<\infty\) and fixed
nonzero \(\varphi\) there is \(C>1\) such that for all sufficiently large \(R\),
\[
 \sup_{\substack{0\ne f\in\mathcal S(\R^n)\\
   \operatorname{supp}\widehat f\subset\{R/C\le|\xi|\le CR\}}}
 \frac{\|A_{t,R}f\|_{L^p(I\times\R^n)}}{\|f\|_p}
 \asymp N_p(-\Delta,R).
\]
In particular, under \eqref{windows}, \eqref{ls} requires \(s\ge\sigma_p\), and
\(s=0\) fails at \(p=p_c\).
\end{corollary}
\begin{proof}
\textit{Localisation of the input.} Take an even smooth annular cutoff \(b\) equal to one on the support of \(\varphi\) and put
\(B_R=b(\sqrt L/R)\). Since \(A_{t,R}=A_{t,R}B_R\), it suffices to
estimate \(B_R\) off the ordinary annulus. For high frequencies
use \eqref{lowhigh}. For low frequencies write \(b(\tau)=\tau^2b_1(\tau)\).
By the form identity
and \eqref{gradmult}, for smooth compactly supported \(f,g\),
\[
 \begin{aligned}
 |\langle B_Rf,g\rangle|
 &\lesssim R^{-2}\|\nabla f\|_p
 \|\nabla\overline{b_1}(\sqrt L/R)g\|_{p'}\\
 &\lesssim R^{-1}\|\nabla f\|_p\|g\|_{p'}.
 \end{aligned}
\]
Thus \(\|B_R f\|_p\lesssim R^{-1}\|\nabla f\|_p\).
Let \(P_{\le K}\) be a smooth ordinary low pass, one on the ball of radius \(K\) and
supported in the ball of radius \(2K\). For \(M\ge2\) set
\(P=P_{\le MR}-P_{\le R/M}\). By Bernstein's inequality at the low frequencies and
\eqref{lowhigh} on each of the high frequency annuli,
\[
 \|B_R(1-P)\|_{p\to p}
 \lesssim \frac{R/M}{R}+\sum_{K\gtrsim MR}\frac RK
 \lesssim M^{-1}.
\]
It follows that
\[
 N_p(L,R)\le\|A_{t,R}P\|_{L^p_x\to L^p_{t,x}}
              +C_0 M^{-1}N_p(L,R).
\]
Fix \(M>2C_0\), with \(M\ge2\). The first term is then at least
\(N_p(L,R)/2\). Since \(P\) is uniformly bounded on \(L^p\) and its
symbol is supported in \(R/M\le|\xi|\le2MR\), density of Schwartz
functions and Theorem~\ref{twosided} give the assertion with \(C=2M\).
\par
\textit{Necessary Sobolev order.} Suppose \eqref{ls} holds. Approximation
in \(W^{s,p}\) and \(L^2\) extends it to Schwartz data. Apply the
spectral cutoff to the output of the evolution. For \(f\) in the indicated ordinary
annulus, \eqref{smoothrem} gives
\[
 \|A_{t,R}f\|_{L^p_{t,x}}\lesssim
 \|e^{it\sqrt L}f\|_{L^p_{t,x}}\lesssim
 \|f\|_{W^{s,p}}\lesssim_s R^s\|f\|_p .
\]
Thus \(N_p(-\Delta,R)\lesssim R^s\) for each fixed nonzero
cutoff. The expanding bumps in Section~\ref{cube}
give \(s\ge0\).
\par
The second necessary condition comes from the focusing example
of \cite[Proposition~8.1]{O}. Take a nonnegative nonzero
\(\phi\in C_c^\infty((1,2))\), take \(\varphi=1\) on its support and put
\(\widehat g_R(\xi)=e^{-it_0|\xi|}\phi(|\xi|/R)\), \(t_0=3/2\).
The \(L^2\) norm is \(O(R^{n/2})\) and the \(L^\infty\) norm is \(O(R^{(n+1)/2})\),
by radial integration by parts for \(|x|<t_0/2\) and stationary phase on the sphere
otherwise. Thus \(\|g_R\|_p\lesssim R^{(n+1)/2-1/p}\). The wave has modulus
at least \(cR^n\) for \(|x|+|t-t_0|\le c/R\), by taking real parts. This gives
\(N_p(-\Delta,R)\gtrsim R^{(n-1)/2-n/p}\).
\par
At \(p=p_c\) the power of \(R\) vanishes. The logarithmic lower bound
comes from the outgoing shells after the focus. Put \(\tau=t-t_0\). For \(C_1/R\le\tau\le1/4\) and
\(\big||x|-\tau\big|\le c_1/R\), the wave has modulus at least
\(cR^{(n+1)/2}\tau^{-(n-1)/2}\). Indeed the angular stationary phase expansion,
after factoring out \(R^{(n+1)/2}|x|^{-(n-1)/2}\), has leading terms
\[
 \sum_{\pm} c_\pm\int_1^2 e^{iRr(\tau\pm|x|)}
                  r^{(n-1)/2}\phi(r)\,dr
\]
with \(c_\pm\ne0\) and error \(O((R|x|)^{-1})\). The minus term stays bounded away
from zero for small \(c_1\), while the plus term and the error are small for large
\(C_1\). The shell has volume comparable to \(R^{-1}\tau^{n-1}\). Since \((n-1)(1-p_c/2)=-1\), integration over these shells gives
\[
 \|e^{it|D|}g_R\|_{L^{p_c}_{t,x}}^{p_c}
 \gtrsim R^{(n+1)p_c/2-1}
 \int_{C_1/R}^{1/4}\frac{d\tau}{\tau}.
\]
Comparing with the bound for \(\|g_R\|_{p_c}^{p_c}\), we obtain
\(N_{p_c}(-\Delta,R)\gtrsim(\log R)^{1/p_c}\). This excludes \(s=0\)
at the critical exponent.
\end{proof}

\subsection{Periodic boundary conditions}\label{periodic-boundary}
A nonconstant \(1\)-periodic coefficient has infinite variation
on \(\R\). For~\eqref{windows}, bounded variation on one period
suffices. Indeed, we can translate any interval of length at most
one into \([0,2]\) by an integer and apply the argument in
Section~\ref{transfertimes}. We apply the estimates on \(\R^n\)
to periodic data cut off on large cubes.
\begin{corollary}\label{torus}
Let \(a_j\) be uniformly elliptic functions of bounded variation on \(\R/\mathbb Z\). On the torus
\(\mathbb T^n=\R^n/\mathbb Z^n\) let \(L_{\rm per}\) be given by the form of \eqref{operator} with
periodic boundary conditions. Then \eqref{ls}, \eqref{annular} and \eqref{bothdata} hold on \(\mathbb
T^n\) with the same exponents and the usual periodic Sobolev spaces. The constants may depend on the periodic profiles.
\end{corollary}
\begin{proof}
Write \(\widetilde h\) for the periodic lift of \(h\) and \(L\) for
the operator on \(\R^n\) with the lifted coefficients. Take
\(\chi\in C_c^\infty(\R^n)\) equal to one on \([-2,2]^n\). For
\(M\in\mathbb N\) put \(Q_M=[-M,M]^n\) and
\(h_M(x)=\chi(x/M)\widetilde h(x)\). For every trigonometric
polynomial \(h\) and \(r\in\R\),
\[
 M^{-n/p}\|h_M\|_{W^{r,p}(\R^n)}
 \longrightarrow \|\chi\|_{L^p(\R^n)}\|h\|_{W^{r,p}(\mathbb T^n)} .
\]
Indeed, on the \(k\)-th mode, demodulation and dilation reduce the
Bessel multiplier to \(\langle 2\pi k+\xi/M\rangle^r\) acting on
\(\chi\), where \(\langle \xi\rangle=(1+|\xi|^2)^{1/2}\). The result
converges in Schwartz space to \(\langle 2\pi k\rangle^r\chi\).
Sum over the modes and use periodic averaging.
\par
For trigonometric polynomial data let \(u\) denote the solution on
the torus and \(u_M\) the solution on \(\R^n\) for the cut-off data.
In each case we have
\[
 |Q_M|^{-1/2}\|u_M-\widetilde u\|_{L^2(I\times Q_M)}
 \longrightarrow0 .
\]
In~\eqref{bothdata} the initial displacements and velocities agree
on \(Q_{2M}\), so finite propagation gives \(u_M=\widetilde u\)
on \(I\times Q_M\) once \(M>2\sqrt\Lambda\). For a half-wave,
cutting off the displacement may change the initial velocity even
inside \(Q_M\), since \(\sqrt L\) is nonlocal.
\par
For~\eqref{ls} and~\eqref{annular}, fix \(t\) and extend the multiplier
evenly. A smooth cutoff at frequency \(B\) costs \(O_f(B^{-1})\) in
the normalised \(L^2\) norm, since the quadratic form gives
\(\|\sqrt L f_M\|_2\lesssim_f M^{n/2}\) and
\(\|\sqrt{L_{\rm per}}f\|_2\lesssim_f1\).
Convolve the truncated multiplier with an even Schwartz approximate
identity with compact Fourier support. By cosine inversion each
approximant involves only bounded propagation times, so the two
outputs agree on \(Q_M\) for large \(M\). Uniform approximation and the
spectral theorem give convergence at fixed \(t\), then dominated
convergence in \(t\) gives the stated limit.
\par
For smooth \(v\) on \(I\times\mathbb T^n\), periodicity and
Cauchy--Schwarz give
\[
 \int_{I\times\mathbb T^n}u\overline v
 =\lim_{M\to\infty}|Q_M|^{-1}
 \int_{I\times Q_M}u_M\overline{\widetilde v}.
\]
Since \(\|\widetilde v\|_{L^{p'}(I\times Q_M)}
=|Q_M|^{1/p'}\|v\|_{p'}\), H\"older's inequality and the estimates on
\(\R^n\) give the result by duality. We use the input limit with
\(r=s\) in~\eqref{ls}, \(r=0\) in~\eqref{annular} and \(r=s\)
and \(r=s-1\) for the two data in~\eqref{bothdata}. We conclude
by density.
\end{proof}

\subsection{Spherical maximal functions}\label{sphere-proof}
In Section~\ref{smoothing-maximal} we saw how a gain in local
smoothing leads to a maximal estimate for circular averages.
For the operators~\eqref{operator} we can transfer the Euclidean
spherical maximal theorem directly, independently of~\eqref{ls}.
At each radius we sum the contributions with their signs and
average over \(\sph\) before taking the absolute value. For a finite
set \(F\) of radii the pointwise maximum is just the
\(\ell^\infty(F)\) norm of \((A_t^Lf(x))_{t\in F}\).
\par
To treat surface measure we extend Theorem~\ref{twosided} to
finite measures. An upper bound independent of the size of the
support will give both the estimate for all radii and the
Bochner--Riesz estimates of Section~\ref{spectralconseq}.

\begin{lemma}[Transference for measures]\label{transfer-measures}
Suppose that \(L\) satisfies~\eqref{operator} and~\eqref{windows},
and let \(1<p<\infty\). Let \(K_1,\ldots,K_m\) be finite measures
supported in \(P=[-S,S]^n\), \(S>0\), each even in every coordinate.
Use the notation of Section~\ref{transfertimes} with
\(B_{K_k}f=\int D(v)f\,dK_k(v)\). Then~\eqref{twonorm} holds.
If \(\max_j\TV(\log a_j)\le 2\pi-\kappa\) for some \(\kappa>0\), then
\begin{equation}\label{uniform-upper}
 \mathcal B_p(K;E)\lesssim_{n,p,\ell,\Lambda,\kappa}\mathcal C_p(K;E)
\end{equation}
uniformly in \(S\), \(m\), the measures and the norm on \(E=\mathbb C^m\).
\end{lemma}
\begin{proof}
For the upper bound let \(U\) be a cube centred at zero and set
\(F_f(u,x)=\mathbf1_{U+P}(u)D(u)f(x)\). By evenness and the cosine
addition formula, as in~\eqref{orbitidentity},
\[
 (K_k*_u F_f)(u,x)=D(u)B_{K_k}f(x),\qquad u\in U.
\]
For \(U=Q_0=[-2,2]^n\) we have
\(\|F_f\|_{L^p_{u,x}}\lesssim_S\|f\|_p\) by Lemma~\ref{cosine}.
Applying the recovery estimate of Lemma~\ref{recovercube} gives
the upper bound in~\eqref{twonorm}.
\par
For the reverse bound use \(\mathcal A_*,\Phi_*\) and \(Q\) from
Section~\ref{transference-proof}. Integrating~\eqref{ancint} in
all \(n\) coordinates against \(K_k\) gives
\[
 B_{K_k}\mathcal A_*g=\mathcal A_*(K_k*g)
 \quad\text{on }\Phi_*^{-1}Q.
\]
Indeed the free cosines average over the coordinate signs, under
which \(K_k\) is invariant. Both identities hold as \(L^p\) integrals
by Lemmas~\ref{cosine} and~\ref{anchor}. Since \(K_k*g\) on \(Q\)
depends only on \(g\) on \(Q+P\), the restriction and translation
argument of Section~\ref{transference-proof} gives the lower bound.
\par
Under the additional variation hypothesis take \(U=P\) and put
\(h=(B_{K_k}f)_k\). In the proof of Lemma~\ref{recovercube} we may
now integrate the double-angle identity over \(P/2\), since
Lemma~\ref{cosine} bounds the cosines on \(L^p_x(E)\) uniformly
for all times. Thus
\[
 \begin{aligned}
 |P|^{1/p}\|h\|_{L^p_x(E)}
 &\lesssim\|D(u)h\|_{L^p(P\times\R^n;E)}\\
 &\le\mathcal C_p(K;E)\|F_f\|_{L^p_{u,x}}
 \lesssim\mathcal C_p(K;E)|P|^{1/p}\|f\|_p ,
 \end{aligned}
\]
where the last inequality uses \(U+P=2P\).
Cancelling the volume factor proves~\eqref{uniform-upper}.
\end{proof}

\begin{proof}[Proof of Corollary~\ref{sphere-max}]
For finite \(F\subset(0,T)\) take \(K=(\sigma_t)_{t\in F}\),
where \(\sigma_t\) is normalised surface measure on the sphere
of radius \(t\) about zero. As in Section~\ref{sphere-intro},
averaging the values of \(g\) at the \(2^n\) vertices of the box
and then over directions gives \(\sigma_t*g\). With \(E=\ell^\infty(F)\) and
\(S=T\), Lemma~\ref{transfer-measures} gives
\[
 \left\|f\mapsto\max_{t\in F}|A_t^Lf|\right\|_{p\to p}
 \asymp
 \left\|g\mapsto\max_{t\in F}|\sigma_t*g|\right\|_{p\to p}
\]
with constants independent of \(F\).
\par
For \(p>n/(n-1)\), Stein~\cite{SteinMax} and Bourgain~\cite{Bourgain86}
give the upper bound uniformly in \(F\). Exhausting a countable dense
subset of \((0,T)\) by finite sets gives the bound on that subset
by monotone convergence. For smooth compactly supported
data, differentiating \(D(t\omega)\) one factor at a time and applying
Lemma~\ref{cosine} gives
\(\|\p_t A_t^L f\|_p\lesssim_T\|f\|_{W^{1,p}}\).
Thus the means have a continuous representative in \(t\) for almost
every \(x\), so the supremum over the dense set suffices.
The maximal bound extends the map by density to \(L^p_x(C[0,T])\).
Since \(A_0^L=\id\), we obtain \(A_t^Lf\to f\) almost everywhere
as \(t\downarrow0\).
\par
Conversely, a bound for the rough maximal operator would give the
Euclidean bound on \((0,T)\) by the reverse comparison, first on
smooth data. For \(1<p\le n/(n-1)\) take
\[
 g(y)=\frac{\mathbf1_{\{|y|<1/2\}}}{|y|^{n-1}\log(e/|y|)}.
\]
Then \(g\in L^p\), but every sphere through the origin has infinite
integral of \(g\), since the integral near zero dominates a constant
times \(\int_0^\delta dr/(r\log(e/r))\). Applying the bound to smooth
nonnegative functions increasing to \(g\) and taking \(t=|x|\) for
\(0<|x|<T\) gives a contradiction.
\par
If \(\max_j\TV(\log a_j)<2\pi\), the upper bound is independent of
\(T\) by~\eqref{uniform-upper} and the Euclidean maximal theorem.
Letting \(T\to\infty\) gives the assertion for all radii.
\end{proof}

\smallskip\noindent\textit{The mean in physical space.}
Suppose each \(a_j\) is piecewise constant with finitely many jumps.
Fix a point \(x^0\) off the interfaces. Starting at \(x_j^0\) in
direction \(\varepsilon=\pm1\), trace the wave back for time \(s>0\)
with initial weight one. At a jump from impedance \(b\) to \(b'\)
the reflected term has weight \(r=(b-b')/(b+b')\). For the
transmitted term we undo the normalisation in~\eqref{scattering},
which gives
\[
 \sqrt{\frac{b'}{b}}\,\tau
 =\sqrt{\frac{b'}{b}}\,\frac{2\sqrt{bb'}}{b+b'}
 =\frac{2b'}{b+b'}=1-r.
\]
Each splitting therefore preserves the sum of the signed weights.
At the endpoint of each path we put a point mass equal to
the product of its factors. The resulting signed measure
\(\mu_{j,\varepsilon s}\) has mass one. Put \(\mu_{j,0}=\delta_{x_j^0}\).
The two initial directions have equal weight since the initial
velocity vanishes. Thus
\[
 (C_j(s)g)(x_j^0)=\frac12\sum_{\varepsilon=\pm1}
 \int_\R g(y)\,d\mu_{j,\varepsilon s}(y).
\]
To apply the \(n\) cosines we sum over all choices of one endpoint
in each coordinate and multiply their weights. Including the \(2^n\)
choices of signs in the spherical integral gives, for \(f\in C_c^\infty(\R^n)\),
\[
 A_t^Lf(x^0)=\int_{\sph}\int_{\R^n}f(x)
 \prod_{j=1}^n d\mu_{j,t\omega_j}(x_j)\,d\sigma(\omega).
\]
Fix the signs of the \(\omega_j\) and a sequence of reflections and
transmissions in each coordinate. In coordinate \(j\) let \(z_j\) and \(\tau_j\)
be the position and time of the last encounter, with \(z_j=x_j^0\)
and \(\tau_j=0\) if there is none. The wave travels for the remaining
time \(t|\omega_j|-\tau_j\) with constant signed velocity \(v_j\).
Since \(\sum_j\omega_j^2=1\),
\[
 x_j=z_j+v_j(t|\omega_j|-\tau_j),\qquad
 \sum_{j=1}^n\frac{(x_j-z_j+v_j\tau_j)^2}{v_j^2}=t^2.
\]
As \(\omega\) varies subject to these choices, \(x\) traces a portion
of an ellipsoid. The path weight multiplies the image of
\(d\sigma(\omega)\) under this map. Its density with respect to
surface measure on the ellipsoid is generally nonconstant. For
instance, the transmitted arc in Figure~\ref{fig:spheres} has
arclength element
\(t(\sin^2\theta+4\cos^2\theta)^{1/2}\,d\theta\), whereas its
contribution to the mean carries the measure
\(\frac43\,d\theta/(2\pi)\).

\subsubsection{Repeated reflections in two coordinates}\label{crossed-reflections}
Consider the two perpendicular strips in Figure~\ref{fig:crossed}.
In~\eqref{operator} take
\[
 a_j(x_j)=
 \begin{cases}
  1,& |x_j|<1,\\
  c_j^2,& |x_j|\ge1,
 \end{cases}
 \qquad c_1=2,\quad c_2=3.
\]
We compute the circular mean at the origin. A single direction
\(\omega\) can now contribute arbitrarily many points to the mean
as \(t\) increases.
\par
In coordinate \(j\) start at zero and travel for time \(s=t|\omega_j|\)
in the direction \(\varepsilon=\operatorname{sgn}\omega_j\).
The first interface is reached at time \(1\). The reflected wave
reaches the opposite interface two units of time later, and so on.
By~\eqref{scattering}, at each encounter we multiply the reflected
term by \(r_j=(1-c_j)/(1+c_j)\) and the transmitted term by
\(1-r_j\), as in the single-interface example of Section~\ref{sphere-intro}.
\par
\begin{samepage}
The path which reflects at every encounter reaches an interface
\(q_j=\lfloor(s+1)/2\rfloor\) times by time \(s\). If instead it
is transmitted after \(k\) reflections, it travels for the remaining
time \(s-2k-1\) at speed \(c_j\). Thus the measure
\(\mu_{j,t\omega_j}\) has the following points and weights.
\[
\renewcommand{\arraystretch}{1.18}
\begin{array}{c|c|c}
 &\text{point}&\text{weight}\\ \hline
 0\le k<q_j &\varepsilon(-1)^k\big[1+c_j(s-2k-1)\big]
             &(1-r_j)r_j^k\\
 k=q_j &\varepsilon(-1)^{q_j}(s-2q_j)&r_j^{q_j}.
\end{array}
\]
\end{samepage}
The last term comes from the path which stays in the strip.
At an encounter the two terms at the same point are added.
The weights sum to one by the geometric series formula.
Taking the product of the two measures gives
\[
 A_t^Lf(0)=\int_{\mathbb S^1}\int_{\R^2} f(x_1,x_2)\,
 d\mu_{1,t\omega_1}(x_1)\,d\mu_{2,t\omega_2}(x_2)\,d\sigma(\omega).
\]
For \(t=10\) and \(\omega=(3/5,4/5)\) the travel times are \(6\)
and \(8\). The first coordinate gives \(11,-7,3,0\) and the second
gives \(22,-16,10,-4,0\). Their Cartesian product gives the twenty
points in Figure~\ref{fig:crossed}. For instance, transmission at
the first encounter in both coordinates contributes
\((4/3)(3/2)f(11,22)=2f(11,22)\). After three reflections in one
strip and four in the other we return to the origin with
weight \((-1/3)^3(-1/2)^4=-1/432\).
\par
For \(10\omega_1,10\omega_2>1\), transmission at both first encounters
gives \(x_1=20\omega_1-1\) and \(x_2=30\omega_2-2\). Thus the point
\((11,22)\) lies on the elliptical arc
\[
 \frac{(x_1+1)^2}4+\frac{(x_2+2)^2}9=100,\qquad x_1,x_2>1.
\]
The other choices of signs and reflection counts give the remaining
arcs in Figure~\ref{fig:crossed}. For \(\omega=(3/5,4/5)\) the
number of paths, counted before combining coincident endpoints, is
\((q_1+1)(q_2+1)=3t^2/25+O(t)\) as \(t\to\infty\).
Since \(\TV(\log a_j)=4\log c_j<2\pi\) for both profiles,
Corollary~\ref{sphere-max} controls all radii at once and gives
\[
 \left\|\sup_{t>0}|A_t^Lf|\right\|_{L^p(\R^2)}
 \lesssim_p\|f\|_{L^p(\R^2)},\qquad 2<p<\infty.
\]
The supremum is taken after summing the signed contributions
from all the arcs.
\par
If we repeat each strip with period \(6\) in its coordinate, the
variation on the whole line is infinite. The local condition
\eqref{windows} still holds, so we retain the same sharp range
on every bounded interval of radii.

\subsubsection{Spherical means on products of metric graphs}\label{graph-means}
We can realise the weights in Figure~\ref{fig:crossed} by attaching
\(c_j\) half-lines to each end of an edge of length \(2\) in
coordinate \(j\), where \(c_1=2\) and \(c_2=3\). Impose continuity
at each vertex and require the sum of the outward derivatives to
vanish. For a unit wave incident along the central edge, these
Kirchhoff conditions give the reflected and transmitted amplitudes
\(r\) and \(b\) by
\[
 1+r=b,\qquad 1-r=c_j b.
\]
Thus \(r=r_j\) and the transmitted amplitudes sum to \(1-r_j\)
(see also~\cite[Section~2.2]{BKgraph}). The weight \(2\) at
\((11,22)\) comes from six choices of outgoing half-lines, each
with weight \((2/3)(1/2)=1/3\).
\par
Give the \(c_j\) half-lines at each end identical data, assigning
at distance \(y\) the value at \(x_j=\pm(1+c_jy)\) on the
corresponding side. By symmetry the solutions agree there.
Their outward derivatives sum to \(c_j^2\) times the outward
\(x_j\)-derivative, as required by the flux condition. Thus for these
data Figure~\ref{fig:crossed} gives the circular mean on the product of the two graphs.
\par
A metric graph \(G_j\) with Kirchhoff Laplacian
\(H_j=-d^2/dy^2\) on the edges is a quantum graph.
On \(X=G_1\times\cdots\times G_n\) with product length measure
we average over the sphere of propagation times,
\[
 A_t^X f=\int_{\sph}\prod_{j=1}^n
        \cos(t\omega_j\sqrt{H_j})f\,d\sigma(\omega).
\]
\par
Write \(\Gamma_\delta\) for the first graph with central edge of
length \(\delta>0\). For symmetric data this gives a strip
\(|x_1|<\delta/2\) of speed one. As the interfaces coalesce, the two
vertices of degree three merge into one of degree four, giving the
star \(\Gamma_0\). We allow arbitrary data on \(X_\delta=\Gamma_\delta\times Y\),
\(\delta\ge0\), with the second graph \(Y\) fixed. In the first coordinate
\(J_\delta\) copies data from each half-line of \(\Gamma_0\) to
the corresponding half-line of \(\Gamma_\delta\) and extends by
zero on the central edge.
\par
A unit pulse from a left half-line reaches each right half-line
with amplitude \((2/3)^2\). Each round trip adds a delay \(2\delta\)
and a factor \((-1/3)^2\). The amplitudes sum to
\[
 \left(\frac23\right)^2\sum_{k=0}^\infty
 \left(\frac19\right)^k=\frac12,
\]
the transmission coefficient at the limiting vertex.
\par
Berkolaiko, Latushkin and Sukhtaiev~\cite[Theorem~3.5]{BLSgraph}
proved generalised norm resolvent convergence in \(L^2\) for compact
quantum graphs with shrinking edges under a non-resonance hypothesis.
Their comparison map, like \(J_\delta\), extends data by zero on
the shrinking edges. Here the half-lines make the graphs noncompact.
We take the supremum of the error in the spherical means over all
radii before taking the \(L^p\) norm. Resolvent convergence alone
does not give this maximal estimate.

\begin{proposition}[Spherical means under edge contraction]\label{graph-limit}
For \(2<p<\infty\) we have, uniformly in \(\delta\ge0\),
\[
 \left\|\sup_{t>0}|A_t^{X_\delta}g|\right\|_{L^p(X_\delta)}
 \lesssim_p\|g\|_{L^p(X_\delta)} .
\]
Moreover, for every \(f\in L^p(X_0)\),
\[
 \lim_{\delta\downarrow0}
 \left\|\sup_{t>0}
 \left|A_t^{X_\delta}J_\delta f-J_\delta A_t^{X_0}f\right|
 \right\|_{L^p(X_\delta)}=0 .
\]
\end{proposition}

\begin{proof}
For each edge we extend the data to the line so that the free
wave agrees with the wave on the graph along that edge.
The extension is independent of time, so Bourgain's maximal
theorem applies to a single function on the plane for each pair
of edges.
\par
\textit{Extension to the line.} Take \(G=\Gamma_\delta\) or \(G=Y\),
with Kirchhoff Laplacian \(H_G\). Write \(h_i\) for the restriction
of the datum \(h\) to edge \(i\). At a vertex of degree \(d\) use coordinates
pointing away from the vertex, with origin there. The Kirchhoff
conditions give transmission \(2/d\) and reflection \(2/d-1\).
Accordingly, set \(U_i=h_i\) on each incident edge and continue
through the vertex by
\begin{equation}\label{graph-rule}
 U_i(-s)=\frac2d\sum_{j=1}^d U_j(s)-U_i(s),\qquad s>0.
\end{equation}
On a central edge of length \(a>0\) the two coordinates are
related by \(s\mapsto a-s\). Each traversal reduces the remaining
distance by \(a\), so iteration determines the extensions at every
finite distance. On \(\Gamma_0\) a single application suffices.
\par
In a fixed orientation of an edge \(e\) write \(E_e^G h\) for this
extension. For \(x\) on \(e\) we have
\begin{equation}\label{graph-cosine}
 \big(\cos(s\sqrt{H_G})h\big)_e(x)
 =\tfrac12\big(E_e^G h(x+s)+E_e^G h(x-s)\big).
\end{equation}
Indeed, for smooth data compactly supported in the open edges,
the extensions are smooth since the data vanish near the vertices.
The right hand side solves the wave equation with data \((h,0)\).
By~\eqref{graph-rule} its value at the vertex is
\(d^{-1}\sum_j U_j(s)\) on every edge, and differentiating the
rule shows that the outward derivatives sum to zero. Uniqueness
gives~\eqref{graph-cosine}.
\par
For a graph with a central edge, label its left and right ends
by \(-\) and \(+\), respectively. Write \(B_\pm\) for the sum of the data on the
half-lines at the indicated end and \(W_\pm\) for the extension
along the central edge starting at that end, restricted to
\(s>0\). Let \(h_\pm^c\) be the data on the central edge in
the same coordinate, extended by zero to \((a,\infty)\).
With functions on \(\R_+\) extended by zero to the left, put
\[
 T_a u(s)=u(s-a)\quad(s>0),\qquad
 b=2/d,\quad r=b-1 .
\]
At distance \(a\) we reach the opposite vertex, so~\eqref{graph-rule}
gives
\begin{equation}\label{graph-delay}
 W_\pm=h_\pm^c+T_a\big(b B_\mp+rW_\mp\big).
\end{equation}
Here \(d=3\) on \(\Gamma_\delta\) for \(\delta>0\) and \(d=4\)
on \(Y\). Since \(T_a\) is an isometry on \(L^p(\R_+)\) and
\(|r|\le1/2\), the right hand side is a contraction in the pair
\((W_-,W_+)\) with the maximum norm. Its fixed point agrees with
the iteration above and satisfies
\(\max_\pm\|W_\pm\|_p\lesssim\|h\|_{L^p(G)}\) independently of \(a\).
On a half-line \(i\) at the indicated end we have
\[
 U_i(-s)=b(B_\pm(s)+W_\pm(s))-h_i(s),\qquad s>0.
\]
The two functions \(W_-(s)\) and \(W_+(a-s)\) determine the
extension from the central edge and agree for \(0<s<a\).
On \(\Gamma_0\) we use~\eqref{graph-rule} directly. Thus
\(\|E_e^G h\|_{L^p(\R)}\lesssim\|h\|_{L^p(G)}\) for every edge,
independently of its length.
\par
\textit{The maximal estimate.} For edges \(e\) of \(\Gamma_\delta\)
and \(e'\) of \(Y\), put
\(P^\delta_{e,e'}=E_e^{\Gamma_\delta}\otimes E_{e'}^Y\).
By Fubini these operators are uniformly bounded from
\(L^p(X_\delta)\) to \(L^p(\R^2)\). Applying~\eqref{graph-cosine}
in both coordinates and averaging the four signs as in
Section~\ref{sphere-intro} gives
\begin{equation}\label{graph-circle}
 (A_t^{X_\delta}g)|_{e\times e'}
 =\big(A_t P^\delta_{e,e'}g\big)|_{e\times e'},
\end{equation}
where \(A_t\) is the ordinary circular mean. Bourgain's maximal
theorem~\cite{Bourgain86} and summation over the bounded number
of edge pairs prove the first assertion for smooth data compactly
supported in the open edge rectangles. By density the estimate
and~\eqref{graph-circle} extend to all \(L^p\) data. Indeed the
maximal bound gives convergence in \(L^p_x(C[0,T])\) of the means
of smooth approximations for every \(T>0\).
\par
\textit{Contraction of the edge.} Apply~\eqref{graph-delay} on
\(\Gamma_\delta\) to
\(J_\delta h\), \(h\in L^p(\Gamma_0)\). Here \(h_\pm^c=0\),
\(a=\delta\) and \(r=-1/3\). Replacing \(T_\delta\) by the identity
gives the solution
\[
 W_\pm^*=\tfrac23 B_\mp-\tfrac13 W_\mp^*
         =\tfrac34 B_\mp-\tfrac14 B_\pm .
\]
Since \(W_\pm-W_\pm^*=(T_\delta-\id)W_\pm^*
-\tfrac13T_\delta(W_\mp-W_\mp^*)\), we obtain
\[
 \max_\pm\|W_\pm-W_\pm^*\|_p
 \le \tfrac32\max_\pm\|(T_\delta-\id)W_\pm^*\|_p
 \longrightarrow0
\]
by continuity of translation. For a half-line \(i\) at either end,
\(s\mapsto U_i(-s)\) therefore converges in \(L^p(\R_+)\) to
\[
 \tfrac23(B_\pm+W_\pm^*)-h_i
 =\tfrac12(B_-+B_+)-h_i .
\]
This is precisely~\eqref{graph-rule} at the vertex of degree four.
Thus \(E_i^{\Gamma_\delta}J_\delta h\to E_i^{\Gamma_0}h\) in
\(L^p(\R)\).
\par
For the central edge \(c=(0,\delta)\) oriented from left to right,
the extension equals \(W_-(s)\) for \(s>0\) and
\(W_+(\delta-s)\) for \(s<0\). By continuity of translation it
converges in \(L^p(\R)\) to the function equal to \(W_-^*(s)\) for
\(s>0\) and \(W_+^*(-s)\) for \(s<0\).
\par
Tensoring with \(E_{e'}^Y\) preserves these strong limits, first
on finite sums of simple tensors and then by uniform boundedness
and density. On \(i\times e'\), where \(i\) is any of the four
half-lines, the \(L^p\) norm of the maximal error is bounded by
\[
 C_p\|P^\delta_{i,e'}J_\delta f-P^0_{i,e'}f\|_{L^p(\R^2)}
 \longrightarrow0
\]
by~\eqref{graph-circle} and Bourgain's theorem. On \(c\times e'\)
we have \(J_\delta A_t^{X_0}f=0\). Write \(g_\delta=P^\delta_{c,e'}
J_\delta f\), let \(g_*\) be its \(L^p(\R^2)\) limit and put
\(Mg=\sup_{t>0}|A_tg|\). Then
\[
 \|Mg_\delta\|_{L^p(c\times e')}
 \le C_p\|g_\delta-g_*\|_{L^p(\R^2)}
 +\|\mathbf1_{(0,\delta)\times\R}Mg_*\|_{L^p(\R^2)}.
\]
Since \(Mg_*\in L^p(\R^2)\), the second term tends to zero by
absolute continuity of the integral. Summing over the edge pairs
proves the claim.
\end{proof}

If several finite edges meet at a vertex, transmitted waves can
also return. For which such networks is the maximal bound uniform
as these edges shrink? In Section~\ref{graph-energy} we examine the
effect of the contraction in Proposition~\ref{graph-limit} on energy
transport.

\subsection{Bochner--Riesz means}\label{spectralconseq}
For Corollary~\ref{br-cor} put \(m_R(\xi)=(1-|\xi|^2/R^2)_+^\alpha\) and
\(K_R(v)=\chi(\e v)\check m_R(v)\), with \(\chi\in C_c^\infty(\R^n)\)
radial and equal to one near zero.
Then \(\widehat K_R=m_R*\eta_\e\) for a common approximate identity.
Uniform convergence to \(m_R\) gives \(B_{K_R}f\to S_R^\alpha f\) in \(L^2\).
\par
For \(n=2\) and \(\alpha=1/2\), \(2Rm_R(\xi)\) is the vertical chord
length at \(\xi\) in the ball of radius \(R\) in \(\R^3\).
Slicing perpendicular to \(e_1\) gives
\(8\pi R\check m_R(te_1)=\int_{-R}^R(R^2-s^2)e^{its}\,ds\).
Hence by polar coordinates in \(B_{K_R}\),
\[
 S_R^{1/2}f=\lim_{\e\downarrow0}\int_0^\infty
 \chi(\e te_1)A_t^Lf\,w_R(t)\,dt,\qquad
 w_R(t)=2\pi t\check m_R(te_1)=\frac{\sin(Rt)-Rt\cos(Rt)}{Rt^2}.
\]
Thus \(R\) determines the weight of the signed arcs in Figure~\ref{fig:crossed}
as the travel time \(t\) varies. Since \(w_R\notin L^1\), estimating
\(A_t^Lf\) by the spherical maximum gives no bound.
\par
For~\eqref{roughBR} put \(E=\ell^\infty(F)\) for finite \(F\subset(0,\infty)\).
Translating all \(m_R\) by the same vector conjugates the family by one
modulation. For \(2\le p<\infty\), \eqref{uniform-upper}, Minkowski's inequality and the Euclidean
maximal estimate~\cite[Theorem~10.1]{O} give
\(\mathcal B_p(K;E)\lesssim\mathcal C_p(K;E)\lesssim\|\eta_\e\|_1\lesssim1\)
uniformly in \(F,\e\). For \(f\in L^2\cap L^p\) apply Fatou's lemma along a
common subsequence.
\par
By spectral calculus \((1+L)^k S_R^\alpha f\) depends continuously on \(R\) in \(L^2\).
For \(k>n/4\), \((1+L)^{-k}:L^2\to L^\infty\) by the proof of
Lemma~\ref{cutoffs}. Thus \(S_R^\alpha f\) is locally uniformly continuous
in \(L^\infty\). Considering all pairs of rational radii gives a continuous
representative in \(R\) off one null set. Monotone convergence and density
give~\eqref{roughBR} as in Section~\ref{sphere-proof}, with duality at fixed \(R\) for \(p<2\).

\smallskip\noindent\textit{The Fourier symbol at an interface.}
With \(a\) as in Section~\ref{br-results} put \(P=-\p_z(a\p_z)\) and
\(u(t)=\cos(t\sqrt P)f\), \(f\in H^1(\R)\).
Testing with \(\phi(t,-z)\) on the left and \(\phi(t,z/2)\) on the right
shows that \(u(t,-y)+2u(t,2y)\) solves the free Neumann problem for \(y>0\).
The weights are the Jacobians. Even reflection gives \(3u(t,0)=f(-t)+2f(2t)\) for \(t>0\).
\par
For \(m(s)=(1-s^2)_+^{1/2}\), slicing the unit disc gives
\(4\pi k(t)=\int_{|x|<1}e^{itx_1}\,dx\), where \(k=\check m\).
Thus \(k(t)=O(|t|^{-3/2})\) by the divergence theorem and stationary
phase on the circle.
Cosine inversion converges in \(H^1\), where evaluation at zero is continuous, so
\[
 3[m(\sqrt P)f](0)=2\int_{-\infty}^0 k(z)f(z)\,dz
                  +2\int_0^\infty k(z/2)f(z)\,dz .
\]
Cutoff and dominated convergence give \(3b(\eta)=G(-\eta)+2G(2\eta)\), where
for \(\operatorname{Im}w>0\)
\[
 G(w)=2\int_0^\infty k(t)e^{iwt}\,dt
 =\frac i\pi\int_{-1}^1\frac{\sqrt{1-s^2}}{w-s}\,ds
 =i(w-\sqrt{w^2-1}).
\]
We used \(s=\cos\theta\), \(v=\tan(\theta/2)\) and the root asymptotic
to \(w\). The boundary value \(m+iH\) gives Figure~\ref{fig:interface-symbol}.
In \(2H(2\eta)-H(\eta)\) the leading terms of
\(H(s)=1/(2s)+1/(8s^3)+O(|s|^{-5})\) cancel, giving
\(b(\eta)=-i/(32\eta^3)+O(|\eta|^{-5})\).

\subsection{Restriction and extension}\label{restrictionconseq}
For \(q<\infty\) a plane wave has infinite \(L^q(\R^n)\) norm.
In Corollary~\ref{ext-cor} we therefore apply~\eqref{forward} after
integrating over the sphere. For \(v(y)=e^{i\lambda y}\)
on the line, apply~\eqref{der} to
\(v(y)\chi(y/M)\) with \(\chi\in C_c^\infty(\R)\) equal to one near zero.
These functions and their first derivatives are uniformly bounded for \(M\ge1\).
Dominated convergence in~\eqref{ordered} gives \(b(T_bv)'=i\lambda T_{1/b}v\)
weakly. Applying this identity with \(1/b\) gives
\(-(b(T_bv)')'=\lambda^2 bT_bv\).
\par
With \(\Phi=(\Phi_j)_j\) as in Section~\ref{travel}, normalise
\(b_j(-\infty)=1\) and put
\(\mathcal T v=[(\bigotimes_j T_{b_j})v]\circ\Phi\).
Taking products with \(\lambda=R\omega_j\) and returning to
physical coordinates gives \(L\psi_{R,\omega}=R^2\psi_{R,\omega}\)
weakly for \(\psi_{R,\omega}=\mathcal T(e^{iR\omega\cdot y})\).
\par
By~\eqref{forward} and the Jacobian of \(\Phi^{-1}\),
\(\|\mathcal T\|_{q\to q}\le\Lambda^{n/(2q)}\exp(\tfrac12\sum_j\TV(\log a_j))\).
Absolute convergence in~\eqref{ordered} lets us pass \(\mathcal T\)
through the sphere integral. Thus by~\cite[Corollary~9.3]{O},
\[
 \|E_{L,R}g\|_q=\|\mathcal T[(Eg)(R\,\cdot)]\|_q
 \lesssim R^{-n/q}\|Eg\|_q\lesssim R^{-n/q}\|g\|_r .
\]
For test functions \(f\), Fubini gives
\(\langle\mathcal F_L f(R\,\cdot),g\rangle=\langle f,E_{L,R}g\rangle\).
Taking the supremum over \(\|g\|_r\le1\) proves the restriction
estimate, including \(r=\infty\).

\subsection{Rough density and stiffness}\label{section:density}
\begingroup
\setlength{\baselineskip}{0.95\baselineskip}
\setlength{\abovedisplayskip}{4pt plus 2pt minus 1pt}
\setlength{\belowdisplayskip}{4pt plus 2pt minus 1pt}
For \(L\) in~\eqref{operator} the wave speed and impedance in the
\(j\)-th coordinate both equal \(\sqrt{a_j(x_j)}\) at \(x_j\).
When density and stiffness vary independently, it suffices for
local smoothing to control the variation of the impedance.
The speed may be any measurable function subject to ellipticity.
\par
Let the density \(w_j\) and stiffness \(k_j\) be bounded measurable
functions of \(x_j\) with a common positive lower bound. Put
\(w(x)=\prod_j w_j(x_j)\). On \(L^2(w\,dx)\) define
\[
 H=-\sum_j w_j^{-1}\p_{x_j}(k_j\p_{x_j})
 \quad\text{by the form}\quad
 \mathcal Q[f]=\int_{\R^n}\sum_j\frac{k_j}{w_j}|\p_{x_j}f|^2w\,dx,
 \qquad f\in H^1.
\]
The speed \(c_j\), travel time \(\Phi_j\) and impedance \(b_j\) are given by
\[
 c_j=\sqrt{k_j/w_j},\qquad \Phi_j(x)=\int_0^x\frac{du}{c_j(u)},\qquad
 b_j=\sqrt{w_jk_j}\circ\Phi_j^{-1}.
\]
\begin{corollary}\label{weights}
The estimates~\eqref{ls} and~\eqref{annular} hold for \(H\) if the
measures \(\mu_j=\tfrac12D\log b_j\) are finite or, more generally,
if \(|\mu_j|\) satisfy~\eqref{windows} in travel time. For fixed
coefficient bounds the estimates are uniform when
\(\max_j\TV(\log b_j)\le\pi-\kappa\), \(\kappa>0\).
\end{corollary}
\begin{proof}
Use the mass coordinates \(z_j=Z_j(x_j)=\int_0^{x_j}w_j(u)\,du\).
Then \(dz=w\,dx\) and, for \(f=v\circ Z\),
\(\p_{x_j}f(x)=w_j(x_j)(\p_{z_j}v)(Z(x))\). Hence
\[
 \mathcal Q[f]=\int_{\R^n}\sum_j\widetilde a_j(z_j)|\p_{z_j}v|^2\,dz,
 \qquad \widetilde a_j(Z_j(x_j))=(w_jk_j)(x_j)=b_j(\Phi_j(x_j))^2.
\]
Thus \(\tfrac14|D\log\widetilde a_j|\) is the image of \(|\mu_j|\)
under the increasing bi-Lipschitz map \(Z_j\circ\Phi_j^{-1}\).
Hence~\eqref{windows} holds after shortening the intervals if
necessary, and \(\TV(\log\widetilde a_j)=2\TV(\log b_j)\).
Unitary conjugation and \(w\,dx\asymp dx\) now give~\eqref{annular}.
\par
Composition with \(Z^{-1}\) may fail to preserve \(W^{s,p}\) for \(s>1\).
To prove~\eqref{ls}, pull back~\eqref{smoothrem} and Lemma~\ref{cosine}
using only \(L^p\) and \(W^{1,p}\). Differentiating each cosine at
most once gives~\eqref{mixed} in the original coordinates.
With the cutoffs \(P_B\) of Proposition~\ref{offdiag}, put \(A=\{j:B_j>K\}\).
Bernstein's inequality in \(x\) and division by \(i\xi_j\) on each
band \(j\in A\) in the propagation variables give
\[
 \|\p_{u,A}F_{f_K}\|_{L^p_{u,x}}\lesssim K^{|A|}\|f_K\|_p,\qquad
 \|P_BF_{f_K}\|_{L^p_{u,x}}\lesssim
 \Big(\prod_{j\in A}K/B_j\Big)\|f_K\|_p .
\]
For \(R\gg K\) a dominant coordinate has \(B_j\asymp R\), giving
\(K/R\). Summing~\eqref{box} over the remaining scales as in
Proposition~\ref{offdiag} and applying~\eqref{localineq} gives~\eqref{offdiagbound}.
For \(R\lesssim K\) the unrestricted annular bound suffices.
\par
Below \(K\) the integration by parts in~\eqref{lowhigh} would
differentiate \(w\), so we forgo the gain \(R/K\). Summing
\(h(R)R^{\sigma_p}\) for \(2\le R\le K\), using~\eqref{smoothrem}
at \(R=1\) and summing as in Section~\ref{separated-proof} above \(K\) gives
\[
 \|e^{it\sqrt H}f_K\|_{L^p(I\times\R^n)}
 \lesssim K^{\sigma_p}h(K)
 \big(1+\mathbf1_{\{\sigma_p=0\}}\log(2+K)\big)\|f_K\|_p .
\]
Take \(h(R)=R^\e\), \(0<\e<\min\{1,s-\sigma_p\}\). The sum converges
since \(\|f_K\|_p\lesssim K^{-s}\|f\|_{W^{s,p}}\).
\end{proof}
To prescribe \(c_j,b_j\) take \(k_j=c_j(b_j\circ\Phi_j)\) and
\(w_j=(b_j\circ\Phi_j)/c_j\). A speed jump at constant impedance
causes no reflection. If \(k_j=w_j\) jumps from one to three, the
speed stays one and the left reflection coefficient is \(-1/2\)
by~\eqref{scattering}.
\endgroup

\section{Kakeya estimates and reflected rays}\label{rays}
A classical Kakeya set in \(\R^n\) contains a unit line segment in every
direction. In a layered medium we ask that it contain a path of
unit travel time in every \emph{initial} direction. Even after fixing
the starting point and direction we can choose at each interface
whether to follow the reflected or the transmitted branch.
\par
In the example of Section~\ref{rays-intro} all the paths can start
at the same point and remain in an arbitrarily thin slab by
reflecting at every encounter. A normally incident ray simply
retraces the same short segment. Yet after \(k\) reflections only
\(9^{-k}\) of the initial energy remains in the slab. Thus a region can contain a
whole path in every initial direction and still record very little
energy on average in most directions.
\par
For a fixed finite family of layers these Kakeya sets have full
Hausdorff dimension. By unfolding the paths we obtain weighted
Kakeya and Nikodym estimates uniform in the layer spacing for
bounded logarithmic variation.
\par
In their bilinear argument, Rozendaal and Schippa~\cite[(3.36)]{RS}
restrict the wave packet frequencies and count the curved tubes that meet
a given spacetime cube. Here we weight each visit to a spatial region
by its duration and the energy carried by the branch.
\begingroup
\setlength{\baselineskip}{0.95\baselineskip}
\setlength{\abovedisplayskip}{4pt plus 2pt minus 1pt}
\setlength{\belowdisplayskip}{4pt plus 2pt minus 1pt}
\subsection{Directly transmitted rays}\label{direct-rays}
Suppose first that we follow the transmitted branch at every
interface. Uniform ellipticity alone makes the travel time map
\(y=\Phi(x)\), \(\Phi_j(x_j)=\int_0^{x_j}a_j(u)^{-1/2}\dd u\),
bi-Lipschitz, even for measurable coefficients. This single map
straightens all the rays. In physical coordinates the ray from
\(x\) with travel direction \(\omega\in\sph\) is
\[
 \gamma_{x,\omega}(s)=\Phi^{-1}(\Phi(x)+s\omega),\qquad 0\le s\le1.
\]
In travel coordinates we average over a ball moving along the ray.
This definition also counts repeated visits to a region when
a reflected ray retraces its path. Put
\[
 B_\delta g(y)=\frac1{|B(0,\delta)|}\int_{|z-y|<\delta}|g(z)|\,dz,\qquad
 \mathcal A_\delta g(y,\omega)=\int_0^1 B_\delta g(y+s\omega)\,ds .
\]
For \(0<\delta\le1\) define
\[
 \mathcal K_\delta g(\omega)=\sup_{y\in\R^n}\mathcal A_\delta g(y,\omega),
 \qquad
 \mathcal N_\delta g(y)=\sup_{\omega\in\sph}\mathcal A_\delta g(y,\omega).
\]
A straight ray spends at most \(2\delta\) units of time within distance
\(\delta\) of any given point. Fubini therefore bounds
\(\mathcal A_\delta g\) by a dimensional constant times the average
of \(|g|\) on the \(\delta\)-neighbourhood of the segment. Put \(D_\delta=[\log(2/\delta)]^{4/p_c}\). The Kakeya and
Nikodym estimates of \cite[Corollary~9.1 and (9.7)]{O} give
\begin{equation}\label{euclideankakeya}
 \norm{\mathcal K_\delta g}_{L^n(\sph)}
 +\norm{\mathcal N_\delta g}_{L^n(\R^n)}
 \lesssim_n D_\delta\norm g_n.
\end{equation}
Indeed the exponent in \cite[(9.7)]{O} is \(2A\) with \(A=2/p_c\).
A segment starting at \(y\) is among the segments through \(y\).
\par
Put \(d_\Phi(x,z)=|\Phi(x)-\Phi(z)|\). Define
\(\mathcal K^\Phi_\delta,\mathcal N^\Phi_\delta\) using \(\gamma_{x,\omega}\)
and Lebesgue averages on \(d_\Phi\)-balls. For \(g=f\circ\Phi^{-1}\)
the average of \(|f|\) on such a ball about \(x\) is
\[
 \frac{\int_{B(\Phi(x),\delta)}|g(v)|\,J(v)\,dv}
      {\int_{B(\Phi(x),\delta)}J(v)\,dv},
 \qquad J(v)=|\det D\Phi^{-1}(v)|.
\]
Since \(\ell^{n/2}\le J\le\Lambda^{n/2}\) almost everywhere,
this is comparable to \(B_\delta g(\Phi(x))\). Applying
\eqref{euclideankakeya} and changing variables once more gives
\begin{equation}\label{straight}
 \norm{\mathcal K^\Phi_\delta f}_{L^n(\sph)}
 +\norm{\mathcal N^\Phi_\delta f}_{L^n(dx)}
 \lesssim_{n,\ell,\Lambda}D_\delta\norm f_n.
\end{equation}
Bi-Lipschitz comparison gives the same bounds for Euclidean balls in
physical coordinates. The map \(\Phi\) also preserves Hausdorff dimension.
\subsection{Splitting at an interface}
Suppose now that in each coordinate the impedance \(b_j\) is a step function with finitely many jumps in
travel time. At a jump \(z\) let
\[
 h_{j,z}=\tfrac12\log\frac{b_j(z+)}{b_j(z-)},\qquad
 V_j=\sum_z |h_{j,z}|.
\]
Write \(\rho_{j,z}=|\tanh h_{j,z}|\) and
\(\tau_{j,z}=\operatorname{sech}h_{j,z}\) as in \eqref{scattering}.
To identify the energy weights, consider a plane wave \(u=b_j^{-1/2}\operatorname{Re}(F e^{i(k\cdot y-\nu t)})\)
in a constant layer, where \(\nu=|k|>0\). Multiplication of the wave
equation by \(u_t\) gives the normal energy flux
\(-a_j u_t\p_{x_j}u=-b_j u_t\p_{y_j}u\). Its average over a period is
\(\nu k_j|F|^2/2\). The temporal and tangential frequencies agree
across the interface, so \(|k_j|\) is unchanged. For incidence from
one side the fractions of incoming flux reflected and transmitted
are therefore \(\rho_{j,z}^2\) and \(\tau_{j,z}^2\). Reflection
reverses the \(j\)-th velocity component in travel coordinates.
\par
From \((y,\omega)\) launch a ray of weight one. At each encounter
split the weight \(w\) into \(w\rho_{j,z}\) and \(w\tau_{j,z}\).
Write \(w_\gamma(s)\) for the weight of branch \(\gamma\) at time \(s\).
Simultaneous encounters act independently in each coordinate.
At an initial interface continue the line backwards to determine
the incident side. A zero velocity component gives no crossings.
Finitely many layers give only finitely many encounters in unit time.
For \(\beta=1,2\), define
\begin{equation}\label{split}
 \mathcal A_{\delta,\beta}g(y,\omega)
 =\int_0^1\sum_{\gamma\ {\rm at}\ s}
 w_\gamma(s)^\beta B_\delta g(\gamma(s))\,ds .
\end{equation}
As in Section~\ref{direct-rays}, take the supremum over \(y\) for
\(\mathcal K_{\delta,\beta}\) and over \(\omega\) for
\(\mathcal N_{\delta,\beta}\), allowing outer norms.
For \(\beta=1\) we sum absolute amplitudes. At a jump from \(1\)
to \(2\) these are \(1/3\) and \(2\sqrt2/3\), whose sum exceeds one.
The energy fractions \(1/9\) and \(8/9\) sum to one.
\par
For \(\beta=2\) choose reflection and transmission with probabilities
\(\rho_{j,z}^2\) and \(\tau_{j,z}^2\). The random ray \(\Gamma\)
then follows branch \(\gamma\) at time \(s\) with probability
\(w_\gamma(s)^2\). Thus \eqref{split} gives the expected integral of
\(B_\delta g\) along \(\Gamma\). For \(g=\mathbf1_D\) this is the time
average of the energy recorded in \(D\) when each branch's energy
is spread uniformly over its ball. This model omits interference.
\par
\smallskip\noindent\textit{Two nearby interfaces.}
Take impedance
\(2\) in \(0<y_1<\delta\) and \(1\) outside, with all other impedances constant. From \(y=(\delta/2,0,\ldots,0)\),
a ray reflecting at every encounter stays in
\([0,\delta]\times[-1,1]^{n-1}\) for one unit of time in every
initial direction (Figure~\ref{fig:zigzag}). For the indicator
\(g_\delta\) of the \(\delta\)-neighbourhood of this box the average
along each chosen path is one, but \(\|g_\delta\|_n\lesssim\delta^{1/n}\).
Thus no loss \(\delta^{-\e}\), \(\e<1/n\), suffices for a supremum
over branches uniformly in the spacing, even at fixed variation.
\par
For the random ray the mean time to first transmission is
\(5\delta/(8|\omega_1|)\) by Section~\ref{rays-intro} when \(\omega_1\ne0\).
Within \(2\delta/|\omega_1|\) of transmission the ball leaves the
support of \(g_\delta\). Thus \(\mathcal A_{\delta,2}g_\delta(y,\omega)
\lesssim\min\{1,\delta/|\omega_1|\}\), whose \(L^n(\sph)\) norm is
\(O_n(\delta^{1/n})\) by summing dyadic bands in \(|\omega_1|\).
Theorem~\ref{raytheorem} allows the starting point \(y\) to vary with \(\omega\).
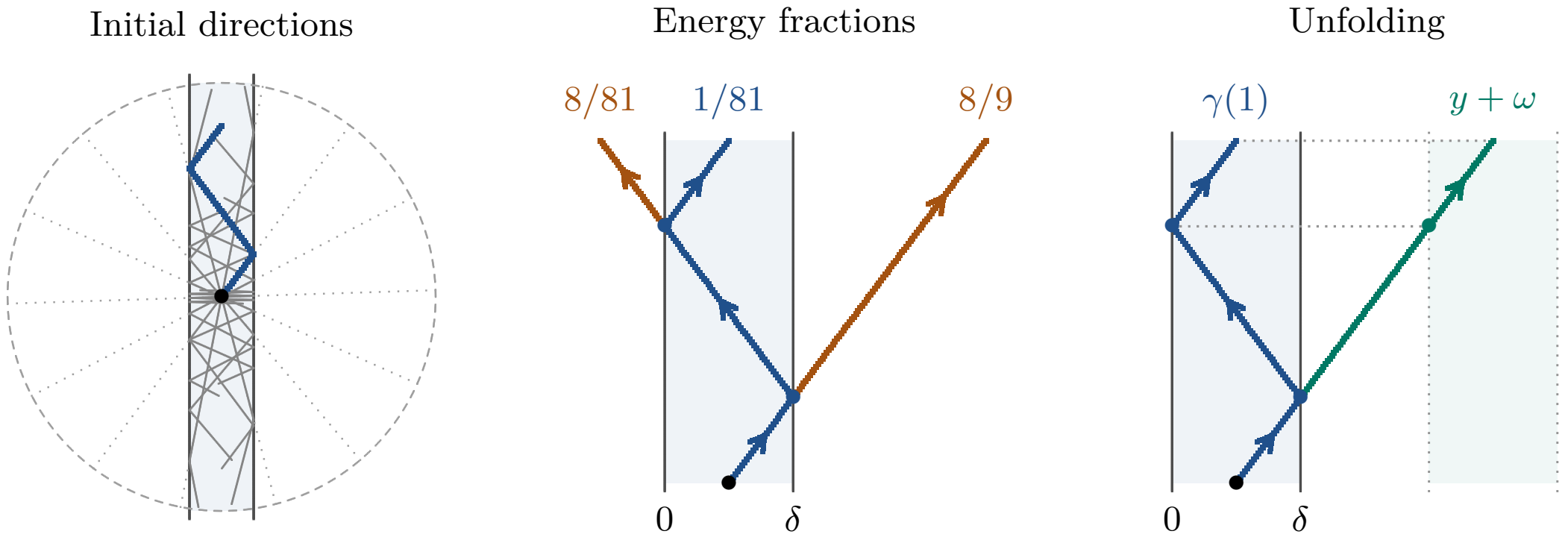
\begin{figure}[htbp]
\centering
\definecolor{sblue}{HTML}{20508B}
\definecolor{sor}{HTML}{A45210}
\definecolor{sgreen}{HTML}{007964}
\setlength{\unitlength}{1pt}
\begin{picture}(420,135)%
\footnotesize%
\put(62.000,129.000){\makebox(0,0){\color{black}Initial directions}}%
\put(204.000,129.000){\makebox(0,0){\color{black}Energy fractions}}%
\put(351.000,129.000){\makebox(0,0){\color{black}Unfolding}}%
\put(53.90,6.00){\color{sblue!7}\rule{16.20pt}{108.00pt}}%
{\color{black!70}\linethickness{0.65pt}\qbezier(53.900,4.000)(53.900,60.000)(53.900,116.000)}%
{\color{black!70}\linethickness{0.65pt}\qbezier(70.100,4.000)(70.100,60.000)(70.100,116.000)}%
{\color{black!38}\linethickness{0.45pt}\qbezier(116.000,60.000)(115.984,60.918)(115.969,61.836)}%
{\color{black!38}\linethickness{0.45pt}\qbezier(115.868,63.767)(115.789,64.681)(115.709,65.596)}%
{\color{black!38}\linethickness{0.45pt}\qbezier(115.474,67.515)(115.331,68.422)(115.188,69.329)}%
{\color{black!38}\linethickness{0.45pt}\qbezier(114.820,71.227)(114.614,72.122)(114.408,73.016)}%
{\color{black!38}\linethickness{0.45pt}\qbezier(113.908,74.884)(113.640,75.762)(113.372,76.640)}%
{\color{black!38}\linethickness{0.45pt}\qbezier(112.743,78.469)(112.415,79.326)(112.086,80.183)}%
{\color{black!38}\linethickness{0.45pt}\qbezier(111.331,81.964)(110.944,82.796)(110.556,83.628)}%
{\color{black!38}\linethickness{0.45pt}\qbezier(109.679,85.351)(109.235,86.155)(108.790,86.958)}%
{\color{black!38}\linethickness{0.45pt}\qbezier(107.795,88.616)(107.295,89.386)(106.795,90.156)}%
{\color{black!38}\linethickness{0.45pt}\qbezier(105.687,91.740)(105.135,92.474)(104.583,93.207)}%
{\color{black!38}\linethickness{0.45pt}\qbezier(103.366,94.711)(102.764,95.404)(102.163,96.097)}%
{\color{black!38}\linethickness{0.45pt}\qbezier(100.844,97.512)(100.196,98.161)(99.547,98.810)}%
{\color{black!38}\linethickness{0.45pt}\qbezier(98.133,100.130)(97.441,100.732)(96.748,101.335)}%
{\color{black!38}\linethickness{0.45pt}\qbezier(95.246,102.553)(94.513,103.105)(93.780,103.658)}%
{\color{black!38}\linethickness{0.45pt}\qbezier(92.196,104.768)(91.427,105.268)(90.657,105.769)}%
{\color{black!38}\linethickness{0.45pt}\qbezier(89.000,106.765)(88.197,107.211)(87.395,107.656)}%
{\color{black!38}\linethickness{0.45pt}\qbezier(85.672,108.535)(84.840,108.923)(84.008,109.312)}%
{\color{black!38}\linethickness{0.45pt}\qbezier(82.229,110.068)(81.372,110.397)(80.515,110.727)}%
{\color{black!38}\linethickness{0.45pt}\qbezier(78.687,111.357)(77.809,111.626)(76.931,111.895)}%
{\color{black!38}\linethickness{0.45pt}\qbezier(75.064,112.396)(74.169,112.603)(73.275,112.810)}%
{\color{black!38}\linethickness{0.45pt}\qbezier(71.377,113.180)(70.470,113.324)(69.564,113.468)}%
{\color{black!38}\linethickness{0.45pt}\qbezier(67.645,113.704)(66.730,113.785)(65.816,113.865)}%
{\color{black!38}\linethickness{0.45pt}\qbezier(63.885,113.967)(62.967,113.984)(62.049,114.000)}%
{\color{black!38}\linethickness{0.45pt}\qbezier(60.115,113.967)(59.199,113.919)(58.282,113.872)}%
{\color{black!38}\linethickness{0.45pt}\qbezier(56.355,113.704)(55.444,113.593)(54.533,113.481)}%
{\color{black!38}\linethickness{0.45pt}\qbezier(52.623,113.180)(51.722,113.005)(50.821,112.830)}%
{\color{black!38}\linethickness{0.45pt}\qbezier(48.936,112.396)(48.049,112.159)(47.163,111.922)}%
{\color{black!38}\linethickness{0.45pt}\qbezier(45.313,111.357)(44.445,111.059)(43.577,110.760)}%
{\color{black!38}\linethickness{0.45pt}\qbezier(41.771,110.068)(40.926,109.710)(40.081,109.351)}%
{\color{black!38}\linethickness{0.45pt}\qbezier(38.328,108.535)(37.510,108.119)(36.692,107.702)}%
{\color{black!38}\linethickness{0.45pt}\qbezier(35.000,106.765)(34.213,106.293)(33.426,105.821)}%
{\color{black!38}\linethickness{0.45pt}\qbezier(31.804,104.768)(31.051,104.242)(30.299,103.716)}%
{\color{black!38}\linethickness{0.45pt}\qbezier(28.754,102.553)(28.041,101.975)(27.327,101.398)}%
{\color{black!38}\linethickness{0.45pt}\qbezier(25.867,100.130)(25.195,99.504)(24.524,98.878)}%
{\color{black!38}\linethickness{0.45pt}\qbezier(23.156,97.512)(22.529,96.840)(21.903,96.169)}%
{\color{black!38}\linethickness{0.45pt}\qbezier(20.634,94.711)(20.056,93.997)(19.478,93.284)}%
{\color{black!38}\linethickness{0.45pt}\qbezier(18.313,91.740)(17.786,90.989)(17.259,90.237)}%
{\color{black!38}\linethickness{0.45pt}\qbezier(16.205,88.616)(15.732,87.829)(15.259,87.042)}%
{\color{black!38}\linethickness{0.45pt}\qbezier(14.321,85.351)(13.904,84.534)(13.487,83.716)}%
{\color{black!38}\linethickness{0.45pt}\qbezier(12.669,81.964)(12.309,81.119)(11.950,80.274)}%
{\color{black!38}\linethickness{0.45pt}\qbezier(11.257,78.469)(10.957,77.601)(10.658,76.733)}%
{\color{black!38}\linethickness{0.45pt}\qbezier(10.092,74.884)(9.854,73.998)(9.616,73.111)}%
{\color{black!38}\linethickness{0.45pt}\qbezier(9.180,71.227)(9.004,70.326)(8.829,69.425)}%
{\color{black!38}\linethickness{0.45pt}\qbezier(8.526,67.515)(8.413,66.604)(8.301,65.693)}%
{\color{black!38}\linethickness{0.45pt}\qbezier(8.132,63.767)(8.083,62.850)(8.035,61.933)}%
{\color{black!38}\linethickness{0.45pt}\qbezier(8.000,60.000)(8.016,59.082)(8.031,58.164)}%
{\color{black!38}\linethickness{0.45pt}\qbezier(8.132,56.233)(8.211,55.319)(8.291,54.404)}%
{\color{black!38}\linethickness{0.45pt}\qbezier(8.526,52.485)(8.669,51.578)(8.812,50.671)}%
{\color{black!38}\linethickness{0.45pt}\qbezier(9.180,48.773)(9.386,47.878)(9.592,46.984)}%
{\color{black!38}\linethickness{0.45pt}\qbezier(10.092,45.116)(10.360,44.238)(10.628,43.360)}%
{\color{black!38}\linethickness{0.45pt}\qbezier(11.257,41.531)(11.585,40.674)(11.914,39.817)}%
{\color{black!38}\linethickness{0.45pt}\qbezier(12.669,38.036)(13.056,37.204)(13.444,36.372)}%
{\color{black!38}\linethickness{0.45pt}\qbezier(14.321,34.649)(14.765,33.845)(15.210,33.042)}%
{\color{black!38}\linethickness{0.45pt}\qbezier(16.205,31.384)(16.705,30.614)(17.205,29.844)}%
{\color{black!38}\linethickness{0.45pt}\qbezier(18.313,28.260)(18.865,27.526)(19.417,26.793)}%
{\color{black!38}\linethickness{0.45pt}\qbezier(20.634,25.289)(21.236,24.596)(21.837,23.903)}%
{\color{black!38}\linethickness{0.45pt}\qbezier(23.156,22.488)(23.804,21.839)(24.453,21.190)}%
{\color{black!38}\linethickness{0.45pt}\qbezier(25.867,19.870)(26.559,19.268)(27.252,18.665)}%
{\color{black!38}\linethickness{0.45pt}\qbezier(28.754,17.447)(29.487,16.895)(30.220,16.342)}%
{\color{black!38}\linethickness{0.45pt}\qbezier(31.804,15.232)(32.573,14.732)(33.343,14.231)}%
{\color{black!38}\linethickness{0.45pt}\qbezier(35.000,13.235)(35.803,12.789)(36.605,12.344)}%
{\color{black!38}\linethickness{0.45pt}\qbezier(38.328,11.465)(39.160,11.077)(39.992,10.688)}%
{\color{black!38}\linethickness{0.45pt}\qbezier(41.771,9.932)(42.628,9.603)(43.485,9.273)}%
{\color{black!38}\linethickness{0.45pt}\qbezier(45.313,8.643)(46.191,8.374)(47.069,8.105)}%
{\color{black!38}\linethickness{0.45pt}\qbezier(48.936,7.604)(49.831,7.397)(50.725,7.190)}%
{\color{black!38}\linethickness{0.45pt}\qbezier(52.623,6.820)(53.530,6.676)(54.436,6.532)}%
{\color{black!38}\linethickness{0.45pt}\qbezier(56.355,6.296)(57.270,6.215)(58.184,6.135)}%
{\color{black!38}\linethickness{0.45pt}\qbezier(60.115,6.033)(61.033,6.016)(61.951,6.000)}%
{\color{black!38}\linethickness{0.45pt}\qbezier(63.885,6.033)(64.801,6.081)(65.718,6.128)}%
{\color{black!38}\linethickness{0.45pt}\qbezier(67.645,6.296)(68.556,6.407)(69.467,6.519)}%
{\color{black!38}\linethickness{0.45pt}\qbezier(71.377,6.820)(72.278,6.995)(73.179,7.170)}%
{\color{black!38}\linethickness{0.45pt}\qbezier(75.064,7.604)(75.951,7.841)(76.837,8.078)}%
{\color{black!38}\linethickness{0.45pt}\qbezier(78.687,8.643)(79.555,8.941)(80.423,9.240)}%
{\color{black!38}\linethickness{0.45pt}\qbezier(82.229,9.932)(83.074,10.290)(83.919,10.649)}%
{\color{black!38}\linethickness{0.45pt}\qbezier(85.672,11.465)(86.490,11.881)(87.308,12.298)}%
{\color{black!38}\linethickness{0.45pt}\qbezier(89.000,13.235)(89.787,13.707)(90.574,14.179)}%
{\color{black!38}\linethickness{0.45pt}\qbezier(92.196,15.232)(92.949,15.758)(93.701,16.284)}%
{\color{black!38}\linethickness{0.45pt}\qbezier(95.246,17.447)(95.959,18.025)(96.673,18.602)}%
{\color{black!38}\linethickness{0.45pt}\qbezier(98.133,19.870)(98.805,20.496)(99.476,21.122)}%
{\color{black!38}\linethickness{0.45pt}\qbezier(100.844,22.488)(101.471,23.160)(102.097,23.831)}%
{\color{black!38}\linethickness{0.45pt}\qbezier(103.366,25.289)(103.944,26.003)(104.522,26.716)}%
{\color{black!38}\linethickness{0.45pt}\qbezier(105.687,28.260)(106.214,29.011)(106.741,29.763)}%
{\color{black!38}\linethickness{0.45pt}\qbezier(107.795,31.384)(108.268,32.171)(108.741,32.958)}%
{\color{black!38}\linethickness{0.45pt}\qbezier(109.679,34.649)(110.096,35.466)(110.513,36.284)}%
{\color{black!38}\linethickness{0.45pt}\qbezier(111.331,38.036)(111.691,38.881)(112.050,39.726)}%
{\color{black!38}\linethickness{0.45pt}\qbezier(112.743,41.531)(113.043,42.399)(113.342,43.267)}%
{\color{black!38}\linethickness{0.45pt}\qbezier(113.908,45.116)(114.146,46.002)(114.384,46.889)}%
{\color{black!38}\linethickness{0.45pt}\qbezier(114.820,48.773)(114.996,49.674)(115.171,50.575)}%
{\color{black!38}\linethickness{0.45pt}\qbezier(115.474,52.485)(115.587,53.396)(115.699,54.307)}%
{\color{black!38}\linethickness{0.45pt}\qbezier(115.868,56.233)(115.917,57.150)(115.965,58.067)}%
{\color{black!37}\linethickness{0.47pt}\qbezier[23](62.000,60.000)(88.987,60.848)(115.973,61.696)}%
{\color{black!48}\linethickness{0.48pt}\qbezier(62.000,60.000)(66.050,60.127)(70.100,60.255)}%
{\color{black!48}\linethickness{0.48pt}\qbezier(70.100,60.255)(62.000,60.509)(53.900,60.764)}%
{\color{black!48}\linethickness{0.48pt}\qbezier(53.900,60.764)(62.000,61.018)(70.100,61.273)}%
{\color{black!48}\linethickness{0.48pt}\qbezier(70.100,61.273)(63.363,61.484)(56.627,61.696)}%
{\color{black!37}\linethickness{0.47pt}\qbezier[23](62.000,60.000)(85.946,72.473)(109.892,84.946)}%
{\color{black!48}\linethickness{0.48pt}\qbezier(62.000,60.000)(66.050,62.110)(70.100,64.219)}%
{\color{black!48}\linethickness{0.48pt}\qbezier(70.100,64.219)(62.000,68.438)(53.900,72.657)}%
{\color{black!48}\linethickness{0.48pt}\qbezier(53.900,72.657)(62.000,76.877)(70.100,81.096)}%
{\color{black!48}\linethickness{0.48pt}\qbezier(70.100,81.096)(66.404,83.021)(62.708,84.946)}%
{\color{black!37}\linethickness{0.47pt}\qbezier[23](62.000,60.000)(78.163,81.628)(94.326,103.256)}%
{\color{black!48}\linethickness{0.48pt}\qbezier(62.000,60.000)(66.050,65.419)(70.100,70.839)}%
{\color{black!48}\linethickness{0.48pt}\qbezier(70.100,70.839)(62.000,81.678)(53.900,92.516)}%
{\color{black!48}\linethickness{0.48pt}\qbezier(53.900,92.516)(57.913,97.886)(61.926,103.256)}%
{\color{black!37}\linethickness{0.47pt}\qbezier[23](62.000,60.000)(67.178,86.499)(72.357,112.998)}%
{\color{black!48}\linethickness{0.48pt}\qbezier(62.000,60.000)(66.050,80.725)(70.100,101.450)}%
{\color{black!48}\linethickness{0.48pt}\qbezier(70.100,101.450)(68.972,107.224)(67.843,112.998)}%
{\color{black!37}\linethickness{0.47pt}\qbezier[23](62.000,60.000)(55.168,86.121)(48.336,112.243)}%
{\color{black!48}\linethickness{0.48pt}\qbezier(62.000,60.000)(57.950,75.485)(53.900,90.970)}%
{\color{black!48}\linethickness{0.48pt}\qbezier(53.900,90.970)(56.682,101.606)(59.464,112.243)}%
{\color{black!37}\linethickness{0.47pt}\qbezier[23](62.000,60.000)(44.511,80.570)(27.022,101.141)}%
{\color{black!48}\linethickness{0.48pt}\qbezier(62.000,60.000)(57.950,64.764)(53.900,69.527)}%
{\color{black!48}\linethickness{0.48pt}\qbezier(53.900,69.527)(62.000,79.054)(70.100,88.581)}%
{\color{black!48}\linethickness{0.48pt}\qbezier(70.100,88.581)(64.761,94.861)(59.422,101.141)}%
{\color{black!37}\linethickness{0.47pt}\qbezier[23](62.000,60.000)(37.318,70.945)(12.636,81.890)}%
{\color{black!48}\linethickness{0.48pt}\qbezier(62.000,60.000)(57.950,61.796)(53.900,63.592)}%
{\color{black!48}\linethickness{0.48pt}\qbezier(53.900,63.592)(62.000,67.184)(70.100,70.776)}%
{\color{black!48}\linethickness{0.48pt}\qbezier(70.100,70.776)(62.000,74.367)(53.900,77.959)}%
{\color{black!48}\linethickness{0.48pt}\qbezier(53.900,77.959)(58.332,79.925)(62.764,81.890)}%
{\color{black!37}\linethickness{0.47pt}\qbezier[23](62.000,60.000)(35.013,59.152)(8.027,58.304)}%
{\color{black!48}\linethickness{0.48pt}\qbezier(62.000,60.000)(57.950,59.873)(53.900,59.745)}%
{\color{black!48}\linethickness{0.48pt}\qbezier(53.900,59.745)(62.000,59.491)(70.100,59.236)}%
{\color{black!48}\linethickness{0.48pt}\qbezier(70.100,59.236)(62.000,58.982)(53.900,58.727)}%
{\color{black!48}\linethickness{0.48pt}\qbezier(53.900,58.727)(60.637,58.516)(67.373,58.304)}%
{\color{black!37}\linethickness{0.47pt}\qbezier[23](62.000,60.000)(38.054,47.527)(14.108,35.054)}%
{\color{black!48}\linethickness{0.48pt}\qbezier(62.000,60.000)(57.950,57.890)(53.900,55.781)}%
{\color{black!48}\linethickness{0.48pt}\qbezier(53.900,55.781)(62.000,51.562)(70.100,47.343)}%
{\color{black!48}\linethickness{0.48pt}\qbezier(70.100,47.343)(62.000,43.123)(53.900,38.904)}%
{\color{black!48}\linethickness{0.48pt}\qbezier(53.900,38.904)(57.596,36.979)(61.292,35.054)}%
{\color{black!37}\linethickness{0.47pt}\qbezier[23](62.000,60.000)(45.837,38.372)(29.674,16.744)}%
{\color{black!48}\linethickness{0.48pt}\qbezier(62.000,60.000)(57.950,54.581)(53.900,49.161)}%
{\color{black!48}\linethickness{0.48pt}\qbezier(53.900,49.161)(62.000,38.322)(70.100,27.484)}%
{\color{black!48}\linethickness{0.48pt}\qbezier(70.100,27.484)(66.087,22.114)(62.074,16.744)}%
{\color{black!37}\linethickness{0.47pt}\qbezier[23](62.000,60.000)(56.822,33.501)(51.643,7.002)}%
{\color{black!48}\linethickness{0.48pt}\qbezier(62.000,60.000)(57.950,39.275)(53.900,18.550)}%
{\color{black!48}\linethickness{0.48pt}\qbezier(53.900,18.550)(55.028,12.776)(56.157,7.002)}%
{\color{black!37}\linethickness{0.47pt}\qbezier[23](62.000,60.000)(68.832,33.879)(75.664,7.757)}%
{\color{black!48}\linethickness{0.48pt}\qbezier(62.000,60.000)(66.050,44.515)(70.100,29.030)}%
{\color{black!48}\linethickness{0.48pt}\qbezier(70.100,29.030)(67.318,18.394)(64.536,7.757)}%
{\color{black!37}\linethickness{0.47pt}\qbezier[23](62.000,60.000)(79.489,39.430)(96.978,18.859)}%
{\color{black!48}\linethickness{0.48pt}\qbezier(62.000,60.000)(66.050,55.236)(70.100,50.473)}%
{\color{black!48}\linethickness{0.48pt}\qbezier(70.100,50.473)(62.000,40.946)(53.900,31.419)}%
{\color{black!48}\linethickness{0.48pt}\qbezier(53.900,31.419)(59.239,25.139)(64.578,18.859)}%
{\color{black!37}\linethickness{0.47pt}\qbezier[23](62.000,60.000)(86.682,49.055)(111.364,38.110)}%
{\color{black!48}\linethickness{0.48pt}\qbezier(62.000,60.000)(66.050,58.204)(70.100,56.408)}%
{\color{black!48}\linethickness{0.48pt}\qbezier(70.100,56.408)(62.000,52.816)(53.900,49.224)}%
{\color{black!48}\linethickness{0.48pt}\qbezier(53.900,49.224)(62.000,45.633)(70.100,42.041)}%
{\color{black!48}\linethickness{0.48pt}\qbezier(70.100,42.041)(65.668,40.075)(61.236,38.110)}%
{\color{sblue}\linethickness{1.35pt}\qbezier(62.000,60.000)(66.050,65.400)(70.100,70.800)}%
{\color{sblue}\linethickness{1.35pt}\qbezier(70.100,70.800)(62.000,81.600)(53.900,92.400)}%
{\color{sblue}\linethickness{1.35pt}\qbezier(53.900,92.400)(57.950,97.800)(62.000,103.200)}%
\put(62.000,60.000){\makebox(0,0){\color{black}\(\bullet\)}}%
\put(173.80,13.00){\color{sblue!7}\rule{32.40pt}{86.40pt}}%
{\color{black!70}\linethickness{0.60pt}\qbezier(173.800,11.000)(173.800,56.200)(173.800,101.400)}%
\put(173.800,4.000){\makebox(0,0){\color{black}\(0\)}}%
{\color{black!70}\linethickness{0.60pt}\qbezier(206.200,11.000)(206.200,56.200)(206.200,101.400)}%
\put(206.200,4.000){\makebox(0,0){\color{black}\(\delta\)}}%
{\color{sor}\linethickness{1.40pt}\qbezier(206.200,34.600)(230.500,67.000)(254.800,99.400)}%
{\color{sor}\linethickness{1.18pt}\qbezier(243.562,81.080)(243.835,83.112)(244.108,85.144)}%
{\color{sor}\linethickness{1.18pt}\qbezier(240.360,83.482)(242.234,84.313)(244.108,85.144)}%
{\color{sor}\linethickness{1.35pt}\qbezier(173.800,77.800)(165.700,88.600)(157.600,99.400)}%
{\color{sor}\linethickness{1.13pt}\qbezier(167.018,90.178)(165.144,91.009)(163.270,91.840)}%
{\color{sor}\linethickness{1.13pt}\qbezier(163.816,87.776)(163.543,89.808)(163.270,91.840)}%
\put(254.800,109.400){\makebox(0,0){\color{sor}\(8/9\)}}%
\put(157.600,109.400){\makebox(0,0){\color{sor}\(8/81\)}}%
\put(190.000,109.400){\makebox(0,0){\color{sblue}\(1/81\)}}%
{\color{sblue}\linethickness{1.45pt}\qbezier(190.000,13.000)(198.100,23.800)(206.200,34.600)}%
{\color{sblue}\linethickness{1.22pt}\qbezier(198.526,21.032)(198.799,23.064)(199.072,25.096)}%
{\color{sblue}\linethickness{1.22pt}\qbezier(195.324,23.434)(197.198,24.265)(199.072,25.096)}%
{\color{sblue}\linethickness{1.45pt}\qbezier(206.200,34.600)(190.000,56.200)(173.800,77.800)}%
{\color{sblue}\linethickness{1.22pt}\qbezier(191.804,57.130)(189.930,57.961)(188.056,58.792)}%
{\color{sblue}\linethickness{1.22pt}\qbezier(188.602,54.728)(188.329,56.760)(188.056,58.792)}%
{\color{sblue}\linethickness{1.45pt}\qbezier(173.800,77.800)(181.900,88.600)(190.000,99.400)}%
{\color{sblue}\linethickness{1.22pt}\qbezier(182.326,85.832)(182.599,87.864)(182.872,89.896)}%
{\color{sblue}\linethickness{1.22pt}\qbezier(179.124,88.234)(180.998,89.065)(182.872,89.896)}%
\put(190.000,13.000){\makebox(0,0){\color{black}\(\bullet\)}}%
\put(206.200,34.600){\makebox(0,0){\color{sblue}\(\bullet\)}}%
\put(173.800,77.800){\makebox(0,0){\color{sblue}\(\bullet\)}}%
\put(301.80,13.00){\color{sblue!7}\rule{32.40pt}{86.40pt}}%
{\color{black!70}\linethickness{0.60pt}\qbezier(301.800,11.000)(301.800,56.200)(301.800,101.400)}%
\put(301.800,4.000){\makebox(0,0){\color{black}\(0\)}}%
{\color{black!70}\linethickness{0.60pt}\qbezier(334.200,11.000)(334.200,56.200)(334.200,101.400)}%
\put(334.200,4.000){\makebox(0,0){\color{black}\(\delta\)}}%
\put(366.60,13.00){\color{sgreen!6}\rule{32.40pt}{86.40pt}}%
{\color{black!42}\linethickness{0.55pt}\qbezier[37](366.600,11.000)(366.600,56.200)(366.600,101.400)}%
{\color{black!42}\linethickness{0.55pt}\qbezier[37](399.000,11.000)(399.000,56.200)(399.000,101.400)}%
{\color{black!42}\linethickness{0.60pt}\qbezier[30](301.800,77.800)(334.200,77.800)(366.600,77.800)}%
{\color{black!42}\linethickness{0.60pt}\qbezier[30](318.000,99.400)(350.400,99.400)(382.800,99.400)}%
{\color{sgreen}\linethickness{1.40pt}\qbezier(334.200,34.600)(358.500,67.000)(382.800,99.400)}%
{\color{sgreen}\linethickness{1.18pt}\qbezier(374.478,84.968)(374.751,87.000)(375.024,89.032)}%
{\color{sgreen}\linethickness{1.18pt}\qbezier(371.276,87.370)(373.150,88.201)(375.024,89.032)}%
\put(366.600,77.800){\makebox(0,0){\color{sgreen}\(\bullet\)}}%
\put(382.800,109.400){\makebox(0,0){\color{sgreen}\(y+\omega\)}}%
\put(318.000,109.400){\makebox(0,0){\color{sblue}\(\gamma(1)\)}}%
{\color{sblue}\linethickness{1.45pt}\qbezier(318.000,13.000)(326.100,23.800)(334.200,34.600)}%
{\color{sblue}\linethickness{1.22pt}\qbezier(326.526,21.032)(326.799,23.064)(327.072,25.096)}%
{\color{sblue}\linethickness{1.22pt}\qbezier(323.324,23.434)(325.198,24.265)(327.072,25.096)}%
{\color{sblue}\linethickness{1.45pt}\qbezier(334.200,34.600)(318.000,56.200)(301.800,77.800)}%
{\color{sblue}\linethickness{1.22pt}\qbezier(319.804,57.130)(317.930,57.961)(316.056,58.792)}%
{\color{sblue}\linethickness{1.22pt}\qbezier(316.602,54.728)(316.329,56.760)(316.056,58.792)}%
{\color{sblue}\linethickness{1.45pt}\qbezier(301.800,77.800)(309.900,88.600)(318.000,99.400)}%
{\color{sblue}\linethickness{1.22pt}\qbezier(310.326,85.832)(310.599,87.864)(310.872,89.896)}%
{\color{sblue}\linethickness{1.22pt}\qbezier(307.124,88.234)(308.998,89.065)(310.872,89.896)}%
\put(318.000,13.000){\makebox(0,0){\color{black}\(\bullet\)}}%
\put(334.200,34.600){\makebox(0,0){\color{sblue}\(\bullet\)}}%
\put(301.800,77.800){\makebox(0,0){\color{sblue}\(\bullet\)}}%
\end{picture}
\caption{In the slab \(0<y_1<\delta\), with \(\delta=3/10\), the blue path
starts at \((\delta/2,0)\) in direction \((3/5,4/5)\). Dotted radii
show the paths without reflection. The middle panel gives the energy
fractions at time one. Unfolding the slab gives the straight
continuation in green.}\label{fig:zigzag}
\end{figure}
\begin{theorem}\label{raytheorem}
Let each impedance have finitely many constant layers. For \(\beta=2\) allow
arbitrary \(V_j\). For \(\beta=1\) suppose that in each coordinate either
\(V_j<\pi/2\) or the hypothesis of \eqref{onejump} holds.
Then for \(0<\delta\le1\),
\begin{equation}\label{weightedK}
 \norm{\mathcal K_{\delta,\beta}g}_{L^n(\sph)}
 +\norm{\mathcal N_{\delta,\beta}g}_{L^n(\R^n)}
 \lesssim_n [\log(2/\delta)]^{4/p_c}\norm g_n\prod_{j=1}^n C_{\beta,j},
\end{equation}
where one can take
\[
 C_{2,j}=1+V_je^{2V_j},\qquad
 C_{1,j}=\sec V_j+\tan V_j\quad (V_j<\pi/2).
\]
For \(C_{1,j}\) one may alternatively use the single-site bound \eqref{onejump}
in any coordinate where its hypothesis holds.
The constants are independent of the number and spacing of the layers.
In physical coordinates the same bounds hold up to the Jacobian
constants in \eqref{straight}. In particular the loss is
\(O_\e(\delta^{-\e})\) for every \(\e>0\).
\end{theorem}

\begin{proof}
\textit{Unfolding the paths.} Reflecting the slab at each encounter
straightens the blue path in Figure~\ref{fig:zigzag}. In general,
fix the signs of the initial velocity,
assigning a zero component either sign. In coordinate \(j\) record
the reflection sites \(z_1,\ldots,z_m\), allowing the empty list.
If \(s_z(u)=2z-u\), the position after these reflections and before the next one is
\[
 s_{z_m}\circ\cdots\circ s_{z_1}(y_j+s\omega_j).
\]
Indeed the next reflected line agrees with the previous one at the time of impact and has the opposite
slope. The combined lists \(H=(H_1,\ldots,H_n)\) thus give an affine
isometry \(U_H\) acting separately on the coordinates. At a time
\(s\) when these are the lists of reflections already made,
\[
 \gamma(s)=U_H(y+s\omega),\qquad
 B_\delta g(\gamma(s))=B_\delta(g\circ U_H)(y+s\omega).
\]
Once \(y,\omega,s\) are fixed, the lists determine at most one
branch, since every intervening crossing must be a transmission.
\par
Suppose each coordinate weight raised to \(\beta\) is bounded by
\(c_j(z_1,\ldots,z_m)\), independently of the starting point, speed
and time, and the sum of these bounds over the lists is at most \(C_{\beta,j}\).
Positivity allows us to extend each list's time interval to all of \([0,1]\). Thus
\[
 \mathcal A_{\delta,\beta}g(y,\omega)
 \le\sum_H\left(\prod_j c_j(H_j)\right)
             \mathcal A_\delta(g\circ U_H)(y,\omega).
\]
Take either supremum and apply Minkowski's inequality and
\eqref{euclideankakeya}. Each \(U_H\) preserves the \(L^n\) norm.
Thus the sum of the list weights controls the cost independently of
\(\delta\). Summing over the initial orthants costs only a dimensional constant.
\par
\textit{Summation of the weights.} For \(\beta=1\), Lemma~\ref{lists}
gives both bounds in each coordinate. For \(\beta=2\), energy
conservation at a fixed starting point does not directly bound the sum
of the separate suprema over starting points. We retain the transmission factors
between successive reflections.
\par
Suppress the coordinate index and write \(V=V_j\). The empty list
has bound one. For a nonempty list bound the first reflection by
\(\rho_{z_1}^2\), discarding earlier transmissions. Its sum over \(z_1\) is at most \(V\), since \(\tanh^2
h\le |h|\). After a reflection at \(z\) the direction is known. In that direction the weight for next
reflecting at \(z'\) is
\[
 \rho_{z'}^2\prod_{u\ {\rm strictly\ between}\ z,z'}\tau_u^2.
\]
List the sites ahead as \(u_1,\ldots,u_N\) in order of encounter.
Since \(\rho_u^2=1-\tau_u^2\), the total weight for the next
reflection is
\[
 \sum_{k=1}^N \rho_{u_k}^2\prod_{l<k}\tau_{u_l}^2
 =1-\prod_{k=1}^N\tau_{u_k}^2
 \le 1-e^{-2V}.
\]
The inequality follows from \(\cosh h\le e^{|h|}\): in either direction
there is a uniformly positive probability of no further reflection.
Discarding transmissions after the last reflection bounds the total
for lists of length \(m\ge1\) by
\(V(1-e^{-2V})^{m-1}\). Including the empty list gives
\[
 C_{2,j}=1+V\sum_{m=1}^\infty(1-e^{-2V})^{m-1}=1+Ve^{2V}.
 \qedhere
\]
\end{proof}

\smallskip\noindent\textit{Size of the observation region.}
Suppose that for every direction in a measurable set
\(\Omega\subset\sph\) we can place the source so that the detector
records a time average of at least \(\theta>0\). Applying
\eqref{weightedK} to \(\mathbf1_D\) gives
\[
 \theta^n|\Omega|\le\|\mathcal K_{\delta,2}\mathbf1_D\|_n^n
 \lesssim_n [\log(2/\delta)]^{2(n-1)} |D|\prod_j C_{2,j}^n .
\]
Thus a region of volume \(O(\delta)\) cannot retain a fixed fraction
of the energy in every direction as \(\delta\to0\) with bounded
variation, even though it can contain an entire path in every direction.

We can also estimate the probability that a random ray spends at
least a prescribed time in \(D\), including all returns. For a
Borel set \(D\subset\R^n\) in travel coordinates write
\(D^{(\delta)}\) for its open \(\delta\)-neighbourhood and put
\(L_D=\int_0^1\mathbf1_D(\Gamma(s))\dd s\). Whenever the ray is in
\(D\), the entire ball of radius \(\delta\) about it lies in
\(D^{(\delta)}\).
\begin{corollary}[Occupation times]\label{occupation}
Under the hypotheses of Theorem~\ref{raytheorem} for \(\beta=2\),
we have, for \(0<\theta,\delta\le1\),
\[
 \int_{\sph}\sup_y\mathbb P_{y,\omega}(L_D\ge\theta)\dd\omega
 \lesssim_n \theta^{-n}[\log(2/\delta)]^{2(n-1)}
 |D^{(\delta)}|\prod_{j=1}^n C_{2,j}^n .
\]
\end{corollary}
\begin{proof}
Let \(M(\omega)\) be the maximum of
\(\mathcal K_{\delta,2}\mathbf1_{D^{(\delta)}}\) over coordinate
sign changes of \(\omega\). Since
\(\mathbf1_D\le B_\delta\mathbf1_{D^{(\delta)}}\), we have
\(\mathbb E_{y,\omega}L_D\le M(\omega)\). By the Markov property of
position and velocity, the same bound holds conditionally for the
remaining time, since reflections only change velocity signs.
\par
Expand \(L_D^n\) and order the times \(s_1<\cdots<s_n\).
Conditioning at \(s_{n-1}\) bounds the expected integral in \(s_n\)
by \(M(\omega)\). Iteration gives
\(\mathbb E_{y,\omega}L_D^n\le n!\,M(\omega)^n\).
Now apply Markov's inequality and~\eqref{weightedK}, using invariance
of surface measure under sign changes.
\end{proof}

\subsection{Hausdorff dimension}
In the slab example the medium varies with \(\delta\). For fixed layers
the dimension conclusion holds however little energy the chosen paths carry.
\begin{corollary}
For a fixed finite set of layers, any set containing a path of unit
travel time in every initial travel direction has Hausdorff dimension \(n\).
\end{corollary}
\begin{proof}
Write \(E\) for the set in travel coordinates. Each path has a
straight initial piece of positive length. A reflection at time zero
can only change coordinate signs. Thus \(\bigcup_{m\ge1}\bigcup_S m S E\),
over positive integers \(m\) and coordinate sign changes \(S\), contains
a unit segment in every direction. Apply \cite[Corollary~9.1]{O},
countable stability of Hausdorff dimension and bi-Lipschitz invariance.
\end{proof}
\subsection{Energy transport on a network}\label{graph-energy}
The energy weights in Theorem~\ref{raytheorem} can depend on the
choice of step approximation to a BV profile.
A jump \(h\ne0\) in \(\tfrac12\log b_j\) transmits an energy fraction
\(\operatorname{sech}^2 h\). Splitting it into \(m\) equal jumps in a
shrinking interval gives direct transmission \(\operatorname{sech}^{2m}(h/m)\to1\).
The network of Section~\ref{graph-means} illustrates why the order of
combining arrivals and squaring amplitudes matters when the two faces
of a layer coalesce.
\par
In Figure~\ref{fig:contract} the ray probabilities are \(P_{ij}=|S_{ij}|^2\)
for the vertex scattering matrix \(S\). From blue to orange the amplitude
after \(k\) round trips is \(u_k=(2/3)^2(1/9)^k\). For edge length
\(\delta>0\) arrivals are \(2\delta\) apart and we add probabilities.
At contraction we add amplitudes first. Thus
\[
 p_\delta=\sum_{k\ge0}|u_k|^2=\frac{(4/9)^2}{1-1/81}=\frac15\quad(\delta>0),
 \qquad
 p_0=\left|\sum_{k\ge0}u_k\right|^2=\left(\frac{4/9}{1-1/9}\right)^2=\frac14.
\]
The difference comes from constructive interference. Although the
spherical means converge by Proposition~\ref{graph-limit}, the ray
transmission probabilities satisfy \(\lim_{\delta\downarrow0}p_\delta\ne p_0\).
\par
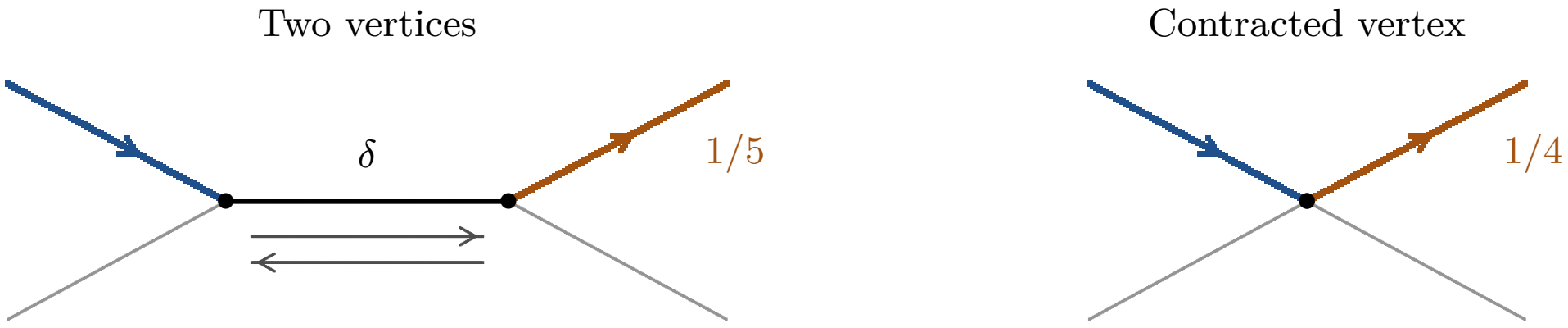
\begin{figure}[htbp]
\centering
\definecolor{sblue}{HTML}{20508B}
\definecolor{sor}{HTML}{A45210}
\definecolor{sgreen}{HTML}{007964}
\setlength{\unitlength}{1pt}
\begin{picture}(420,82)%
\footnotesize%
\put(105.000,76.000){\makebox(0,0){\color{black}Two vertices}}%
{\color{black}\linethickness{1.00pt}\qbezier(72.500,35.000)(105.000,35.000)(137.500,35.000)}%
\put(105.000,46.000){\makebox(0,0){\color{black}\(\delta\)}}%
{\color{black!70}\linethickness{0.70pt}\qbezier(78.500,27.000)(105.000,27.000)(131.500,27.000)}%
{\color{black!70}\linethickness{0.59pt}\qbezier(126.332,24.998)(128.121,25.999)(129.910,27.000)}%
{\color{black!70}\linethickness{0.59pt}\qbezier(126.332,29.002)(128.121,28.001)(129.910,27.000)}%
{\color{black!70}\linethickness{0.70pt}\qbezier(131.500,21.000)(105.000,21.000)(78.500,21.000)}%
{\color{black!70}\linethickness{0.59pt}\qbezier(83.668,23.002)(81.879,22.001)(80.090,21.000)}%
{\color{black!70}\linethickness{0.59pt}\qbezier(83.668,18.998)(81.879,19.999)(80.090,21.000)}%
{\color{black!42}\linethickness{0.65pt}\qbezier(72.500,35.000)(47.500,21.500)(22.500,8.000)}%
{\color{sblue}\linethickness{1.50pt}\qbezier(22.500,62.000)(47.500,48.500)(72.500,35.000)}%
{\color{sblue}\linethickness{1.26pt}\qbezier(47.900,46.009)(49.950,46.040)(52.000,46.070)}%
{\color{sblue}\linethickness{1.26pt}\qbezier(49.802,49.531)(50.901,47.801)(52.000,46.070)}%
\put(72.500,35.000){\makebox(0,0){\color{black}\(\bullet\)}}%
{\color{black!42}\linethickness{0.65pt}\qbezier(137.500,35.000)(162.500,21.500)(187.500,8.000)}%
{\color{sor}\linethickness{1.50pt}\qbezier(137.500,35.000)(162.500,48.500)(187.500,62.000)}%
{\color{sor}\linethickness{1.26pt}\qbezier(163.302,46.659)(164.401,48.389)(165.500,50.120)}%
{\color{sor}\linethickness{1.26pt}\qbezier(161.400,50.181)(163.450,50.150)(165.500,50.120)}%
\put(189.500,46.000){\makebox(0,0){\color{sor}\(1/5\)}}%
\put(137.500,35.000){\makebox(0,0){\color{black}\(\bullet\)}}%
\put(321.000,76.000){\makebox(0,0){\color{black}Contracted vertex}}%
{\color{black!42}\linethickness{0.65pt}\qbezier(321.000,35.000)(296.000,21.500)(271.000,8.000)}%
{\color{sblue}\linethickness{1.50pt}\qbezier(271.000,62.000)(296.000,48.500)(321.000,35.000)}%
{\color{sblue}\linethickness{1.26pt}\qbezier(296.400,46.009)(298.450,46.040)(300.500,46.070)}%
{\color{sblue}\linethickness{1.26pt}\qbezier(298.302,49.531)(299.401,47.801)(300.500,46.070)}%
\put(321.000,35.000){\makebox(0,0){\color{black}\(\bullet\)}}%
{\color{black!42}\linethickness{0.65pt}\qbezier(321.000,35.000)(346.000,21.500)(371.000,8.000)}%
{\color{sor}\linethickness{1.50pt}\qbezier(321.000,35.000)(346.000,48.500)(371.000,62.000)}%
{\color{sor}\linethickness{1.26pt}\qbezier(346.802,46.659)(347.901,48.389)(349.000,50.120)}%
{\color{sor}\linethickness{1.26pt}\qbezier(344.900,50.181)(346.950,50.150)(349.000,50.120)}%
\put(373.000,46.000){\makebox(0,0){\color{sor}\(1/4\)}}%
\put(321.000,35.000){\makebox(0,0){\color{black}\(\bullet\)}}%
\end{picture}
\caption{From the blue to the orange half-line the transmission probability
is \(1/5\) for \(\delta>0\) and \(1/4\) at the contracted vertex.}\label{fig:contract}
\end{figure}
\par
In future work we shall study uniform weighted Kakeya and Nikodym
bounds on products of metric graphs and the limiting law of the random ray as edges
shrink. We shall also consider \emph{dispersing billiards}, in which
parallel rays spread apart on reflection from strictly convex obstacles.
We ask which weights control concentration at nearly tangential collisions
and how long-time bounds relate to escape rates under partial absorption.
\par
\endgroup
\medskip
\begingroup
\small
\noindent\textbf{Use of AI tools.}
During the preparation of this article, the authors used \mbox{ChatGPT-6.3 Astra}
(OpenAI, accessed through ChatGPT) to assist with drafting and revising
the text, performing symbolic and numerical checks, restructuring and
writing out proofs, checking bibliographic details and citations
against the sources, and creating all figures in this article. All AI-assisted material was reviewed and edited
by the authors, who take full responsibility for the content of the article.
\par
\endgroup

\providecommand{\bysame}{\leavevmode\hbox to3em{\hrulefill}\thinspace}

\end{document}